\documentclass[11pt,reqno,twoside]{amsart}
\usepackage[utf8]{inputenc}
\usepackage[T1]{fontenc}
\usepackage{lmodern}
\usepackage{amsmath,amssymb,amsthm,mathtools}
\usepackage{enumitem}
\usepackage[textwidth=5.55in,textheight=8.3in,centering]{geometry}
\usepackage{microtype}
\usepackage{tikz}
\usetikzlibrary{arrows.meta,positioning,calc}
\usepackage{booktabs,array,longtable}
\usepackage{needspace}
\usepackage[pagebackref,colorlinks=true,linkcolor=blue!45!black,citecolor=blue!45!black,urlcolor=blue!45!black]{hyperref}
\hypersetup{pdftitle={Filling functions, distortion and divergence of S-arithmetic groups over global fields},pdfauthor={Ralf K\"ohl}}
\renewcommand*{\backrefalt}[4]{\ifcase#1\relax(Not cited.)\or Cited on p.~#2.\else Cited on pp.~#2.\fi}

\newtheoremstyle{bkwplain}{7pt plus 2pt}{7pt plus 2pt}{\itshape}{\parindent}{\scshape}{.}{.55em}{\thmname{#1}\thmnumber{ #2}\thmnote{ {\upshape(#3)}}}
\newtheoremstyle{bkwdef}{7pt plus 2pt}{7pt plus 2pt}{\upshape}{\parindent}{\scshape}{.}{.55em}{\thmname{#1}\thmnumber{ #2}\thmnote{ {\upshape(#3)}}}
\theoremstyle{bkwplain}
\newtheorem{theorem}{Theorem}[section]
\newtheorem{lemma}[theorem]{Lemma}
\newtheorem{proposition}[theorem]{Proposition}
\newtheorem{corollary}[theorem]{Corollary}

\newtheorem{maincor}{Corollary}

\theoremstyle{bkwdef}
\newtheorem{definition}[theorem]{Definition}
\newtheorem{remark}[theorem]{Remark}
\newtheorem{example}[theorem]{Example}
\numberwithin{equation}{section}
\newcommand{\paperversion}{Version 7.41, January 2, 2027}
\makeatletter
\def\section{\@startsection{section}{1}\z@{1.4\linespacing\@plus\linespacing}{.7\linespacing}{\normalfont\bfseries\centering}}
\def\@secnumfont{\bfseries}
\def\@settitle{\begin{center}\baselineskip18\p@\relax\normalfont\Large\bfseries\@title\end{center}}
\def\@setauthors{\begin{center}\normalsize By \textsc{\authors}\\[4\p@]\small\paperversion\end{center}}
\renewenvironment{proof}[1][\proofname]{\par\pushQED{\qed}\normalfont\topsep6\p@\@plus6\p@\relax\trivlist\item[\hskip\labelsep\hskip\parindent\itshape#1\@addpunct{.}]\ignorespaces}{\popQED\endtrivlist\@endpefalse}
\makeatother

\newcommand{\F}{\mathbb{F}}
\newcommand{\Fq}{\mathbb{F}_q}
\newcommand{\R}{\mathbb{R}}
\newcommand{\Z}{\mathbb{Z}}
\newcommand{\Q}{\mathbb{Q}}
\newcommand{\E}{\mathbb{E}}
\newcommand{\PR}{\mathbb{P}}
\newcommand{\A}{\mathbb{A}}
\newcommand{\OO}{\mathcal{O}}
\newcommand{\Gm}{\Gamma}
\newcommand{\SL}{\mathrm{SL}}
\newcommand{\GL}{\mathrm{GL}}
\newcommand{\Sp}{\mathrm{Sp}}
\newcommand{\FV}{\operatorname{FV}}
\newcommand{\mass}{\operatorname{mass}}
\newcommand{\supp}{\operatorname{supp}}
\newcommand{\diam}{\operatorname{diam}}
\newcommand{\Lip}{\operatorname{Lip}}
\newcommand{\vol}{\operatorname{vol}}
\newcommand{\Ad}{\operatorname{Ad}}
\newcommand{\Lie}{\operatorname{Lie}}
\newcommand{\Stab}{\operatorname{Stab}}
\newcommand{\rk}{\operatorname{rk}}
\newcommand{\pr}{\operatorname{pr}}
\newcommand{\car}{\operatorname{car}}
\newcommand{\dT}{d_{\mathrm{T}}}
\newcommand{\kmin}{k_{\min}}
\newcommand{\bG}{\mathcal{G}}
\newcommand{\bA}{\mathcal{A}}
\newcommand{\bB}{\mathcal{B}}
\newcommand{\bP}{\mathcal{P}}
\newcommand{\bM}{\mathcal{M}}
\newcommand{\bN}{\mathcal{N}}
\newcommand{\bU}{\mathcal{U}}
\newcommand{\bZ}{\mathcal{Z}}
\newcommand{\bH}{\mathcal{H}}
\newcommand{\bT}{\mathcal{T}}
\newcommand{\bQ}{\mathcal{Q}}
\newcommand{\fg}{\mathfrak{g}}
\newcommand{\Fl}{\mathcal{F}}
\newcommand{\Sk}{\mathcal{S}}
\newcommand{\Ve}{\mathcal{V}}
\newcommand{\fa}{\mathfrak{a}}
\newcommand{\rr}{\varrho}
\newcommand{\Cw}{\mathfrak{C}}
\newcommand{\zst}{z^{*}}
\newcommand{\tensor}{\otimes}
\newcommand{\Xinf}{X^{\infty}}
\newcommand{\Xf}{X^{\mathrm f}}
\newcommand{\Lm}{\Lambda}
\newcommand{\Hm}{\mathcal H}
\providecommand{\dist}{\operatorname{dist}}
\newcommand{\Ch}{\operatorname{Ch}}
\newcommand{\op}{\operatorname{op}}
\newcommand{\Pic}{\operatorname{Pic}}
\newcommand{\Xp}{X_{+}}
\newcommand{\Xm}{X_{-}}
\newcommand{\Kp}{K_{+}}
\newcommand{\Km}{K_{-}}
\title[FILLING FUNCTIONS OF $S$-ARITHMETIC GROUPS]{Filling functions, distortion and divergence\\ of $S$-arithmetic groups over global fields}
\author{Ralf K\"ohl}
\address{Mathematisches Seminar, Christian-Albrechts-Universit\"at zu Kiel, Heinrich-Hecht-Platz~6, 24118 Kiel, Germany}
\email{koehl@math.uni-kiel.de}
\thanks{arXiv:2612.48275. Not refereed.}

\newcommand{\TT}{\mathcal{T}}
\newcommand{\kc}{\mathfrak{c}}
\begin{document}
\begin{abstract}
Let $\bG$ be an isotropic, absolutely almost simple group over a global field, $S$ a finite non-empty set of places, and $k$ the sum of the local ranks of $\bG$ over $S$. We prove the conjecture of Bux and Wortman for $S$-arithmetic groups: up to dimension $k-2$, filling a sphere near an orbit in the associated product $X$ of symmetric spaces and buildings costs, up to a constant factor, no more than filling it in $X$. In dimension $k-1$ this fails, exponentially if $S$ contains an archimedean place and completely otherwise. It follows that the filling functions below dimension $k$ are euclidean, and that the Dehn function is quadratic if $k\ge3$. If $k\ge2$, every asymptotic cone is $(k-2)$-connected, and none is $(k-1)$-connected. Every lattice in a connected semisimple Lie group of real rank at least $2$ has linear divergence, as conjectured by Dru\c tu, Mozes and Sapir. Following Bader and Sauer we deduce that lattices in simple groups of rank $r\ge2$ over local fields of positive characteristic have vanishing unitary cohomology in the degrees $1,\dots,r-1$. We also give a new proof of the Rank Theorem of Bux, K\"ohl and Witzel. If $S$ does not contain all archimedean places, the main results hold for $S$-arithmetic approximate groups. The main tool is a height function that agrees near every point with a single Busemann function up to a quadratic error.
\end{abstract}
\maketitle
\setcounter{tocdepth}{1}
\tableofcontents
\section{Introduction}\label{sec:intro}

\subsection{The question}
Let $K$ be a global field, that is, a number field or a global function field, and let $S$ be a finite non-empty set of places of $K$ that contains all archimedean places. Let $\bG$ be a connected, simply connected, absolutely almost simple and $K$-isotropic $K$-group, for example $\SL_n$. The $S$-arithmetic group $\Gm=\bG(\OO_S)$ acts properly on the product
\[
X=\prod_{v\in S}X_v
\]
of the symmetric spaces and euclidean buildings of $\bG$ over the completions $K_v$. Since $\bG$ is $K$-isotropic, the quotient is not compact. How much of the geometry of $X$ is visible in $\Gm$? Suppose that a sphere of dimension $m$ runs close to an orbit of $\Gm$. Since $X$ is contractible, the sphere bounds a ball in $X$. Does it also bound a ball that stays close to the orbit, and how much larger must this ball be?

For $m=0$ this is the question whether $\Gm$ is undistorted. Lubotzky, Mozes and Raghunathan \cite[Theorem~A]{LMR00} answered it for irreducible lattices of total rank at least $2$. Bux and Wortman \cite[Question~1.6]{BW07} (Question~F of the arXiv version) asked for the higher-dimensional statement. The answer should depend only on the sum of the local ranks
\[
k:=\sum_{v\in S}\rk_{K_v}\bG ,
\]
and there should be a change in dimension $k-1$. We show that this is so. Up to dimension $k-2$ it costs no more to fill a sphere near the orbit than to fill it in $X$, up to a constant factor. In dimension $k-1$ it costs exponentially more if $S$ contains an archimedean place, and it is impossible otherwise.

\subsection{The main theorem}\label{ss:main}
All our results follow from one theorem about one function on $X$. Every rational point $\zeta$ of the spherical building of $\bG$ over $K$ gives a multiple $\mu(\zeta)$ of a Busemann function on $X$, normalized in a $\Gm$-invariant way with the help of the product formula. The \emph{Kempf--Rousseau height} is
\[
h(y):=\max\bigl(0,\sup_\zeta\mu_y(\zeta)\bigr),\qquad X_T:=\{y\in X:h(y)\le T\}.
\]
By reduction theory the sets $X_T$ are $\Gm$-cocompact (Proposition~\ref{prop:orbits}), so up to bounded distance they are the neighborhoods of an orbit.

The theorem holds without the assumption that $S$ contains all archimedean places. Let $V_\infty$ be the set of archimedean places. If some of them are missing in $S$, the $(S\cup V_\infty)$-arithmetic group is not discrete in $G=\prod_{v\in S}\bG(K_v)$. But the set of those of its elements whose components at the missing places lie in a fixed compact symmetric neighborhood of $1$, a \emph{window}, is discrete in $G$. It is not a group but an approximate group. The author learned this point of view from Hartnick and Witzel \cite{HW22}. For example, let $W$ be a compact symmetric neighborhood of $1$ in $\SL_n(\R)$. Then
\[
\SL_n(\Z[1/p])_W:=\{\gamma\in\SL_n(\Z[1/p]):\gamma\in W\}
\]
is an approximate subgroup of $\SL_n(\Q_p)$. We write $\Lm$ for the $S$-arithmetic group $\Gm$ or for the $S$-arithmetic approximate group (\S\ref{ss:base}). In both cases the sets $X_T$ are, up to bounded distance, the neighborhoods $N_r(\Lm.o)$ of an orbit in $X$ (Proposition~\ref{prop:orbits}). A reader who cares only about groups takes $S\supseteq V_\infty$ and loses nothing.

\begin{theorem}[Main Theorem]\label{thm:main}
Let $K$ be a global field, $S$ a finite non-empty set of places, $\bG$ simply connected, absolutely almost simple and $K$-isotropic, and $k=\sum_{v\in S}\rk_{K_v}\bG$.
\begin{enumerate}[label=\textup{(\alph*)}]
\item\label{Ma} \textup{(Descent)} For every $T\ge1$ there are $T'$, $C$ such that for $1\le i\le k-1$ and $M>0$ every $M$-Lipschitz map $\partial I^i\to X_T$ extends to a $CM$-Lipschitz map $I^i\to X_{T'}$.
\item\label{Mb} \textup{(Linear fillings)} For every $T\ge1$ there are $T'$, $C$ such that the following holds for $1\le n\le k-1$. Let $f\colon P\to X$ be a Lipschitz map of a finite simplicial complex of dimension at most $n$. There is a Lipschitz map $\Phi\colon f(P)\to X_{T'}$ that is the identity on $f(P)\cap X_T$ such that $f':=\Phi\circ f$ satisfies
\[
\vol_nf'\le C\vol_nf\qquad\text{and}\qquad\Hm^n(f'(P))\le C\,\Hm^n(f(P)).
\]
\item\label{Mc} \textup{(Dimension $k$)} There are $T_0$, $C$ and, for all large $L$, Lipschitz spheres $a_L\colon S^{k-1}\to X_{T_0}$ of volume at most $CL^{k-1}$ such that for every $T\ge T_0$ and all large $L$ the following holds. If $S$ contains an archimedean place, every filling of $a_L$ in $X_T$ has mass at least $e^{cL}$, with $c>0$ independent of $T$. Otherwise $a_L$ is not a boundary in $X_T$, for any coefficients.
\end{enumerate}
\end{theorem}

In \ref{Mb} $\vol_n$ is the $n$-dimensional volume of a map, counted with multiplicity, and $\Hm^n$ is the $n$-dimensional Hausdorff measure of the image. The map $f'$ agrees with $f$ on every set $A\subseteq P$ with $f(A)\subseteq X_T$. Taking for $P$ a ball and for $A$ its boundary sphere we get the statement about spheres and balls. Chains are images of complexes, so \ref{Mb} also contains the statement about cycles and chains (Corollary~\ref{cor:chains}).

\emph{The anisotropic case.} The bound $k-1$ comes from the cusps. Suppose for a moment that $\bG$ is $K$-anisotropic. Then there are no proper parabolic $K$-subgroups, so there are no points $\zeta$, the height is $0$ and $X_T=X$. This agrees with Godement's compactness criterion: $\bG(\A)/\bG(K)$ is compact if and only if $\bG$ is $K$-anisotropic. It was proved by Borel and Harish-Chandra \cite{BHC62} and by Mostow and Tamagawa \cite{MT62} for number fields, and by Harder \cite[Korollar~2.2.7]{Har69} for function fields. In particular, for $S\supseteq V_\infty$ the group $\Gm$ is a uniform lattice in $G$ if and only if $\bG$ is $K$-anisotropic \cite[Theorem~I.3.2.4(b)]{Mar91}, and then it is quasi-isometric to $X$ by the \v{S}varc--Milnor lemma \cite[Proposition~I.8.19]{BH99}. For every $S$ it follows, as in the proof of Proposition~\ref{prop:orbits}, that a neighborhood of $\Lm.o$ is all of $X$. Since $X$ is a CAT(0) space, $\Lm$ is then of type $F_\infty$, which for groups goes back to Serre \cite[Th\'eor\`eme~4, pp.~124--127]{Ser71}, there is no distortion in any dimension, and the filling functions are at most euclidean in \emph{every} dimension by (Iso) in \S\ref{ss:chains}. For $m$-cycles with $m\le k-1$ they are euclidean, because $X$ contains flats of dimension $k$. From now on $\bG$ is $K$-isotropic again.

\subsection{A new proof of the Rank Theorem}
The first consequence concerns finiteness properties.

\begin{maincor}[Rank Theorem]\label{cor:rank}
Let $\bG$, $S$ and $k$ be as in the Main Theorem. If $K$ is a function field, it is enough that $\bG$ is connected, non-commutative, absolutely almost simple and $K$-isotropic.
\begin{enumerate}[label=\textup{(\arabic*)}]
\item If $S$ contains no archimedean place, then $\Lm$ is of type $F_{k-1}$, but not of type $FP_k$ over any commutative ring $R\ne0$.
\item If $S$ contains an archimedean place, then $\Lm$ is of type $F_\infty$.
\end{enumerate}
\end{maincor}

For approximate groups these properties are defined in \S\ref{ss:rank}.

Over function fields, (1) is the Rank Theorem. Its positive half is the theorem of Bux, K\"ohl and Witzel \cite{BKW13}, its negative half the theorem of Bux and Wortman \cite{BW07}. Over number fields (1) is the theorem of Hartnick and Witzel \cite{HW22} about approximate groups. We give a new proof of the positive half and a different proof of the negative half, and both come from the same height function.

\emph{The positive half} follows from part \ref{Ma}, and the weaker form in Theorem~\ref{thm:extend} is enough. We fill a sphere of dimension at most $k-2$ in $X$ and lower the filling step by step until it lies in a fixed sublevel set. This uses reduction theory and the geometry of $\partial X$, but no Morse function on cells, no descending links, no random maps and no matrix coefficients. The proof is complete at the end of Section~\ref{sec:descent}, and a reader who is interested only in the positive half can stop there and pass to \S\ref{ss:rank}. In \cite{BKW13} the work lies in the analysis of the descending links of a Morse function on the cells of $X$. This gives more, a \emph{single} $(k-2)$-connected cocompact subcomplex. With the help of this analysis we find such a set for every $S$ in Appendix~\ref{sec:thick}.

\emph{The negative half} is part \ref{Mc}. The spheres $a_L$ run around a point deep in a cusp, and in a contractible complex of dimension $k$ every filling must pass through this point. The principle is that of \cite{BW07}, see \S\ref{ss:history}. Since $a_L$ is one sphere, the argument works with every ring of coefficients, also with $\Q$. In $K$-rank at least $2$ the construction of $a_L$ uses a random flat, which the proofs in \cite{BW07} and \cite{Gan12} do not need.

The negative half also has a cohomological form. Stuhler \cite{Stu80} for $\SL_2$ and Wortman \cite[Theorem~3]{Wor16} in general proved that $H^k(\Gm,\F_p)$ is infinite for every residually $p$-finite subgroup $\Gm$ of finite index in $\bG(\OO_S)$, where $p$ is the characteristic of $K$. The rational cohomology behaves differently: for a congruence subgroup $\Gm$ of a simply connected simple Chevalley group over $\Fq$, Harder \cite[Satz, p.~136]{Har77} proved that $H^i(\Gm,\Q)=0$ for $i\ne0,k$ and that $H^k(\Gm,\Q)$ has finite dimension. This does not contradict Corollary~\ref{cor:rank}, since finite-dimensional cohomology with coefficients in $\Q$ does not imply type $FP_k$ over $\Q$.

\subsection{Distortion, filling functions and asymptotic cones}\label{ss:results}
For $r\ge0$ let $X(r)$ be the $r$-neighborhood of $\Lm.o$. By the definition in \cite{BW07} $\Lm$ is undistorted up to dimension $d$ if for every $r$ there are $r'\ge r$ and $C$ such that for all $m<d$ every Lipschitz $m$-sphere in $X(r)$ bounds a Lipschitz ball in $X(r')$ whose volume is at most $C\vol(B)+C$ for \emph{every} Lipschitz ball $B$ in $X$ with the same boundary. The largest such $d$ is the \emph{distortion dimension}.

\begin{maincor}[Conjecture of Bux and Wortman]\label{cor:dist}
Let $\bG$, $S$ and $k$ be as in the Main Theorem.
\begin{enumerate}[label=\textup{(\arabic*)}]
\item The distortion dimension of $\Lm$ is equal to $k-1$.
\item If $k\ge2$, then $\Lm$ is undistorted: the metric of $X$ on $\Lm.o$ is equivalent to the word metric of $\Gm$ if $\Lm=\Gm$, and to the restriction of a word metric of the group generated by $\Lm$ in general.
\end{enumerate}
\end{maincor}

This answers the question of Bux and Wortman in its original form, for $S$-arithmetic groups. It also gives their Conjecture~E (in the numbering of the arXiv version) for these groups, namely that the distortion dimension is infinite only if the lattice is cocompact; in positive characteristic they deduced this from the theorem in \cite{BW07}. The converse is the anisotropic case in \S\ref{ss:main}.

Let $\FV^{m+1}_\Lm(V)$ be the largest filling volume of an $m$-cycle of volume at most $V$. For approximate groups filling functions make sense if volumes are counted at a fixed scale (Definition~\ref{def:coarsefv}), and for groups this agrees with the usual definition (Lemma~\ref{lem:agree}).

\begin{maincor}[Filling functions]\label{cor:fill}
Let $\bG$, $S$ and $k$ be as in the Main Theorem.
\begin{enumerate}[label=\textup{(\arabic*)}]
\item $\FV^{m+1}_\Lm(V)\approx V^{(m+1)/m}$ for $1\le m\le k-2$.
\item If $k\ge3$, the Dehn function of $\Lm$ is quadratic.
\item Let $k\ge2$. If $S$ contains an archimedean place, then $\FV^k_\Lm(V)\approx\exp(V^{1/(k-1)})$, and for $k=2$ the Dehn function of $\Lm$ is exponential. Otherwise $\FV^k_\Lm=\infty$.
\end{enumerate}
\end{maincor}

So the behavior of $(k-1)$-cycles depends only on whether $S$ contains an archimedean place. One such place is enough: fillings near $\Lm$ exist, but they can be exponentially large. This includes approximate groups for which some archimedean places are missing, such as $\SL_n(\Z[\sqrt2])_W$ in $\SL_n(\R)$, with a window $W$ for the second embedding of $\Q(\sqrt2)$. If there is none, as for all groups over function fields and for $\SL_n(\Z[1/p])_W$ in $\SL_n(\Q_p)$, then some $(k-1)$-cycles near $\Lm$ have no filling near $\Lm$ at all, and exponential growth is replaced by the failure of the finiteness property $FP_k$. The $(k-1)$-cycles that do have a filling near $\Lm$ also have one of euclidean size (Proposition~\ref{prop:unique}).

For number fields, $S=V_\infty$ and $k\ge3$ part~(1), part~(2) and the lower bound in~(3) are theorems of Leuzinger and Young \cite[Theorems~1.1--1.3]{LY}, see \S\ref{ss:history}. The upper bound in~(3) rests on an argument of Gromov \cite[5.A$_7$]{Gro93}. He carries it out for loops in lattices and remarks that it applies to all filling invariants. For irreducible lattices in semisimple Lie groups of rank at least $2$ Leuzinger \cite[Corollary~5.4]{Leu04} deduced the upper bound $\exp(CV)$ in all dimensions. We carry the argument out for all $S$ with an archimedean place, with a filling close to the given cycle. This gives $\exp(CV^{1/(k-1)})$, which matches the lower bound. The Dehn function measures fillings of loops by discs. It is not determined by $\FV^2$, see \cite{ABDY13}. This is one reason why we work with maps instead of chains.

\begin{maincor}[Asymptotic cones]\label{cor:cones}
Let $\bG$, $S$ and $k$ be as in the Main Theorem and $k\ge2$. Every asymptotic cone of $\Lm$ is $(k-2)$-connected, and none is $(k-1)$-connected.
\end{maincor}

A point is a \emph{cut point} of a path-connected space if its complement is not path-connected. The \emph{divergence} of a finitely generated group measures how long a path must be that avoids a ball: for small $\delta>0$ and $\gamma\ge0$ let $\operatorname{Div}(n)$ be the supremum, over all $a,b,c$ with $d(a,b)\le n$, of the length of a shortest path from $a$ to $b$ outside the ball around $c$ of radius $\delta\min(d(a,c),d(b,c))-\gamma$. Dru\c tu, Mozes and Sapir \cite[Lemma~3.17]{DMS10} showed that it is linear if and only if no asymptotic cone has a cut point, and they conjectured \cite[\S1.5]{DMS10} that this is so for all lattices of higher rank.

\begin{maincor}[Conjecture of Dru\c tu, Mozes and Sapir]\label{cor:divergence}
\begin{enumerate}[label=\textup{(\arabic*)}]
\item Let $\bG$, $S$ and $k$ be as in the Main Theorem and $k\ge2$. If $\mathsf F$ is a compact subset of an asymptotic cone $\Lm_\omega$ of $\Lm$, then $\Lm_\omega\smallsetminus\mathsf F$ is $(k-2)$-connected. In particular $\Lm_\omega$ has no cut point.
\item If in addition $S\supseteq V_\infty$, then $\bG(\OO_S)$ has linear divergence, in every characteristic.
\item Every lattice in a connected semisimple Lie group of real rank at least $2$ has linear divergence.
\end{enumerate}
\end{maincor}

Part~(3) is the conjecture. Its cases known before are listed in \S\ref{ss:history}. For cut points only the case of $K$-rank at least $2$ is needed here, and its proof in \S\ref{ss:cutpoints} is short: the random maps that we use for the linear bound in \ref{Ma} also avoid every given ball with high probability.

Table~\ref{tab:ex} contains some examples. Similar statements hold for reductive groups, with the minimum of the numbers $k$ of the $K$-isotropic simple factors (Theorem~\ref{thm:red}), for general irreducible lattices in semisimple groups over local fields (Corollary~\ref{cor:irred}), and for general irreducible approximate lattices in characteristic zero (Corollary~\ref{cor:lattices}). Following Bader and Sauer we deduce a higher property T: for lattices in simple groups of rank $r\ge2$ over local fields of positive characteristic the unitary cohomology vanishes in the degrees $1,\dots,r-1$ (Corollary~\ref{cor:highert}). In Appendix~\ref{sec:thick} we show that one can replace the pairs $X_T\subseteq X_{T'}$ by a single set at finite Hausdorff distance from $\Lm.o$, which is $(k-2)$-connected in the Lipschitz sense, with linear constants (Corollary~\ref{cor:lipconn}). If $S$ contains no archimedean place, this uses the results on descending links in \cite{BKW13} and the reduction theory of \cite{HW22}. In Appendix~\ref{sec:twin} we show that for the groups $\bG(\Fq[t,t^{-1}])$ and $\bG(\Fq[t])$, with $\bG$ defined over $\Fq$, our height function is the metric codistance of a twin building, which Bux, Gramlich and Witzel \cite{BGW09} and Witzel \cite{Wit12} used for these groups. In Appendix~\ref{sec:ambient} we combine our results with a theorem of Basso, Wenger and Young \cite{BWY}: $\Lm$ is undistorted up to dimension $k-1$ not only in $X$ but in every complete metric space that contains the thick part isometrically. A glossary and an index of notation are at the end.

\begin{table}[ht]
\centering\scriptsize\setlength{\tabcolsep}{3.1pt}
\begin{tabular}{@{}lllllll@{}}\toprule
&&\multicolumn{2}{c}{finiteness type}&\multicolumn{3}{c}{filling functions}\\\cmidrule(r){3-4}\cmidrule{5-7}
$\Lm$&$k$&&known by&$V^{(m+1)/m}$ for&dim.\ $k$&known before\\\midrule
$\SL_n(\Z)$, $n\ge3$&$n-1$&$F_\infty$&\cite{Rag68}&$m\le n-3$&exp.&\cite{LY}; $n=3$: \cite{ECH92}\\
$\SL_n(\Z[\sqrt2])$, $n\ge2$&$2n-2$&$F_\infty$&\cite{Rag68}&$m\le2n-4$&exp.&\cite{LY}; $n=2$: \cite{LP96}\\
$\operatorname{SU}_J(\Z[\sqrt[4]2])$, $n\ge3$&$n$&$F_\infty$&\cite{Rag68}&$m\le n-2$&exp.&\cite{LY}\\
$\SL_n(\Z[1/p])$, $n\ge2$&$2n-2$&$F_\infty$&\cite{BS76}&$m\le2n-4$&exp.&$n=2$: \cite{Tab03}; pol.: \cite{Ces}, \cite{SW26}\\
$\SL_2(\Z[1/pq])$&$3$&$F_\infty$&\cite{BS76}&$m=1$&exp.&pol.: \cite{BEW13}\\
$\SL_2(\OO_S)$, $K=\Fq(t)$&$|S|$&$F_{k-1}$&\cite{Stu80}&$m\le k-2$&&\cite{You14}\\
$\SL_n(\Fq[t])$, $n\ge3$&$n-1$&$F_{n-2}$&\cite{BKW13}&$m\le n-3$&&new\\
$\SL_n(\Fq[t,t^{-1}])$, $n\ge3$&$2n-2$&$F_{2n-3}$&\cite{BKW13}&$m\le2n-4$&&new; pol.: \cite{Ces}\\
unitary forms, $n\ge2$&$n$&$F_{n-1}$&\cite{BKW13}&$m\le n-2$&&new\\\midrule
$\SL_n(\Z[1/p])_W$, $n\ge2$&$n-1$&$F_{n-2}$&\cite{HW22}&$m\le n-3$&&new\\
$\SL_2(\Z[1/pqr])_W$&$3$&$F_2$&\cite{HW22}&$m=1$&&new\\
$\SL_n(\Z[\sqrt2])_W$, $n\ge3$&$n-1$&$F_\infty$&new&$m\le n-3$&exp.&new\\
$\operatorname{SU}_J(\Z[\sqrt[4]2])_W$, $n\ge3$&$1$&$F_\infty$&new&&exp.&distorted: \cite{Mac23}\\
$\SL_2(\Z[\sqrt2])_W$&$1$&$F_\infty$&new&&exp.&distorted: \cite{Mac23}\\\bottomrule
\end{tabular}
\medskip
\caption{\emph{Examples, and what was known.} In the upper half $\Lm$ is a group, in the lower half an approximate group: the index $W$ means that only the elements with image in $W$ are taken, where the window $W$ is a compact symmetric neighborhood of $1$ in $\SL_n(\R)$, with $n=2$ in the rows for $\SL_2$. For $\Z[1/p]$, $\Z[1/pqr]$ and $\Z[\sqrt[4]2]$ the image is that under the inclusion into $\SL_n(\R)$, for $\Z[\sqrt2]$ that under $\sqrt2\mapsto-\sqrt2$. The groups $\operatorname{SU}_J$ are defined in the text above. The third column is sharp: where it says $F_j$, the group is not of type $FP_{j+1}$. The fifth column gives the dimensions $m\ge1$ of cycles with euclidean filling functions; if $m=1$ occurs, the Dehn function is quadratic. In the sixth column ``exp.''\ stands for $\exp(V^{1/(k-1)})$, and for exponential distortion if $k=1$. If it is empty, there are $(k-1)$-cycles without filling. In the last column ``pol.''\ means that only polynomial bounds were known, in all or part of the dimensions in the fifth column, and as far as we know nothing in dimension $k$. ``New'' means that we know of no earlier result, except that all these groups were known to be undistorted for $k\ge2$ \cite{LMR00}. That the groups with \cite{BKW13} in the fourth column are not of type $FP_k$ is due to \cite{BW07}. In \cite{You14} the bound is stated for cycles. For earlier cases see \S\ref{ss:history}, and for the upper bounds in dimension $k$ see the text after Corollary~\ref{cor:fill}. Here $p$, $q$, $r$ are different primes, except in $\Fq$.}\label{tab:ex}
\end{table}

\emph{Unitary forms.} The last row of the upper half of Table~\ref{tab:ex} stands for the following groups. Let $\sigma$ be the automorphism of $\F_{q^2}(t)$ with $\sigma(t)=t^{-1}$ and $\sigma(c)=c^q$ for $c\in\F_{q^2}$. Let $\mathbf H$ be $\SL_{n+1}$ or $\Sp_{2n}$, $n\ge1$, and
\[
\Gm:=\{A\in\mathbf H(\F_{q^2}[t,t^{-1}]):\sigma(A)^{\mathsf T}A=1\},
\]
where $\Sp_{2n}$ belongs to the form with the matrix $J=\bigl(\begin{smallmatrix}0&1\\-1&0\end{smallmatrix}\bigr)$. To find the fixed field $K$ of $\sigma$ take $\epsilon\in\F_{q^2}\smallsetminus\Fq$ and put $x:=(\epsilon t+\epsilon^q)/(t+1)$. Then $\sigma(x)=x$ and $\F_{q^2}(t)=\F_{q^2}(x)$. So $\sigma$ acts on $\F_{q^2}(x)$ through the coefficients, and $K=\Fq(x)$ is a rational function field with $\F_{q^2}(t)$ as its extension of degree $2$ by constants. The places $0$ and $\infty$ are exchanged by $\sigma$. So they lie over one place $s$ of $K$, which has degree $2$ and $K_s\cong\F_{q^2}(\!(t)\!)$, and the ring fixed by $\sigma$ in $\F_{q^2}[t,t^{-1}]$ is $\OO_S$ for $S=\{s\}$.
\begin{itemize}
\item For $\mathbf H=\SL_{n+1}$ the group $\Gm$ is $\bG(\OO_S)$ for the special unitary group $\bG$ of the hermitian form $\sum x_i\sigma(x_i)$, which is defined over $\Fq$. It is isotropic, because $-1$ is a norm from $\F_{q^2}$, and it becomes $\SL_{n+1}$ over $K_s$.
\item For $\mathbf H=\Sp_{2n}$ the elements of $\Gm$ are the symplectic matrices over $\F_{q^2}[t,t^{-1}]$ that commute with the semilinear map $\varphi(x)=J\sigma(x)$, and $\varphi^2=-1$. Choose $c\in\F_{q^2}$ with $c^{q+1}=-1$. Then $c\varphi$ is a semilinear involution. Its fixed vectors form a $K$-space of dimension $2n$, on which a multiple of the symplectic form by an element of $\F_{q^2}^\times$ has values in $K$. As all this is defined over $\Fq$, $\Gm\cong\Sp_{2n}(\OO_S)$.
\end{itemize}
In both cases $k=n$. So all results above hold for these groups, for every $q$.

\emph{Unitary groups over number fields.} Let $K=\Q(\sqrt2)$ and $L=\Q(\sqrt[4]2)$, let $\tau$ be the involution of $L$ over $K$, and for $n\ge3$ let $\bG$ be the special unitary group of $J=\operatorname{diag}(1,\dots,1,-1)$, so
\[
\Gm=\{g\in\SL_n(\Z[\sqrt[4]2])\mid g\,J\,\tau(g)^t=J\}.
\]
At the real place with $\sqrt2>0$ the group is $\SL_n(\R)$, at the other one it is $\operatorname{SU}(n-1,1)$. So $\bG$ has $K$-rank $1$, and $k=n$ for $\Gm$. With a window at the second place we get an approximate group in $\SL_n(\R)$ with $k=n-1$. With a window at the first place we get one in $\operatorname{SU}(n-1,1)$ with $k=1$, which is exponentially distorted. If we replace the entry $-1$ of $J$ by $-\sqrt2$, then the second group becomes the compact group $\operatorname{SU}(n)$. Now $\bG$ is $K$-anisotropic, $\Gm$ is a cocompact lattice in $\SL_n(\R)$, and the Main Theorem does not apply. By \S\ref{ss:main} there is no distortion in any dimension, and the filling functions are at most euclidean in every dimension.

\subsection{The idea of the proof, in an example}\label{ss:sl4}
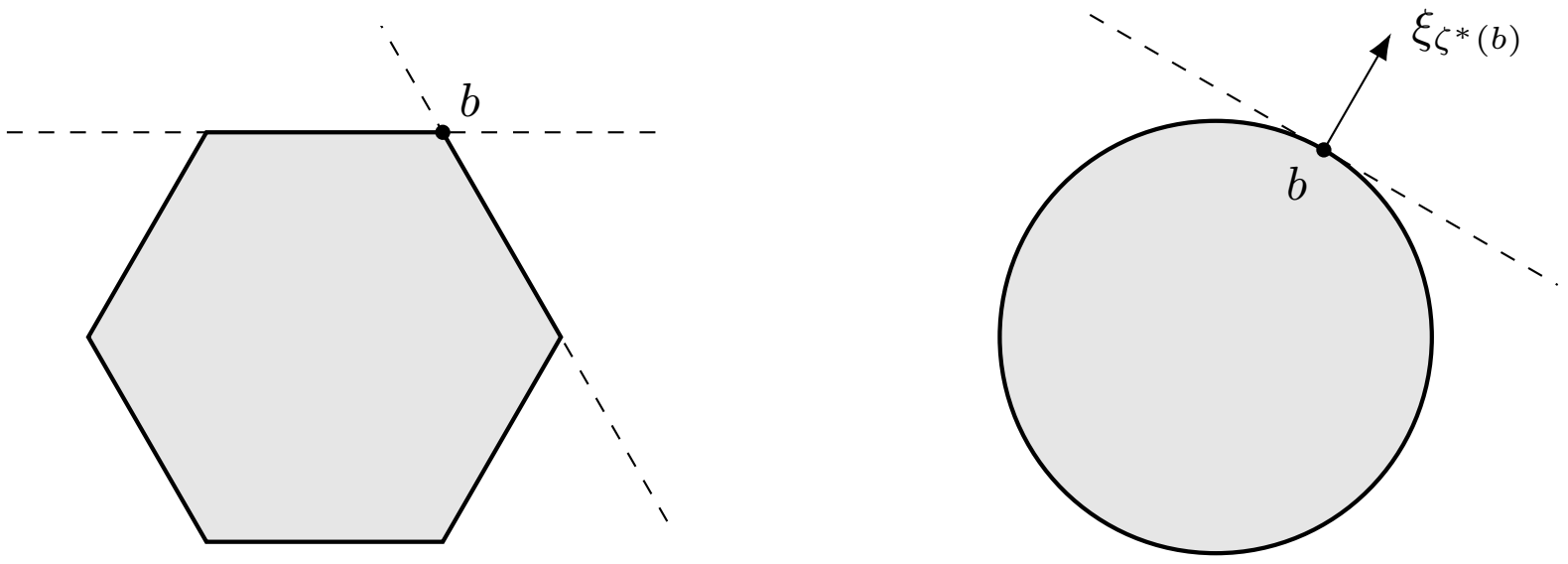
\begin{figure}[ht]
\centering
\begin{tikzpicture}[scale=0.9]
\begin{scope}
\clip (-2.6,-2.3) rectangle (2.6,2.3);
\draw[fill=gray!20,thick] (0:1.75)\foreach \a in {60,120,180,240,300}{ -- (\a:1.75)} -- cycle;
\draw[dashed] ($(0:1.75)!-0.9!(60:1.75)$) -- ($(0:1.75)!1.9!(60:1.75)$);
\draw[dashed] ($(60:1.75)!-0.9!(120:1.75)$) -- ($(60:1.75)!1.9!(120:1.75)$);
\fill (60:1.75) circle (1.6pt) node[above right=-1pt] {\footnotesize $b$};
\end{scope}
\begin{scope}[xshift=6.6cm]
\draw[fill=gray!20,thick] (0,0) circle (1.6);
\draw[dashed] ($(60:1.6)+(150:2)$) -- ($(60:1.6)+(-30:2)$);
\fill (60:1.6) circle (1.6pt) node[below left=-1pt] {\footnotesize $b$};
\draw[-{Latex[length=1.8mm]}] (60:1.6) -- (60:2.6) node[right] {\footnotesize $\xi_{\zeta^*(b)}$};
\end{scope}
\end{tikzpicture}
\caption{\emph{Corners and round sublevel sets.} Left: a sublevel set that is cut out by finitely many horospheres, seen in an apartment. Near a corner no single horosphere approximates it to first order. Right: a sublevel set of the Kempf--Rousseau height. The horosphere through $b$ centered at the Kempf--Rousseau center is tangent to it.}\label{fig:round}
\end{figure}

\emph{A round height.} A set that is cut out by finitely many horospheres has corners. The supremum over \emph{all} rational points makes the sublevel sets round, see Figure~\ref{fig:round}. It is attained at exactly one point $\zeta^*(y)$, the Kempf--Rousseau center of $y$, and near a point $b$ the height is given by a \emph{single} Busemann function up to a quadratic error (Lemma~\ref{lem:P}):
\begin{equation}\label{eq:intro-quad}
\mu_y(\zeta^*(b))\le h(y)\le\mu_y(\zeta^*(b))+C\,\frac{d(y,b)^2}{h(b)}.
\end{equation}
So a set of diameter $\delta H$ at height $H$ sees one horosphere, up to an error of order $\delta^2H$. The new ingredient of this paper is the descent that rests on this estimate. The geometry behind the estimate is known in a neighboring situation: for norms over a non-archimedean field, relative to a trivially valued subfield, Cornut \cite[Theorem~5.8]{Cor18} characterizes the Harder--Narasimhan filtration by the inequality of Lemma~\ref{lem:cos} and deduces that it depends on the norm in a non-expanding way. We use a similar argument over global fields, for all places in $S$ at once. We have not found the form \eqref{eq:intro-quad}, or its use for fillings, in the literature. The map into horospheres is a version of a map of Young \cite{You14}, and the passage from polynomial to linear bounds follows Leuzinger and Young \cite{LY}.

\emph{The descent.} Let $\Gm=\SL_4(\Fq[t])$. Here $S=\{\infty\}$, and $X$ is the Bruhat--Tits building of $\SL_4$ over $\Fq(\!(t^{-1})\!)$, of dimension $k=3$. A vertex $y\in G.o$ is a vector bundle $E_y$ of rank $4$ and degree $0$ on the projective line, trivialized over the affine line. By a theorem of Grothendieck \cite{Gro57}, which holds over every field \cite[Theorem~4.1]{HM82}, $E_y\cong\OO(a_1)\oplus\dots\oplus\OO(a_4)$ with $a_1\ge\dots\ge a_4$ and $\sum a_i=0$, and by Example~\ref{ex:SLn}, with the base point $o_0$ at the place $0$,
\[
h(y)=\sqrt8\,\log q\cdot\bigl(a_1^2+a_2^2+a_3^2+a_4^2\bigr)^{1/2}.
\]
The height does not depend on $S$, see the proof of Corollary~\ref{cor:fqt}. So $h(y)$ measures how far $E_y$ is from being trivial. The Kempf--Rousseau center of $y$ is the Harder--Narasimhan flag \cite{HN75} of $E_y$, weighted by the slopes $a_i$.

\emph{Neighbors with different centers.} Let $E_y=\OO(a)\oplus\OO^2\oplus\OO(-a)$ with $a>0$, and put $H:=h(y)=4a\log q$. The flag of $E_y$ is $\OO(a)\subset\OO(a)\oplus\OO^2\subset E_y$, and no line in the middle part $\OO^2$ is preferred. Now let $0<b\le a$. Each of the $q+1$ lines $\ell$ in $\Fq^2$ gives a vertex $y_\ell$ near $y$: change $\OO^2$ at the place $\infty$ into $\OO(b)\oplus\OO(-b)$, where the summand $\OO(b)$ is spanned by $\ell$ over the affine line. So $y_\ell$ has the type $(a,b,-b,-a)$ instead of $(a,0,0,-a)$. Its flag is a full flag that contains $\ell$, and the $q+1$ flags are different. But the \emph{weighted} flags are close to each other. The centers of $y$ and $y_\ell$ form the angle $\arctan(b/a)$, and those of $y_\ell$ and $y_{\ell'}$ twice this angle.

The heights are close as well. In a flat that contains $y$ and $y_\ell$ the step from $y$ to $y_\ell$ is the vector $(0,b,-b,0)$. It has length $d(y,y_\ell)=\frac ba H$ and is orthogonal to $(a,0,0,-a)$, the direction of the center of $y$. So the function $\mu(\zeta^*(y))$ has the same value $H$ at $y$ and at $y_\ell$, whereas
\[
h(y_\ell)=H\sqrt{1+\tfrac{b^2}{a^2}}\le H+\frac{b^2}{2a^2}\,H=\mu_{y_\ell}(\zeta^*(y))+\frac{d(y,y_\ell)^2}{2h(y)} .
\]
This is \eqref{eq:intro-quad} with $C=\frac12$, and for $b/a\to0$ the quotient of the two error terms tends to $1$. For $b\approx\delta a$ all $y_\ell$ have distance about $\delta H$ from $y$, their centers differ by angles of order $\delta$, and one horosphere describes the height at all of them up to $\frac12\delta^2H$.

\emph{One step.} Let $\alpha$ be a loop of length $M$ in $X_T$, so only bundles with bounded $a_i$ occur on it. It bounds a disc in $X$, the geodesic cone, whose points have height at most $H\approx M$. We lower this disc. Fix a small $\delta>0$ and triangulate the disc such that every triangle has diameter about $\delta H$ in $X$.
\begin{itemize}
\item \emph{Vertices.} Move every vertex of height more than $(1-2\delta)H$ away from its own Kempf--Rousseau center by a distance proportional to $\delta H$, such that its height becomes at most $(1-2\delta)H$. In a suitable flat this shrinks the vector $(a_1,\dots,a_4)$ towards $0$ and keeps its direction.\item \emph{Edges and triangles.} Neighboring vertices may have different Kempf--Rousseau centers, like the $y_\ell$ above, so the old triangles do not fit any more. We fill the edges again, and then the triangles. A loop of length about $\delta H$ below height $H'\approx H$ sees, by \eqref{eq:intro-quad}, a single horosphere up to an error of order $\delta^2H$. Near this horosphere it can be filled by a disc of the same size.
\end{itemize}
The new disc has height at most $(1-2\delta)H+C\delta^2H\le(1-\delta)H$. After about $\log M$ steps the height is bounded, and since every step multiplies the Lipschitz constant by a fixed factor, the final disc is $CM^E$-Lipschitz. So loops in $X_T$ bound discs in $X_{T'}$, and $\Gm$ is finitely presented.

\emph{Where $k$ enters.} To fill a simplex near a horosphere one maps it to the boundary $\partial X$, a spherical building of dimension $k-1$, and flows back along rays. The boundary of a simplex of dimension at most $k-1$ has dimension at most $k-2$. So it can be pushed off the open chambers of $\partial X$ and coned off from an opposite chamber, see Figure~\ref{fig:cone}. In the example this works for edges and triangles. For a tetrahedron it fails, as it must, because $\Gm$ is not of type $F_3$.

\emph{Linear bounds.} The descent costs a power of the height. Following Leuzinger and Young one first makes the filling random. Then it is high only at rare places, and the descent is needed only there. To pay for its loss we stretch the cube on which the filling is defined near these places. This gives discs with a Lipschitz constant at most $CM$. In $K$-rank one no random choice is needed, because the cusps are separated by disjoint horoballs. For $\SL_4(\Fq[t])$ we get discs of area at most $CM^2$, so the Dehn function is quadratic.

\emph{Dimension $k$.} A flat that enters a cusp to depth $L$ and leaves it in all directions gives a $(k-1)$-sphere of size $L$ near the orbit. In a building of dimension $k$ every filling must pass through the deep point. If there is a symmetric space, the filling can go around it, but only at exponential cost.

\begin{figure}[ht]
\centering
\begin{tikzpicture}[scale=.97,
  bx/.style={draw,align=center,font=\footnotesize,inner sep=3.5pt,minimum height=2.5em,text width=9.2em},
  ar/.style={-{Latex[length=2mm]}}]
\node[bx] (H) at (0,0) {Height, reduction theory\\ Sections~\ref{sec:height}, \ref{sec:reduction}};
\node[bx] (C) at (4.7,0) {Cones at infinity\\ Section~\ref{sec:infinity}};
\node[bx] (M) at (9.4,0) {Matrix coefficients\\ \S\ref{ss:mc} ($K$-rank $\ge2$)};
\node[bx] (D) at (0,-1.7) {Descent\\ Section~\ref{sec:descent}};
\node[bx] (Y) at (4.7,-1.7) {Young's map\\ Section~\ref{sec:young}};
\node[bx] (R) at (9.4,-1.7) {\ref{Ma} Linear bound\\ Section~\ref{sec:random}};
\node[bx] (K) at (0,-3.4) {\ref{Mc} Dimension $k$\\ Section~\ref{sec:dimk}};
\node[bx] (L) at (9.4,-3.4) {\ref{Mb} Linear fillings\\ Section~\ref{sec:linear}};
\node[bx,text width=27.5em] (E) at (4.7,-5.1) {Finiteness, distortion, filling functions, asymptotic cones; reductive groups and approximate lattices: Sections~\ref{sec:cor}, \ref{sec:acones}, \ref{sec:reductive}};
\draw[ar] (H) -- (D); \draw[ar] (C) -- (Y); \draw[ar] (Y) -- (D); \draw[ar] (M) -- (R); \draw[ar] (D.south) ++(1.3,0) -- ++(0,-0.25) -| ([xshift=-1cm]R.south);
\draw[ar] (D) -- (K); \draw[ar] (R) -- (L); \draw[ar] (R.south west) -- (K.north east);
\draw[ar] (K.south) -- (K.south |- E.north); \draw[ar] (L.south) -- (L.south |- E.north); \draw[ar] (D.west) -- ++(-0.35,0) |- (E.west);
\end{tikzpicture}
\caption{\emph{Structure of the proof.} The height enters everywhere. Matrix coefficients or, in $K$-rank one, disjoint horoballs are needed for the linear bound and for the spheres in part~\ref{Mc}, but not for the descent.}\label{fig:structure}
\end{figure}
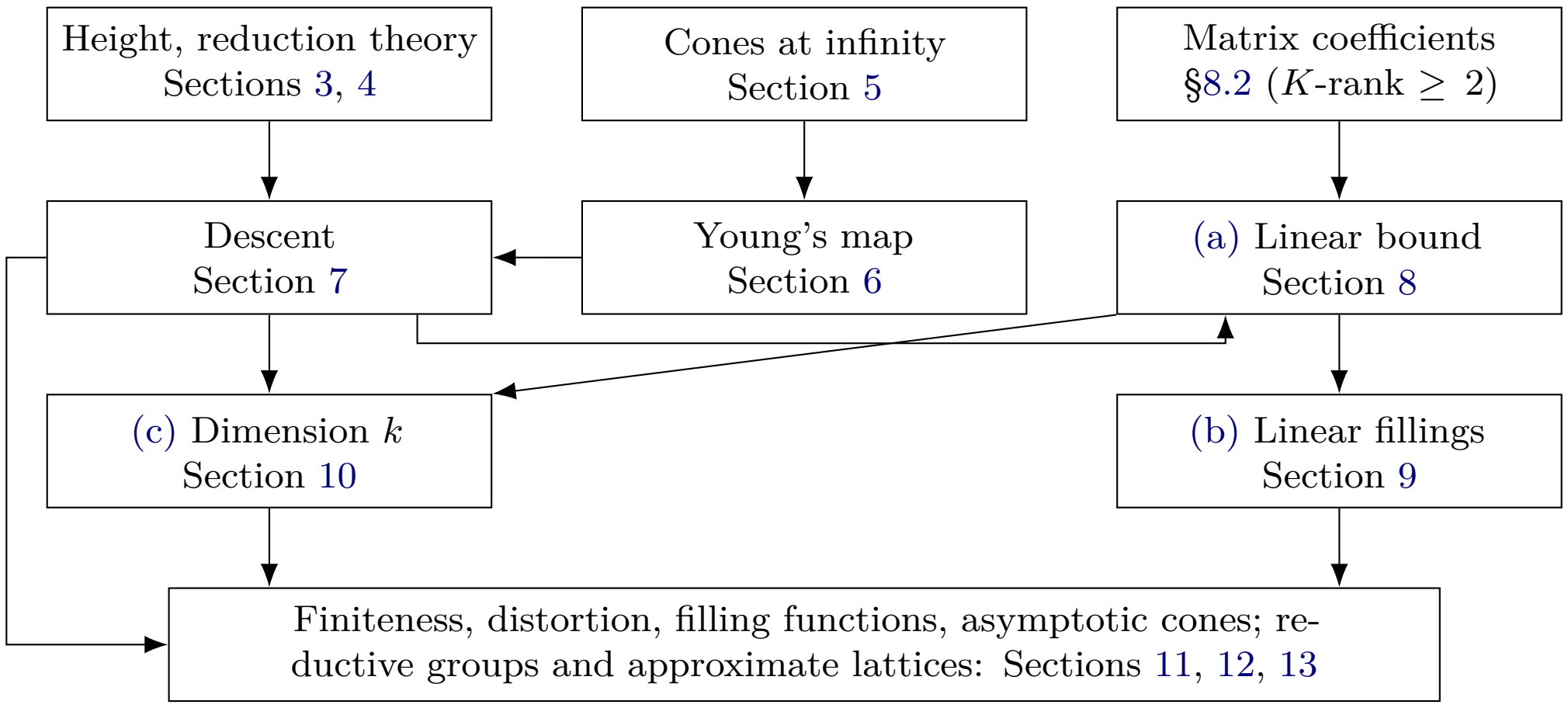

\emph{What depends on what.} Table~\ref{tab:dep} lists the parts of the paper that the results use, besides Sections~\ref{sec:setting}, \ref{sec:height} and~\ref{sec:reduction}. Part~\ref{Mb}, and with it Corollaries~\ref{cor:dist} and~\ref{cor:fill}, can also be proved without the linear bound in part~\ref{Ma}, see \S\ref{ss:second}. So these results do not depend on Lemma~\ref{lem:recursion} and \S\S\ref{ss:linstretch}, \ref{ss:linrefill}, the last and longest step of the proof of the linear bound.

\begin{table}[ht]
\centering\footnotesize
\begin{tabular}{@{}>{\raggedright\arraybackslash}p{0.33\textwidth}>{\raggedright\arraybackslash}p{0.17\textwidth}>{\raggedright\arraybackslash}p{0.42\textwidth}@{}}\toprule
Result&$K$-rank one&$K$-rank at least $2$\\\midrule
Cor.~\ref{cor:rank}(1), positive half&\multicolumn{2}{l}{Sections~\ref{sec:infinity}--\ref{sec:descent}}\\
\ref{Mc}, Cor.~\ref{cor:rank}(1), negative half&\S\ref{ss:disjoint}, Section~\ref{sec:dimk}&Sections~\ref{sec:infinity}--\ref{sec:descent}, \S\ref{ss:mc}, Section~\ref{sec:dimk}\\
\ref{Ma} with a linear bound&\S\ref{ss:disjoint}&Sections~\ref{sec:infinity}--\ref{sec:descent}, \S\S\ref{ss:mc}--\ref{ss:linrefill}\\
\ref{Mb}, Cor.~\ref{cor:dist}, \ref{cor:fill}, \ref{cor:highert}&\S\ref{ss:disjoint}, Sections~\ref{sec:linear}--\ref{sec:cor}&Sections~\ref{sec:infinity}--\ref{sec:descent}, \S\ref{ss:mc}, Sections~\ref{sec:linear}--\ref{sec:cor}, and either \ref{Ma} or \S\S\ref{ss:linflow}, \ref{ss:linmix}, \ref{ss:linmap}, \ref{ss:second}\\
Cor.~\ref{cor:cones}&\multicolumn{2}{l}{as for \ref{Mc}, and \S\S\ref{ss:conesupper}, \ref{ss:coneslower}; \cite{LMR00} or Cor.~\ref{cor:dist}(2)}\\
Cor.~\ref{cor:divergence}, cut points&\S\ref{ss:disjoint}, \cite{DMS10}&as for Cor.~\ref{cor:cones}, without Section~\ref{sec:dimk} and \S\ref{ss:coneslower}, and \S\S\ref{ss:linflow}, \ref{ss:linmix}, \ref{ss:linmap}, \ref{ss:cutpoints}\\
Thm.~\ref{thm:thick}, \ref{thm:ambient}, Cor.~\ref{cor:lipconn}&\multicolumn{2}{l}{as for \ref{Ma}, and Section~\ref{sec:linear}; \cite{BKW13}, \cite{HW22}, \cite{BWY}}\\\bottomrule
\end{tabular}
\medskip
\caption{\emph{Where the weight rests.} The parts of the proof that each result uses. In $K$-rank one parts~\ref{Ma} and~\ref{Mb} also use Sections~\ref{sec:infinity} and~\ref{sec:young}, the triangulations of \S\ref{ss:triang} and two steps of the proof of Lemma~\ref{lem:local}, and part~\ref{Mc} uses Lemmas~\ref{lem:pair} and~\ref{lem:eps}.}\label{tab:dep}
\end{table}

\subsection{History}\label{ss:history}
\emph{Finiteness properties.} The history begins with Nagao \cite{Nag59}, who showed that $\SL_2(\Fq[t])$ is not finitely generated. Behr proved for groups over function fields that $\Gm$ is finitely generated if and only if $k\ge2$ \cite{Beh69}, with a few exceptions that are removed by Harder's reduction theory \cite{Har69}, and finitely presented if and only if $k\ge3$ \cite{Beh98}. Many cases of the second statement were known before, see the survey in \cite[\S1]{Beh87}; in particular $\SL_3(\Fq[t])$ is not finitely presented \cite{Beh79}. Stuhler \cite{Stu80} proved the Rank Theorem for $\SL_2(\OO_S)$. Abels \cite{Abe91} and Abramenko \cite{Abr87} proved it for $\SL_n(\Fq[t])$ and large $q$, and Abramenko \cite{Abr96} extended this to classical groups. Devillers, Gramlich and M\"uhlherr \cite[Theorem~5.5]{DGM09} showed that the unitary forms of $\SL_{n+1}(\F_{q^2}[t,t^{-1}])$ are of type $F_{n-1}$ but not $F_n$, and K\"ohl and Witzel \cite[Theorem~6.1]{KW13} that those of $\Sp_{2n}(\F_{q^2}[t,t^{-1}])$ are of type $F_{n-1}$ but not $FP_n$, if $q$ is large compared with $n$. They filter one half of the twin building by the codistance between a chamber and its image under a flip, and the relative links are generalized Phan geometries. These two papers were forerunners of \cite{BKW13}. See \cite[pp.~312--313]{BKW13} for a detailed account. Bux and Wortman proved the negative half of the Rank Theorem for all groups \cite{BW07}, even over the field $\F_p$, where $p$ is the characteristic, and the positive half for groups of $K$-rank one \cite{BW11}. In the second paper they determined the connectivity of horospheres in euclidean buildings. The positive half in general is the theorem of \cite{BKW13}. For the negative half Bux and Wortman follow a principle that goes back to the proof of Epstein and Thurston that $\SL_3(\Z)$ is not combable \cite{ECH92}: find cycles near the orbit that surround a point deep in a cusp. Their cycles are assembled modulo $p$ from pieces of many apartments. Ours are single spheres, obtained from one flat with a deep center. This gives the result for every ring of coefficients, and over number fields the same spheres have exponential filling volume. Gandini \cite{Gan12} found a very short proof of the negative half over $\Z$, which uses the orders of finite subgroups. Over number fields $S$-arithmetic groups of reductive groups are of type $F_\infty$ by Borel and Serre \cite{BS76}; for arithmetic groups this is due to Raghunathan \cite{Rag68}. Serre \cite[Th\'eor\`eme~4(a)]{Ser71} had shown before \cite{BS76} that $S$-arithmetic subgroups of reductive groups over number fields have subgroups of finite index of type $FL$. In particular they are of type $FP_\infty$. For general algebraic groups Tiemeyer \cite{Tie97} proved a local-global principle for the finiteness properties, which rests on the compactness properties of locally compact groups of Abels and Tiemeyer \cite{AT97}.

\emph{A question.} K\"ohl and Witzel \cite[Theorem~6.11]{KW13} also treat the unitary forms of certain hyperbolic Kac--Moody groups over $\F_{q^2}$. By a theorem of Gramlich and M\"uhlherr \cite[Theorem~1]{GM08} such a unitary form is a lattice in the completion of the Kac--Moody group if $\sum_wq^{-2\ell(w)}$ converges, where $w$ runs through the Weyl group and $\ell$ is the word length. If the Weyl group has $n$ generators, it has at most $n(n-1)^{l-1}$ elements of length $l\ge1$, so the series converges under the assumption on $q$ in \cite{KW13}. Our results do not cover these groups: the apartments are no longer euclidean, and there is no product formula. It would be interesting to know whether the Main Theorem has an analogue for them. There is a natural candidate for the height, the metric codistance of Appendix~\ref{sec:twin}: the function $x\mapsto\frac12d^*(x,\theta(x))$ on one half of the twin building, where $\theta$ is the involution that defines the group. It exchanges the two halves, and $d^*$ is defined as in the appendix, with the hyperbolic metric of the apartments. For the unitary forms in \S\ref{ss:results} this function is the Kempf--Rousseau height, see Proposition~\ref{prop:flip}.

\emph{Approximate groups.} Hartnick and Witzel \cite{HW22} discovered that the Rank Theorem holds over number fields if one passes to approximate groups, and that the difference between the characteristics is due only to the archimedean places. The present paper takes this as its starting point: $S$ is arbitrary, and the proofs do not distinguish between groups and approximate groups. Several of our results answer questions from \cite[Section~1.6]{HW22}, for $S$-arithmetic approximate groups: they are of type $F_\infty$ if $S$ contains an archimedean place, the filling functions change in the critical dimension, and for $k\ge2$ they are undistorted. The last question was asked by Machado. In rank one undistortedness was known to fail \cite[Section~1.2.4]{Mac23}, and in rank at least $2$ Machado extended the theorem of \cite{LMR00} to a weaker property, efficient generation \cite[Theorem~4.2]{Mac23}.

\emph{Distortion and filling functions.} For $k\le2$ the distortion dimension was known; in \cite{BW07} it is deduced from \cite{LMR00} and from work of Leuzinger and Pittet \cite{LP96}, of Behr \cite{Beh98} and of Taback \cite{Tab03}. See also the discussion by Leuzinger in \cite[\S5.3]{Leu14}. Caprace and R\'emy \cite{CR10} gave another proof of undistortedness for twin building lattices, and Bestvina, Eskin and Wortman \cite{BEW13} gave one for $|S|\ge2$, together with polynomial bounds in dimensions below $|S|-1$. Young \cite{You14}, \cite{You16} gave a quantitative version of the result of \cite{BW11} on horospheres and deduced the conjecture for $K$-rank one over function fields. Basso, Wenger and Young generalized the criterion \cite[Theorem~1.3]{You14} to arbitrary ambient spaces \cite[Theorem~1.1]{BWY}. For arithmetic groups of $\Q$-rank one Leuzinger and Young determined the distortion dimension \cite[Theorem~A]{LY17}.

For number fields, $S=V_\infty$ and $k\ge3$ Leuzinger and Young \cite{LY} proved the conjecture for cycles and chains, the euclidean bounds for the filling functions, the quadratic Dehn function and the exponential lower bound in dimension $k$. This confirmed conjectures of Thurston, of Gromov, and of Leuzinger and Pittet \cite{LP96}. The quadratic Dehn function was known for $\SL_n(\Z)$, $n\ge5$, by Young \cite{You13}, and for $\Sp_{2n}(\Z)$, $n\ge5$, by Cohen \cite{Coh17}. The exponential lower bound was known for $\SL_n(\Z)$ by Epstein and Thurston \cite{ECH92}, for $\SL_2(\OO)$ and $\SL_n(\OO)$, where $\OO$ is the ring of integers of a totally real number field, by Pittet \cite{Pit95} and Hattori \cite{Hat95}, for $k=2$ by Leuzinger and Pittet \cite{LP96}, and by Wortman \cite[Theorem~1]{Wor11} if the relative root system over $\Q$ is of type $A_n$, $B_n$, $C_n$, $D_n$, $E_6$ or $E_7$. That filling functions of lattices are at most exponential is due to Gromov \cite[5.A$_7$]{Gro93} and Leuzinger \cite[Corollary~5.4]{Leu04}. Leuzinger and Young introduced random maps into the subject, and at the end of the introduction of \cite{LY} they speculate that their methods extend to $S$-arithmetic groups. Weis \cite{Wei26} uses random choices to push cellular chains into sublevel sets of discrete Morse functions on CAT(0) cube complexes. Recently Sauer and Weis \cite{SW26} showed by homological algebra that $\FV^i_\Gm$ is polynomial for $2\le i\le k_\infty-1$, if $K$ is a number field and $k_\infty$ is the sum of the local ranks at the archimedean places \cite[Theorem~8.5]{SW26}, and they conjecture the same for $2\le i\le k-1$ \cite[Conjecture~8.1]{SW26}. Corollary~\ref{cor:fill} and Theorem~\ref{thm:red}(3) contain this conjecture, with the euclidean exponent. Bader and Sauer \cite[\S6.6]{BaS} use polynomial bounds for filling functions, those of \cite{LY} and \cite{BEW13}, to compare polynomial and ordinary cohomology of arithmetic groups in low degrees. In \cite[Conjecture~86]{BaS2} they conjecture that the filling functions of irreducible $S$-arithmetic lattices are polynomial below the rank, in every characteristic, and they derive consequences for the cohomology of these lattices with unitary coefficients \cite[Theorems~87 and~88]{BaS2}. Corollaries~\ref{cor:fill} and~\ref{cor:irred} prove this conjecture, and Corollary~\ref{cor:polcoh} gives the comparison of polynomial and ordinary cohomology in all degrees below $k$. With it we prove higher property T for lattices in simple groups over local fields of positive characteristic, see Corollary~\ref{cor:highert}. Bader, Dogon, Glasner and Gorfine \cite{BDGG} determine the unitary cohomology of irreducible lattices in characteristic zero below the rank; for non-uniform $S$-arithmetic lattices they assume this conjecture, see Remark~\ref{rem:bdgg}.

\emph{What is new compared with \cite{LY}.} From \cite{LY} we take the idea of random maps, the passage from polynomial to sharp bounds, and the idea to use flats with a deep center for the lower bound. Three things are different.
\begin{itemize}
\item \emph{The polynomial bounds.} In \cite{LY} they come from a retraction of $X$ onto the thick part whose Lipschitz constant grows exponentially, applied to random maps that stay logarithmically close to the thick part. If $S$ contains no archimedean place, there is no such retraction: $X$ is contractible, and by part~\ref{Mc} the sets $X_T$ are not, for large $T$. We obtain the polynomial bounds from the descent. It rests on the height $h$, which near every point is given by a single horosphere up to the quadratic error \eqref{eq:intro-quad}, it is deterministic, and it treats all places at once. It also gives the positive half of the Rank Theorem.
\item \emph{Equidistribution.} In \cite{LY} it is taken from the work of Kleinbock and Margulis \cite{KM99}. We do not use it. In $K$-rank one the horoballs are disjoint, and no equidistribution is needed. In $K$-rank at least $2$ every local factor has rank at least $2$, and one place at a time is enough. There we use the decay of matrix coefficients, with a bound that depends only on the dimensions of the spans of the orbits of the vectors under maximal compact subgroups. Over number fields it follows from the integrability of matrix coefficients \cite{GGN} and the theorem of Cowling, Haagerup and Howe \cite{CHH88}. Over function fields we prove it, in every characteristic, by restriction to a suitable $\SL_2$. Together with the exponential decay of the volume of the cusps it shows that the random map is high only at rare places.
\item \emph{Maps in all dimensions.} For loops, and for Lipschitz extensions with polynomial constants, Leuzinger and Young also work with maps: they extend Lipschitz spheres to balls of logarithmic height and then to balls in the thick part, and they replace a map by one into the thick part without changing it where it already takes values there \cite[Proposition~8.1, Corollary~8.2, Lemma~8.3]{LY}. Their linear bounds for the filling volume in higher dimensions are proved for chains. We compose a given filling with a map that is defined on its image and is the identity on $X_T$. So spheres bound balls of controlled volume in every dimension up to $k-2$, and the same constructions work in the asymptotic cones, for approximate groups, and in dimension $k$ without an archimedean place. In addition the Lipschitz constant of an extension is controlled linearly. For this a random map must be good everywhere at the same time, and there we use the Lov\'asz local lemma.
\end{itemize}

For all global fields Bestvina, Eskin and Wortman \cite[Conjecture~3]{BEW13} conjectured a euclidean isoperimetric inequality for spheres of dimension $m\le k-2$, and in particular a quadratic Dehn function for $k\ge3$. Corollary~\ref{cor:fill} and Theorem~\ref{thm:red}(3) prove this for the Dehn function, and for cycles in place of spheres in all dimensions $1\le m\le k-2$. For spheres and balls see Proposition~\ref{prop:balls}. The following was known about the Dehn function. It is bounded by a polynomial if $|S|\ge3$ \cite[Corollary~5]{BEW13}. If the $K$-type is $A_n$, $n\ge2$, and $|S|\ge2$, Cesa \cite[Theorem~2]{Ces} proved a polynomial bound of degree $3\cdot2^n$. Both results hold over every global field. If $S$ contains only archimedean places, the $K$-rank is one and $k\ge3$, Dru\c tu \cite{Dru98} proved the bound $x^{2+\varepsilon}$ for every $\varepsilon>0$. As far as we know, the euclidean bounds of Corollary~\ref{cor:fill} were open for all function fields and $K$-rank at least $2$, in dimensions $m\ge1$.

\emph{Asymptotic cones.} By Corollary~\ref{cor:cones} every asymptotic cone of $\SL_n(\Z)$, $n\ge3$, is $(n-3)$-connected and none is $(n-2)$-connected. Riley \cite[Question~5.4.4]{Ril06} asked for groups, discrete if possible, whose asymptotic cones are all $n$-connected but not all $(n+1)$-connected. Following Gromov he suggested $\SL_n(\Z)$. He noted that its cones are not all $(n-2)$-connected, by the exponential lower bound of Epstein and Thurston and his theorem in \cite{Ril03}, and that it remains to show that they are $(n-3)$-connected. For $n=1$ the question was answered by Dison, Elder, Riley and Young \cite[Corollary~1.3]{DERY}. For all $n$ such groups are contained in Young's work \cite{You14}, \cite{You16}, although he does not mention asymptotic cones, for instance the groups of $K$-rank one over function fields; his Lipschitz connectedness passes to the cones by \cite[Lemma~3.2]{You14}. An earlier result for loops, in lattices of $\Q$-rank one, is due to Dru\c tu \cite{Dru04}. We have not found the statement for $\SL_n(\Z)$ in the literature.

\emph{Cut points and divergence.} Dru\c tu, Mozes and Sapir \cite{DMS10} noted that the divergence is linear for uniform lattices of higher rank \cite[\S1.5]{DMS10}, and they proved it for irreducible lattices of $\Q$-rank one in semisimple Lie groups of rank at least $2$ and for $\SL_n(\OO_S)$, $n\ge3$, over number fields \cite[Theorem~1.4]{DMS10}, and conjectured it for all lattices of higher rank \cite[\S1.5]{DMS10}. Over function fields Caprace, Dahmani and Guirardel \cite[Theorem~1]{CDG} proved it for twin building lattices, for example for $\SL_n(\Fq[t,t^{-1}])$, and Le~Boudec \cite[Theorem~1.2]{LeB} for $\SL_n(\OO_S)$, $n\ge3$, and for $n=2$ if $|S|\ge2$. In $K$-rank one the absence of cut points follows for every $S$ with $k\ge2$ from \cite[Theorem~5.12 and Lemma~3.17(i)]{DMS10}, which concerns complements of disjoint horoballs in products of symmetric spaces and buildings, and Lemma~\ref{lem:disjoint}. So the contribution of Corollary~\ref{cor:divergence} to the absence of cut points concerns $K$-rank at least $2$. There we know of no proof in the literature, apart from the cases above. For compact sets in place of points, and for higher connectivity, we have not found a predecessor in any case. Although the conjecture is stated for Lie groups, it makes sense for $S$-arithmetic groups in every characteristic, and Corollary~\ref{cor:divergence}(2) answers it there; for approximate groups we only speak about cut points, because \cite[Lemma~3.17]{DMS10} assumes a periodic space.

\emph{Other formulations.} Bux and Wortman ask their question for a non-cocompact irreducible lattice in a semisimple group over local fields. By Margulis' arithmeticity theorem \cite[Theorem~IX.1.11]{Mar91} such a lattice is arithmetic in every characteristic if $k\ge2$ and the semisimple group has no anisotropic factors (in positive characteristic see also Venkataramana \cite{Ven88}): up to a homomorphism with finite kernel and cocompact image it is commensurable to $\bG(\OO_S)$ for an absolutely almost simple group $\bG$ over a global field $K$, which we may assume to be simply connected. As the lattice is not cocompact, $\bG$ is $K$-isotropic and $S$ contains all archimedean places \cite[Remarks~IX.1.6(i) and~(vii)]{Mar91}. So our results apply to it, see Corollary~\ref{cor:irred}. For a cocompact lattice there is no bound on the dimension: it is quasi-isometric to $X$, and its filling functions are at most euclidean in every dimension, as in \S\ref{ss:main}. Young \cite[Conjecture~1.2]{You14} restated the conjecture for cycles and chains in a single set, see Appendix~\ref{sec:thick}. Bestvina, Eskin and Wortman \cite[Conjecture~2]{BEW13} ask for fillings by manifolds of a prescribed topological type, see also \cite[Conjecture~9.10]{Gra}. For Lipschitz maps of compact triangulated manifolds and their volumes this is part~\ref{Mb}. In \cite{BEW13} the volume is the number of vertices of a triangulation. We do not prove it in this form, since a map of small volume need not have a triangulation with few vertices and small images of the simplices.

\subsection{AI disclosure, and what is not proved}
This paper was prepared with substantial help of an AI assistant (Claude, by Anthropic). It was used for finding and writing out proofs, for searching and comparing the literature, for checking the arguments, for drafting and editing the text, and for the figures and the typesetting. The questions, the choice of the approach and many of the ideas and connections to the literature are due to the author; the proofs were worked out in a long exchange with the AI assistant. The author takes full responsibility for all errors.

If $S$ contains an archimedean place, the exact growth of the filling functions in dimensions above $k$ is open, see the end of \S\ref{ss:periodic}.

\emph{Changes since the first version on the arXiv.} The title is different. Part~\ref{Ma} of the Main Theorem now has a linear bound; in version~1 the bound was linear only up to a factor $C^{1+\log^*M}$. New are Corollary~\ref{cor:divergence}, Remark~\ref{rem:families}, \S\ref{ss:second}, \S\ref{ss:balls}, \S\S\ref{ss:cutpoints} and~\ref{ss:rankonecompact}, Corollaries~\ref{cor:localcompact}, \ref{cor:irred}, \ref{cor:polcoh}, \ref{cor:highert} and~\ref{cor:lipconn}, Theorem~\ref{thm:red}(5), Remark~\ref{rem:bdgg}, Appendix~\ref{sec:ambient}, the glossary and the index of notation. The Main Theorem is now Theorem~\ref{thm:main}. Other numbers have changed only in Section~\ref{sec:random}: Lemmas and Propositions 8.2--8.9 of version~1 are now 8.1--8.8, Theorem~8.15 is now Theorem~\ref{thm:lin}, and 8.1 and 8.10--8.14 are no longer needed. In Definition~\ref{def:datum} the function $h$ and the conditions (D1) and (D4) of version~1 have been dropped. Its conditions (D2) and (D3) are now \ref{D2} and~\ref{D3}, and in the latter the bound is now linear.
\section{Setting and tools}\label{sec:setting}

We fix the notation, for an arbitrary finite set $S$ of places, and collect standard tools about CAT(0) spaces and chains. A reader who is interested only in arithmetic groups may assume that $S$ contains all archimedean places. Then $S^+=S$, $\Lm=\Gm$, and all superscripts $+$ and $\flat$ can be ignored.

\subsection{Places and groups}\label{ss:places}
$K$ is a global field, that is, a number field or a global function field, $V_\infty$ is the finite set of its archimedean places, and $S$ is a finite non-empty set of places of $K$. Put
\[
S^+:=S\cup V_\infty,\qquad S^\flat:=S^+\smallsetminus S .
\]
We call the places in $S^\flat$ the \emph{missing} places. $K_v$ is the completion at $v$ and $|\cdot|_v$ the normalized absolute value, so that the product formula $\prod_v|x|_v=1$ holds for $x\in K^\times$. In particular, at a complex place $|\cdot|_v$ is the \emph{square} of the usual absolute value. The scaling of the metric in \S\ref{ss:metric} takes this into account. For non-archimedean $v$ let $\OO_v$ be the valuation ring, $\varpi_v$ a uniformizer and $q_v=|\varpi_v|_v^{-1}$ the order of the residue field. $\A$ is the adele ring and $\log$ the natural logarithm.

Except in Section~\ref{sec:reductive}, and where we say otherwise, $\bG$ is a simply connected, absolutely almost simple and $K$-isotropic $K$-group. Let
\[
r_v:=\rk_{K_v}\bG\ge1,\qquad k:=\sum_{v\in S}r_v,\qquad G:=\prod_{v\in S}\bG(K_v).
\]
Let $\bA_0$ be a maximal $K$-split torus, $V:=X_*(\bA_0)\tensor\R$, $W_0$ the relative Weyl group, $\bP_0$ a minimal parabolic $K$-subgroup containing $\bM_0:=Z_\bG(\bA_0)$, $\bN_0$ its unipotent radical and $\Cw\subset V$ the closed Weyl chamber of $\bP_0$. For each place $v$ let $\bA_v\supseteq\bA_0$ be a maximal $K_v$-split torus.

\subsection{The metric}\label{ss:metric}
For a split torus $\bA$ of $\bG$ over an extension of $K$ let $\fg_\chi$ be the weight spaces of $\bA$ in $\fg=\Lie\bG$ and put
\begin{equation}\label{eq:form}
(\lambda,\mu):=\sum_\chi\dim(\fg_\chi)\,\chi(\lambda)\,\chi(\mu),\qquad\lambda,\mu\in X_*(\bA)\tensor\R .
\end{equation}
This form is positive definite, invariant under the normalizer of $\bA$, and compatible with subtori, field extensions and conjugation. For $a\in\bA_v(K_v)$ let $H_v(a)\in X_*(\bA_v)\tensor\R$ be the vector with $\chi(H_v(a))=\log|\chi(a)|_v$ for all characters $\chi$.

$X_v$ is the symmetric space (for archimedean $v$) or the Bruhat--Tits building of $\bG(K_v)$, which exists for every $\bG$ by \cite[Th\'eor\`eme~5.1.20]{BT84}. We call the maximal flats of a symmetric space apartments as well. The apartment of $\bA_v$ is an affine space over $X_*(\bA_v)\tensor\R$, and we scale the metric $d_v$ so that $a\in\bA_v(K_v)$ translates it by $H_v(a)$, with length measured by \eqref{eq:form}. Put
\[
X:=\prod_{v\in S}X_v,\qquad d^2:=\sum_{v\in S}d_v^2 .
\]
$X$ is a product of a symmetric space $\Xinf$ and a euclidean building $\Xf$. If $S$ contains no archimedean place, there is no factor $\Xinf$. The space $X$ is proper and CAT(0). Indeed, euclidean buildings are complete \cite[Th\'eor\`eme~(2.5.12)]{BT72} and satisfy the inequality (CN) of Bruhat and Tits \cite[Lemme~(3.2.1)]{BT72}, so they are CAT(0) \cite[II.1.9(1)(c)]{BH99}. Symmetric spaces of noncompact type are complete, simply connected and of nonpositive sectional curvature, so they are CAT(0) \cite[Theorems~II.1A.6 and~II.4.1]{BH99}. Products of CAT(0) spaces are CAT(0) \cite[II.1.15(3)]{BH99}. We write $\dT(\xi,\xi')$ for the angular metric on $\partial X$, the supremum over $x\in X$ of the Alexandrov angles at $x$ between the rays to $\xi$ and $\xi'$ \cite[II.9.4]{BH99}. It is the minimum of $\pi$ and the Tits metric of \cite[II.9.18]{BH99}. With $\dT$ the boundary $\partial X$ is the spherical join of the $\partial X_v$ \cite[II.9.11]{BH99}, and it is a CAT(1) space \cite[II.9.13]{BH99}. It is a spherical building of dimension $k-1$, the join of the buildings of parabolic $K_v$-subgroups of $\bG$, and $G$ acts on it strongly transitively by type-preserving isometries \cite[Th\'eor\`eme~5.15]{BT65}. It is not locally finite.

\subsection{Base points and the groups \texorpdfstring{$\Gm$}{Gamma} and \texorpdfstring{$\Lambda$}{Lambda}}\label{ss:base}
Choose in the apartment of each $\bA_v$ a point $o_v$, special if $v$ is non-archimedean. For almost all $v$ we take the hyperspecial point given by a fixed integral model of $(\bG,\bA_0)$, where $\bA_v$ is a maximal split torus of the model containing $\bA_0$. Put
\[
U_v:=\Stab_{\bG(K_v)}(o_v),\qquad o:=(o_v)_{v\in S}\in X,\qquad U:=\prod_{v\in S}U_v .
\]
Let $G^\flat$, $X^\flat$, $o^\flat$ be the products and the base point for the missing places, and $G^+=G\times G^\flat$, $X^+=X\times X^\flat$, $U^+$ and $o^+=(o,o^\flat)$ those for $S^+$. Put
\[
\Gm:=\{\gamma\in\bG(K):\gamma.o_v=o_v\text{ for all }v\notin S^+\}.
\]
$\Gm$ is discrete in $G^+$ and commensurable to $\bG(\OO_{S^+})$. It is a lattice, see Proposition~\ref{prop:red}(4). By strong approximation \cite[Theorem~A]{Pra77}, \cite[Theorem~II.6.8]{Mar91}, $\bG(K)\,G^+$ is dense in $\bG(\A)$, hence
\begin{equation}\label{eq:strong}
\Gm\backslash G^+=\bG(K)\backslash\bG(\A)\big/\textstyle\prod_{v\notin S^+}U_v ,
\end{equation}
and for every $v\in S^+$ the group $\Gm\,\bG(K_v)$ is dense in $G^+$.

If places are missing, $\Gm$ is not discrete in $G$, but it gives rise to an approximate group. A subset $\Lm=\Lm^{-1}\ni1$ of a group is an \emph{approximate subgroup}, or an approximate group, if $\Lm\Lm\subseteq\Lm\Phi$ for a finite set $\Phi$, and two approximate subgroups $\Lm,\Lm'$ are \emph{commensurable} if $\Lm\subseteq\Lm'\Phi$ and $\Lm'\subseteq\Lm\Phi$ for a finite set $\Phi$. We write $\gamma=(\gamma_S,\gamma_\flat)$ for the components of $\gamma\in\Gm$ in $G$ and $G^\flat$. Let $\mathsf W\subset G^\flat$ be a compact symmetric neighborhood of $1$. The \emph{$S$-arithmetic approximate group} with window $\mathsf W$ is
\[
\Lm=\Lm_{\mathsf W}:=\{\gamma_S:\gamma\in\Gm,\ \gamma_\flat\in\mathsf W\}\subset G .
\]
Different windows, and different realizations of $\bG$ as a matrix group, lead to commensurable approximate groups \cite[Section~3]{HW22}. In \cite{HW22} such an approximate group is denoted by $\bG(\OO_S)$. We use this notation only for $S\supseteq V_\infty$, where $\OO_S$ is the ring of $S$-integers. If $S^+=S$, then $G^\flat$ is trivial and $\Lm=\Gm$. This is always so over function fields.

Let $X_\A$ be the set of families $(y_v)_v$ with $y_v\in X_v$ for all places $v$ and $y_v=o_v$ for almost all $v$. The group $\bG(\A)$ acts on it. We identify $y\in X$ with the family that is $o_v$ outside $S$. In this way $X\subseteq X^+\subseteq X_\A$, and $X$ is the slice $X\times\{o^\flat\}$ of $X^+$.

Fix a closed embedding $\bG\to\GL_m$ over $K$. By the Cartan decomposition, for $v\in S$ and $g\in\bG(K_v)$ with $d_v(o_v,g.o_v)\le D$ the entries of $g$ and $g^{-1}$ satisfy
\begin{equation}\label{eq:entries}
\log\max_{i,j}|g^{\pm1}_{ij}|_v\le C(D+1).
\end{equation}

\subsection{Conventions}\label{ss:conv}
For a group acting on a space we write $g.x$ or $gx$ for the image of the point $x$, and always $g.o$, $\Gm.o$, $\Lm.o$ for the base point, its orbit and the corresponding set for $\Lm$.
$C,c>0$ denote constants that depend only on $\bG$, $K$, $S$ and choices made once and for all. They may change from line to line. We write $a\lesssim b$ for $a\le Cb$, and $a\approx b$ for $a\lesssim b\lesssim a$. Lipschitz constants are usually called $M$. $I$ is the unit interval. ``Triangulation of uniform shape'' means that the simplices have finitely many shapes up to similarity.

\subsection{Rays}\label{ss:rays}
For the basic facts on CAT(0) spaces, rays and Busemann functions we refer to \cite[Chapters II.1--II.3, II.8, II.9]{BH99}. For $x\in X$, $\xi\in\partial X$ and $t\ge0$ let $e_x(\xi,t)$ be the point at distance $t$ from $x$ on the ray from $x$ to $\xi$. In a CAT(0) space
\begin{equation}\label{eq:rays}
d\bigl(e_x(\xi,t),e_{x'}(\xi',t')\bigr)\le d(x,x')+|t-t'|+\min(t,t')\,\dT(\xi,\xi').
\end{equation}
The \emph{Busemann function} of a ray $r$ with end point $\xi$ is $y\mapsto\lim_{t\to\infty}(d(y,r(t))-t)$. Up to a constant it depends only on $\xi$, its \emph{center}, and it decreases towards $\xi$. Its level sets are \emph{horospheres}, and its sublevel sets are \emph{horoballs}.

\emph{First variation.} Let $b$ be the Busemann function of $\xi$, let $c$ be a unit-speed geodesic with $c(0)=y$, and let $\varphi$ be the Alexandrov angle at $y$ between $c$ and the ray $r$ from $y$ to $\xi$. Then $b\circ c$ has the right derivative $-\cos\varphi$ at $0$. For distance functions this is \cite[II.3.6]{BH99}, and the general case follows: normalize $b(y)=0$ and put $f_n(s):=d(c(s),r(n))-n$. These functions are convex, vanish at $0$, decrease in $n$, converge to $b\circ c$, and have the right derivative $-\cos\varphi$ at $0$. By convexity $f_n(s)\ge-s\cos\varphi$, hence $b(c(s))\ge-s\cos\varphi$. On the other hand $b(c(s))/s\le f_1(s)/s\to-\cos\varphi$.

\subsection{Chains, nerves, Federer--Fleming}\label{ss:chains}
\emph{Chains.} A \emph{Lipschitz $m$-chain} in a space $\Xi$ is a finite sum $\sum_in_i\sigma_i$ with $n_i\in\Z$ and Lipschitz maps $\sigma_i$ from the standard $m$-simplex to $\Xi$. Chains in this paper are Lipschitz chains, and $\partial$ is the usual boundary of singular chains. A Lipschitz map $g\colon\Xi\to\Xi'$ sends a chain $a=\sum_in_i\sigma_i$ to the chain
\[
g_\#a:=\sum_in_i\,(g\circ\sigma_i)
\]
in $\Xi'$. We have $\partial g_\#a=g_\#\partial a$. If $g$ is $M$-Lipschitz, the mass of an $m$-chain grows under $g_\#$ at most by the factor $M^m$. A chain in a simplicial complex is called \emph{cellular} if it is an integral combination of oriented simplices of the complex. Then its mass is, up to a constant, the sum of the absolute values of the coefficients, weighted by the volumes of the simplices. We also use integral currents, the completion of the chains in a suitable sense \cite{FF60}, \cite{AK00}. They occur only inside proofs. Every Lipschitz chain defines an integral current, and $g_\#$ and $\partial$ are defined for currents as well.

\emph{Mass and filling volume.} For a cycle $\alpha$ in a space $\Xi$, $\FV_\Xi(\alpha)$ is the infimum of the masses of chains in $\Xi$ with boundary $\alpha$. The mass of a chain $\sum_in_i\sigma_i$ is $\sum_i|n_i|\vol\sigma_i$. Cycles of dimension $0$ are assumed to have degree $0$.

\emph{Nerves.} The \emph{nerve} of a cover $(C_\iota)$ of $X$ is the simplicial complex with one vertex for each $\iota$ in which finitely many vertices span a simplex if the corresponding sets have a common point. A Lipschitz partition of unity for the cover gives a map from $X$ to the nerve. The first tool says that $X$ has good covers at every scale, also at scales that vary from point to point. With it we replace $X$ by a simplicial complex. The second tool pushes chains in such a complex into a skeleton, and the last one leads back from the complex to $X$.

\smallskip\noindent\textbf{(QC)} Symmetric spaces, euclidean buildings, euclidean spaces, and finite products of them, have finite Assouad--Nagata dimension \cite[Theorem~2.6, Propositions~3.3 and~3.6]{LS05}; the definition is recalled after Definition~\ref{def:datum}. So for every $1$-Lipschitz $w\colon X\to(0,\infty)$ there are a finite-dimensional simplicial complex $\Sigma_w$, whose simplices are of uniform shape and have a size $s(\delta)$, comparable for adjacent simplices, and a map $g\colon X\to\Sigma_w$ that is $C$-Lipschitz for the metric in which $\delta$ has diameter $s(\delta)$. Each vertex $\iota$ of $\Sigma_w$ belongs to a set $C_\iota\subset X$ of diameter at most $Cs(\iota)$ on which $w\approx s(\iota)$; the sets of adjacent vertices meet; and $g(y)$ lies in the simplex spanned by the $\iota$ with $y\in C_\iota$ \cite[Lemmas~9.5, 9.6]{LY}. The dimension of $\Sigma_w$ and all constants do not depend on $w$. In \cite{LY} the cover is constructed for an arbitrary $1$-Lipschitz function on a path metric space of finite Assouad--Nagata dimension, on the set where it is positive. So positive constant functions are included.

\smallskip\noindent\textbf{(FF)} Let $a$ be a Lipschitz $n$-chain in $\Sigma_w$ whose boundary is cellular; for instance $a$ may be a cycle. There are a cellular $n$-chain $P(a)$ and a Lipschitz $(n+1)$-chain $Q(a)$ with
\[
\partial Q(a)=a-P(a),\qquad\mass P(a)\lesssim\mass a,\qquad\mass Q(a)\lesssim s_0\mass a ,
\]
and both lie in the cells near $\supp a$, whose sizes are at most $s_0$ \cite[Theorem~9.1]{LY}, after \cite[\S10.3]{ECH92}. In particular $\partial P(a)=\partial a$. For maps we prove a similar statement in Lemma~\ref{lem:skel}.

\smallskip\noindent\textbf{(Iso)} \emph{(Euclidean isoperimetric inequality.)} For $m\ge1$ every $m$-cycle $\alpha$ in $X$ with $\mass\alpha\ge1$ has $\FV_X(\alpha)\lesssim(\mass\alpha)^{(m+1)/m}$ \cite{Gro83}, \cite{Wen05}. In \cite{Wen05} this is stated for integral currents. By \cite[Lemma~3.4]{Wen05} the filling can moreover be chosen in the neighborhood of $\supp\alpha$ of radius $C(\mass\alpha)^{1/m}$. It remains to replace the filling current by a Lipschitz chain.

Let $g\colon X\to\Sigma$ be the map of (QC) for $w\equiv1$. For every vertex $\iota$ choose a point of $C_\iota$, and extend this to a Lipschitz map $j\colon\Sigma\to X$ by (Cone) below. Then $d(j(g(y)),y)\le C$ for all $y\in X$. Let $B$ be an integral current as above with $\partial B=\alpha$. By (FF) $g_\#\alpha=P(g_\#\alpha)+\partial Q(g_\#\alpha)$. So the current $g_\#B-Q(g_\#\alpha)$ has the cellular boundary $P(g_\#\alpha)$. The construction of $P$ by radial projections works for integral currents as well \cite{FF60}, and an integral current of dimension $m+1$ in the $(m+1)$-skeleton with cellular boundary is a cellular chain, by the constancy theorem \cite[4.1.7]{Fed69} in every open cell. We get a cellular chain $B'$ with
\[
\partial B'=P(g_\#\alpha),\qquad\mass B'\lesssim\mass B+\mass\alpha .
\]
Let $H$ be the chain of the geodesic homotopy from $\alpha$ to $j_\#g_\#\alpha$. Its mass is $\lesssim\mass\alpha$. With suitable signs $H+j_\#Q(g_\#\alpha)+j_\#B'$ is a Lipschitz chain with boundary $\alpha$ and mass $\lesssim(\mass\alpha)^{(m+1)/m}$, since $\mass\alpha\ge1$. All supports move only by a bounded distance.

\smallskip\noindent\textbf{(Cone)} Since $X$ is CAT(0), a map from the vertices of a simplicial complex to $X$, or a map defined on a subcomplex and on all vertices, extends over the remaining cells in order of dimension by geodesic coning. On a cell of size $s$ the Lipschitz constant is at most $C$ times the maximum of the Lipschitz constant on the boundary and of $s^{-1}$ times the diameter of the image of the vertices.
\section{The Kempf--Rousseau height}\label{sec:height}

In this section we define the height $h$ and prove that near every point it agrees with a single Busemann function up to a quadratic error (Lemma~\ref{lem:P}). We use only the product formula and the geometry of CAT(0) spaces. The height is the $S$-arithmetic version of the reduction-theoretic heights of Stuhler \cite{Stu76} and Grayson \cite{Gra84}, \cite{Gra86}, which are related to the Harder--Narasimhan filtration \cite{HN75}. Its maximizer is the instability direction of Kempf \cite{Kem78} and Rousseau \cite{Rou78}.

\subsection{Busemann functions and characters}\label{ss:busemann}
Recall from \S\ref{ss:places} that $V=X_*(\bA_0)\tensor\R$ carries the scalar product \eqref{eq:form}, and that $\Cw\subset V$ is the closed Weyl chamber of the minimal parabolic subgroup $\bP_0$, that is, the cone of all $\lambda$ with $\alpha(\lambda)\ge0$ for all simple $K$-roots $\alpha$ in $\bN_0$.

For $\lambda\in V$ let $\bP_\lambda\supseteq\bM_\lambda:=Z_\bG(\lambda)$ be the parabolic $K$-subgroup whose Lie algebra is the sum of the weight spaces $\fg_\chi$ of $\bA_0$ with $\chi(\lambda)\ge0$. Let $\fg_{\lambda,c}$ be the sum of the $\fg_\chi$ with $\chi(\lambda)=c$ and
\[
\chi_\lambda:=\sum_cc\cdot\det\bigl(\Ad|_{\fg_{\lambda,c}}\bigr),
\]
a real combination of $K$-characters of $\bM_\lambda$, which we extend to $\bP_\lambda$ trivially on the unipotent radical. By \eqref{eq:form} its restriction to $\bA_v$ is $\mu\mapsto(\lambda,\mu)$. For a place $v$ and $y\in X_v$ let
\[
b_{\lambda,v}(y):=\lim_{t\to\infty}\frac{d_v(y,o_v+t\lambda)^2-t^2|\lambda|^2}{2t}.
\]
This is $|\lambda|$ times the Busemann function of the end point of the ray $o_v+t\lambda$: the quotient is the product of $d_v(y,o_v+t\lambda)-t|\lambda|$ and $(d_v(y,o_v+t\lambda)+t|\lambda|)/2t$, and the second factor tends to $|\lambda|$. In particular $b_{\lambda,v}(o_v)=0$.

\begin{lemma}\label{lem:shift}
For $p\in\bP_\lambda(K_v)$ and $y\in X_v$ we have $b_{\lambda,v}(py)-b_{\lambda,v}(y)=-\log|\chi_\lambda(p)|_v$.
\end{lemma}
\begin{proof}
$\bP_\lambda(K_v)$ fixes the end point of the ray $o_v+t\lambda$. So the left side does not depend on $y$ and is a continuous homomorphism $f\colon\bP_\lambda(K_v)\to\R$. The right side is one as well. A homomorphism to $\R$ is invariant under conjugation. If $u$ is in the unipotent radical, there is $a\in\bA_v(K_v)$ with $a^nua^{-n}\to1$, so $f(u)=0$. By the Cartan decomposition of $\bM_\lambda(K_v)$ and since $Z_\bG(\bA_v)(K_v)/\bA_v(K_v)$ is compact, it remains to compare both sides on $\bA_v(K_v)$. There $a$ translates the apartment by $H_v(a)$, and the left side is $-(\lambda,H_v(a))=-\log|\chi_\lambda(a)|_v$.
\end{proof}

\subsection{The degree of a rational point}\label{ss:degree}
A \emph{rational point} is a class $\zeta=[g,\lambda]$ with $g\in\bG(K)$ and $\lambda\in V$, for the equivalence relation generated by $(g,\lambda)\sim(gp,\lambda)$ with $p\in\bP_\lambda(K)$ and $(g,\lambda)\sim(gn^{-1},w\lambda)$ with $n\in N_\bG(\bA_0)(K)$ mapping to $w\in W_0$. The rational points with $|\lambda|=1$ form the spherical building of $\bG$ over $K$. The image of $\{g\}\times V$ is a \emph{rational flat}. Two parabolic $K$-subgroups contain a common maximal $K$-split torus, and these tori are conjugate under $\bG(K)$. So any two rational points lie in a common rational flat, and there we measure the angle $\angle(\zeta,\zeta')$. It does not depend on the flat: the rational flats are the cones over the apartments of the spherical building of $\bG$ over $K$, and two apartments that contain $\zeta$ and $\zeta'$ are related by an isometry fixing both points, by the building axioms and since the form \eqref{eq:form} is $W_0$-invariant.

Let $F_v\subseteq X_v$ be the union of the apartments of all maximal $K_v$-split tori that contain $\bA_0$. We show that it is convex and splits as $F_v=V\times F'_v$.

The maximal $K_v$-split tori that contain $\bA_0$ are the maximal $K_v$-split tori of $\bM_0=Z_\bG(\bA_0)$, and $\bM_0(K_v)$ permutes them transitively. For $\lambda\in V$ the group $\bM_0(K_v)$ is contained in $\bP_\lambda(K_v)$ and $\bP_{-\lambda}(K_v)$, so it fixes the two end points of the line $o_v+\R\lambda$. Hence all lines in direction $\lambda$, in all apartments of $F_v$, have the same two end points, that is, they are parallel. Conversely let $E$ be a flat parallel to $o_v+V$. It lies in an apartment, for buildings by \cite[Proposition~4.6.1]{KL97}, and the torus of this apartment fixes $\partial E=\partial(o_v+V)$. So it is contained in $\bP_\lambda\cap\bP_{-\lambda}=\bM_0$ for a regular $\lambda\in V$, and as a maximal split torus of $\bM_0$ it contains $\bA_0$. So $F_v$ is the union of all flats parallel to $o_v+V$. Apply the product decomposition theorem \cite[II.2.14]{BH99} to the lines in the directions of an orthogonal basis of $V$, one after the other: the union of the lines parallel to the first one is convex and splits off a factor $\R$, and the other lines through $o_v$ lie in the complementary factor. This proves the claim.

Let $\pr\colon F_v\to V$ be the projection, normalized by $\pr(o_v)=0$. On $F_v$ we have $b_{\lambda,v}=-(\lambda,\pr(\cdot))$. An element $n\in N_\bG(\bA_0)(K_v)$ with image $w$ permutes the tori above and maps lines in direction $\lambda$ to lines in direction $w\lambda$. So it preserves $F_v$ and the splitting, and it acts on $V$ by an affine map with linear part $w$.

\begin{proposition}\label{prop:mu}
There is exactly one $x\in V$ such that
\begin{equation}\label{eq:mu}
\mu_y([g,\lambda]):=(\lambda,x)-\sum_vb_{\lambda,v}(g^{-1}y_v)
\end{equation}
is well defined on rational points for all $y\in X_\A$. Moreover $\mu_{\gamma y}(\gamma\zeta)=\mu_y(\zeta)$ for $\gamma\in\bG(K)$, and $\mu_y$ is concave and positively homogeneous on every rational flat.
\end{proposition}
\begin{proof}
The proof has four steps. We first collect simple properties of the sum in \eqref{eq:mu}, then we check that it does not change under the two moves that generate the equivalence relation, and finally we prove concavity. The vector $x$ is forced on us by the second move.

\emph{Step 1: simple properties.} The sum is finite: for almost all $v$ we have $g\in U_v$ and $y_v=o_v$, hence $b_{\lambda,v}(g^{-1}y_v)=b_{\lambda,v}(o_v)=0$. For $c>0$ we have $b_{c\lambda,v}=c\,b_{\lambda,v}$, as one sees by substituting $t/c$ for $t$ in the definition, and $b_{0,v}=0$. So \eqref{eq:mu} is positively homogeneous in $\lambda$. If $\gamma\in\bG(K)$, then $\gamma[g,\lambda]=[\gamma g,\lambda]$ and $(\gamma g)^{-1}\gamma y_v=g^{-1}y_v$. This is the equivariance.

\emph{Step 2: change of $g$ by $p\in\bP_\lambda(K)$.} By Lemma~\ref{lem:shift}, applied to $p^{-1}$ and the point $g^{-1}y_v$,
\[
\sum_vb_{\lambda,v}\bigl((gp)^{-1}y_v\bigr)-\sum_vb_{\lambda,v}(g^{-1}y_v)=-\sum_v\log|\chi_\lambda(p^{-1})|_v=\sum_v\log|\chi_\lambda(p)|_v .
\]
The character $\chi_\lambda$ is a real combination $\sum_ic_i\chi_i$ of $K$-characters of $\bP_\lambda$, and by definition $\log|\chi_\lambda(p)|_v=\sum_ic_i\log|\chi_i(p)|_v$. As $\chi_i(p)\in K^\times$, the product formula gives $\sum_v\log|\chi_i(p)|_v=0$ for every $i$. So the right side is $0$, and $\mu_y([gp,\lambda])=\mu_y([g,\lambda])$ for \emph{every} choice of $x$.

\emph{Step 3: change by $n\in N_\bG(\bA_0)(K)$ with image $w\in W_0$.} We compare the two representatives $(g,\lambda)$ and $(gn^{-1},w\lambda)$ of the same point, and we first compare the functions $b_{w\lambda,v}(n\,\cdot)$ and $b_{\lambda,v}$ at a fixed place $v$. The isometry $n$ maps the ray $o_v+t\lambda$ to the ray $n.o_v+t\,w\lambda$, which is asymptotic to $o_v+t\,w\lambda$, and $|w\lambda|=|\lambda|$. So both functions are $|\lambda|$ times a Busemann function with center the end point of $o_v+t\lambda$, and they differ by a constant. Evaluation at $o_v$ gives
\begin{equation}\label{eq:nchange}
b_{w\lambda,v}(n\,z)=b_{\lambda,v}(z)+b_{w\lambda,v}(n.o_v)=b_{\lambda,v}(z)-\bigl(w\lambda,\pr(n.o_v)\bigr)\qquad(z\in X_v).
\end{equation}
The last equality holds since $n.o_v\in F_v$ and $b_{w\lambda,v}=-(w\lambda,\pr(\cdot))$ on $F_v$. To see this formula, let $f\in F_v=V\times F'_v$ and let $f'$ and $o'$ be the components of $f$ and $o_v$ in $F'_v$. Then $d_v(f,o_v+t\lambda)^2=|\pr(f)-t\lambda|^2+d(f',o')^2$. Subtract $t^2|\lambda|^2$, divide by $2t$ and let $t\to\infty$.

Put
\[
c(n):=\sum_v\pr(n.o_v)\in V .
\]
This sum is finite, since $n\in U_v$ for almost all $v$. With $z=g^{-1}y_v$ in \eqref{eq:nchange} summation over $v$ gives
\[
(w\lambda,x)-\sum_vb_{w\lambda,v}\bigl((gn^{-1})^{-1}y_v\bigr)=\bigl(w\lambda,x+c(n)\bigr)-\sum_vb_{\lambda,v}(g^{-1}y_v).
\]
This is equal to $(\lambda,x)-\sum_vb_{\lambda,v}(g^{-1}y_v)$ if and only if $(w\lambda,x+c(n))=(\lambda,x)=(w\lambda,wx)$. So \eqref{eq:mu} is well defined for all $\lambda$ if and only if
\begin{equation}\label{eq:cocycle}
c(n)=wx-x\qquad\text{for all }n\in N_\bG(\bA_0)(K)\text{ with image }w .
\end{equation}

\emph{Existence of $x$.} The element $n$ acts on the factor $V$ of $F_v$ by the affine map with linear part $w$ that sends $0=\pr(o_v)$ to $\pr(n.o_v)$, that is, $\pr(n\,f)=w\pr(f)+\pr(n.o_v)$. With $f=n'.o_v$ and summation over $v$ we get
\[
c(nn')=c(n)+w\,c(n').
\]
Let $m\in\bM_0(K)$. Its image in $W_0$ is trivial, and $\bM_0\subseteq\bP_\lambda$ for every $\lambda\in V$. By the formula for $b_{\lambda,v}$ on $F_v$, by Lemma~\ref{lem:shift} and by the product formula,
\[
(\lambda,c(m))=-\sum_vb_{\lambda,v}(m.o_v)=\sum_v\log|\chi_\lambda(m)|_v=0\qquad\text{for all }\lambda\in V .
\]
So $c(m)=0$. Hence $c(nm)=c(n)$, and $c$ depends only on the image $w$ of $n$ in $W_0=N_\bG(\bA_0)(K)/\bM_0(K)$. We write $c(w)$. This is a cocycle of the finite group $W_0$ with values in the vector space $V$, and we can write down a solution of \eqref{eq:cocycle}: put
\[
x:=-\frac1{|W_0|}\sum_{w'\in W_0}c(w').\qquad\text{Then}\qquad wx=-\frac1{|W_0|}\sum_{w'}\bigl(c(ww')-c(w)\bigr)=x+c(w).
\]

\emph{Uniqueness of $x$.} Two solutions of \eqref{eq:cocycle} differ by a vector fixed by $W_0$. As $\bG$ is semisimple, $V^{W_0}=0$.

\emph{Step 4: concavity.} Let $g$ be fixed and put $z:=g^{-1}y_v$. For $\lambda_0,\lambda_1\in V$ and $s\in[0,1]$ let $\lambda_s:=(1-s)\lambda_0+s\lambda_1$ and $p_s:=o_v+t\lambda_s$. The CAT(0) inequality for the point $z$ and the geodesic $p_s$, and the same computation in the euclidean space $V$, where equality holds, are
\begin{align*}
d_v(z,p_s)^2&\le(1-s)\,d_v(z,p_0)^2+s\,d_v(z,p_1)^2-s(1-s)\,t^2|\lambda_0-\lambda_1|^2,\\
t^2|\lambda_s|^2&=(1-s)\,t^2|\lambda_0|^2+s\,t^2|\lambda_1|^2-s(1-s)\,t^2|\lambda_0-\lambda_1|^2 .
\end{align*}
Subtract the second line from the first. The correction terms cancel, so $\lambda\mapsto(d_v(z,o_v+t\lambda)^2-t^2|\lambda|^2)/2t$ is convex on $V$ for every $t>0$, and so is its limit $\lambda\mapsto b_{\lambda,v}(z)$. Therefore $\mu_y([g,\cdot])$ is a linear function minus a finite sum of convex functions, that is, concave on $V$.
\end{proof}

Concavity and homogeneity together say that $\mu_y(\zeta+\zeta')\ge\mu_y(\zeta)+\mu_y(\zeta')$ for two points of a common rational flat. We shall use this form.

For $|\lambda|=1$ each function $b_{\lambda,v}$ is a Busemann function of slope one. So with
\[
\kappa:=\sqrt{|S|}
\]
the function $\mu(\zeta)\colon y\mapsto\mu_y(\zeta)$ on $X$ is, up to a constant, $-\kappa$ times the Busemann function of a point $\xi_\zeta\in\partial X$. The point $\xi_\zeta$ has a component at \emph{every} $v\in S$, and all components have the same length $1/\kappa$ in the join $\partial X$. We say that $\xi_\zeta$ has \emph{slope one}.

Let $\zeta,\zeta'$ be two rational points of length one and $\theta=\angle(\zeta,\zeta')$. We compare the functions $\mu(\zeta)$ and $\mu(\zeta')$ on $X$. Represent both points in a common rational flat as $[g,\lambda]$ and $[g,\lambda']$. At every place $v$ the components of $\xi_\zeta$ and $\xi_{\zeta'}$ in $\partial X_v$ are the directions $g\lambda$ and $g\lambda'$ in one apartment. So their distance is $\theta$, \emph{for every} $v\in S$. Let $\gamma$ be a unit-speed geodesic in $X$ that starts at $y$ with components of direction $a_v$ and speed $|a_v|$, so $\sum_v|a_v|^2=1$ and, by the Cauchy--Schwarz inequality, $\sum_{v\in S}|a_v|\le\sqrt{|S|}=\kappa$. Let $\varphi_v$ and $\varphi'_v$ be the Alexandrov angles at $y_v$ between $a_v$ and the rays to these two components. The Alexandrov angle between the two rays is at most $\theta$, by the definition of $\dT$, so $|\varphi_v-\varphi'_v|\le\theta$. By the first variation formula in \S\ref{ss:rays} and the sum-to-product formula the right derivative of $\mu(\zeta)-\mu(\zeta')$ along $\gamma$ at $y$ is
\[
\begin{aligned}\sum_{v\in S}|a_v|(\cos\varphi_v-\cos\varphi'_v)&=\sum_{v\in S}2|a_v|\sin\frac{\varphi_v+\varphi'_v}2\sin\frac{\varphi'_v-\varphi_v}2\\ &\le2\sin\frac\theta2\sum_{v\in S}|a_v|\le2\kappa\sin\frac\theta2 .\end{aligned}
\]
If $a_v=0$, the angles at $v$ are not defined, and the term is $0$. Exchanging $\zeta$ and $\zeta'$ gives the lower bound. This holds at every point of every geodesic, and as a difference of convex functions $\mu(\zeta)-\mu(\zeta')$ is on a geodesic the integral of its right derivative. Hence
\begin{equation}\label{eq:lipdiff}
\mu(\zeta)-\mu(\zeta')\ \text{ is }\ 2\kappa\sin(\theta/2)\text{-Lipschitz on }X.
\end{equation}
So two rational points at small angle have Busemann functions that differ by a function with a small Lipschitz constant.

\subsection{The height and its center}\label{ss:center}
We first describe $\mu_y$ on a single chamber. \emph{Every point $y\in X_v$ is of the form $uf$ with $u\in\bN_0(K_v)$ and $f\in F_v$.} Indeed, let $\bP_v\subseteq\bP_0$ be a minimal parabolic $K_v$-subgroup containing $\bA_v$, with unipotent radical $\bN_v$. By the Iwasawa decomposition $y=u'f'$ with $u'\in\bN_v(K_v)$ and $f'$ in the apartment of $\bA_v$. As $\bN_v=\bN_0\rtimes(\bN_v\cap\bM_0)$ and $\bM_0(K_v)$ preserves $F_v$, the claim follows. By Lemma~\ref{lem:shift} the functions $b_{\lambda,v}$, $\lambda\in\Cw$, are invariant under $\bN_0(K_v)$, and on $F_v$ they are equal to $-(\lambda,\pr(\cdot))$. Since $\Cw$ spans $V$, $\pr(f)$ depends only on $y$. So $\rho_v(uf):=\pr(f)$ defines a map $\rho_v\colon X_v\to V$ with $b_{\lambda,v}=-(\lambda,\rho_v(\cdot))$ for $\lambda\in\Cw$. For $g\in\bG(K)$ and $y\in X_\A$ put
\begin{equation}\label{eq:Hg}
H_g(y):=x+\sum_v\rho_v(g^{-1}y_v)\in V,\qquad\text{so that}\qquad\mu_y([g,\lambda])=(\lambda,H_g(y))\quad(\lambda\in\Cw).
\end{equation}

\begin{definition}
The \emph{Kempf--Rousseau height} of $y\in X_\A$ is $h(y):=\max(0,\sup_\zeta\mu_y(\zeta))$, where $\zeta$ runs over the rational points with $|\zeta|=1$. For $T\ge0$ put $X_T:=\{y\in X:h(y)\le T\}$.
\end{definition}

The function $h$ is $\bG(K)$-invariant on $X_\A$, and it is $\kappa$-Lipschitz on $X$. If $S=S^+$, it is $\Gm$-invariant on $X$. In general it is invariant under $\Lm$ up to a bounded error, see Lemma~\ref{lem:window}. Whenever we speak of $h$ on $X^+$, we mean the restriction of the same function on $X_\A$.

\begin{proposition}[Kempf--Rousseau center]\label{prop:center}
If $h(y)>0$, the supremum is attained at exactly one rational point $\zeta^*(y)$ with $|\zeta^*(y)|=1$.
\end{proposition}
\begin{proof}
\emph{Reduction to vertices.} Fix $g$ and let $\lambda=\sum c_i\omega_i\in\Cw$ with $c_i\ge0$ and $\omega_i$ on the extremal rays of $\Cw$. On $\Cw$ the function $\mu_y([g,\cdot])$ is linear by \eqref{eq:Hg}. The $\omega_i$ have pairwise non-negative scalar products, so $|\lambda|^2=\sum_{i,j}c_ic_j(\omega_i,\omega_j)$ does not increase if one omits a term $c_i\omega_i$. If $\mu_y([g,\omega_i])<0$, omitting this term increases $\mu_y([g,\lambda])=\sum_ic_i\,\mu_y([g,\omega_i])$. If the value is positive, dividing by the length then increases the value at the point of length one. So only simplices all of whose vertices satisfy $\mu_y\ge0$ matter for the supremum.

\emph{Finiteness.} Let $\lambda=\omega_i$. Then $\bQ:=\bP_\lambda$ is a maximal parabolic $K$-subgroup, and $X^*(\bQ)_K$ has rank one. Let $d$ be the dimension of its unipotent radical, $e\in\bigwedge^d\fg(K)$ a generator of the $d$-th exterior power of the Lie algebra of the radical, and $\chi_e$ the character by which $\bQ$ acts on it. Then $\chi_\lambda=c\,\chi_e$ with $c>0$, as both are positive on $\lambda$. Choose for each $v$ a norm on $\bigwedge^d\fg(K_v)$ invariant under $\Stab(y_v)$, for almost all $v$ the standard one. By Lemma~\ref{lem:shift} the function
\[
\phi_v(g):=-b_{\lambda,v}(g^{-1}y_v)+c\log\|\Ad(g)e\|_v\qquad(g\in\bG(K_v))
\]
is right invariant under $\bQ(K_v)$. It is left invariant under $\Stab(y_v)$ and continuous, and $\bG(K_v)/\bQ(K_v)$ is compact, so it is bounded; for almost all $v$ it is $0$. Summation over $v$ shows that $\mu_y([g,\lambda])$ differs by a bounded amount from $-c$ times the logarithmic height of the line $K\Ad(g)e$. So the lines with $\mu_y([g,\lambda])\ge0$ have bounded height, and there are only finitely many of them. This is Northcott's theorem. It holds over every global field: scale a vector of the line such that one coordinate is $1$. Then the maximum of the absolute values of the coordinates is at least $1$ at every place, so it is bounded at every place by one constant $C$. If $q_v>C$, the coordinates are therefore in $\OO_v$. So they lie in a compact subset of $\A$, in which $K$ is discrete. The line determines the parabolic subgroup $g\bQ g^{-1}$: its stabilizer contains this maximal parabolic subgroup, and it is not all of $\bG$, because $\chi_e$ is not trivial while $\bG$ has no non-trivial characters. So the supremum is a maximum over finitely many compact simplices.

\emph{Uniqueness.} Let $\zeta\ne\zeta'$ be two maximizers. In a common rational flat concavity and homogeneity give $\mu_y(\zeta+\zeta')\ge\mu_y(\zeta)+\mu_y(\zeta')=2h(y)>0$. If $\zeta'=-\zeta$, this contradicts $\mu_y(0)=0$. Otherwise $0<|\zeta+\zeta'|<2$, because $\zeta\ne\zeta'$ have length one, and the definition of $h$ and homogeneity give $\mu_y(\zeta+\zeta')\le|\zeta+\zeta'|\,h(y)<2h(y)$, a contradiction.
\end{proof}

For principal bundles on curves the corresponding object is the canonical reduction to a parabolic subgroup of Atiyah and Bott \cite[\S10]{AB83} and Behrend \cite{Beh95}, which generalizes the Harder--Narasimhan filtration; see \cite{RS25} for an exposition. The version closest to ours is due to Stuhler \cite{Stu02}. For a reductive group over a global function field he takes a point in the building at every place, as we do, and proves that there is a unique canonical parabolic $K$-subgroup. We compare it with the center in Remark~\ref{rem:stuhler}. For torsors under parahoric group schemes on curves Heinloth \cite[\S3.F]{Hei17} obtains the canonical reduction, as in our definition of $h$, by maximizing the weight of a one-parameter subgroup divided by its norm; he also mentions an unpublished manuscript of Harder and Stuhler on Bruhat--Tits groups.

\begin{lemma}[Cosine decay]\label{lem:cos}
If $h(y)>0$, then $\mu_y(\zeta)\le h(y)\cos\angle(\zeta,\zeta^*(y))$ for all rational $\zeta$ with $|\zeta|=1$.
\end{lemma}
\begin{proof}
Put $\zeta^*=\zeta^*(y)$. In a common rational flat we have for $s>0$, by concavity and homogeneity,
\[
h(y)\,|\zeta^*+s\zeta|\ge\mu_y(\zeta^*+s\zeta)\ge h(y)+s\,\mu_y(\zeta).
\]
The first inequality is the definition of $h$, applied to $\zeta^*+s\zeta$ divided by its length, which is not zero for small $s$. Moreover $|\zeta^*+s\zeta|=1+s\cos\angle(\zeta,\zeta^*)+O(s^2)$. Subtract $h(y)$, divide by $s$ and let $s\to0$.
\end{proof}

For the asymptotic slopes of a convex Lipschitz function on a euclidean space this inequality is \cite[Lemma~3.5]{KLM09}. For Harder--Narasimhan filtrations of normed vector spaces it is part of \cite[Theorem~5.8]{Cor18}, and Lemma~\ref{lem:P}(2) below is close to the proof of the last statement there.

The next lemma compares $h$ near a point $b$ with the single function $\mu(\zeta^*(b))$. The idea is this. At $b$ a competitor $\zeta'$ at angle $\theta'$ from the center is worse by at least $h(b)(1-\cos\theta')$, which is of order $h(b)\theta'^2$. On the way from $b$ to $y$ it can gain at most $2\kappa\,d(y,b)\sin(\theta'/2)$, which is of order $d(y,b)\,\theta'$. So it can win only if $\theta'$ is of order at most $d(y,b)/h(b)$, and then its advantage is of order at most $d(y,b)^2/h(b)$.

\begin{lemma}[Comparison and slow motion of the center]\label{lem:P}
Let $h(b)>0$.
\begin{enumerate}[label=(\arabic*)]
\item For all $y\in X$
\[
\mu_y(\zeta^*(b))\le h(y)\le\mu_y(\zeta^*(b))+\frac{\kappa^2\,d(y,b)^2}{2h(b)} .
\]
\item If also $h(y)>0$ and $\theta=\angle(\zeta^*(b),\zeta^*(y))$, then
\[
\sin\frac\theta2\le\frac{\kappa\,d(y,b)}{h(y)+h(b)} .
\]
\end{enumerate}
\end{lemma}
\begin{proof}
Put $\zeta:=\zeta^*(b)$, $H:=h(b)>0$ and $d:=d(y,b)$. By Proposition~\ref{prop:center} $\mu_b(\zeta)=H$.

(1) \emph{Left inequality.} By definition $h(y)$ is at least the value of $\mu_y$ at every rational point of length one, in particular at $\zeta$.

\emph{Right inequality.} Let $\zeta'$ be any rational point of length one, $\theta':=\angle(\zeta,\zeta')\in[0,\pi]$ and $s:=\sin(\theta'/2)\in[0,1]$. We estimate $\mu_y(\zeta')-\mu_y(\zeta)$ by its value at $b$ and its change between $b$ and $y$.

At the point $b$, Lemma~\ref{lem:cos} gives $\mu_b(\zeta')\le H\cos\theta'$, hence, by the half-angle formula,
\[
\mu_b(\zeta')-\mu_b(\zeta)\le H(\cos\theta'-1)=-2Hs^2 .
\]
By \eqref{eq:lipdiff} the function $\mu(\zeta')-\mu(\zeta)$ is $2\kappa s$-Lipschitz, hence
\[
\bigl(\mu_y(\zeta')-\mu_y(\zeta)\bigr)-\bigl(\mu_b(\zeta')-\mu_b(\zeta)\bigr)\le2\kappa ds .
\]
We add the two inequalities and complete the square:
\[
\mu_y(\zeta')-\mu_y(\zeta)\le-2Hs^2+2\kappa ds=\frac{\kappa^2d^2}{2H}-2H\Bigl(s-\frac{\kappa d}{2H}\Bigr)^2\le\frac{\kappa^2d^2}{2H}.
\]
The right side does not depend on $\zeta'$. We take the supremum over all $\zeta'$ and get
\[
\sup_{\zeta'}\mu_y(\zeta')\le\mu_y(\zeta)+\frac{\kappa^2d^2}{2H}.
\]
If $h(y)>0$, the left side is $h(y)$, and we are done. If $h(y)=0$, we have to show that the right side is not negative. Along a geodesic $\mu(\zeta)$ changes at most at the rate $\kappa$, so $\mu_y(\zeta)\ge H-\kappa d$, and
\[
H-\kappa d+\frac{\kappa^2d^2}{2H}=\frac{(H-\kappa d)^2+H^2}{2H}>0 .
\]

(2) Let $\zeta':=\zeta^*(y)$, so that $\mu_y(\zeta')=h(y)$ and $\angle(\zeta,\zeta')=\theta$. Consider $f:=\mu(\zeta)-\mu(\zeta')$ at the two points. Lemma~\ref{lem:cos} at the point $b$, whose center is $\zeta$, and at the point $y$, whose center is $\zeta'$, gives
\begin{align*}
f(b)&=h(b)-\mu_b(\zeta')\ge h(b)(1-\cos\theta),\\
f(y)&=\mu_y(\zeta)-h(y)\le-h(y)(1-\cos\theta).
\end{align*}
By the half-angle formula $1-\cos\theta=2\sin^2(\theta/2)$, subtraction and \eqref{eq:lipdiff} give
\[
2\bigl(h(b)+h(y)\bigr)\sin^2\frac\theta2\le f(b)-f(y)\le2\kappa d\,\sin\frac\theta2 .
\]
If $\sin(\theta/2)=0$, the claim is trivial. Otherwise divide by $2(h(b)+h(y))\sin(\theta/2)$.
\end{proof}

All geometric arguments of this paper rest on this lemma. A set of diameter $\delta H$ at height about $H$, with a small constant $\delta$, sees only one horosphere, up to an error of order $\delta^2H$.

\emph{A parallel in optimization.} The proof follows a pattern that is well known in the perturbation theory of optimization problems. Let a function have a maximizer at which it satisfies a second-order growth condition with constant $c$, and add a perturbation that is Lipschitz with constant $\ell$ near this point. Then the maximizer moves at most by $\ell/c$ \cite[Proposition~6.1]{BS98}, and the maximal value differs from the value of the perturbed function at the old maximizer at most by a multiple of $\ell^2/c$. Here the variable is the rational point $\zeta$, measured by $\sin(\theta/2)$. Lemma~\ref{lem:cos} is the growth condition, with the constant $2h(b)$, and the perturbation is the passage from $b$ to $y$, which by \eqref{eq:lipdiff} has the Lipschitz constant $2\kappa\,d(y,b)$. Parts~(1) and~(2) are the two conclusions. What is special here is that the growth condition is a consequence of concavity on the rational flats, holds with an explicit constant at every point, and becomes better when the height grows.

\emph{Why there are no descending links.} The proof of the Rank Theorem in \cite{BKW13} filters $X$ by cells and shows that all descending links are contractible or spherical of dimension $k-1$. This gives a single $(k-2)$-connected sublevel complex. We do not look at cells. We fill a sphere in $X$ and lower the filling, and we obtain only pairs $X_T\subseteq X_{T'}$, but with quantitative control. Both proofs begin with reduction theory and with a height whose sublevel sets are round, an idea of \cite{BGW09}. The dimension $k$ enters \cite{BKW13} through the sphericity of links, and here through the dimension of the building at infinity.

\emph{Corners.} In \cite{BKW13} and \cite{HW22} the height is the distance to a convex set cut out by the Busemann functions of the \emph{vertices} of the rational building, and these functions have to be scaled so that the normal cones are nested \cite[Section~8]{HW22}. Here all rational points of length one are used, with respect to one invariant scalar product. The proof of Proposition~\ref{prop:center} needs only that the $\omega_i$ have pairwise non-negative scalar products, and this holds for every root system.

\begin{lemma}[Lowering]\label{lem:lower}
Let $h(b)>0$ and let $y$ be the point at distance $s\le h(b)/\kappa$ from $b$ on a ray from $b$ pointing away from $\xi_{\zeta^*(b)}$, that is, towards the antipode of $\xi_{\zeta^*(b)}$ in an apartment that contains $b$ and has $\xi_{\zeta^*(b)}$ in its boundary. Then $h(y)\le h(b)-\kappa s/2$.
\end{lemma}
\begin{proof}
Along the ray $\mu(\zeta^*(b))$ decreases at the rate $\kappa$. So $h(y)\le h(b)-\kappa s+\kappa^2s^2/2h(b)$ by Lemma~\ref{lem:P}(1).
\end{proof}

\begin{example}\label{ex:SLn}
Let $\bG=\SL_n$, $K=\Fq(t)$ and $S=\{0,\infty\}$. A vertex $y\in G.o$ defines a vector bundle $E_y$ of rank $n$ and degree $0$ on the projective line, and $h(y)=\sqrt{2n}\,\log q\cdot|\lambda_{\mathrm{HN}}(E_y)|$, where $\lambda_{\mathrm{HN}}$ is the vector of Harder--Narasimhan slopes with multiplicities. Indeed, let $\zeta$ be given by a flag $F_1\subset F_2\subset\cdots$ and a decreasing weight vector $w$, constant on the blocks of the flag. Then
\[
\mu_y(\zeta)=2n\log q\cdot\sum_i\bigl(w_{(i)}-w_{(i+1)}\bigr)\deg_yF_i ,
\]
where $w_{(i)}$ is the value on the $i$-th block: both sides are $\SL_n(\Fq[t,t^{-1}])$-equivariant and agree up to a constant for each $\zeta$, the constant is $0$ for the standard flag at $y=o$, and $\SL_n(\Fq[t,t^{-1}])$ is transitive on flags of each type. The factor $2n$ comes from \eqref{eq:form}. Now $\deg_yF_i$ is at most the value of the Harder--Narasimhan polygon at $\dim F_i$. By Abel summation $\mu_y(\zeta)\le2n\log q\,\langle w,\lambda_{\mathrm{HN}}\rangle$, with equality for the Harder--Narasimhan flag, and $|\zeta|=1$ means $2n|w|^2=1$.
\end{example}

\begin{remark}\label{rem:codist}
Let $K=\Fq(t)$ and $S=\{0,\infty\}$, and let $\bG$ be defined over $\Fq$. Then $X$ is the product of the two halves of a twin building, and the height is equal to the metric codistance of Bux, Gramlich and Witzel \cite{BGW09}, see Appendix~\ref{sec:twin}. For $\SL_n$ this can be seen in Example~\ref{ex:SLn}: up to the order of its entries and the factor $\log q$, $\lambda_{\mathrm{HN}}(E_y)$ is the vector between $y_+$ and the point opposite $y_-$ in a common twin apartment, since both are given by the splitting type of $E_y$.
\end{remark}

\begin{remark}[Stuhler's canonical parabolic subgroup]\label{rem:stuhler}
Let $K$ be a function field and $h(y)>0$. The parabolic subgroup $\bP^*$ of $\zeta^*:=\zeta^*(y)$ is the canonical one of \cite[Theorems~6.2--6.4]{Stu02}. We do not use this.

First let $\bG$ be split. For a chamber $C$ of a rational flat let $d(C)$ be the vector with $\mu_y(\zeta)=(\zeta,d(C))$ for $\zeta\in\bar C$. Up to the factor $\log q$ these vectors form Stuhler's complementary polyhedron \cite[Theorem~5.13]{Stu02}. To see this, note that by the uniqueness of $x$ the function $\mu_y$ does not depend on the base points, so we may take the $o_v$ with stabilizers $\bG(\OO_v)$ for a Chevalley group scheme. Then $x=0$, because $W_0$ has representatives that fix all $o_v$. So for $y=(o_v)_v$ and the flat of $\bA_0$ both $\mu_y$ and the degrees in \cite{Stu02} are $0$. For every Borel subgroup $\bB\supseteq\bA_0$ over $K$ both change in the same way under $\bB(\A)$, we have $\bG(\A)=\bB(\A)\prod_v\bG(\OO_v)$, and both are affine on apartments. Hence they agree for all $y$, and for the other flats by equivariance under $\bG(K)$. Let $F$ be the open face that contains $\zeta^*$, let $\omega_1,\dots,\omega_r$ be its vertices, $\zeta^*=\sum c_i\omega_i$ with $c_i>0$, and let $F\subseteq\bar C$. By Lemma~\ref{lem:cos} $(\omega_i,d(C))\le h(y)(\omega_i,\zeta^*)$. Multiplication by $c_i$ and summation gives $h(y)$ on both sides, so equality holds for every $i$. Hence $h(y)\zeta^*$ is the orthogonal projection of $d(C)$ to the span of $F$, and $c_i>0$ means that the numerical invariants of $\bP^*$ are positive. Now let $\bQ\subset\bP^*$ be a parabolic $K$-subgroup. It contains a maximal split torus, whose flat contains $\zeta^*$. Let $C$ be a chamber of this flat whose closure contains the face of $\bQ$, and let $v$ be the sum of the roots in the unipotent radical of $\bQ$ minus the same sum for $\bP^*$. Then $v$ is orthogonal to $F$, and $\zeta^*+sv\in\bar C$ for small $s>0$. By Lemma~\ref{lem:cos}
\[
h(y)+s\,(v,d(C))=\mu_y(\zeta^*+sv)\le h(y)\,(\zeta^*+sv,\zeta^*)=h(y),
\]
so $(v,d(C))\le0$. This says that $\bQ$ does not violate the semistability of $\bP^*$ modulo its unipotent radical, and $\bP^*$ is canonical.

In general let $K'/K$ be a finite Galois extension that splits $\bG$. The center of $y$ over $K'$ is unique, hence fixed by the Galois group. So its parabolic subgroup is defined over $K$, and the center is a vector in the $K$-split part of the center of a Levi subgroup, that is, a rational point over $K$. On rational points over $K$ the function $\mu_y$ over $K'$ is $[K':K]$ times the one over $K$. So the two centers agree, and Stuhler defines the canonical parabolic subgroup by the same descent.
\end{remark}

\begin{remark}[Other families of functions]\label{rem:families}
Lemma~\ref{lem:P} does not need an arithmetic group. Let $Y$ be a metric space and $\Theta$ a set with a function $\angle\colon\Theta\times\Theta\to[0,\pi]$. For each $\zeta\in\Theta$ let $\mu(\zeta)\colon Y\to\R$, $y\mapsto\mu_y(\zeta)$, be a function such that $\mu(\zeta)-\mu(\zeta')$ is $2\kappa\sin(\frac12\angle(\zeta,\zeta'))$-Lipschitz for all $\zeta,\zeta'$, with a fixed $\kappa$. Put $h(y):=\sup_\zeta\mu_y(\zeta)$. Call $\zeta^*\in\Theta$ a \emph{center} of $b\in Y$ if $h(b)>0$ and
\[
\mu_b(\zeta^*)=h(b),\qquad\mu_b(\zeta)\le h(b)\cos\angle(\zeta,\zeta^*)\quad\text{for all }\zeta\in\Theta .
\]
Then (1) of Lemma~\ref{lem:P} holds for every $b$ with a center $\zeta^*(b)$ and every $y\in Y$, and (2) holds for two points $b$ and $y$ with centers $\zeta^*(b)$ and $\zeta^*(y)$. The proof is the same; only the discussion of the case $h(y)=0$ is superfluous. As in Lemma~\ref{lem:cos}, the second condition on $\zeta^*$ follows from the first if any two elements of $\Theta$ are unit vectors in a common euclidean space, with $\angle$ as their angle, on which $\mu_b$ extends to a concave, positively homogeneous function that is at most $h(b)|\cdot|$.
\end{remark}
\section{Reduction theory and orbits}\label{sec:reduction}

We compare the Kempf--Rousseau height with classical reduction theory. This shows that the sublevel sets $X_T$ are the neighborhoods of the orbit $\Lm.o$ (Proposition~\ref{prop:orbits}) and that the volume of the cusps decays exponentially with the height. We use the reduction theory of Godement and Harder.

\subsection{Two facts}
For $m\in\bM_0(\A)$ let $H(m):=\sum_v\pr(m_v.o_v)$. This is a homomorphism with $\chi(H(m))=\log|\chi(m)|_\A$ for $\chi\in X^*(\bM_0)_K$. We use:
\begin{enumerate}[label=(Re\arabic*)]
\item\label{Re1} There is $c_1$ such that for every $y\in\bG(\A)\cdot(o_v)_v$ there is $g\in\bG(K)$ with $\alpha(H_g(y))\ge-c_1$ for all simple $K$-roots $\alpha$. This is due to Godement \cite[Th\'eor\`eme~7]{God64} for number fields, see \cite[Theorem~6.3]{HW22}, and to Harder \cite[Satz~2.3.2]{Har69} for function fields, see \cite[Theorem~11.6]{BKW13}; before Harder, Behr \cite{Beh69} had carried Godement's approach over to function fields under restrictions on the characteristic.
\item\label{Re2} $\bN_0(\A)/\bN_0(K)$ is compact, and $H$ induces a proper map $\bM_0(\A)/\bM_0(K)\to V$. For the second claim note that $\bM_0/\bA_0$ is reductive and $K$-anisotropic, so its adelic quotient is compact \cite[Th\'eor\`eme~4]{God64}, \cite[Theorem~11.2]{BKW13}. The maps $\bM_0(K)\to(\bM_0/\bA_0)(K)$ and $\bM_0(\A)\to(\bM_0/\bA_0)(\A)$ are surjective by Hilbert's Theorem~90, and for the split torus $\bA_0$ the claim is the compactness of the idele classes of norm one.
\end{enumerate}
These are statements about $\bG(\A)$. The set $S$ does not occur in them.

\subsection{The height}

\begin{proposition}\label{prop:red}
\begin{enumerate}[label=(\arabic*)]
\item Let $y\in X_\A$, and let $g\in\bG(K)$ satisfy the inequalities in \ref{Re1}. Then
\[
0\le h(y)-\max\bigl(0,\max\{(\lambda,H_g(y)):\lambda\in\Cw,\ |\lambda|=1\}\bigr)\le C .
\]
In particular $c\,|H_g(y)|-C\le h(y)\le|H_g(y)|+C$.
\item $d(y,X_1)\le2h(y)/\kappa$ for all $y\in X$.
\item For every $T\ge0$ the set $\{y\in X^+:h(y)\le T\}$ is $\Gm$-cocompact.
\item There is $\eta_1>0$ such that $\vol\{\Gm g\in\Gm\backslash G^+:h(g.o^+)>s\}\le C\,e^{-\eta_1s}$ for all $s\ge0$ and an invariant measure. In particular $\Gm$ is a lattice in $G^+$, and we normalize the measure to be a probability measure.
\end{enumerate}
\end{proposition}
\begin{proof}
Let $2\rho$ be the sum of the $K$-roots in $\bN_0$ with multiplicities and $\lambda_\rho\in V$ the vector with $(\lambda_\rho,\cdot)=2\rho$. It lies in the interior of $\Cw$, and $2\rho=\sum n_\alpha\alpha$ with $n_\alpha>0$, the sum over the simple $K$-roots. Therefore
\begin{equation}\label{eq:rho}
2\rho(H)\ge c|H|-C\quad\text{if }\alpha(H)\ge-c_1\text{ for all simple }\alpha .
\end{equation}

(1) The left inequality is the definition of $h$, since $\mu_y([g,\lambda])=(\lambda,H_g(y))$ for $\lambda\in\Cw$. For the right one let $\zeta$ be a rational point of length one.

\emph{Normal form.} By the second move in \S\ref{ss:degree} we may write $\zeta=[g',\lambda]$ with $\lambda\in\Cw$. By the Bruhat decomposition $g^{-1}g'=unp$ with $u\in\bN_0(K)$, $n\in N_\bG(\bA_0)(K)$ with image $w\in W_0$, and $p\in\bP_0(K)$. As $\lambda\in\Cw$, we have $\bP_0\subseteq\bP_\lambda$. The two moves give $\zeta=[gunp,\lambda]=[gun,\lambda]=[gu,w\lambda]$.

\emph{A concave function lies below its linear extension.} Consider $f(\nu):=\mu_y([gu,\nu])$ for $\nu\in V$. It is concave by Proposition~\ref{prop:mu}. For $\nu\in\Cw$ we have $u\in\bN_0(K)\subseteq\bP_\nu(K)$, so $f(\nu)=\mu_y([g,\nu])=(\nu,H_g(y))$. Let $\nu_0$ be an interior point of $\Cw$ and $\nu\in V$. For small $s\in(0,1)$ the point $(1-s)\nu_0+s\nu$ lies in $\Cw$, and concavity gives
\[
(1-s)(\nu_0,H_g(y))+s(\nu,H_g(y))=f\bigl((1-s)\nu_0+s\nu\bigr)\ge(1-s)(\nu_0,H_g(y))+s f(\nu).
\]
So $f(\nu)\le(\nu,H_g(y))$ for all $\nu\in V$. With $\nu=w\lambda$ we get $\mu_y(\zeta)\le(w\lambda,H_g(y))$.

\emph{Moving $w\lambda$ back.} For a simple $K$-root $\alpha$ let $\alpha^\sharp\in V$ be the vector with $(\alpha^\sharp,\cdot)=\alpha$. As $\lambda$ is dominant, $\lambda-w\lambda=\sum_\alpha n'_\alpha\alpha^\sharp$ with $n'_\alpha\ge0$, the sum over the simple $K$-roots. The $n'_\alpha$ are bounded, because $|\lambda|=1$ and $W_0$ is finite. By \ref{Re1}
\[
(\lambda-w\lambda,H_g(y))=\sum_\alpha n'_\alpha\,\alpha(H_g(y))\ge-c_1\sum_\alpha n'_\alpha\ge-C .
\]
Hence $\mu_y(\zeta)\le(\lambda,H_g(y))+C$. Take the supremum over $\zeta$.

\emph{The second claim.} The upper bound is the Cauchy--Schwarz inequality. For the lower bound take $\lambda=\lambda_\rho/|\lambda_\rho|$ and use \eqref{eq:rho}.

(2) As long as the height is $>1$, apply Lemma~\ref{lem:lower} with $s=h/\kappa$. Each step at least halves the height, so the distances are at most $h(y)/\kappa$, $h(y)/2\kappa$, $h(y)/4\kappa$, and so on.

(3) and (4) concern the set $S^+$. Every point of $X^+$ has bounded distance from $G^+.o^+$, and $h$ is Lipschitz. So, after enlarging $T$ in (3) by a constant, it is enough to consider points $y=g_y.o^+$ with $g_y\in G^+\subset\bG(\A)$. Let $U_\A:=\prod_vU_v$ over all places.

\emph{Coordinates.} The set $\bP_0(\A)\backslash\bG(\A)/U_\A$ is finite: $\bP_0(K_v)\backslash\bG(K_v)$ is compact and $\bG(K_v)=\bP_0(K_v)U_v$ for almost all $v$ and for archimedean $v$, by the Iwasawa decomposition, and at the other places $U_v$ is open. Let $k_1,\dots,k_a$ be representatives. Choose $g\in\bG(K)$ as in \ref{Re1} and write $g^{-1}g_y=u\,m\,k_i\,k'$ with $u\in\bN_0(\A)$, $m\in\bM_0(\A)$ and $k'\in U_\A$. As $\rho_v$ is invariant under $\bN_0(K_v)$ and $\bM_0(K_v)$ acts on $V$ by translations,
\begin{equation*}
H_g(y)=H(m)+O(1).\tag{$*$}
\end{equation*}
For $p\in\bP_0(K)$ we have $H_{gp}(y)=H_g(y)$, since both sides give the values $\mu_y([g,\lambda])$, $\lambda\in\Cw$. So we may multiply $um$ from the left by elements of $\bP_0(K)$ without losing \ref{Re1}.

(3) Let $h(y)\le T$. By (1) $|H_g(y)|\le C(T+1)$, so $H(m)$ is bounded. By \ref{Re2} there is $m_0\in\bM_0(K)$ such that $m_0m$ lies in a fixed compact set, and then $u_0\in\bN_0(K)$ such that $u_0(m_0um_0^{-1})$ lies in a fixed compact set. So $g_y\in\bG(K)\cdot\Omega\cdot U_\A$ with a compact set $\Omega$ that depends only on $T$. By \eqref{eq:strong} the image of $g_y$ in $\Gm\backslash G^+/U^+$ lies in a compact set. The set in question is closed and $\Gm$-invariant, so it is $\Gm$-cocompact.

(4) For a unit ball $B\subset V$ let $\tilde\Omega_B\subset\bP_0(K)\backslash\bG(\A)$ be the set of the classes of the elements $u\,m\,k_i\,k'$ as above with $H(m)\in B$. This is well defined, as $H=0$ on $\bM_0(K)$. On each of the finitely many double cosets $\bP_0(\A)k_iU_\A$ the Haar measure of $\bG(\A)$ is, up to a constant, the image of $d_lp\,dk'$, where $d_lp=e^{-2\rho(H(m))}du\,dm$ for $p=um$ is the left Haar measure of $\bP_0(\A)$. By \ref{Re2} $\bN_0(\A)/\bN_0(K)$ has finite volume, and the volume of $\{m\in\bM_0(\A)/\bM_0(K):H(m)\in B\}$ is bounded by a constant that does not depend on $B$, because $H$ is a homomorphism and the volume does not change under translations. Hence
\[
\vol\tilde\Omega_B\le C\sup_{H\in B}e^{-2\rho(H)} .
\]
The map $\bP_0(K)\backslash\bG(\A)\to\bG(K)\backslash\bG(\A)$ does not increase volumes of sets, and the measure on $\Gm\backslash G^+$ is the one induced by \eqref{eq:strong}. Now let $h(y)>s$. By (1) and ($*$) the class of $g_y$ lies in the image of some $\tilde\Omega_B$ where $B$ meets
\[
\{H\in V:\alpha(H)\ge-C\text{ for all simple }\alpha,\ |H|\ge s-C\}.
\]
As in \eqref{eq:rho} $e^{-2\rho}\le Ce^{-cn}$ on the balls that meet $\{n\le|H|\le n+1\}$, and we need at most $C(n+1)^{\dim V}$ of them. The sum over $n\ge s-C-1$ is at most $Ce^{-\eta_1s}$ for every $\eta_1<c$. For $s=0$ the bound and (3) show that $\Gm\backslash G^+$ has finite volume.
\end{proof}

\begin{lemma}\label{lem:count}
For $y\in X^+$ and $r\ge0$ there are at most $Ce^{C(h(y)+r)}$ elements $\gamma\in\Gm$ with $d(y,\gamma y)\le r$.
\end{lemma}
\begin{proof}
Let $Z_1:=\{y\in X^+:h(y)\le1\}$ and choose $y_0\in Z_1$ with $d(y,y_0)\le2h(y)$, by Proposition~\ref{prop:red}(2) for $S^+$. Then $d(y_0,\gamma y_0)\le4h(y)+r$. Since $\Gm$ is discrete and cocompact on $Z_1$, the stabilizers of points of $Z_1$ have bounded order, and the number of such $\gamma$ is at most $C$ times the volume of a ball of radius $4h(y)+r+C$ in $G^+$.
\end{proof}

\subsection{Orbits}
\begin{lemma}[Windows]\label{lem:window}
\begin{enumerate}[label=(\arabic*)]
\item For windows $\mathsf W,\mathsf W'$ there is a finite set $\Phi\subset G$ with $\Lm_{\mathsf W'}\subseteq\Lm_{\mathsf W}\Phi$.
\item $|h(\lambda x)-h(x)|\le C_{\mathsf W}$ for all $\lambda\in\Lm_{\mathsf W}$ and $x\in X$.
\end{enumerate}
\end{lemma}
\begin{proof}
(1) Cover $\mathsf W'$ by finitely many sets $\mathsf W_0w_i$ with $\mathsf W_0\mathsf W_0^{-1}\subseteq\mathsf W$. If there are elements $\gamma\in\Gm$ with $\gamma_\flat\in\mathsf W'\cap\mathsf W_0w_i$, fix one of them, $\gamma_i$. For all others $(\gamma\gamma_i^{-1})_\flat\in\mathsf W$.

(2) Let $\gamma\in\Gm$ with $\gamma_S=\lambda$ and $\gamma_\flat\in\mathsf W$. By invariance of $h$ on $X^+$ we have $h(\lambda x,o^\flat)=h(\gamma(x,\gamma_\flat^{-1}.o^\flat))=h(x,\gamma_\flat^{-1}.o^\flat)$. As $h$ is Lipschitz and $\gamma_\flat$ lies in a compact set, this differs from $h(x,o^\flat)$ by a bounded amount.
\end{proof}

\begin{proposition}[Orbits]\label{prop:orbits}
The filtrations $(X_T)_{T\ge0}$ and $(N_r(\Lm.o))_{r>0}$ of $X$ are cofinal in each other. If $S^+=S$, the sets $X_T$ are $\Gm$-cocompact.
\end{proposition}
\begin{proof}
By Lemma~\ref{lem:window}(2) $h$ is bounded on $N_r(\Lm.o)$. Conversely let $x\in X$ with $h(x)\le T$. By Proposition~\ref{prop:red}(3) $(x,o^\flat)=\gamma(c,c^\flat)$ with $\gamma\in\Gm$ and $(c,c^\flat)$ in a compact set. So $\gamma_\flat$ lies in a compact set $\mathsf W'$, $\gamma_S\in\Lm_{\mathsf W'}\subseteq\Lm\Phi$, and $x=\gamma_Sc$ has bounded distance from $\Lm\Phi.o$. Finally $d(\lambda\phi.o,\lambda.o)=d(\phi.o,o)$ is bounded for $\phi\in\Phi$. The last claim is Proposition~\ref{prop:red}(3).
\end{proof}

From now on we study the filtration $(X_T)$ and the function $h$ on $X$. The groups $\Gm$ and $\Lm$ are needed again only for the corollaries, with one exception: the decay of matrix coefficients is used on $\Gm\backslash G^+$ in Section~\ref{sec:random}.

\subsection{Comparison with the literature}
\emph{Harder's functions.} Let $K$ be a function field and $\bG$ a simply connected simple Chevalley group over $\Fq$, with the points $o_v$ given by $\bG(\OO_v)$. Harder describes the cusps, in \cite[\S1.3]{Har69} for reductive groups and in \cite[\S1.4]{Har77}, by the volumes $p(y,\bP)$ of $\Stab(y)\cap\bU(\A)$, where $\bU$ is the unipotent radical of a maximal parabolic $K$-subgroup $\bP=g\bP_\lambda g^{-1}$ and $\lambda\in\Cw$ is the vector for which $(\lambda,\cdot)$ is the sum of the roots in the radical of $\bP_\lambda$. Then
\begin{equation}\label{eq:harder}
\log p(y,\bP)=\mu_y([g,\lambda])+C,
\end{equation}
where $C$ depends only on the type of $\bP$. For $g=1$ both sides change by the same amount under $\bP_\lambda(\A)$, by Lemma~\ref{lem:shift}, and $\bG(\A)=\bP_\lambda(\A)\prod_v\bG(\OO_v)$; the general case follows by equivariance under $\bG(K)$, and both sides are affine on the apartments with the point of $[g,\lambda]$ in their boundary. So Harder works with the values of $\mu_y$ at the vertices of the rational building, one by one, while $h$ is obtained by maximizing over all directions of length one. For the vertices Proposition~\ref{prop:red}(1) is \cite[Lemma~1.4.1]{Har74}: if $g$ is as in \ref{Re1}, all $\mu_y([g,\omega_i])$ are maximal in their types up to a constant. Classical reduction theory also shows that far out in a cusp the parabolic subgroup attached to $y$ is unique \cite[Satz~2.3.3]{Har69}, \cite[Theorem~1.1.3]{Har74}. The center $\zeta^*(y)$ is a point and not only a parabolic subgroup, and it is unique as soon as $h(y)>0$.

\emph{Hartnick and Witzel.} In \cite{HW22} reduction theory is developed for all global fields and all $S$ at once. The logarithms of the dual horofunctions of \cite[Section~5.4]{HW22} are the functions $\alpha(H_g)$, for the simple $K$-roots $\alpha$, up to additive constants, and Mahler's criterion \cite[Theorem~6.5]{HW22} corresponds to Proposition~\ref{prop:red}(3).
\section{Geometry at infinity}\label{sec:infinity}

This section provides the two tools at infinity for Young's map: a contraction argument that produces opposite chambers with control, and cone maps into $\partial X$. It uses only the group $G=\prod_{v\in S}\bG(K_v)$ and the spherical building $\partial X$ of dimension $k-1$. No lattice and no height occurs. In this section and the next, except in Lemma~\ref{lem:eps} and the last sentence of Proposition~\ref{prop:young}, $S$ may be any finite index set, the $K_v$ any local fields, and $G=\prod_{v\in S}\bG_v(K_v)$ with simply connected, absolutely almost simple and isotropic $K_v$-groups $\bG_v$, which may be unrelated. Then $\bA_v$ is any maximal $K_v$-split torus of $\bG_v$, and the condition $\bP_v\subseteq\bP_0$ below is dropped.

\subsection{Notation}\label{ss:infnot}
For $v\in S$ let $\bP_v\subseteq\bP_0$ be a minimal parabolic $K_v$-subgroup containing $\bA_v$, with unipotent radical $\bN_v$. Put
\[
A:=\prod_{v\in S}\bA_v(K_v),\ \ P:=\prod_{v\in S}\bP_v(K_v),\ \ N:=\prod_{v\in S}\bN_v(K_v),\ \ Z(A):=\prod_{v\in S}Z_\bG(\bA_v)(K_v),
\]
so that $P=Z(A)N$. Let $E_0\ni o$ be the apartment of $A$, $z$ the chamber of $\partial X$ fixed by $P$, and $\zst$ the chamber of $\partial E_0$ opposite to $z$. The set of chambers of $\partial X$ is $\Fl:=G/P$, with $z=P$. The Iwasawa decomposition $G=UP$ holds, because the $o_v$ are special. So $U$ is transitive on $\Fl$ and every point of $G.o$ is of the form $g.o$ with $g\in P$. $N$ is simply transitive on the chambers opposite $z$.

Let $W$ be the product of the relative Weyl groups of the $\bA_v$, $w_0$ its longest element, $\Theta\subset\Fl\times\Fl$ the open set of opposite pairs, and for $w\in W$
\[
m_w\colon\Theta\to\Fl,\qquad m_w(gP,gw_0P):=gwP .
\]
This is well defined, since $\Theta=G/Z(A)$ and $w$ normalizes $Z(A)$, and it is $G$-equivariant and continuous. The $m_w(b,c)$, $w\in W$, are the chambers of the apartment at infinity spanned by $b$ and $c$; $m_e(b,c)=b$ and $m_{w_0}(b,c)=c$.

Fix $\pi_v\in K_v$ with $0<|\pi_v|_v<1$ and a cocharacter $\sigma_v$ of $\bA_v$ that is strictly positive on all roots in $\bN_v$, and put $\alpha_0:=(\sigma_v(\pi_v^{-1}))_{v\in S}\in A$. Then $\alpha_0$ translates $E_0$ in the direction of an interior point of $z$, it fixes $z$ and $\zst$, and it is central in $Z(A)$.

\subsection{Contraction}\label{ss:contraction}

\begin{lemma}\label{lem:contract}
For every neighborhood $B$ of $1$ in $N$ there is $C_B$ such that $\alpha_0^{-t}n\alpha_0^t\in B$ for all $n\in N$ with $d(o,n.o)\le D$ and all integers $t\ge C_B(D+1)$.
\end{lemma}
\begin{proof}
We work in one factor $v$. All weights of $\sigma_v$ on $\Lie\bN_v$ are positive. So the action map $(s,n)\mapsto\sigma_v(s)n\sigma_v(s)^{-1}$ extends to a morphism $\mathbb A^1\times\bN_v\to\bN_v$ that sends $\{0\}\times\bN_v$ to $1$. Hence the coordinate ring $K_v[\bN_v]$ is graded by weights $\ge0$, and its part of weight $0$ consists of the constants. Choose homogeneous generators $f_1,\dots,f_r$ of weights $w_i\ge1$. They vanish at $1$ and embed $\bN_v$ as a closed subvariety of an affine space, so the sets $\{|f_i|_v<\epsilon\text{ for all }i\}$ form a neighborhood basis of $1$. As $\sigma_v(\pi_v)n\sigma_v(\pi_v)^{-1}=\alpha_0^{-1}n\alpha_0$, we have $|f_i(\alpha_0^{-t}n\alpha_0^t)|_v=|\pi_v|_v^{tw_i}|f_i(n)|_v$. The $f_i$ are polynomials in the matrix entries, so $\log|f_i(n)|_v\le C(D+1)$ by \eqref{eq:entries}.
\end{proof}

\begin{lemma}\label{lem:levi}
Let $p=mn\in P$ with $m\in Z(A)$, $n\in N$ and $d(o,p.o)\le D$. Then $d(o,m.o)\le D$ and $d(o,n.o)\le2D$.
\end{lemma}
\begin{proof}
The points $\alpha_0^s.o$, $s\in\Z$, lie on a line in $E_0$ that points to an interior point of $z$. This point is fixed by $p$, so $s\mapsto d(\alpha_0^s.o,p\,\alpha_0^s.o)=d(o,\alpha_0^{-s}p\,\alpha_0^s.o)$ is non-increasing. As $s\to\infty$, $\alpha_0^{-s}p\,\alpha_0^s=m\,\alpha_0^{-s}n\alpha_0^s\to m$. The second claim follows from $n=m^{-1}p$.
\end{proof}

\begin{lemma}[A good pair]\label{lem:pair}
Let $Q\subset N\zst$ be a compact neighborhood of $\zst$ that is a product of a compact set at the archimedean places and a compact open set at the others. There are $n_0\in N$ and compact neighborhoods $Q_1$ of $n_0\zst$ and $Q_2$ of $\zst$ of the same product form, both contained in $Q$, such that $Q_1\times Q_2\subset\Theta$ and $m_w(Q_1\times Q_2)\subset Q$ for all $w\in W$.
\end{lemma}
\begin{proof}
For $v\in S$ and $w$ in the Weyl group at $v$ the set of $g\in\bG$ such that $gw\bP_v$ is opposite $\bP_v$ is non-empty and Zariski open. As $\bG$ is irreducible and $\bG(K_v)$ is Zariski dense \cite[V.18.3]{Bor91}, some $g\in G$ satisfies all these conditions. So all chambers $gwP$, $w\in W$, lie in $N\zst$. After translation by an element of $N$ we have $gw_0P=\zst$. Write $gwP=n_w\zst$. Then $\alpha_0^{-t}gwP=(\alpha_0^{-t}n_w\alpha_0^t)\zst$ tends to $\zst$ as $t\to\infty$. For large $t$ all chambers of the apartment $\alpha_0^{-t}g\,\partial E_0$ lie in the interior of $Q$. It is spanned by $n_0\zst$ and $\zst$ with $n_0=\alpha_0^{-t}n_e\alpha_0^t$. The maps $m_w$ are continuous and $\Theta$ is open, so small neighborhoods $Q_1$, $Q_2$ have the required properties.
\end{proof}

We fix $Q$, $n_0$, $Q_1$ and $Q_2$.

\begin{lemma}[Sweeping]\label{lem:sweep}
There is $C_*$ such that $n_0\alpha_0^{-t}p\,Q\subset Q_1$ for all $p\in P$ and all integers $t\ge C_*(d(o,p.o)+1)$.
\end{lemma}
\begin{proof}
Put $D=d(o,p.o)$, $p=mn$, and let $q\zst\in Q$ with $q$ in a compact subset of $N$. As $m$ fixes $\zst$, we have $p\,q\zst=n'\zst$ with $n'=m\,nq\,m^{-1}\in N$. By Lemma~\ref{lem:levi}, $d(o,n'.o)\le C(D+1)$. By Lemma~\ref{lem:contract}, $\alpha_0^{-t}p\,q\zst=(\alpha_0^{-t}n'\alpha_0^t)\zst$ lies in any prescribed neighborhood of $\zst$ for $t\ge C(D+1)$, uniformly in $q$. Since $Q_1$ is a neighborhood of $n_0\zst$, the claim follows.
\end{proof}

\subsection{Cones at infinity}\label{ss:cones}
Let $\Ve$ be a set and $\Sk=\Sk(\Ve)$ the $(k-1)$-skeleton of the full simplex with vertex set $\Ve$, each simplex being a euclidean simplex with edges of length one. For a simplex $\delta$ with barycenter $c_\delta$ we write points of $\delta$ as $(t,\psi)_\delta=t\psi+(1-t)c_\delta$ with $t\in[0,1]$ and $\psi\in\partial\delta$.

For a family $D=(d_\delta)$ of chambers, indexed by the simplices of $\Sk$, let $\Ch_v(D):=\{d_v\}$ for vertices $v$. For $\dim\delta\ge1$ let $\Ch_{\partial\delta}(D)$ be the union of the $\Ch_\lambda(D)$ over the proper faces $\lambda$ of $\delta$. If $d_\delta$ is opposite to all chambers in $\Ch_{\partial\delta}(D)$, let $\Ch_\delta(D)$ be the set of all $m_w(b,d_\delta)$ with $w\in W$ and $b\in \Ch_{\partial\delta}(D)$. If this condition holds inductively for all $\delta$, we call $D$ \emph{well-opposed}. Each $\Ch_\delta(D)$ is finite and contains $\Ch_{\partial\delta}(D)$. It depends only on the chambers $d_\lambda$ with $\lambda\subseteq\delta$ and not on larger simplices. The maps constructed below are therefore compatible on common faces.

Let $\Delta$ be the closed model chamber of $\partial X$, a spherical simplex, and $\tau\colon\partial X\to\Delta$ the type map. Every $p\in\partial X$ lies in the interior of a unique simplex, its carrier $\car(p)$, and has barycentric coordinates with respect to the vertices of $\car(p)$.

\begin{lemma}\label{lem:bary}
Let $\beta(p)$ be the vertex of $\car(p)$ with the largest barycentric coordinate, where ties are broken by a fixed order of the types. There is $\epsilon>0$, depending only on $\Delta$, such that $\beta(p)$ is a vertex of $\car(p')$ whenever $\dT(p,p')\le\epsilon$.
\end{lemma}
\begin{proof}
Let $\iota_p$ be the vector of barycentric coordinates, a finitely supported function on the vertices of $\partial X$. On a closed simplex $p\mapsto\iota_p$ is Lipschitz with a constant depending only on $\Delta$. If $\dT(p,p')<\pi$, the geodesic from $p$ to $p'$ lies in an apartment, so it consists of finitely many segments, each in one closed simplex. Hence $\|\iota_p-\iota_{p'}\|_1\le L\,\dT(p,p')$ with $L\ge1$ depending only on $\Delta$. If $\dT(p,p')=\pi$, this holds as well, since the left side is at most $2$. Since $\car(p)$ has at most $k$ vertices, $\iota_p(\beta(p))\ge1/k$, and $\epsilon=1/(2kL)$ works.
\end{proof}

If $r_v=1$, then $\partial X_v$ is a discrete set of points with mutual distance $\pi$. The simplicial structure and the metric on the join $\partial X$ are still those of a spherical building, so this case needs no separate treatment.

\begin{proposition}[Cones]\label{prop:cones}
For every well-opposed $D$ there is a map $P_D\colon\Sk\to\partial X$, and for every simplex $\delta$ with $\dim\delta\ge1$ there is a map $w_\delta\colon\delta\smallsetminus\partial\delta\to W$ independent of $D$, with the following properties. The constant $C$ depends only on $\Delta$.
\begin{enumerate}[label=(\arabic*)]
\item $P_D$ is $C$-Lipschitz on every simplex, and $P_D(\delta)$ lies in the union of the closed chambers of $\Ch_\delta(D)$.
\item The type $\zeta(x):=\tau(P_D(x))$ does not depend on $D$.
\item Put $b_D(v):=d_v$ for vertices and $b_D(x):=m_{w_\delta(x)}(b_D(\psi),d_\delta)$ for $x=(t,\psi)_\delta$ in the interior of $\delta$. Then $b_D(x)\in \Ch_\delta(D)$, and $P_D(x)$ lies in the closed chamber $b_D(x)$.
\item $b_D((t,\psi)_\delta)=b_D(\psi)$ for $t\in[\frac12,1]$.
\end{enumerate}
\end{proposition}

\begin{proof}
Let $c_\Delta$ be the barycenter of $\Delta$, $c(d)$ the point of type $c_\Delta$ in a chamber $d$, and $r_0>0$ the distance from $c_\Delta$ to $\partial\Delta$. For vertices put $P_D(v):=c(d_v)$. Let $\dim\delta=i+1\le k-1$ and suppose that $P_D$ is defined on $\partial\delta$ with (1)--(3) and Lipschitz constant $L_i$.

\emph{Simplicial approximation.} Triangulate $\partial\delta$ by simplices of uniform shape and diameter at most $\epsilon/L_i$, compatibly with faces and in the same way for all $\delta$ of the same dimension \cite[Lemma~5.3]{LY}. By Lemma~\ref{lem:bary}, applied to the vertices and an arbitrary point $\psi$ of a small simplex, the points $\beta(P_D(u))$, $u$ a vertex of the small simplex, are all vertices of $\car(P_D(\psi))$. So $u\mapsto\beta(P_D(u))$ extends to a simplicial map $s_D\colon\partial\delta\to\partial X$, affine in barycentric coordinates, with
\begin{equation}\label{eq:carrier}
s_D(\psi)\in\overline{\car}(P_D(\psi)).
\end{equation}
It is Lipschitz with a constant depending on $L_i$ and $\Delta$. As $\beta$ commutes with $\tau$, the map $\tau\circ s_D$ depends only on $\tau\circ P_D|_{\partial\delta}$, so it is independent of $D$. Because $\dim\partial\delta\le k-2$, the image of $s_D$ lies in the $(k-2)$-skeleton of $\partial X$.

\emph{Collar, $\frac12\le t\le1$.} As $t$ decreases from $1$ to $\frac12$ let $P_D((t,\psi)_\delta)$ run along the segment, linear in barycentric coordinates, from $P_D(\psi)$ to $s_D(\psi)$ in the closed simplex $\overline{\car}(P_D(\psi))$. To see that this is Lipschitz, note that the barycentric coordinates of $P_D(\psi)$ and $s_D(\psi)$ are Lipschitz functions of $\psi$. If $\psi'$ is close enough to $\psi$, then $\car(P_D(\psi))$ is a face of $\car(P_D(\psi'))$, so by \eqref{eq:carrier} both segments lie in one closed simplex, where the metric is comparable to the distance of the coordinates. This gives a uniform bound for the local Lipschitz constant at every point, and hence for the Lipschitz constant on $\delta$. The type of the segment does not depend on $D$, and by \eqref{eq:carrier} it stays in the closed chamber $b_D(\psi)$. Put $w_\delta:=e$ on the collar. This gives (3) and (4) there.

\emph{Cone, $0\le t\le\frac12$.} Let $b:=b_D(\psi)\in \Ch_{\partial\delta}(D)$. By \eqref{eq:carrier} and the last remark on $s_D$, the point $s_D(\psi)$ lies in $\partial b$, the union of the proper faces of $b$. As $D$ is well-opposed, $b$ is opposite $d_\delta$. In the round sphere spanned by $b$ and $d_\delta$ the antipode of $c(d_\delta)$ is an interior point of $b$ at distance $r_0$ from $\partial b$, since the antipodal map is an isometry between the chambers $d_\delta$ and $b$. Hence
\begin{equation}\label{eq:margin}
\dT(c(d_\delta),s_D(\psi))\le\pi-r_0 .
\end{equation}
So there is a unique geodesic $\gamma_\psi\colon[0,1]\to\partial X$ from $c(d_\delta)$ to $s_D(\psi)$, parametrized proportionally to arc length, and it lies in the apartment spanned by $b$ and $d_\delta$. By uniqueness it does not depend on $b$. Put $P_D((t,\psi)_\delta):=\gamma_\psi(2t)$. 

\begin{figure}[ht]
\centering
\begin{tikzpicture}[scale=1.0]
\begin{scope}
\coordinate (A) at (-1.7,-1); \coordinate (B) at (1.7,-1); \coordinate (Cc) at (0,1.95);
\draw[thick] (A)--(B)--(Cc)--cycle;
\draw[fill=gray!25] ($(A)!0.5!(0,-0.02)$)--($(B)!0.5!(0,-0.02)$)--($(Cc)!0.5!(0,-0.02)$)--cycle;
\draw[thick,densely dotted] (0,-0.02)--(0.75,0.65);
\fill (0,-0.02) circle (1.4pt) node[below=1pt] {\footnotesize $c_\delta$};
\fill (0.75,0.65) circle (1.4pt) node[right] {\footnotesize $\psi$};
\node at (-1.05,-0.8) {\footnotesize collar};
\node at (0,-1.35) {\footnotesize $\delta$};
\end{scope}
\draw[-{Latex[length=2mm]}] (2.1,0.4) -- node[above] {\footnotesize $P_D$} (3.1,0.4);
\begin{scope}[xshift=6.3cm,yshift=0.3cm]
\draw[gray!45,densely dotted] (1.216,1.747) -- (1.129,1.795) -- (1.039,1.837) -- (0.946,1.875) -- (0.851,1.907) -- (0.753,1.934) -- (0.653,1.956) -- (0.552,1.973) -- (0.449,1.984) -- (0.345,1.990) -- (0.239,1.990) -- (0.133,1.985) -- (0.027,1.974) -- (-0.079,1.958) -- (-0.185,1.936) -- (-0.291,1.910) -- (-0.396,1.878) -- (-0.499,1.841) -- (-0.602,1.798) -- (-0.703,1.751) -- (-0.801,1.699) -- (-0.898,1.643) -- (-0.992,1.582) -- (-1.083,1.516) -- (-1.172,1.447) -- (-1.257,1.373) -- (-1.339,1.296) -- (-1.417,1.215) -- (-1.491,1.131) -- (-1.561,1.044) -- (-1.627,0.954) -- (-1.689,0.861) -- (-1.745,0.766) -- (-1.797,0.669) -- (-1.845,0.570) -- (-1.887,0.469) -- (-1.923,0.367) -- (-1.955,0.264) -- (-1.981,0.161) -- (-2.002,0.057) -- (-2.017,-0.048) -- (-2.027,-0.152) -- (-2.031,-0.255) -- (-2.030,-0.358) -- (-2.023,-0.460) -- (-2.010,-0.561) -- (-1.992,-0.660) -- (-1.969,-0.758) -- (-1.940,-0.853) -- (-1.906,-0.946) -- (-1.867,-1.036) -- (-1.822,-1.124) -- (-1.773,-1.208) -- (-1.718,-1.289) -- (-1.659,-1.367) -- (-1.596,-1.441);
\draw[gray!45,densely dotted] (1.596,1.441) -- (1.528,1.511) -- (1.455,1.576) -- (1.379,1.638) -- (1.299,1.695) -- (1.216,1.747);
\draw[gray!45,densely dotted] (1.622,-1.030) -- (1.564,-1.026) -- (1.501,-1.019) -- (1.434,-1.010) -- (1.364,-0.997) -- (1.289,-0.982) -- (1.211,-0.965) -- (1.130,-0.944) -- (1.045,-0.921) -- (0.958,-0.896) -- (0.868,-0.868) -- (0.775,-0.837) -- (0.681,-0.805) -- (0.585,-0.770) -- (0.487,-0.733) -- (0.387,-0.694) -- (0.287,-0.653) -- (0.186,-0.610) -- (0.084,-0.566) -- (-0.018,-0.520) -- (-0.119,-0.472) -- (-0.221,-0.424) -- (-0.322,-0.374) -- (-0.422,-0.323) -- (-0.521,-0.272) -- (-0.618,-0.219) -- (-0.714,-0.166) -- (-0.807,-0.113) -- (-0.899,-0.059) -- (-0.988,-0.005) -- (-1.075,0.049) -- (-1.158,0.103) -- (-1.238,0.157) -- (-1.315,0.210) -- (-1.388,0.262) -- (-1.458,0.314) -- (-1.523,0.365) -- (-1.585,0.415) -- (-1.642,0.464) -- (-1.694,0.512) -- (-1.742,0.558) -- (-1.785,0.602) -- (-1.823,0.645) -- (-1.856,0.687) -- (-1.884,0.726) -- (-1.907,0.763) -- (-1.925,0.798) -- (-1.937,0.832) -- (-1.944,0.862) -- (-1.946,0.891) -- (-1.942,0.917) -- (-1.933,0.940);
\draw[gray!45,densely dotted] (1.933,-0.940) -- (1.919,-0.961) -- (1.900,-0.979) -- (1.875,-0.995) -- (1.845,-1.008) -- (1.810,-1.018) -- (1.771,-1.025) -- (1.726,-1.030) -- (1.676,-1.031) -- (1.622,-1.030);
\draw[gray!45,densely dotted] (1.622,-1.030) -- (1.634,-0.942) -- (1.640,-0.851) -- (1.642,-0.758) -- (1.640,-0.663) -- (1.633,-0.566) -- (1.622,-0.467) -- (1.606,-0.367) -- (1.586,-0.267) -- (1.561,-0.165) -- (1.532,-0.063) -- (1.499,0.039) -- (1.462,0.141) -- (1.421,0.243) -- (1.376,0.344) -- (1.327,0.444) -- (1.275,0.543) -- (1.219,0.640) -- (1.159,0.736) -- (1.097,0.830) -- (1.031,0.921) -- (0.963,1.010) -- (0.892,1.096) -- (0.819,1.179) -- (0.743,1.259) -- (0.666,1.335) -- (0.586,1.408) -- (0.505,1.477) -- (0.423,1.542) -- (0.339,1.602) -- (0.254,1.658) -- (0.169,1.710) -- (0.083,1.757) -- (-0.003,1.799) -- (-0.089,1.836) -- (-0.174,1.868) -- (-0.260,1.896) -- (-0.344,1.917) -- (-0.428,1.934) -- (-0.510,1.945) -- (-0.591,1.951) -- (-0.670,1.952) -- (-0.748,1.947) -- (-0.823,1.937) -- (-0.897,1.922) -- (-0.967,1.901) -- (-1.036,1.875) -- (-1.101,1.844) -- (-1.163,1.808) -- (-1.222,1.767);
\draw[gray!45,densely dotted] (1.222,-1.767) -- (1.278,-1.721) -- (1.330,-1.671) -- (1.379,-1.616) -- (1.424,-1.556) -- (1.464,-1.492) -- (1.501,-1.424) -- (1.534,-1.352) -- (1.563,-1.277) -- (1.587,-1.198) -- (1.607,-1.116) -- (1.622,-1.030);
\draw[gray!45,densely dotted] (1.713,1.126) -- (1.682,1.106) -- (1.646,1.083) -- (1.606,1.058) -- (1.562,1.029) -- (1.513,0.998) -- (1.460,0.963) -- (1.403,0.927) -- (1.342,0.887) -- (1.277,0.845) -- (1.209,0.801) -- (1.138,0.755) -- (1.063,0.707) -- (0.986,0.656) -- (0.906,0.604) -- (0.823,0.551) -- (0.739,0.495) -- (0.652,0.439) -- (0.563,0.381) -- (0.473,0.322) -- (0.382,0.262) -- (0.289,0.202) -- (0.196,0.141) -- (0.102,0.079) -- (0.008,0.018) -- (-0.086,-0.044) -- (-0.180,-0.105) -- (-0.274,-0.167) -- (-0.366,-0.227) -- (-0.458,-0.288) -- (-0.548,-0.347) -- (-0.637,-0.406) -- (-0.724,-0.463) -- (-0.810,-0.519) -- (-0.893,-0.574) -- (-0.973,-0.627) -- (-1.051,-0.678) -- (-1.126,-0.727) -- (-1.198,-0.775) -- (-1.266,-0.820) -- (-1.331,-0.863) -- (-1.393,-0.904) -- (-1.451,-0.942) -- (-1.504,-0.978) -- (-1.554,-1.011) -- (-1.599,-1.041) -- (-1.640,-1.069) -- (-1.676,-1.093) -- (-1.708,-1.115) -- (-1.735,-1.133) -- (-1.758,-1.148) -- (-1.775,-1.161) -- (-1.788,-1.170) -- (-1.796,-1.175) -- (-1.799,-1.178) -- (-1.797,-1.177);
\draw[gray!45,densely dotted] (1.797,1.177) -- (1.790,1.173) -- (1.778,1.166) -- (1.761,1.156) -- (1.739,1.142) -- (1.713,1.126);
\draw[gray!45,densely dotted] (-1.921,-0.966) -- (-1.874,-1.051) -- (-1.822,-1.133) -- (-1.765,-1.212) -- (-1.703,-1.288) -- (-1.637,-1.360) -- (-1.566,-1.428) -- (-1.491,-1.493) -- (-1.412,-1.553) -- (-1.329,-1.609) -- (-1.242,-1.661) -- (-1.152,-1.708) -- (-1.059,-1.750) -- (-0.962,-1.788) -- (-0.864,-1.821) -- (-0.762,-1.849) -- (-0.659,-1.871) -- (-0.554,-1.889) -- (-0.447,-1.901) -- (-0.340,-1.909) -- (-0.231,-1.911) -- (-0.121,-1.907) -- (-0.012,-1.899) -- (0.098,-1.885) -- (0.208,-1.866) -- (0.317,-1.842) -- (0.425,-1.813) -- (0.532,-1.779) -- (0.637,-1.740) -- (0.741,-1.697) -- (0.842,-1.648) -- (0.942,-1.596) -- (1.038,-1.538) -- (1.132,-1.477) -- (1.223,-1.412) -- (1.311,-1.342) -- (1.395,-1.269) -- (1.475,-1.193) -- (1.551,-1.113) -- (1.622,-1.030) -- (1.690,-0.945) -- (1.752,-0.856) -- (1.810,-0.766) -- (1.863,-0.673) -- (1.911,-0.579) -- (1.954,-0.483) -- (1.991,-0.385) -- (2.023,-0.287) -- (2.049,-0.187) -- (2.070,-0.088) -- (2.084,0.012) -- (2.094,0.112) -- (2.097,0.212) -- (2.095,0.311) -- (2.087,0.409) -- (2.073,0.507) -- (2.054,0.602) -- (2.029,0.696) -- (1.998,0.788) -- (1.962,0.878) -- (1.921,0.966);
\draw[gray!45,densely dotted] (-0.109,2.146) -- (-0.134,2.137) -- (-0.159,2.123) -- (-0.183,2.103) -- (-0.207,2.077) -- (-0.231,2.046) -- (-0.253,2.009) -- (-0.275,1.966) -- (-0.296,1.918) -- (-0.317,1.865) -- (-0.336,1.807) -- (-0.355,1.743) -- (-0.373,1.675) -- (-0.389,1.602) -- (-0.405,1.525) -- (-0.419,1.444) -- (-0.433,1.359) -- (-0.445,1.270) -- (-0.456,1.178) -- (-0.465,1.082) -- (-0.474,0.983) -- (-0.481,0.882) -- (-0.487,0.778) -- (-0.491,0.672) -- (-0.494,0.565) -- (-0.496,0.456) -- (-0.496,0.345) -- (-0.495,0.234) -- (-0.493,0.122) -- (-0.489,0.009) -- (-0.484,-0.103) -- (-0.478,-0.216) -- (-0.470,-0.327) -- (-0.461,-0.438) -- (-0.451,-0.547) -- (-0.439,-0.655) -- (-0.427,-0.761) -- (-0.413,-0.865) -- (-0.398,-0.967) -- (-0.382,-1.066) -- (-0.365,-1.162) -- (-0.347,-1.255) -- (-0.328,-1.345) -- (-0.308,-1.431) -- (-0.287,-1.513) -- (-0.265,-1.590) -- (-0.243,-1.664) -- (-0.220,-1.733) -- (-0.196,-1.797) -- (-0.172,-1.856) -- (-0.148,-1.910) -- (-0.123,-1.959) -- (-0.097,-2.002) -- (-0.072,-2.040) -- (-0.046,-2.073) -- (-0.020,-2.099) -- (0.006,-2.120) -- (0.032,-2.135) -- (0.058,-2.145) -- (0.084,-2.148) -- (0.109,-2.146);
\fill[gray!22] (-0.148,-1.909) -- (-0.168,-1.866) -- (-0.187,-1.820) -- (-0.206,-1.771) -- (-0.225,-1.719) -- (-0.243,-1.664) -- (-0.260,-1.607) -- (-0.278,-1.546) -- (-0.295,-1.483) -- (-0.311,-1.417) -- (-0.327,-1.349) -- (-0.342,-1.278) -- (-0.357,-1.205) -- (-0.371,-1.130) -- (-0.384,-1.053) -- (-0.397,-0.975) -- (-0.409,-0.894) -- (-0.420,-0.813) -- (-0.431,-0.729) -- (-0.441,-0.645) -- (-0.450,-0.559) -- (-0.458,-0.473) -- (-0.466,-0.385) -- (-0.472,-0.297) -- (-0.371,-0.349) -- (-0.268,-0.401) -- (-0.164,-0.451) -- (-0.060,-0.500) -- (0.044,-0.548) -- (0.148,-0.594) -- (0.251,-0.638) -- (0.354,-0.680) -- (0.456,-0.721) -- (0.557,-0.759) -- (0.656,-0.795) -- (0.753,-0.829) -- (0.848,-0.861) -- (0.940,-0.890) -- (1.030,-0.917) -- (1.117,-0.941) -- (1.200,-0.962) -- (1.281,-0.981) -- (1.357,-0.996) -- (1.430,-1.009) -- (1.498,-1.019) -- (1.563,-1.026) -- (1.622,-1.030) -- (1.566,-1.096) -- (1.507,-1.160) -- (1.445,-1.222) -- (1.380,-1.282) -- (1.314,-1.340) -- (1.245,-1.395) -- (1.173,-1.448) -- (1.100,-1.499) -- (1.025,-1.547) -- (0.948,-1.592) -- (0.870,-1.634) -- (0.790,-1.674) -- (0.708,-1.711) -- (0.626,-1.745) -- (0.542,-1.776) -- (0.458,-1.803) -- (0.372,-1.828) -- (0.286,-1.850) -- (0.200,-1.868) -- (0.113,-1.883) -- (0.026,-1.895) -- (-0.061,-1.903) -- (-0.148,-1.909) -- cycle;
\draw[thick,densely dashed] (-0.148,-1.909) -- (-0.168,-1.866) -- (-0.187,-1.820) -- (-0.206,-1.771) -- (-0.225,-1.719) -- (-0.243,-1.664) -- (-0.260,-1.607) -- (-0.278,-1.546) -- (-0.295,-1.483) -- (-0.311,-1.417) -- (-0.327,-1.349) -- (-0.342,-1.278) -- (-0.357,-1.205) -- (-0.371,-1.130) -- (-0.384,-1.053) -- (-0.397,-0.975) -- (-0.409,-0.894) -- (-0.420,-0.813) -- (-0.431,-0.729) -- (-0.441,-0.645) -- (-0.450,-0.559) -- (-0.458,-0.473) -- (-0.466,-0.385) -- (-0.472,-0.297) -- (-0.371,-0.349) -- (-0.268,-0.401) -- (-0.164,-0.451) -- (-0.060,-0.500) -- (0.044,-0.548) -- (0.148,-0.594) -- (0.251,-0.638) -- (0.354,-0.680) -- (0.456,-0.721) -- (0.557,-0.759) -- (0.656,-0.795) -- (0.753,-0.829) -- (0.848,-0.861) -- (0.940,-0.890) -- (1.030,-0.917) -- (1.117,-0.941) -- (1.200,-0.962) -- (1.281,-0.981) -- (1.357,-0.996) -- (1.430,-1.009) -- (1.498,-1.019) -- (1.563,-1.026) -- (1.622,-1.030) -- (1.566,-1.096) -- (1.507,-1.160) -- (1.445,-1.222) -- (1.380,-1.282) -- (1.314,-1.340) -- (1.245,-1.395) -- (1.173,-1.448) -- (1.100,-1.499) -- (1.025,-1.547) -- (0.948,-1.592) -- (0.870,-1.634) -- (0.790,-1.674) -- (0.708,-1.711) -- (0.626,-1.745) -- (0.542,-1.776) -- (0.458,-1.803) -- (0.372,-1.828) -- (0.286,-1.850) -- (0.200,-1.868) -- (0.113,-1.883) -- (0.026,-1.895) -- (-0.061,-1.903) -- (-0.148,-1.909);
\draw[very thick,densely dashed] (0.410,-1.324) -- (0.504,-1.333) -- (0.597,-1.340) -- (0.689,-1.343) -- (0.779,-1.344) -- (0.868,-1.342) -- (0.954,-1.337) -- (1.039,-1.329) -- (1.121,-1.317) -- (1.201,-1.304) -- (1.278,-1.287) -- (1.353,-1.267) -- (1.424,-1.245) -- (1.492,-1.220) -- (1.557,-1.192) -- (1.619,-1.162) -- (1.677,-1.129) -- (1.731,-1.093) -- (1.782,-1.055) -- (1.829,-1.015) -- (1.871,-0.973) -- (1.910,-0.929) -- (1.944,-0.882) -- (1.975,-0.834) -- (2.000,-0.783) -- (2.022,-0.731) -- (2.039,-0.678);
\draw (0,0) circle (2.15);
\draw[gray!75] (-1.596,-1.441) -- (-1.528,-1.511) -- (-1.455,-1.576) -- (-1.379,-1.638) -- (-1.299,-1.695) -- (-1.216,-1.747) -- (-1.129,-1.795) -- (-1.039,-1.837) -- (-0.946,-1.875) -- (-0.851,-1.907) -- (-0.753,-1.934) -- (-0.653,-1.956) -- (-0.552,-1.973) -- (-0.449,-1.984) -- (-0.345,-1.990) -- (-0.239,-1.990) -- (-0.133,-1.985) -- (-0.027,-1.974) -- (0.079,-1.958) -- (0.185,-1.936) -- (0.291,-1.910) -- (0.396,-1.878) -- (0.499,-1.841) -- (0.602,-1.798) -- (0.703,-1.751) -- (0.801,-1.699) -- (0.898,-1.643) -- (0.992,-1.582) -- (1.083,-1.516) -- (1.172,-1.447) -- (1.257,-1.373) -- (1.339,-1.296) -- (1.417,-1.215) -- (1.491,-1.131) -- (1.561,-1.044) -- (1.627,-0.954) -- (1.689,-0.861) -- (1.745,-0.766) -- (1.797,-0.669) -- (1.845,-0.570) -- (1.887,-0.469) -- (1.923,-0.367) -- (1.955,-0.264) -- (1.981,-0.161) -- (2.002,-0.057) -- (2.017,0.048) -- (2.027,0.152) -- (2.031,0.255) -- (2.030,0.358) -- (2.023,0.460) -- (2.010,0.561) -- (1.992,0.660) -- (1.969,0.758) -- (1.940,0.853) -- (1.906,0.946) -- (1.867,1.036) -- (1.822,1.124) -- (1.773,1.208) -- (1.718,1.289) -- (1.659,1.367) -- (1.596,1.441);
\draw[gray!75] (-1.933,0.940) -- (-1.919,0.961) -- (-1.900,0.979) -- (-1.875,0.995) -- (-1.845,1.008) -- (-1.810,1.018) -- (-1.771,1.025) -- (-1.726,1.030) -- (-1.676,1.031) -- (-1.622,1.030) -- (-1.564,1.026) -- (-1.501,1.019) -- (-1.434,1.010) -- (-1.364,0.997) -- (-1.289,0.982) -- (-1.211,0.965) -- (-1.130,0.944) -- (-1.045,0.921) -- (-0.958,0.896) -- (-0.868,0.868) -- (-0.775,0.837) -- (-0.681,0.805) -- (-0.585,0.770) -- (-0.487,0.733) -- (-0.387,0.694) -- (-0.287,0.653) -- (-0.186,0.610) -- (-0.084,0.566) -- (0.018,0.520) -- (0.119,0.472) -- (0.221,0.424) -- (0.322,0.374) -- (0.422,0.323) -- (0.521,0.272) -- (0.618,0.219) -- (0.714,0.166) -- (0.807,0.113) -- (0.899,0.059) -- (0.988,0.005) -- (1.075,-0.049) -- (1.158,-0.103) -- (1.238,-0.157) -- (1.315,-0.210) -- (1.388,-0.262) -- (1.458,-0.314) -- (1.523,-0.365) -- (1.585,-0.415) -- (1.642,-0.464) -- (1.694,-0.512) -- (1.742,-0.558) -- (1.785,-0.602) -- (1.823,-0.645) -- (1.856,-0.687) -- (1.884,-0.726) -- (1.907,-0.763) -- (1.925,-0.798) -- (1.937,-0.832) -- (1.944,-0.862) -- (1.946,-0.891) -- (1.942,-0.917) -- (1.933,-0.940);
\draw[gray!75] (-1.222,1.767) -- (-1.278,1.721) -- (-1.330,1.671) -- (-1.379,1.616) -- (-1.424,1.556) -- (-1.464,1.492) -- (-1.501,1.424) -- (-1.534,1.352) -- (-1.563,1.277) -- (-1.587,1.198) -- (-1.607,1.116) -- (-1.622,1.030) -- (-1.634,0.942) -- (-1.640,0.851) -- (-1.642,0.758) -- (-1.640,0.663) -- (-1.633,0.566) -- (-1.622,0.467) -- (-1.606,0.367) -- (-1.586,0.267) -- (-1.561,0.165) -- (-1.532,0.063) -- (-1.499,-0.039) -- (-1.462,-0.141) -- (-1.421,-0.243) -- (-1.376,-0.344) -- (-1.327,-0.444) -- (-1.275,-0.543) -- (-1.219,-0.640) -- (-1.159,-0.736) -- (-1.097,-0.830) -- (-1.031,-0.921) -- (-0.963,-1.010) -- (-0.892,-1.096) -- (-0.819,-1.179) -- (-0.743,-1.259) -- (-0.666,-1.335) -- (-0.586,-1.408) -- (-0.505,-1.477) -- (-0.423,-1.542) -- (-0.339,-1.602) -- (-0.254,-1.658) -- (-0.169,-1.710) -- (-0.083,-1.757) -- (0.003,-1.799) -- (0.089,-1.836) -- (0.174,-1.868) -- (0.260,-1.896) -- (0.344,-1.917) -- (0.428,-1.934) -- (0.510,-1.945) -- (0.591,-1.951) -- (0.670,-1.952) -- (0.748,-1.947) -- (0.823,-1.937) -- (0.897,-1.922) -- (0.967,-1.901) -- (1.036,-1.875) -- (1.101,-1.844) -- (1.163,-1.808) -- (1.222,-1.767);
\draw[gray!75] (-1.797,-1.177) -- (-1.790,-1.173) -- (-1.778,-1.166) -- (-1.761,-1.156) -- (-1.739,-1.142) -- (-1.713,-1.126) -- (-1.682,-1.106) -- (-1.646,-1.083) -- (-1.606,-1.058) -- (-1.562,-1.029) -- (-1.513,-0.998) -- (-1.460,-0.963) -- (-1.403,-0.927) -- (-1.342,-0.887) -- (-1.277,-0.845) -- (-1.209,-0.801) -- (-1.138,-0.755) -- (-1.063,-0.707) -- (-0.986,-0.656) -- (-0.906,-0.604) -- (-0.823,-0.551) -- (-0.739,-0.495) -- (-0.652,-0.439) -- (-0.563,-0.381) -- (-0.473,-0.322) -- (-0.382,-0.262) -- (-0.289,-0.202) -- (-0.196,-0.141) -- (-0.102,-0.079) -- (-0.008,-0.018) -- (0.086,0.044) -- (0.180,0.105) -- (0.274,0.167) -- (0.366,0.227) -- (0.458,0.288) -- (0.548,0.347) -- (0.637,0.406) -- (0.724,0.463) -- (0.810,0.519) -- (0.893,0.574) -- (0.973,0.627) -- (1.051,0.678) -- (1.126,0.727) -- (1.198,0.775) -- (1.266,0.820) -- (1.331,0.863) -- (1.393,0.904) -- (1.451,0.942) -- (1.504,0.978) -- (1.554,1.011) -- (1.599,1.041) -- (1.640,1.069) -- (1.676,1.093) -- (1.708,1.115) -- (1.735,1.133) -- (1.758,1.148) -- (1.775,1.161) -- (1.788,1.170) -- (1.796,1.175) -- (1.799,1.178) -- (1.797,1.177);
\draw[gray!75] (-1.622,1.030) -- (-1.690,0.945) -- (-1.752,0.856) -- (-1.810,0.766) -- (-1.863,0.673) -- (-1.911,0.579) -- (-1.954,0.483) -- (-1.991,0.385) -- (-2.023,0.287) -- (-2.049,0.187) -- (-2.070,0.088) -- (-2.084,-0.012) -- (-2.094,-0.112) -- (-2.097,-0.212) -- (-2.095,-0.311) -- (-2.087,-0.409) -- (-2.073,-0.507) -- (-2.054,-0.602) -- (-2.029,-0.696) -- (-1.998,-0.788) -- (-1.962,-0.878) -- (-1.921,-0.966);
\draw[gray!75] (1.921,0.966) -- (1.874,1.051) -- (1.822,1.133) -- (1.765,1.212) -- (1.703,1.288) -- (1.637,1.360) -- (1.566,1.428) -- (1.491,1.493) -- (1.412,1.553) -- (1.329,1.609) -- (1.242,1.661) -- (1.152,1.708) -- (1.059,1.750) -- (0.962,1.788) -- (0.864,1.821) -- (0.762,1.849) -- (0.659,1.871) -- (0.554,1.889) -- (0.447,1.901) -- (0.340,1.909) -- (0.231,1.911) -- (0.121,1.907) -- (0.012,1.899) -- (-0.098,1.885) -- (-0.208,1.866) -- (-0.317,1.842) -- (-0.425,1.813) -- (-0.532,1.779) -- (-0.637,1.740) -- (-0.741,1.697) -- (-0.842,1.648) -- (-0.942,1.596) -- (-1.038,1.538) -- (-1.132,1.477) -- (-1.223,1.412) -- (-1.311,1.342) -- (-1.395,1.269) -- (-1.475,1.193) -- (-1.551,1.113) -- (-1.622,1.030);
\draw[gray!75] (-0.006,2.120) -- (-0.032,2.135) -- (-0.058,2.145) -- (-0.084,2.148) -- (-0.109,2.146);
\draw[gray!75] (0.109,-2.146) -- (0.134,-2.137) -- (0.159,-2.123) -- (0.183,-2.103) -- (0.207,-2.077) -- (0.231,-2.046) -- (0.253,-2.009) -- (0.275,-1.966) -- (0.296,-1.918) -- (0.317,-1.865) -- (0.336,-1.807) -- (0.355,-1.743) -- (0.373,-1.675) -- (0.389,-1.602) -- (0.405,-1.525) -- (0.419,-1.444) -- (0.433,-1.359) -- (0.445,-1.270) -- (0.456,-1.178) -- (0.465,-1.082) -- (0.474,-0.983) -- (0.481,-0.882) -- (0.487,-0.778) -- (0.491,-0.672) -- (0.494,-0.565) -- (0.496,-0.456) -- (0.496,-0.345) -- (0.495,-0.234) -- (0.493,-0.122) -- (0.489,-0.009) -- (0.484,0.103) -- (0.478,0.216) -- (0.470,0.327) -- (0.461,0.438) -- (0.451,0.547) -- (0.439,0.655) -- (0.427,0.761) -- (0.413,0.865) -- (0.398,0.967) -- (0.382,1.066) -- (0.365,1.162) -- (0.347,1.255) -- (0.328,1.345) -- (0.308,1.431) -- (0.287,1.513) -- (0.265,1.590) -- (0.243,1.664) -- (0.220,1.733) -- (0.196,1.797) -- (0.172,1.856) -- (0.148,1.910) -- (0.123,1.959) -- (0.097,2.002) -- (0.072,2.040) -- (0.046,2.073) -- (0.020,2.099) -- (-0.006,2.120);
\fill[gray!38] (0.148,1.909) -- (0.168,1.866) -- (0.187,1.820) -- (0.206,1.771) -- (0.225,1.719) -- (0.243,1.664) -- (0.260,1.607) -- (0.278,1.546) -- (0.295,1.483) -- (0.311,1.417) -- (0.327,1.349) -- (0.342,1.278) -- (0.357,1.205) -- (0.371,1.130) -- (0.384,1.053) -- (0.397,0.975) -- (0.409,0.894) -- (0.420,0.813) -- (0.431,0.729) -- (0.441,0.645) -- (0.450,0.559) -- (0.458,0.473) -- (0.466,0.385) -- (0.472,0.297) -- (0.371,0.349) -- (0.268,0.401) -- (0.164,0.451) -- (0.060,0.500) -- (-0.044,0.548) -- (-0.148,0.594) -- (-0.251,0.638) -- (-0.354,0.680) -- (-0.456,0.721) -- (-0.557,0.759) -- (-0.656,0.795) -- (-0.753,0.829) -- (-0.848,0.861) -- (-0.940,0.890) -- (-1.030,0.917) -- (-1.117,0.941) -- (-1.200,0.962) -- (-1.281,0.981) -- (-1.357,0.996) -- (-1.430,1.009) -- (-1.498,1.019) -- (-1.563,1.026) -- (-1.622,1.030) -- (-1.566,1.096) -- (-1.507,1.160) -- (-1.445,1.222) -- (-1.380,1.282) -- (-1.314,1.340) -- (-1.245,1.395) -- (-1.173,1.448) -- (-1.100,1.499) -- (-1.025,1.547) -- (-0.948,1.592) -- (-0.870,1.634) -- (-0.790,1.674) -- (-0.708,1.711) -- (-0.626,1.745) -- (-0.542,1.776) -- (-0.458,1.803) -- (-0.372,1.828) -- (-0.286,1.850) -- (-0.200,1.868) -- (-0.113,1.883) -- (-0.026,1.895) -- (0.061,1.903) -- (0.148,1.909) -- cycle;
\draw[thick] (0.148,1.909) -- (0.168,1.866) -- (0.187,1.820) -- (0.206,1.771) -- (0.225,1.719) -- (0.243,1.664) -- (0.260,1.607) -- (0.278,1.546) -- (0.295,1.483) -- (0.311,1.417) -- (0.327,1.349) -- (0.342,1.278) -- (0.357,1.205) -- (0.371,1.130) -- (0.384,1.053) -- (0.397,0.975) -- (0.409,0.894) -- (0.420,0.813) -- (0.431,0.729) -- (0.441,0.645) -- (0.450,0.559) -- (0.458,0.473) -- (0.466,0.385) -- (0.472,0.297) -- (0.371,0.349) -- (0.268,0.401) -- (0.164,0.451) -- (0.060,0.500) -- (-0.044,0.548) -- (-0.148,0.594) -- (-0.251,0.638) -- (-0.354,0.680) -- (-0.456,0.721) -- (-0.557,0.759) -- (-0.656,0.795) -- (-0.753,0.829) -- (-0.848,0.861) -- (-0.940,0.890) -- (-1.030,0.917) -- (-1.117,0.941) -- (-1.200,0.962) -- (-1.281,0.981) -- (-1.357,0.996) -- (-1.430,1.009) -- (-1.498,1.019) -- (-1.563,1.026) -- (-1.622,1.030) -- (-1.566,1.096) -- (-1.507,1.160) -- (-1.445,1.222) -- (-1.380,1.282) -- (-1.314,1.340) -- (-1.245,1.395) -- (-1.173,1.448) -- (-1.100,1.499) -- (-1.025,1.547) -- (-0.948,1.592) -- (-0.870,1.634) -- (-0.790,1.674) -- (-0.708,1.711) -- (-0.626,1.745) -- (-0.542,1.776) -- (-0.458,1.803) -- (-0.372,1.828) -- (-0.286,1.850) -- (-0.200,1.868) -- (-0.113,1.883) -- (-0.026,1.895) -- (0.061,1.903) -- (0.148,1.909);
\draw[very thick,-{Latex[length=2mm]}] (2.039,-0.678) -- (2.051,-0.623) -- (2.059,-0.566) -- (2.063,-0.509) -- (2.062,-0.450) -- (2.056,-0.390) -- (2.046,-0.329) -- (2.032,-0.268) -- (2.013,-0.206) -- (1.990,-0.144) -- (1.962,-0.081) -- (1.930,-0.018) -- (1.894,0.045) -- (1.853,0.108) -- (1.809,0.170) -- (1.760,0.232) -- (1.708,0.294) -- (1.652,0.355) -- (1.592,0.415) -- (1.529,0.475) -- (1.463,0.533) -- (1.393,0.590) -- (1.320,0.646) -- (1.245,0.701) -- (1.166,0.754) -- (1.085,0.805) -- (1.002,0.854) -- (0.917,0.902) -- (0.829,0.948) -- (0.740,0.991) -- (0.649,1.033) -- (0.557,1.072) -- (0.463,1.108) -- (0.368,1.143);
\draw[thick,densely dotted] (-0.262,1.666) -- (-0.192,1.622) -- (-0.122,1.575) -- (-0.052,1.523) -- (0.019,1.468) -- (0.090,1.409) -- (0.160,1.347) -- (0.230,1.282) -- (0.300,1.214) -- (0.368,1.143);
\fill (0.410,-1.324) circle (1.8pt); \draw[very thin] (0.410,-1.324) -- (2.35,-1.75) node[right] {\footnotesize $c(d_\delta)$};
\fill (-0.410,1.324) circle (1.5pt); \draw[very thin] (-0.410,1.324) -- (-1.75,1.75) node[left] {\footnotesize antipode of $c(d_\delta)$};
\fill (-0.262,1.666) circle (1.5pt); \draw[very thin] (-0.262,1.666) -- (1.75,1.95) node[right] {\footnotesize $P_D(\psi)$};
\fill (0.368,1.143) circle (1.8pt); \draw[very thin] (0.368,1.143) -- (2.35,1.35) node[right] {\footnotesize $s_D(\psi)$};
\node at (-2.45,0.9) {\footnotesize $b$}; \draw[very thin] (-2.33,0.9) -- (-0.802,1.035);
\node at (-1.7,-1.95) {\footnotesize $d_\delta$}; \draw[very thin] (-1.55,-1.85) -- (0.802,-1.035);
\end{scope}
\end{tikzpicture}
\caption{\emph{A cone at infinity}, for $k=3$ and $\dim\delta=2$. Right: the apartment of $\partial X$ spanned by $b$ and $d_\delta$, a round $2$-sphere; the chamber $d_\delta$ lies on the back. On the collar the map moves $P_D(\psi)$ to a point $s_D(\psi)$ in the boundary of the chamber $b$. The shaded core of $\delta$ is mapped by geodesics that begin at the barycenter $c(d_\delta)$ of the opposite chamber. The antipode of $c(d_\delta)$ lies in the interior of $b$, at distance $r_0$ from the boundary. So the geodesic to $s_D(\psi)$ has length at most $\pi-r_0$.}\label{fig:cone}
\end{figure}
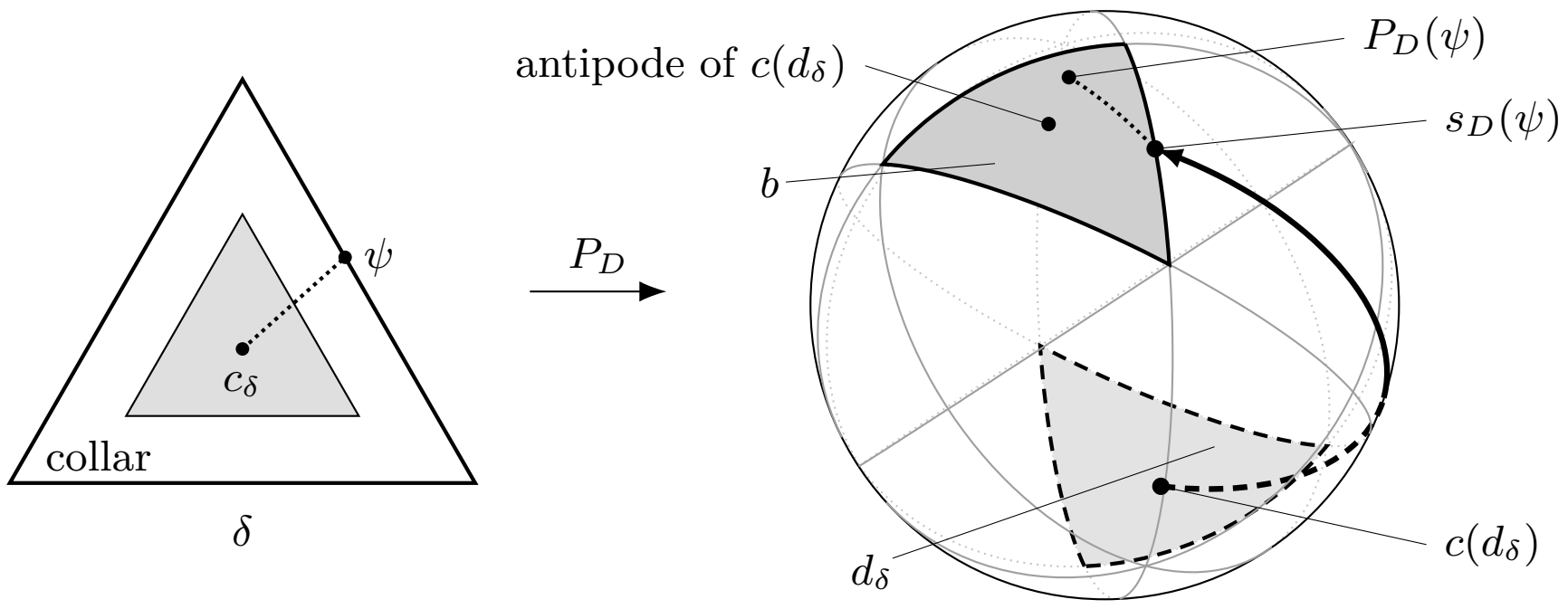

To see that this is Lipschitz we use the following estimate, see \cite[II.3.20 and the proof of II.1.4(1)]{BH99}.

\emph{Claim.} Let $p,q,q'$ be points of a CAT(1) space with $d(p,q),d(p,q')\le\pi-r_0$, and let $\gamma_q,\gamma_{q'}$ be the geodesics from $p$ to $q$ and $q'$, parametrized on $[0,1]$. Then $d(\gamma_q(u),\gamma_{q'}(u))\le C(r_0)\,u\,d(q,q')$ for $u\in[0,1]$.

Let $e:=d(q,q')$. If $e\ge r_0$, the left side is at most $2\pi u\le(2\pi/r_0)\,u\,e$. If $e<r_0$, the triangle $p,q,q'$ has perimeter less than $2\pi$. So it suffices to prove the claim for the comparison triangle in the round sphere $S^2$, which we denote by the same letters. Let $\mathsf w,\mathsf w'\in T_pS^2$ be the vectors of length at most $\pi-r_0$ with $\exp_p(\mathsf w)=q$ and $\exp_p(\mathsf w')=q'$. By Rauch's comparison theorem $\exp_p$ does not increase distances on the disc of radius $\pi$, so $d(\gamma_q(u),\gamma_{q'}(u))\le u\,|\mathsf w-\mathsf w'|$. The geodesic from $q$ to $q'$ stays in the ball of radius $\pi-r_0/2$ around $p$. There the differential of $\exp_p^{-1}$ at distance $a$ has the norm $\max(1,a/\sin a)\le\pi/\sin(r_0/2)$. Hence $|\mathsf w-\mathsf w'|\le(\pi/\sin(r_0/2))\,e$. This proves the claim.

For $x=(t,\psi)_\delta$ and $x'=(t',\psi')_\delta$ with $t'\le t\le\frac12$ the claim with $u=2t'$ gives
\[
\dT(P_D(x),P_D(x'))\le2\pi|t-t'|+C\,t'\,|\psi-\psi'| ,
\]
where $C$ depends on $r_0$ and the Lipschitz constant of $s_D$. By polar coordinates around $c_\delta$ both $|t-t'|$ and $t'|\psi-\psi'|$ are at most $C|x-x'|$. So $P_D$ is Lipschitz on the cone part. With the collar this proves (1), with a constant $L_{i+1}$ that depends on $L_i$ and $\Delta$ only.

\emph{Types and chambers.} Let $\Sigma_0=\partial E_0$, and let $\varrho\colon\partial X\to\Sigma_0$ be the type-preserving retraction centered at $d_\delta$ with $d_\delta\mapsto\zst$. It restricts to an isomorphism on every apartment containing $d_\delta$ and maps every chamber opposite $d_\delta$ to $z$. So $\varrho(s_D(\psi))$ is the point of $z$ of type $\tau(s_D(\psi))$, and $\varrho\circ\gamma_\psi$ is the geodesic in $\Sigma_0$ from $c(\zst)$ to this point. Both are independent of $D$. As $\varrho$ preserves types, (2) follows. Order $W$ and let $w_\delta(x)$ be the first element with $\varrho(P_D(x))$ in the closed chamber $w_\delta(x)z$. The restriction of $\varrho$ to the apartment spanned by $b$ and $d_\delta$ sends $m_w(b,d_\delta)$ to $wz$. So $P_D(x)$ lies in the closed chamber $m_{w_\delta(x)}(b,d_\delta)=b_D(x)$. At $t=0$ the point $c(\zst)$ lies in the closed chamber $w_0z$ only, so $b_D(c_\delta)=d_\delta$ for every $\psi$. On the common boundary $t=\frac12$ use the convention of the collar. This proves (3).
\end{proof}
\section{Young's map into horospheres}\label{sec:young}

In this section we map skeleta of large simplices into horospheres, with linear control of the Lipschitz constant (Proposition~\ref{prop:young}). We use the two tools of Section~\ref{sec:infinity}.

Bux and Wortman \cite[Theorem~7.7]{BW11} determined the connectivity of horospheres in thick euclidean buildings: they are $(k-2)$-connected if the center is not contained in a proper join factor. Young \cite{You14} proved a Lipschitz version for centers of rational slope. Kempf--Rousseau centers have irrational slope in general, and over number fields there are symmetric spaces besides the buildings. We prove a version for all global fields at once. It holds up to bounded errors, and this is all we need. The idea, to map a simplex to the boundary at infinity first and then to flow down to the horosphere, is Young's.

\subsection{The slope of Kempf--Rousseau centers}
For $\tau\in\partial X$ let $\varepsilon(\tau)$ be the minimum of $\cos\dT(\tau,\theta)$ over all closed chambers $c$ of $\partial X$ that contain $\tau$ and all $\theta\in c$. The minimum over a single chamber $c$ depends only on the type of $\tau$, because the type map restricts to an isometry from $c$ to the model chamber $\Delta$. Hence all chambers that contain $\tau$ give the same value, the minimum exists, and $\varepsilon(\tau)$ depends only on the type of $\tau$.

\begin{lemma}\label{lem:eps}
There is $\varepsilon_0>0$ with $\varepsilon(\xi_\zeta)\ge\varepsilon_0$ for all rational $\zeta$ with $|\zeta|=1$.
\end{lemma}
\begin{proof}
Let $D_v$ be the diameter of the closed spherical Weyl chamber of $\bG$ over $K_v$. The relative root system over $K_v$ is irreducible, so every non-zero dominant coweight is a combination of the simple coroots with positive coefficients and has positive scalar product with every non-zero dominant coweight. By compactness $D_v<\pi/2$. Write $\xi_\zeta$ as $\sum_v\kappa^{-1}\tau_v$ with unit vectors $\tau_v$, and a point of a chamber containing it as $\theta=\sum_vx_v\theta_v$ with $x_v\ge0$ and $\sum x_v^2=1$. Then
\[
\cos\dT(\xi_\zeta,\theta)=\sum_v\kappa^{-1}x_v\cos\angle(\tau_v,\theta_v)\ge\kappa^{-1}\min_v\cos D_v=:\varepsilon_0,
\]
as $\sum_vx_v\ge1$.
\end{proof}

\subsection{Points and chambers}\label{ss:choice}
For $x\in X$ let $x+z$ be the sector with tip $x$ in the direction of $z$, the union of the rays from $x$ to the points of the closed chamber $z$. It lies in an apartment. If $x'\in x+z$, then $x'+z\subseteq x+z$. If $d(x,x')\le C$, then $x+z$ and $x'+z$ have Hausdorff distance at most $C$, because the distance of asymptotic rays does not increase. For opposite chambers $b,c$ let $E_{b,c}$ be the apartment they span. We write $N_C$ for the $C$-neighborhood.

\begin{proposition}\label{prop:families}
Let $\Ve$ be a set of points of $X$. For $v\in\Ve$ choose $g_v\in P$ such that $x_v:=g_v.o$ has distance at most $C_0$ from $v$. For a simplex $\delta$ of $\Sk(\Ve)$ let $\sigma(\delta)$ be $1$ plus the diameter of its vertex set in $X$. There are constants $C_1\le\dots\le C_{k-1}$, depending only on $C_0$, $\bG$, $K$ and $S$, such that the following holds. For $\dim\delta\ge1$ choose a vertex $v(\delta)$ and put
\[
g_\delta:=g_{v(\delta)}\alpha_0^{t(\delta)}n_0^{-1}\in P,\qquad t(\delta):=\lceil C_{\dim\delta}\,\sigma(\delta)\rceil,\qquad x_\delta:=g_\delta.o .
\]
\begin{enumerate}[label=(\arabic*)]
\item $d(x_\delta,v)\lesssim\sigma(\delta)$ for the vertices $v$ of $\delta$.
\item $g_\lambda Q\subset g_\delta Q_1$ for every proper face $\lambda$ of $\delta$.
\item If $d_\delta\in g_\delta Q_2$ for all $\delta$, then $D=(d_\delta)$ is well-opposed and $\Ch_\delta(D)\subset g_\delta Q$. In particular all chambers in $\Ch_\delta(D)$ are opposite $z$.
\item $x_\delta\in N_C(x_\lambda+z)$ for every face $\lambda$ of $\delta$.
\item In \textup{(3)}, $d(x_\delta,E_{z,c})\le C$ for every $c\in \Ch_\delta(D)$.
\end{enumerate}
\end{proposition}
\begin{proof}
(1) is the triangle inequality. (2) Put $p:=g_{v(\delta)}^{-1}g_\lambda\in P$. Then $d(o,p.o)=d(x_{v(\delta)},x_\lambda)\le C'\sigma(\delta)$ with $C'$ depending on the constants of lower dimensions. By Lemma~\ref{lem:sweep}, $g_\delta^{-1}g_\lambda Q=n_0\alpha_0^{-t(\delta)}p\,Q\subset Q_1$ if $C_{\dim\delta}$ is large. (3) For vertices $d_v\in g_vQ_2\subset g_vQ$. If $b\in \Ch_\lambda(D)$ for a proper face $\lambda$, then $g_\delta^{-1}b\in Q_1$ by induction and (2), and $g_\delta^{-1}d_\delta\in Q_2$. By Lemma~\ref{lem:pair}, translated by $g_\delta$, $b$ is opposite $d_\delta$ and $m_w(b,d_\delta)\in g_\delta Q$. All chambers in $g_\delta Q\subset N\zst$ are opposite $z$, because $g_\delta\in P$.

(4) Let $\lambda\ne\delta$ and $t=t(\delta)$, and let $p=g_{v(\delta)}^{-1}g_\lambda$ be as in (2). So $d(o,p^{-1}.o)=d(o,p.o)\le D$ with $D:=C'\sigma(\delta)$, where $C'$ depends only on the constants for smaller dimensions. Write $p^{-1}=mn$ with $m\in Z(A)$ and $n\in N$. By Lemma~\ref{lem:levi} $d(o,m.o)\le D$ and $d(o,n.o)\le2D$.

\emph{The element $n$.} By Lemma~\ref{lem:contract} the element $n':=\alpha_0^{-t}n\alpha_0^t$ moves $o$ by less than $1$ if $t\ge C(2D+1)$. Since $\alpha_0$ is central in $Z(A)$,
\[
g_\lambda^{-1}x_\delta=p^{-1}\alpha_0^tn_0^{-1}.o=\alpha_0^tm\,n'n_0^{-1}.o .
\]
The isometry $\alpha_0^tm$ maps $o$ to $\alpha_0^tm.o$, and $d(n'n_0^{-1}.o,o)\le d(n_0^{-1}.o,o)+1$. So $d(g_\lambda^{-1}x_\delta,\alpha_0^tm.o)\le1+d(o,n_0.o)$. This bound does not depend on $\delta$ or on the constants $C_j$.

\emph{The element $m$.} The group $Z(A)$ preserves $E_0$ and fixes $\partial E_0$, so $m$ acts on $E_0$ as the translation by a vector $x_m$ with $|x_m|\le D$. The translation vector $x_0$ of $\alpha_0$ lies in the interior of the closed cone $Q_z$ of directions of $z$. So there is $c_0>0$ with $x_0+x'\in Q_z$ whenever $|x'|\le c_0$. If $t\ge D/c_0$, then $t\,x_0+x_m=t(x_0+x_m/t)\in Q_z$, that is, $\alpha_0^tm.o\in o+z$.

Both conditions on $t$ hold if $C_{\dim\delta}$ is large. As $g_\lambda\in P$ maps $o+z$ to $x_\lambda+z$, we get $x_\delta\in N_C(x_\lambda+z)$ with $C=1+d(o,n_0.o)$.

(5) We have $c=g_\delta n\zst$ with $n$ in a compact subset of $N$, and $E_{z,c}=g_\delta nE_0$ contains $g_\delta n.o$.
\end{proof}

\subsection{The map}

\begin{proposition}[Young's map]\label{prop:young}
For every $\varepsilon_0>0$ there is $C$ such that the following holds for every $\xi\in\partial X$ with $\varepsilon(\xi)\ge\varepsilon_0$. For every horosphere $Z_\tau$ centered at $\xi$ there is a map $\Omega\colon\Sk(Z_\tau)\to N_C(Z_\tau)$ with $d(\Omega(v),v)\le C$ for all vertices $v$ and
\[
\Lip\Omega|_\delta\le C\,(\diam V(\delta)+1)
\]
for every simplex $\delta$, where $V(\delta)\subset Z_\tau$ is its vertex set. By Lemma~\textup{\ref{lem:eps}} this applies, with one constant $C$, to the level sets of $\mu(\zeta)$ for all rational $\zeta$ with $|\zeta|=1$.
\end{proposition}
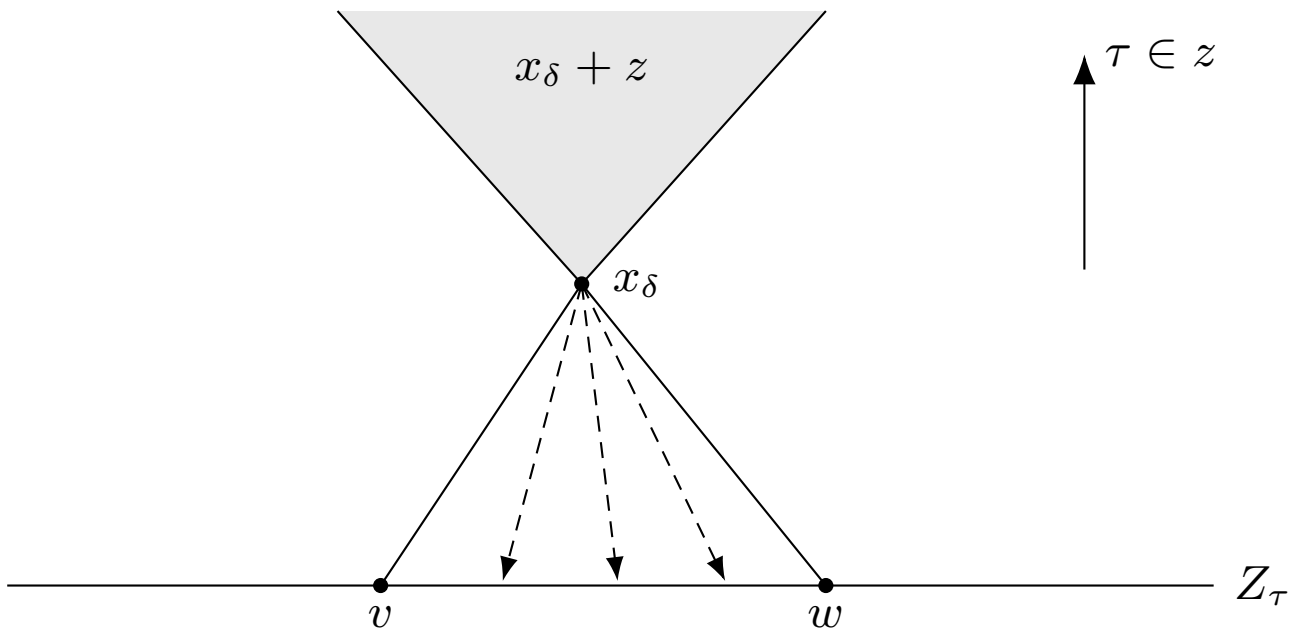
\begin{figure}[ht]
\centering
\begin{tikzpicture}[scale=0.95]
\draw (-4.2,0)--(4.2,0) node[right] {\footnotesize $Z_\tau$};
\fill[gray!18] (-0.2,2.1)--(1.5,4.0)--(-1.9,4.0)--cycle;
\draw (-1.6,0)--(-0.2,2.1)--(1.5,0); \draw (-0.2,2.1)--(1.5,4.0) (-0.2,2.1)--(-1.9,4.0);
\node at (-0.2,3.6) {\footnotesize $x_\delta+z$};
\fill (-1.6,0) circle (1.5pt) node[below] {\footnotesize $v$}; \fill (1.5,0) circle (1.5pt) node[below] {\footnotesize $w$};
\fill (-0.2,2.1) circle (1.5pt) node[right=2pt] {\footnotesize $x_\delta$};
\draw[densely dashed,-{Latex[length=1.6mm]}] (-0.2,2.1)--(-0.75,0.03);
\draw[densely dashed,-{Latex[length=1.6mm]}] (-0.2,2.1)--(0.05,0.03);
\draw[densely dashed,-{Latex[length=1.6mm]}] (-0.2,2.1)--(0.8,0.03);
\draw[-{Latex[length=2mm]}] (3.3,2.2)--(3.3,3.7) node[right] {\footnotesize $\tau\in z$};
\end{tikzpicture}
\caption{\emph{Young's map.} First the simplex is moved into the sectors of its vertices, near the point $x_\delta$. Then one flows back to the horosphere along rays in the directions $F(s)\in\partial X$. All these directions lie in chambers opposite $z$ whose apartments with $z$ pass near the starting point, so the rays descend at a definite rate.}\label{fig:young}
\end{figure}

\begin{proof}
The bound on the dimension enters only through $\Sk$, which is the $(k-1)$-skeleton of the full simplex. As $G$ is transitive on the chambers of $\partial X$, we may assume that $\tau:=\xi$ lies in the closed chamber $z$. Let $\eta$ be minus the Busemann function of $\tau$ with $Z_\tau=\eta^{-1}(0)$. It is $1$-Lipschitz, and if $\xi=\xi_\zeta$, then $\mu(\zeta)$ is $\kappa\eta$ up to a constant. As every point of $X$ has bounded distance from $G.o=P.o$, we can choose $g_v\in P$, $x_\delta$ and $g_\delta$ as in Proposition~\ref{prop:families} for $\Ve=Z_\tau$. Put $\sigma(\delta)=\diam V(\delta)+1$ and $d_\delta:=g_\delta\zst\in g_\delta Q_2$, and let $P_D$ be the map of Proposition~\ref{prop:cones} for $D=(d_\delta)$. 

\emph{Two auxiliary maps.} Define $\theta\colon\Sk\to\Sk$ and $\mathbf x\colon\Sk\to X$ by $\theta(v)=v$, $\mathbf x(v)=x_v$ and inductively
\[
\theta\bigl((t,\psi)_\delta\bigr)=\begin{cases}(2t,\theta(\psi))_\delta,&t\le\frac12,\\ \theta(\psi),&t\ge\frac12,\end{cases}
\qquad
\mathbf x\bigl((t,\psi)_\delta\bigr)=\begin{cases}x_\delta,&t\le\frac12,\\ [x_\delta,\mathbf x(\psi)](2t-1),&t\ge\frac12,\end{cases}
\]
where $[p,q]\colon[0,1]\to X$ is the geodesic from $p$ to $q$. Then $\theta$ maps each simplex to itself and is $C$-Lipschitz, and $\mathbf x$ is $C\sigma(\delta)$-Lipschitz on $\delta$. Put $F:=P_D\circ\theta\colon\Sk\to\partial X$, which is $C$-Lipschitz on every simplex. 

\emph{Position.} Let $R$ bound the constants in Proposition~\ref{prop:families}(4), (5) and $d(x_v,v)$ for all vertices. Put $R_0:=R$ and $R_j:=2(R+R_{j-1})$. For $j=\dim\delta$ and $s\in\delta$ we show:
\begin{enumerate}[label=(\alph*)]
\item $x_\delta\in N_{R_j}(\mathbf x(s)+z)$, and $\mathbf x(s)\in N_{R_j}(x_v+z)$ for some vertex $v$ of $\delta$;
\item $F(s)$ lies in a closed chamber $c$ opposite $z$ with $d(\mathbf x(s),E_{z,c})\le R_j$.
\end{enumerate}
For a vertex $v$ we have $\mathbf x(v)=x_v$, and $F(v)$ lies in $d_v=g_v\zst$ with $x_v=g_v.o\in E_{z,d_v}$. Let $j\ge1$ and $s=(t,\psi)_\delta$.

\emph{Case $t\le\frac12$.} Then $\mathbf x(s)=x_\delta$. The first part of (a) is trivial, and the second is Proposition~\ref{prop:families}(4) for a vertex. Moreover $\theta(s)\in\delta$, so by Proposition~\ref{prop:cones}(1) $F(s)$ lies in a closed chamber of $\Ch_\delta(D)$, and (b) is Proposition~\ref{prop:families}(5).

\emph{Case $t\ge\frac12$.} Let $\psi$ lie in the interior of the proper face $\lambda$, and put $R':=R+R_{j-1}$. By induction there is $q'\in\mathbf x(\psi)+z$ with $d(x_\lambda,q')\le R_{j-1}$. The sectors $x_\lambda+z$ and $q'+z\subseteq\mathbf x(\psi)+z$ have Hausdorff distance at most $R_{j-1}$. So Proposition~\ref{prop:families}(4) gives $q\in\mathbf x(\psi)+z$ with $d(x_\delta,q)\le R'$. Let $q_s$ be the point on the geodesic from $\mathbf x(\psi)$ to $q$ with the same parameter as $\mathbf x(s)$ on the geodesic from $\mathbf x(\psi)$ to $x_\delta$. By convexity of the metric $d(\mathbf x(s),q_s)\le R'$. The geodesic from $\mathbf x(\psi)$ to $q$ lies in the sector $\mathbf x(\psi)+z$, which is a convex cone in an apartment. So $q_s\in\mathbf x(\psi)+z$ and $q\in q_s+z$. Therefore
\[
x_\delta\in N_{R'}(q_s+z)\subseteq N_{2R'}(\mathbf x(s)+z),\qquad\mathbf x(s)\in N_{R'}(\mathbf x(\psi)+z)\subseteq N_{R'+R_{j-1}}(x_v+z)
\]
for a vertex $v$ of $\lambda$, by induction. This is (a). For (b) note that $\theta(s)=\theta(\psi)$, so $F(s)=F(\psi)$. Let $c$ be the chamber of (b) for $\psi$, and let $e\in E_{z,c}$ with $d(\mathbf x(\psi),e)\le R_{j-1}$. Then $e+z\subseteq E_{z,c}$ and
\[
\mathbf x(s)\in N_{R'}(\mathbf x(\psi)+z)\subseteq N_{R'+R_{j-1}}(e+z)\subseteq N_{R_j}(E_{z,c}).
\]

\emph{Heights.} On $y+z$ we have $\eta\ge\eta(y)$, because in an apartment that contains $y+z$ the function $\eta$ has slope $\cos\dT(\tau,\theta')>0$ in every direction $\theta'\in z$. So (a) gives $\eta(\mathbf x(s))\ge\eta(x_v)-C\ge-C$, and $\eta(\mathbf x(s))\le C\sigma(\delta)$, since $\eta$ is $1$-Lipschitz.

\emph{Descending rays.} Let $s\in\delta$, let $c$ be as in (b) and $e\in E_{z,c}$ with $d(\mathbf x(s),e)\le C$. The antipode of $F(s)$ in the sphere $\partial E_{z,c}$ lies in the closed chamber $z$. As $\varepsilon(\tau)\ge\varepsilon_0$, its distance $\phi$ from $\tau$ satisfies $\cos\phi\ge\varepsilon_0$, so
\begin{equation*}
\cos\dT(\tau,F(s))=-\cos\phi\le-\varepsilon_0 .\tag{$*$}
\end{equation*}
In $E_{z,c}$ the function $\eta$ is affine with slope $\cos\dT(\tau,F(s))$ along the ray from $e$ to $F(s)$. The ray from $\mathbf x(s)$ to $F(s)$ stays at distance at most $C$ from it. So for all $t'\ge0$
\begin{equation*}
\bigl|\eta\bigl(e_{\mathbf x(s)}(F(s),t')\bigr)-\eta(\mathbf x(s))-t'\cos\dT(\tau,F(s))\bigr|\le C .\tag{$**$}
\end{equation*}
The chamber $c$ is only an auxiliary object. It depends on $s$ and may jump, but it is used only to prove $(*)$ and $(**)$ for one $s$ at a time. The definitions
\[
T(s):=\frac{\max(\eta(\mathbf x(s)),0)}{-\cos\dT(\tau,F(s))},\qquad\Omega(s):=e_{\mathbf x(s)}(F(s),T(s))
\]
involve only $\mathbf x$, $F$, $\tau$ and $\eta$.

\emph{Lipschitz constants.} Write $T=T_1T_2$ with $T_1=\max(\eta\circ\mathbf x,0)$ and $T_2=-1/\cos\dT(\tau,F(\cdot))$. On $\delta$ we have $0\le T_1\le C\sigma(\delta)$, and $T_1$ is $C\sigma(\delta)$-Lipschitz because $\mathbf x$ is. By $(*)$ $0<T_2\le1/\varepsilon_0$. Since $F$ is $C$-Lipschitz on $\delta$, $\cos\dT(\tau,\cdot)$ is $1$-Lipschitz and $u\mapsto-1/u$ is $\varepsilon_0^{-2}$-Lipschitz on $\{u\le-\varepsilon_0\}$, $T_2$ is $C$-Lipschitz. So $T\le C\sigma(\delta)$, and $T$ is $C\sigma(\delta)$-Lipschitz. By \eqref{eq:rays}, for $s,s'\in\delta$,
\[
\begin{aligned}
d(\Omega(s),\Omega(s'))&\le d(\mathbf x(s),\mathbf x(s'))+|T(s)-T(s')|+\min(T(s),T(s'))\,\dT(F(s),F(s'))\\
&\le C\sigma(\delta)|s-s'| .
\end{aligned}
\]

\emph{$\Omega$ ends near $Z_\tau$.} If $\eta(\mathbf x(s))\ge0$, then $\eta(\mathbf x(s))+T(s)\cos\dT(\tau,F(s))=0$, and $(**)$ gives $|\eta(\Omega(s))|\le C$. If $\eta(\mathbf x(s))<0$, then $T(s)=0$ and $\eta(\Omega(s))\in[-C,0]$. Moving along a ray towards or away from $\tau$ we see that $\Omega(s)\in N_C(Z_\tau)$. For a vertex $v$ we have $|\eta(x_v)|\le C$, so $T(v)\le C$ and $d(\Omega(v),v)\le C$.
\end{proof}

The points $x_\delta$, the chambers $d_\delta$ and the map $F$ do not depend on the position of $\tau$ in $z$, which enters only through $\eta$, $T$ and $\varepsilon_0$. So the slope of $\tau$ plays no role. Nothing is claimed about small scales, where the horospheres themselves need not be highly connected.

Proposition~\ref{prop:young} is a statement about products of symmetric spaces and buildings alone. Its proof uses only the group $G$, and neither the field $K$ nor a lattice. The condition on $\xi$ means that $\xi$ has a non-zero component $\xi_v\in\partial X_v$ for every $v\in S$. Indeed, let $\xi=\sum_va_v\tau_v$ in the join. As in the proof of Lemma~\ref{lem:eps} we have $\varepsilon(\xi)\ge\min_va_v\cos D_v$, and if some $a_v$ vanishes, then $\varepsilon(\xi)=0$.

This condition is essential. If the center lies in a proper join factor of $\partial X$, there need not be such a map. Let $X=X_1\times X_2$ with $k=2$ and let the center lie in $\partial X_1$, so that the horospheres are products of a horosphere of $X_1$ with $X_2$. If $X_1$ is a tree, they are not connected, even up to bounded errors. If $X_1=\mathbb H^2$, they are connected, but exponentially distorted: two points of a horocycle at distance $D$ in $\mathbb H^2$ are joined within a bounded neighborhood of the horocycle only by paths of length at least $ce^{D/2}$.
\section{The descent}\label{sec:descent}

In this section we prove part~(a) of the Main Theorem with a weaker bound: spheres of dimension at most $k-2$ in a sublevel set $X_T$ bound balls in a larger sublevel set $X_{T'}$, with polynomial control of Lipschitz constants. This is all that is needed for the positive half of the Rank Theorem. In Section~\ref{sec:random} we prove the linear bound. We use it in the first proof of part~(b); the second proof in \S\ref{ss:second} needs only the polynomial bound proved here. We use the quadratic comparison (Lemma~\ref{lem:P}) and Young's map (Proposition~\ref{prop:young}), but neither random maps nor matrix coefficients.

\subsection{Triangulations}\label{ss:triang}
We use the following triangulations. Let $u\colon I^i\to(0,1]$ be Lipschitz with a small constant depending on $i$. The maximal dyadic subcubes of $I^i$ whose side is at most a small multiple of the minimum of $u$ on them tile $I^i$, and adjacent ones have comparable size. Subdividing them we get a triangulation of uniform shape in which every simplex $\sigma$ has diameter $\approx u|_\sigma$. We call it a \emph{triangulation of scale $u$}.

\subsection{Local extension}\label{ss:local}

\begin{lemma}[Local extension]\label{lem:local}
There are $c_1,C_1\ge1$ such that the following holds. Let $1\le i\le k-1$, $T\ge C_1$ and $1\le M\le T/C_1$. Every $M$-Lipschitz map $\alpha\colon\partial I^i\to X_T$ extends to a $C_1M$-Lipschitz map $I^i\to X_{T'}$ with $T'=T+c_1+C_1M^2/T$.
\end{lemma}
\begin{proof}
The numbers $K_1,K_2,\dots\ge1$ depend only on $\bG$, $K$, $S$. They are chosen one after the other and do not depend on $T$, $M$ or $\alpha$.

\emph{Step 1: the cone.} Let $a\colon I^i\to X$ be the geodesic cone of $\alpha$ from a point of its image. It is $K_1M$-Lipschitz. Let $b_0$ maximize $h$ on the image of $\alpha$ and put $H:=h(b_0)\le T$. The function $d(\cdot,b_0)$ is convex along geodesics and at most $\diam\alpha(\partial I^i)$ on the image of $\alpha$. So after enlarging $K_1$
\begin{equation*}
d(a(x),b_0)\le K_1M\quad\text{and}\quad h(a(x))\le H+\kappa K_1M\qquad(x\in I^i).\tag{i}
\end{equation*}
If $H\le T-\kappa K_1M$, then $a(I^i)\subset X_T$ and we are done. Otherwise $H\ge T/2>0$, provided that $C_1\ge2\kappa K_1$, because $M\le T/C_1$.

\emph{Step 2: the scale.} Put $\zeta:=\zeta^*(b_0)$ and let $Z_\tau:=\{\mu(\zeta)=H\}$, a horosphere centered at $\tau:=\xi_\zeta$. On the image of $\alpha$ we have $\mu(\zeta)\le h\le H$. Let
\[
d^+(x):=\max\bigl(\mu_{a(x)}(\zeta)-H,0\bigr),\qquad u(x):=c\,\frac{d^+(x)+1}M .
\]
By (i) $d^+\le\kappa K_1M$, and $d^+$ is $\kappa K_1M$-Lipschitz and vanishes on $\partial I^i$. So $u\le c(\kappa K_1+1)$, and $u$ is $c\kappa K_1$-Lipschitz. We fix $c\le1$ so small that $u\le1$, that \S\ref{ss:triang} gives a triangulation of scale $u$, and that $c\kappa K_1\le\frac12$. The triangulation can be chosen such that $\diam\sigma\le u(x)$ for every simplex $\sigma$ and every $x\in\sigma$, and $\diam\sigma\ge u(x)/K_2$. We shall use
\begin{equation*}
Mu=c(d^++1),\qquad\text{so}\qquad Mu\ge c\quad\text{and}\quad d^+\le Mu/c .\tag{ii}
\end{equation*}

\emph{Step 3: the part that is kept.} Let $\mathcal K$ be the union of the closed simplices that contain a point with $d^+=0$. It is a subcomplex and contains $\partial I^i$. If $x_0\in\sigma$ and $d^+(x_0)=0$, then $\diam\sigma\le u(x_0)=c/M$, so $d^+\le c\kappa K_1\le1$ on $\sigma$. Put $a':=a$ on $\mathcal K$. Then $\mu(\zeta)\le H+1$ on $a'(\mathcal K)$.

\emph{Step 4: the horospherical part.} Let $v\notin\mathcal K$ be a vertex. Then $d^+(v)>0$. Let $z_v$ be the point at distance $d^+(v)/\kappa$ from $a(v)$ on a ray pointing away from $\tau$. As $\mu(\zeta)$ decreases along this ray at the rate $\kappa$, $z_v\in Z_\tau$. Let $\sigma$ be a simplex without a vertex in $\mathcal K$, and let $v,w$ be vertices of $\sigma$. By (ii), and since the values of $u$ on $\sigma$ are comparable,
\[
d(z_v,z_w)\le\tfrac1\kappa\bigl(d^+(v)+d^+(w)\bigr)+K_1M\diam\sigma\le K_3Mu(v).
\]
Let $a'|_\sigma$ be the composition of the simplicial map $v\mapsto z_v$ from $\sigma$ to a simplex of $\Sk(Z_\tau)$ with the map $\Omega$ of Proposition~\ref{prop:young}. This is possible because $\dim\sigma\le i\le k-1$. On common faces the maps agree.

\emph{Lipschitz constant.} The simplicial map has the Lipschitz constant $\le C/u(v)$, and $\Omega$ has the constant $\le C(K_3Mu(v)+1)$ on the image. The product is at most $C(K_3M+1/u(v))\le C(K_3+1/c)M$, by $Mu\ge c$.

\emph{Position.} For $x\in\sigma$ the point $a'(x)$ has distance at most $C(Mu(v)+1)\le CMu(v)$ from $z_v$, and $d(z_v,a(v))=d^+(v)/\kappa\le CMu(v)$. Hence
\begin{equation*}
d(a'(x),a(x))\le K_4Mu(x).\tag{iii}
\end{equation*}
Moreover $\mu(\zeta)\le H+C$ at $a'(x)$, because $a'(x)$ lies in $N_C(Z_\tau)$.

\emph{Step 5: the seam.} The remaining simplices $\sigma$ have a vertex $w\in\mathcal K$ but do not lie in $\mathcal K$. By Step~3 $d^+(w)\le1$, so $u(w)\le2c/M$ and $\diam\sigma\le2c/M$. Hence $d^+\le2$ on $\sigma$ and $Mu\le3c$. A face of $\sigma$ either lies in $\mathcal K$, or has no vertex in $\mathcal K$, or is again of the present kind. On faces of the first two kinds $a'$ is defined, it is $CM$-Lipschitz, and by (iii) it moves points by at most $C$. So the images of the vertices of $\sigma$ have mutual distance at most $C$. Extend $a'$ over the faces of the third kind by geodesic coning in order of dimension. By (Cone) in \S\ref{ss:chains} the Lipschitz constant is at most $C\max(M,1/\diam\sigma)\le CM$, since $\diam\sigma\ge c/(K_2M)$. The image of $\sigma$ has diameter at most $C$ and contains points with $\mu(\zeta)\le H+1$, so $\mu(\zeta)\le H+C$ there.

\emph{Step 6: the pieces fit.} Every closed simplex belongs to exactly one of three kinds: it lies in $\mathcal K$, it has no vertex in $\mathcal K$, or neither. The kind of a face is determined by the face alone. So $a'$ is well defined and continuous. It is $CM$-Lipschitz, because it is so on every simplex and $I^i$ is convex. On $\partial I^i\subset\mathcal K$ it is equal to $\alpha$.

\emph{Step 7: the height.} By (i), (iii) and $Mu\le CM$ we have $d(a'(x),b_0)\le K_5M$ for all $x$, and $\mu(\zeta)\le H+C$ on the image of $a'$. Lemma~\ref{lem:P}(1) with $b=b_0$, and $2H\ge T$, give
\[
h(a'(x))\le H+C+\frac{\kappa^2(K_5M)^2}{2H}\le T+C+\frac{\kappa^2K_5^2M^2}T .
\]
This is the claim, with $c_1:=C$ and $C_1$ large.
\end{proof}

No property of the center of $a'(x)$ is used. It may be different from $\zeta$ everywhere.

\subsection{Lowering step by step}\label{ss:descent}

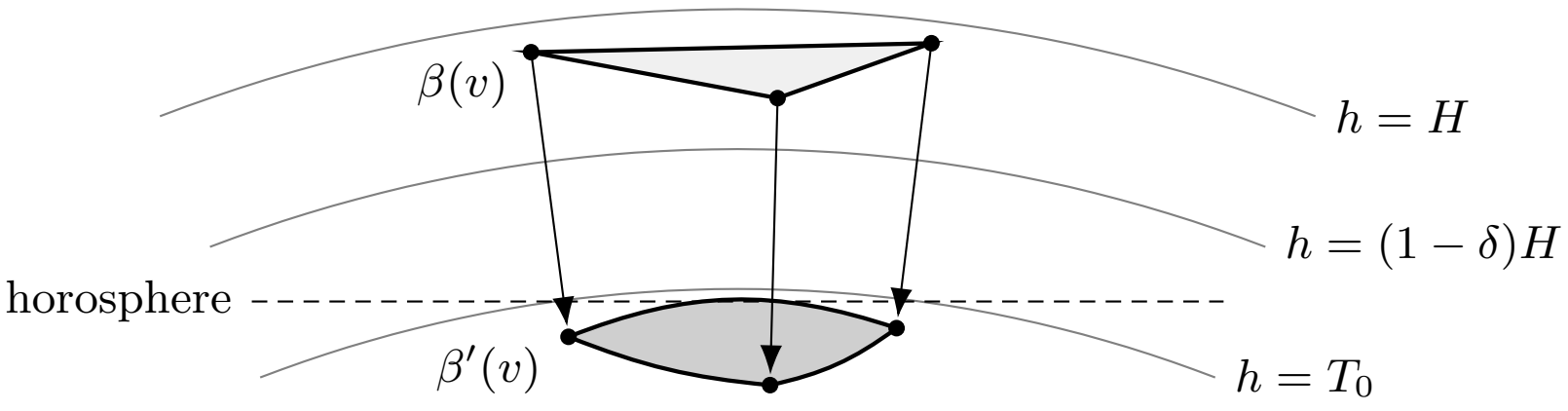
\begin{figure}[ht]
\centering
\begin{tikzpicture}[scale=1.0]
\draw[gray] (-3.924,1.223) -- (-3.745,1.290) -- (-3.565,1.353) -- (-3.384,1.414) -- (-3.201,1.472) -- (-3.018,1.526) -- (-2.834,1.577) -- (-2.649,1.625) -- (-2.463,1.669) -- (-2.277,1.711) -- (-2.089,1.749) -- (-1.901,1.784) -- (-1.713,1.815) -- (-1.524,1.843) -- (-1.334,1.868) -- (-1.145,1.890) -- (-0.954,1.908) -- (-0.764,1.923) -- (-0.573,1.935) -- (-0.382,1.943) -- (-0.191,1.948) -- (0.000,1.950) -- (0.191,1.948) -- (0.382,1.943) -- (0.573,1.935) -- (0.764,1.923) -- (0.954,1.908) -- (1.145,1.890) -- (1.334,1.868) -- (1.524,1.843) -- (1.713,1.815) -- (1.901,1.784) -- (2.089,1.749) -- (2.277,1.711) -- (2.463,1.669) -- (2.649,1.625) -- (2.834,1.577) -- (3.018,1.526) -- (3.201,1.472) -- (3.384,1.414) -- (3.565,1.353) -- (3.745,1.290) -- (3.924,1.223) node[right,black] {\footnotesize $h=H$};
\draw[gray] (-3.584,0.336) -- (-3.420,0.397) -- (-3.256,0.455) -- (-3.090,0.511) -- (-2.924,0.563) -- (-2.756,0.613) -- (-2.588,0.659) -- (-2.419,0.703) -- (-2.250,0.744) -- (-2.079,0.781) -- (-1.908,0.816) -- (-1.736,0.848) -- (-1.564,0.877) -- (-1.392,0.903) -- (-1.219,0.925) -- (-1.045,0.945) -- (-0.872,0.962) -- (-0.698,0.976) -- (-0.523,0.986) -- (-0.349,0.994) -- (-0.175,0.998) -- (0.000,1.000) -- (0.175,0.998) -- (0.349,0.994) -- (0.523,0.986) -- (0.698,0.976) -- (0.872,0.962) -- (1.045,0.945) -- (1.219,0.925) -- (1.392,0.903) -- (1.564,0.877) -- (1.736,0.848) -- (1.908,0.816) -- (2.079,0.781) -- (2.250,0.744) -- (2.419,0.703) -- (2.588,0.659) -- (2.756,0.613) -- (2.924,0.563) -- (3.090,0.511) -- (3.256,0.455) -- (3.420,0.397) -- (3.584,0.336) node[right,black] {\footnotesize $h=(1-\delta)H$};
\draw[gray] (-3.243,-0.551) -- (-3.095,-0.496) -- (-2.946,-0.443) -- (-2.797,-0.393) -- (-2.646,-0.345) -- (-2.495,-0.301) -- (-2.342,-0.258) -- (-2.189,-0.219) -- (-2.036,-0.182) -- (-1.882,-0.148) -- (-1.727,-0.116) -- (-1.572,-0.087) -- (-1.416,-0.061) -- (-1.260,-0.038) -- (-1.103,-0.017) -- (-0.946,0.000) -- (-0.789,0.016) -- (-0.631,0.028) -- (-0.474,0.038) -- (-0.316,0.044) -- (-0.158,0.049) -- (0.000,0.050) -- (0.158,0.049) -- (0.316,0.044) -- (0.474,0.038) -- (0.631,0.028) -- (0.789,0.016) -- (0.946,0.000) -- (1.103,-0.017) -- (1.260,-0.038) -- (1.416,-0.061) -- (1.572,-0.087) -- (1.727,-0.116) -- (1.882,-0.148) -- (2.036,-0.182) -- (2.189,-0.219) -- (2.342,-0.258) -- (2.495,-0.301) -- (2.646,-0.345) -- (2.797,-0.393) -- (2.946,-0.443) -- (3.095,-0.496) -- (3.243,-0.551) node[right,black] {\footnotesize $h=T_0$};
\draw[thick,fill=gray!12] (-1.403,1.658) -- (0.271,1.346) -- (1.316,1.719) -- cycle;
\draw[thick,fill=gray!38] (-1.149,-0.275) to[bend left=20] (1.079,-0.216) to[bend left=12] (0.220,-0.603) to[bend left=8] cycle;
\draw[densely dashed] (-3.3,-0.035) -- (3.3,-0.035);
\draw[-{Latex[length=2mm]},shorten >=2pt] (-1.403,1.658) -- (-1.149,-0.275); \fill (-1.403,1.658) circle (1.6pt); \fill (-1.149,-0.275) circle (1.6pt);
\draw[-{Latex[length=2mm]},shorten >=2pt] (0.271,1.346) -- (0.220,-0.603); \fill (0.271,1.346) circle (1.6pt); \fill (0.220,-0.603) circle (1.6pt);
\draw[-{Latex[length=2mm]},shorten >=2pt] (1.316,1.719) -- (1.079,-0.216); \fill (1.316,1.719) circle (1.6pt); \fill (1.079,-0.216) circle (1.6pt);
\node[left] at (-1.423,1.658-0.22) {\footnotesize $\beta(v)$}; \node[left] at (-1.199,-0.495) {\footnotesize $\beta'(v)$};
\node[left] at (-3.3,-0.035) {\footnotesize horosphere};
\end{tikzpicture}
\caption{\emph{One step of the descent}, seen in a flat in which the level sets of $h$ are round. First every vertex above the level $T_0=(1-2\delta)H$ moves down, away from its own Kempf--Rousseau center. Then the edges and the simplex are filled again. Near the new simplex $h$ agrees, up to an error of order $\delta^2H$, with one Busemann function. So the filling can be kept below a single horosphere (dashed), up to a bounded error, and it stays in $\{h\le(1-\delta)H\}$. The figure is not to scale.}\label{fig:step}
\end{figure}

A step gains height of order $\delta H$ at the vertices and loses height of order $\delta^2H$ when the simplices are filled. Every vertex and every simplex uses its own Kempf--Rousseau center, and no compatibility between these centers is needed, see Figure~\ref{fig:step}.

\begin{lemma}[One step]\label{lem:descent}
There are $\delta\in(0,\frac18)$ and $H_1,C_2\ge1$ such that the following holds. Let $1\le i\le k-1$, $H\ge H_1$ and $M\ge\delta H$, and let $\beta\colon I^i\to X_H$ be an $M$-Lipschitz map with $\beta(\partial I^i)\subset X_{H/2}$. Then there is a $C_2M$-Lipschitz map $\beta'\colon I^i\to X_{(1-\delta)H}$ with $\beta'=\beta$ on $\partial I^i$.
\end{lemma}
\begin{proof}
\emph{Step 1: the constants.} Let $c_1,C_1$ be the constants of Lemma~\ref{lem:local}. Let $C_4\ge1$ be so large that $C_4\ge\kappa$, $C_4\ge1+8/\kappa$ and $C_4\ge C'C_1$, where $C'$ is the loss that comes from comparing cubes with simplices, from rescaling, and from passing from the faces of a simplex to its boundary. Now choose $\delta\in(0,\frac18)$ with
\begin{equation*}
(C_4+2)\delta\le\tfrac12,\qquad2C_1C_4^k\delta\le1,\qquad4kC_1C_4^{2k}\delta\le1,\tag{i}
\end{equation*}
and then $H_1\ge\max(2kc_1/\delta,1/\delta,2C_1)$. Let $H\ge H_1$ and put
\[
r:=\delta H\ge1,\qquad T_0:=(1-2\delta)H\ge\tfrac34H .
\]

\emph{Step 2: triangulation and the part that is kept.} Triangulate $I^i$ by simplices of uniform shape and diameter $\approx r/M\le1$, such that $\beta$ maps every simplex to a set of diameter at most $r$. Then $h\circ\beta$ varies on a simplex by at most $\kappa r\le C_4r$. Let $\mathcal K$ be the union of the closed simplices on which $h\circ\beta\le T_0$, and $\beta':=\beta$ on $\mathcal K$. On a simplex that meets $\partial I^i$ we have $h\circ\beta\le\frac H2+C_4\delta H\le T_0$ by (i). So $\partial I^i\subset\mathcal K$.

\emph{Step 3: the vertices.} Let $v\notin\mathcal K$ be a vertex. If $h(\beta(v))\le T_0$, put $\beta'(v):=\beta(v)$. Otherwise $h(\beta(v))>\frac34H\ge4r$, as $\delta<\frac18$. So Lemma~\ref{lem:lower} applies with $s=4r/\kappa$. It gives a point $\beta'(v)$ at distance $4r/\kappa$ from $\beta(v)$ with
\[
h(\beta'(v))\le h(\beta(v))-2r\le H-2\delta H=T_0 .
\]
The images of two adjacent vertices under $\beta'$ have distance at most $r+8r/\kappa\le C_4r$.

\emph{Step 4: the simplices.} We extend $\beta'$ over the simplices outside $\mathcal K$ in order of dimension $j=1,\dots,i$. Put $M_j:=C_4^jr$ and $T_j:=T_{j-1}+c_1+C_1M_j^2/T_{j-1}$. We claim that $\beta'$ can be defined on all $j$-simplices with values in $X_{T_j}$ and such that, after rescaling the simplices to unit size, it is $C_1M_j$-Lipschitz on each of them, up to the factor for comparing cubes with simplices. Suppose this holds in dimension $j-1$. The faces of a $j$-simplex outside $\mathcal K$ either lie in $\mathcal K$, where $\beta'=\beta$ is $Cr$-Lipschitz after rescaling and $h\le T_0$, or $\beta'$ was defined on them before. So on the boundary of the simplex $\beta'$ has values in $X_{T_{j-1}}$ and is $M_j$-Lipschitz, by the choice of $C_4$; for $j=1$ this is Step~3. The hypotheses of Lemma~\ref{lem:local} for $T=T_{j-1}$ and $M=M_j$ are satisfied:
\[
T_{j-1}\ge T_0\ge\tfrac34H\ge C_1,\qquad1\le r\le M_j\le C_4^k\delta H\le\frac H{2C_1}\le\frac{T_{j-1}}{C_1} .
\]
So the lemma gives the extension.

\emph{Step 5: gain against loss.} By $T_{j-1}\ge\frac34H$, the choice of $H_1$ and (i)
\[
T_i-T_0\le kc_1+k\,C_1\,\frac{C_4^{2k}\delta^2H^2}{\frac34H}\le\frac{\delta H}2+\frac43\cdot\frac14\,\delta H=\frac56\,\delta H .
\]
Hence $T_i\le(1-2\delta)H+\frac56\delta H\le(1-\delta)H$. On the simplices, which have size $\approx r/M$, the map $\beta'$ has the Lipschitz constant $\le C\,C_1C_4^kr\cdot M/r=C_2M$.
\end{proof}

\begin{theorem}[Descent]\label{thm:extend}
Let $T\ge1$. There are $T'\ge T$ and $C,E\ge1$ such that for $1\le i\le k-1$ every continuous map $\partial I^i\to X_T$ extends to a continuous map $I^i\to X_{T'}$. If the given map is $M$-Lipschitz, the extension can be chosen with Lipschitz constant at most $C\max(M,M^E)$.
\end{theorem}
\begin{proof}
Let $\alpha\colon\partial I^i\to X_T$ be $M$-Lipschitz, and let $\beta_0$ be its geodesic cone from a point of its image. It is $C_3M$-Lipschitz, and $h\le T+\kappa C_3M$ on its image. If $M\le1$, take $\beta_0$.

Let $M\ge1$. Let $\delta$, $H_1$ and $C_2$ be the constants of Lemma~\ref{lem:descent}, and put
\[
H^*:=\max(H_1,2T),\qquad H_0:=T+\kappa C_3M,\qquad M_0:=\max(C_3M,H_0),
\]
\[
H_j:=(1-\delta)^jH_0,\qquad M_j:=C_2^j M_0 .
\]
If $H_0<H^*$, take $\beta_0$. Otherwise let $J$ be the least index with $H_J<H^*$. Suppose that $j<J$ and that $\beta_j\colon I^i\to X_{H_j}$ is an $M_j$-Lipschitz extension of $\alpha$. The hypotheses of Lemma~\ref{lem:descent} are satisfied: $H_j\ge H^*\ge H_1$; $M_j\ge M_0\ge H_0\ge\delta H_j$; and $\beta_j(\partial I^i)\subset X_T\subseteq X_{H_j/2}$, because $H_j\ge2T$. So there is a $M_{j+1}$-Lipschitz extension $\beta_{j+1}\colon I^i\to X_{H_{j+1}}$ of $\alpha$. The image of $\beta_J$ lies in $X_{H^*}$. As $J\le1+\log(H_0/H^*)/\log(1/(1-\delta))$, its Lipschitz constant is at most
\[
C_2^J M_0\le C_2\,(H_0/H^*)^{E-1}M_0\le C M^E,\qquad E:=1+\frac{\log C_2}{\log(1/(1-\delta))} .
\]
So $T':=\max(H^*,T+\kappa C_3)$ has the required property. It depends only on $T$ and not on $M$. This will be important in Section~\ref{sec:dimk}.

A continuous map $\partial I^i\to X_T$ is connected by a geodesic homotopy in $X_{T+1}$ with a Lipschitz map, namely the geodesic extension of its restriction to the vertices of a fine triangulation. Apply the first part to this map, with $T+1$ in place of $T$, and take the larger one of the two numbers $T'$.
\end{proof}
\section{Random maps and the linear bound}\label{sec:random}

The descent loses a power of the Lipschitz constant. In this section we prove part~(a) of the Main Theorem, with a linear bound. In $K$-rank one the relevant horoballs are disjoint, and a short argument gives the bound (\S\ref{ss:disjoint}). For higher $K$-rank we use a random map from a cube to $X$. That random maps avoid the cusps with high probability is an idea of Leuzinger and Young \cite{LY}. The chambers at infinity form the compact space $\Fl=G/P$, on which $U$ acts transitively, so we can choose a chamber \emph{at random}. A long ray into it ends at a point whose position in $\Gm\backslash G^+$ is almost equidistributed, and the part of $\Gm\backslash G^+$ above height $s$ has volume at most $Ce^{-\eta_1s}$. The reason is the decay of matrix coefficients, which we prove in \S\ref{ss:mc}.

\subsection{\texorpdfstring{$K$}{K}-rank one: disjoint horoballs}\label{ss:disjoint}
In $K$-rank one the relevant horoballs are disjoint. Bux and Wortman \cite[Section~3]{BW11} removed such horoballs to prove that $\bG(\OO_S)$ is of type $F_{k-1}$ if $K$ is a function field and the $K$-rank is one, and Young \cite{You14} used them for quantitative results. The constants in this subsection do not depend on matrix coefficients.

\begin{lemma}\label{lem:disjoint}
Let the $K$-rank be $1$ and $h(y)>0$. Then $\mu_y(\zeta)<0$ for all rational $\zeta\ne\zeta^*(y)$ with $|\zeta|=1$. So the open sets $\{\mu(\zeta)>0\}$ are pairwise disjoint, their union is $\{h>0\}$, and $h=\mu(\zeta)$ on $\{\mu(\zeta)>0\}$.
\end{lemma}
\begin{proof}
Rational flats are lines, so two different rational unit points are antipodes in every rational flat that contains both. Hence $\angle(\zeta,\zeta^*(y))=\pi$, and Lemma~\ref{lem:cos} gives $\mu_y(\zeta)\le-h(y)$.
\end{proof}

\begin{lemma}\label{lem:rankonepush}
Let the $K$-rank of $\bG$ be one. There is $C$ such that for $1\le i\le k-1$, $T\ge1$ and $M\ge1$ every $M$-Lipschitz map $a\colon I^i\to X$ with $a(\partial I^i)\subset X_T$ agrees on $\partial I^i$ with a $C M$-Lipschitz map $a'\colon I^i\to X_{T+C}$.
\end{lemma}
\begin{proof}
Put $d^+(x):=\max(h(a(x))-T,0)\le C M$ and take a triangulation of scale $u:=c(d^++1)/M$, see \S\ref{ss:triang}. As in Step~2 of the proof of Lemma~\ref{lem:local}, $u\le1$ if $c$ is small, and $Mu\ge c$. Let $\mathcal K$ be the union of the closed simplices that contain a point with $h\circ a\le T$. These simplices have diameter $\approx1/M$, so $h\le T+C$ on $a(\mathcal K)$. Put $a'=a$ on $\mathcal K\supseteq\partial I^i$.

A closed simplex $\sigma\not\subset\mathcal K$ is mapped by $a$ into $\{h>T\}$, hence into one set $\{\mu(\zeta)>0\}$ by Lemma~\ref{lem:disjoint}. The faces of $\sigma$ that do not lie in $\mathcal K$ belong to the same $\zeta$. For a vertex $v\notin\mathcal K$ let $z_v$ be the point at distance $d^+(v)/\kappa$ from $a(v)$ on a chosen ray pointing away from $\xi_\zeta$. It lies on $\{\mu(\zeta)=T\}$. If $\sigma$ has no vertex in $\mathcal K$, let $a'|_\sigma$ be the composition of the simplicial map $v\mapsto z_v$ with the map $\Omega$ of Proposition~\ref{prop:young} for this level set. This is possible because $\dim\sigma\le k-1$, and $\Lip a'|_\sigma\lesssim(M u+1)/u\lesssim M$. As $T>0$, we have $h=T$ on $\{\mu(\zeta)=T\}$ by Lemma~\ref{lem:disjoint}, and so $h\le T+C$ on the image of $\sigma$. The remaining simplices have a vertex in $\mathcal K$, so they have diameter $\approx1/M$ and $d^+\lesssim1$ on them. Extend $a'$ over them by geodesic coning in order of dimension, as in Step~5 there. This keeps the Lipschitz constant $\lesssim M$ and moves points by a bounded distance.
\end{proof}

The maps in Lemma~\ref{lem:rankonepush} give more than Theorem~\ref{thm:extend}. The descent of Section~\ref{sec:descent} loses a constant factor of the Lipschitz constant in each of about $\log M$ steps. For $K$-rank at least $2$ we cannot descend in a single step, because the Kempf--Rousseau center changes on the way down, and there is no common horosphere. For $K$-rank one there is a common horosphere.

\begin{proposition}\label{prop:rankonelip}
Let the $K$-rank of $\bG$ be one. For every $T\ge1$ there is $C$ such that for $1\le i\le k-1$ and $M>0$ every $M$-Lipschitz map $\partial I^i\to X_T$ extends to a $C M$-Lipschitz map $I^i\to X_{T+C}$.
\end{proposition}
\begin{proof}
If $M\le1$, take the geodesic cone. If $M\ge1$, apply Lemma~\ref{lem:rankonepush} to the geodesic cone of the given map.
\end{proof}

For groups of $K$-rank at least $2$, for example $\SL_n(\Z)$ with $n\ge4$, this is Theorem~\ref{thm:lin} below.

\subsection{Decay of matrix coefficients}\label{ss:mc}
We prove that matrix coefficients on $\Gm\backslash G^+$ decay exponentially in the directions of $G$, with a bound that depends polynomially on the dimensions of the spans of the $U$-orbits of the vectors, hence exponentially on their congruence level. We formulate the results for two arbitrary vectors and all elements of $G$, although we need them only if one of the vectors is $U$-invariant. In this form they may be useful elsewhere, and the proofs are the same. Over number fields we quote known theorems. Over function fields we give a proof that works in every characteristic and for every type.

Let $L^2_0(\Gm\backslash G^+)$ be the orthogonal complement of the constants. For $v\in S$ let $A_v^+$ be the set of $a\in\bA_v(K_v)$ with $|\beta(a)|_v\ge1$ for all roots $\beta$ in $\bN_v$, let $A^+\subset G$ be the product of the $A_v^+$, $v\in S$, and $|a|:=d(o,a.o)$. For a unitary representation of $G$ and a vector $\eta$ let $\langle U_v\eta\rangle$ be the span of its $U_v$-orbit. For non-archimedean $v\in S$ choose a lattice in $K_v^m$ stable under $U_v$ and let $U_{v,j}\subseteq U_v$, $j\ge0$, be the subgroup acting trivially modulo $\varpi_v^j$. It is normal in $U_v$ and has index at most $e^{C(j+1)}$. From here to the end of \S\ref{ss:linrefill} we assume
\begin{equation}\label{eq:rankass}
\text{the $K$-rank of $\bG$ is at least }2 .
\end{equation}
Then $r_v\ge2$ for all $v\in S$, and only this is used.

\begin{proposition}[One place]\label{prop:oneplace}
Let $v\in S$ with $r_v\ge2$. There are $\eta_2,C>0$ such that for every unitary representation $\pi$ of $\bG(K_v)$ without non-zero invariant vectors, all $g\in\bG(K_v)$ and all vectors $\xi,\eta$ of $\pi$
\[
|\langle\pi(g)\xi,\eta\rangle|\le C\,\Delta\,e^{-\eta_2\,d(o_v,g.o_v)}\,\|\xi\|\,\|\eta\| .
\]
Here $\Delta=(\dim\langle U_v\xi\rangle\,\dim\langle U_v\eta\rangle)^{1/2}$ if $K_v$ has characteristic zero and $\xi$ and $\eta$ are $U_v$-finite, and $\Delta=e^{Cj}$ if $v$ is non-archimedean and $\xi$ and $\eta$ are $U_{v,j}$-invariant for some $j\ge0$. The constants do not depend on $\pi$. The same holds for every simply connected, absolutely almost simple group of rank at least $2$ over a local field, since the proof uses only the local group.
\end{proposition}

We apply the proposition to the right regular representation on $L^2_0(\Gm\backslash G^+)$. It has no non-zero $\bG(K_v)$-invariant vector, because $\Gm\,\bG(K_v)$ is dense in $G^+$ (\S\ref{ss:base}).

Let $\pi$ be as in the proposition. We may assume that it is separable: replace it by the subrepresentation generated by $\xi$ and $\eta$. It has no non-zero finite-dimensional subrepresentation. Indeed, a finite-dimensional unitary representation is trivial on the subgroup $\bG(K_v)^+$ generated by the unipotent radicals of the parabolic $K_v$-subgroups \cite[pp.~82--83]{HM79}, and $\bG(K_v)^+=\bG(K_v)$, since $\bG$ is simply connected and isotropic over the local field $K_v$ \cite[1.3]{Pra77}.

\begin{proof}[Proof of Proposition~\ref{prop:oneplace} in characteristic zero]
As $r_v\ge2$ and $\pi$ has no non-zero finite-dimensional subrepresentation, there is $p<\infty$ such that $\pi$ has a dense set of vectors whose matrix coefficients are in $L^r$ for all $r>p$ \cite[Theorem~4.6(1)]{GGN}. Choose an integer $q>p/2$. For $\theta_1,\dots,\theta_q$ in this set the diagonal coefficient of $\theta_1\tensor\dots\tensor\theta_q$ in $\pi^{\tensor q}$ is a product of $q$ bounded functions in $L^r$, $r>p$, so by H\"older's inequality it lies in $L^{2+\varepsilon}$ for all $\varepsilon>0$. By \cite[Theorem~1]{CHH88} the subrepresentation generated by this vector is weakly contained in the regular representation. As these vectors are total, the same holds for $\pi^{\tensor q}$ \cite[Lemma~F.1.3]{BHV08}. Now \cite[Theorem~2]{CHH88} bounds the coefficient of $\xi^{\tensor q}$ and $\eta^{\tensor q}$; the hypothesis on $U_v$ made there is the Iwasawa decomposition, which holds because $o_v$ is special. The $U_v$-orbit of $\eta^{\tensor q}$ spans a space of dimension at most $(\dim\langle U_v\eta\rangle)^q$, and similarly for $\xi$. Taking the $q$-th root we get
\[
|\langle\pi(g)\xi,\eta\rangle|\le(\dim\langle U_v\xi\rangle\,\dim\langle U_v\eta\rangle)^{1/2}\,\Xi_v(g)^{1/q}\,\|\xi\|\,\|\eta\| ,
\]
where $\Xi_v(g):=\int_{U_v}\delta_v(gu)^{-1/2}\,du$ is the Harish-Chandra function. Here $\delta_v(up):=|\det(\operatorname{Ad}(p)|_{\Lie\bN_v})|_v$ for $u\in U_v$, $p\in\bP_v(K_v)$, with $\bP_v$ and $\bN_v$ as in \S\ref{ss:infnot}. It decays exponentially in $d(o_v,g.o_v)$. The integer $q$ may depend on $\pi$. But if no constants served for all $\pi$, there would be for every $n$ a representation $\pi_n$, separable and without non-zero invariant vectors, that violates the bound for $\eta_2=1/n$ and $C=n$, and then the direct sum of all $\pi_n$ would violate it for all constants. If $v$ is non-archimedean and the vectors are $U_{v,j}$-invariant, both dimensions are at most $[U_v:U_{v,j}]\le e^{C(j+1)}$.
\end{proof}

\emph{Function fields.} The idea is to find a copy of $\SL_2$ in $\bG(K_v)$ whose restriction is tempered, and to use the tree of $\SL_2$. Let $F$ be a non-archimedean local field with residue field of order $q$, $H=\SL_2(F)$, $R=\SL_2(\OO_F)$, $x_0$ the vertex of the tree of $H$ fixed by $R$, $\lambda_H$ the regular representation, $\prec$ weak containment, and
\[
\Xi_q(m):=q^{-m/2}\Bigl(1+m\,\frac{q-1}{q+1}\Bigr).
\]
A representation that is weakly contained in $\lambda_H$ has exponentially decaying matrix coefficients for $R$-finite vectors (Lemma~\ref{lem:tree}). To see that our restriction has this property we use amenable groups. A locally compact group is amenable if and only if \emph{every} unitary representation of it is weakly contained in its regular representation \cite[Theorem~G.3.2]{BHV08}. Induction preserves weak containment \cite[Theorem~F.3.5]{BHV08}. So every representation of $H$ that is induced from a closed amenable subgroup is weakly contained in $\lambda_H$. Mackey's theorem shows that our restriction is built from such representations (Lemma~\ref{lem:mackey}), if the unipotent group and the $\SL_2$ are well chosen (Lemma~\ref{lem:roots}).

This is the method of Howe and of Oh. In \cite[Theorem~1.1]{Oh02} it gives explicit bounds for all unitary representations without invariant vectors, over all local fields of characteristic different from $2$; the semidirect products of $\SL_2$ that we use are treated there over every local field \cite[Proposition~4.4]{Oh02}. The restriction on the characteristic comes from oscillator representations, which are needed there for some of the roots. We need only one root and choose it such that they do not occur. In return our exponents are not explicit.

\begin{lemma}\label{lem:tree}
Let $\sigma\prec\lambda_H$ be a unitary representation of $H$, $h\in H$, $m=d(x_0,hx_0)$, and let $\xi,\eta$ be $R$-finite. Then
\[
|\langle\sigma(h)\xi,\eta\rangle|\le(\dim\langle R\xi\rangle\dim\langle R\eta\rangle)^{1/2}\,\Xi_q(m)\,\|\xi\|\,\|\eta\| .
\]
\end{lemma}
\begin{proof}
This is \cite[Theorem~2]{CHH88} for $H$, with $\Xi_q(m)$ replaced by the Harish-Chandra function $\Xi(h)=\int_R\delta(hr)^{-1/2}\,dr$. Here $\delta$ is the modular function of the stabilizer of an end of the tree, extended to $H$ by the Iwasawa decomposition. The theorem is stated there for semisimple algebraic groups over local fields, and the proof does not depend on the characteristic. It remains to compute $\Xi$. In terms of the tree it is the mean of $q^{-b_\omega(hx_0)/2}$ over all ends $\omega$, for the $R$-invariant probability measure, where $b_\omega$ is the Busemann function of $\omega$ with $b_\omega(x_0)=0$. If the ray from $x_0$ to $\omega$ has exactly $j$ edges in common with the path from $x_0$ to $hx_0$, then $b_\omega(hx_0)=m-2j$. For $m\ge1$ this happens with probability $\frac q{q+1}$ for $j=0$, $\frac{q-1}{(q+1)q^j}$ for $0<j<m$ and $\frac1{(q+1)q^{m-1}}$ for $j=m$. So
\[
\Xi(h)=q^{-m/2}\Bigl(\frac q{q+1}+(m-1)\,\frac{q-1}{q+1}+\frac q{q+1}\Bigr)=\Xi_q(m).\qedhere
\]
\end{proof}

\begin{lemma}\label{lem:mackey}
Let $H=\SL_2(F)$ act on a finite-dimensional $F$-vector space $V_1$ by an algebraic representation such that the stabilizer of every non-trivial character of $V_1$ is amenable. Let $\sigma$ be a unitary representation of $H\ltimes V_1$ on a separable Hilbert space without non-zero $V_1$-invariant vectors. Then $\sigma|_H\prec\lambda_H$.
\end{lemma}
\begin{proof}
$\sigma$ is a direct integral of irreducible representations $\sigma_z$ \cite[Theorem~F.5.3]{BHV08}. The projection to the $V_1$-invariant vectors is compatible with this decomposition, so almost all $\sigma_z$ have no non-zero $V_1$-invariant vectors.

The group $H$ acts algebraically on the dual group $\hat V_1$, which is isomorphic to the dual vector space. So its orbits there are locally closed, in every characteristic \cite[6.8(c) and Theorem~A in~6.15]{BZ76}. Hence there are countably many invariant Borel sets such that every orbit is the intersection of those that contain it: take the sets $HO$ and their complements, where $O$ runs through a countable basis of the topology. Indeed, let $Z\ne Z'$ be orbits. If $Z'\not\subseteq\bar Z$, some $HO$ contains $Z'$ and is disjoint from $Z$. If $Z'\subseteq\bar Z$, then, as $\bar Z\smallsetminus Z$ is closed and invariant, some $HO$ contains $Z$ and is disjoint from $Z'$. This is the hypothesis of Mackey's theorem \cite[Theorem~14.1]{Mac52}. It says that $\sigma_z|_H$ is induced from a representation of the stabilizer $H_\chi$ of a character $\chi$ of $V_1$, whose orbit carries the spectral measure of $\sigma_z|_{V_1}$. For almost all $z$ this character is not trivial. Then $H_\chi$ is amenable, and $\sigma_z|_H\prec\lambda_H$, as explained above. Direct integrals preserve this, because $\sigma\prec\lambda_H$ means $\|\sigma(f)\|\le\|\lambda_H(f)\|$ for all $f\in L^1(H)$ \cite[Theorem~F.4.4]{BHV08}.
\end{proof}

\begin{lemma}\label{lem:roots}
Let $\bH$ be a split, simply connected, absolutely almost simple $F$-group of rank $r\ge2$ with root system $\Psi$ and a choice of positive roots. There are a positive root $\alpha$ in which every simple root has coefficient $\ge1$, and a unipotent subgroup $V_1$ of $\bH(F)$, such that the group $H_\alpha\cong\SL_2(F)$ generated by the root groups of $\pm\alpha$ normalizes $V_1$ and the pair $(H_\alpha,V_1)$ satisfies the hypothesis of Lemma~\ref{lem:mackey}.
\end{lemma}
\begin{proof}
\emph{Case 1: $\Psi$ is not of type $C_r$, $r\ge2$ \textup{(}with $C_2=B_2$\textup{)}.} Let $\alpha$ be the highest root. In the types $A_r$ $(r\ge2)$, $B_r$ $(r\ge3)$, $D_r$, $E_r$, $F_4$, $G_2$ there is a long root $\beta$ with $\langle\beta,\alpha^\vee\rangle=1$. Then $\alpha$ and $\beta$ span a system of type $A_2$ of long roots. The vectors $\beta+(\beta-\alpha)$, $\beta+\alpha$ and $\beta-2\alpha$ have squared length $3|\alpha|^2$ and are not roots. So $V_1:=U_\beta U_{\beta-\alpha}$ is abelian and normalized by $H_\alpha$, which acts on it by the standard representation as in $\SL_3(F)$; the structure constants involved are $\pm1$. On the dual, $H_\alpha$ is transitive on non-zero vectors, with unipotent stabilizers.

\emph{Case 2: $\bH=\Sp_{2r}$, $r\ge2$.} In the usual coordinates the simple roots are $e_i-e_{i+1}$ and $2e_r$. Let $\alpha:=e_1+e_2$, the highest short root, which equals $(e_1-e_2)+2(e_2-e_3)+\dots+2(e_{r-1}-e_r)+2e_r$. Let $V_1$ be the product of the root groups of $2e_1$, $e_1-e_2$ and $-2e_2$. It is abelian, because no sum of two of these roots is a root. In the subgroup $\Sp_4$ on the coordinates $1,2$ it is, up to the Weyl group, the unipotent radical of the Siegel parabolic, and $H_\alpha$ is the derived group of the Levi subgroup. In every characteristic $V_1$ is therefore the space of symmetric $2\times2$ matrices $s$ with $g\in\SL_2(F)$ acting by $s\mapsto gsg^{\mathsf T}$, and the dual is the space of binary quadratic forms $f=ax^2+bxy+cy^2$. Let $f\ne0$ and let $H_f$ be its stabilizer in $\SL_2(F)$. The group $H_f$ is not Zariski dense in $\SL_2$. Otherwise $\SL_2(F)$ would fix $f$, so $f$ would be constant on $F^2\smallsetminus\{0\}$, which contradicts $f(tx)=t^2f(x)$. So the Zariski closure of $H_f$ has dimension at most $2$, and its identity component is solvable. Hence $H_f$ has a solvable subgroup of finite index and is amenable. This holds in every characteristic, also for the forms $ax^2+cy^2$ in characteristic $2$ that are not multiples of a square.
\end{proof}

\begin{proof}[Proof of Proposition~\ref{prop:oneplace} in positive characteristic]
Let $F=K_v$; recall that $r_v\ge2$. Let $\Phi$ be the root system of $(\bG,\bA_v)$, which is irreducible, and $\Phi'\subseteq\Phi$ the set of non-multipliable roots, an irreducible reduced system of the same rank. If $\Phi$ has type $BC_r$, then $\Phi'$ has type $C_r$. For each simple root of $\Phi'$ the root group is a vector group on which $\bA_v$ acts by scalars, so it contains a one-dimensional subgroup normalized by $\bA_v$. By Borel and Tits \cite[Th\'eor\`eme~7.2]{BT65} there is a connected reductive $F$-split subgroup $\bG'\subseteq\bG$ that contains $\bA_v$ as a maximal torus and has root system $\Phi'$. It is semisimple. Let $\iota\colon\bH\to\bG'\subseteq\bG$ be its simply connected cover, a central isogeny onto $\bG'$, possibly inseparable, that is an isomorphism on root groups. Take $\alpha,H_\alpha,V_1$ from Lemma~\ref{lem:roots} and let $\phi\colon\SL_2\to\bG$ be the restriction of $\iota$ to the $\SL_2$ of $\alpha$.

\emph{Temperedness.} As $\pi$ has no non-zero finite-dimensional subrepresentation, by the theorem of Howe and Moore \cite[Theorem~5.2]{HM79}, see also \cite{Cio14}, the matrix coefficients of $\pi$ vanish at infinity. The group $\iota(V_1)$ is closed and not compact, since $\iota$ is finite. So $\pi\circ\iota$ has no non-zero $V_1$-invariant vector. By Lemma~\ref{lem:mackey}, $\pi\circ\phi\prec\lambda_{\SL_2(F)}$.

\emph{Decay.} Let $\xi$ and $\eta$ be $U_{v,j}$-invariant. By the Cartan decomposition $g=u_1a\omega u_2$ with $u_1,u_2\in U_v$, $a\in A_v^+$ and $\omega$ in a finite subset of $Z_\bG(\bA_v)(K_v)$. So $\langle\pi(g)\xi,\eta\rangle=\langle\pi(a)\xi',\eta'\rangle$ with $\xi':=\pi(\omega u_2)\xi$ and $\eta':=\pi(u_1^{-1})\eta$. As $U_{v,j}$ is normal in $U_v$, $\eta'$ is $U_{v,j}$-invariant, and $\xi'$ is invariant under $\omega U_{v,j}\omega^{-1}\supseteq U_{v,j+C}$. Every simple root of $\Phi'$ is a positive multiple of a root in $\bN_v$ and has coefficient $\ge1$ in $\alpha$, so $\log|\alpha(a)|_v\ge c|a|$. Put $x:=\lfloor\log|\alpha(a)|_v/(2\log q_v)\rfloor$, $t:=\operatorname{diag}(\varpi_v^{-x},\varpi_v^x)$ and $a':=a\,\phi(t)^{-1}$. Then $a'$ commutes with $\phi(t)$, and $a'\phi(g)a'^{-1}=\phi(g')$, where $g'$ arises from $g\in\SL_2(F)$ by multiplying the upper right entry by $\alpha(a')$ and the lower left entry by $\alpha(a')^{-1}$, with $|\alpha(a')|_v\in\{1,q_v\}$. The open subgroup $\phi^{-1}(U_v)$ of $\SL_2(F)$ contains a congruence subgroup of $R=\SL_2(\OO_v)$ of a fixed level, and $\phi^{-1}(U_{v,j+C})$ contains one of level $j+C$, for another constant. So $\pi(a')\xi'$ and $\eta'$ are fixed under $\pi\circ\phi$ by a congruence subgroup of $R$ of level $j+C$, and the spans of their $R$-orbits have dimension at most $e^{C(j+1)}$. Since $\langle\pi(a)\xi',\eta'\rangle=\langle\pi(\phi(t))\pi(a')\xi',\eta'\rangle$, Lemma~\ref{lem:tree} gives the bound $e^{C(j+1)}\,\Xi_{q_v}(2x)\|\xi\|\|\eta\|$. Finally $2x\log q_v\ge c|a|-C$, and $|a|$ differs from $d(o_v,g.o_v)$ by a bounded amount.
\end{proof}

\emph{A uniform proof?} The proof for number fields rests on \cite{GGN} and \cite{CHH88}, the one for function fields on Lemma~\ref{lem:roots}, on Mackey's theorem and on the tree of $\SL_2$. Is there one argument for all places? We expect that the method for function fields works at every place with $r_v\ge2$: over $\R$ and $\mathbb C$ one needs orbits of real algebraic groups instead of Lemma~\ref{lem:mackey} as it is stated, \cite[Theorem~2]{CHH88} for $\SL_2(\R)$ and $\SL_2(\mathbb C)$ instead of Lemma~\ref{lem:tree}, and a split subgroup that is stable under the Cartan involution. As the quoted theorems are available, we do not carry this out.

\emph{Several places and derivatives.} Let $U_\infty$ and $U_{\mathrm f}$ be the products of the $U_v$ over the archimedean and the non-archimedean places in $S$, and $U_j\subseteq U_{\mathrm f}$ the product of the $U_{v,j}$. It is normal in $U_{\mathrm f}$. For a function $F\in L^2(\Gm\backslash G^+)$ that is a smooth vector for the right action of $U_\infty$ let $\|F\|_{(l)}$ be the maximum of the $L^2$-norms of $\mathcal D_IF$ over all monomials $\mathcal D_I$ of degree $\le l$ in a fixed basis of $\Lie U_\infty$, acting by right differentiation. If $S$ contains no archimedean place, this is $\|F\|_2$.

\begin{proposition}[Mixing]\label{prop:decay}
Assume \eqref{eq:rankass}. There are $l,\eta_3,C$ such that for all $j\ge0$, all $U_j$-invariant functions $F_1,F_2\in L^2(\Gm\backslash G^+)$ that are smooth vectors for $U_\infty$, and all $g\in G$
\[
\Bigl|\int F_1(x)F_2(xg)\,dx-\int F_1\int F_2\Bigr|\le C\,e^{C j-\eta_3\,d(o,g.o)}\,\|F_1\|_{(l)}\,\|F_2\|_{(l)} .
\]
\end{proposition}
\begin{proof}
Subtracting the means does not increase the norms, since $\Gm\backslash G^+$ has measure $1$. So let $F_1,F_2\in L^2_0(\Gm\backslash G^+)$, and let $\pi$ be the right regular representation. We have to estimate $\langle\pi(g)F_2,\bar F_1\rangle$. Choose $v$ with $d(o_v,g_v.o_v)\ge d(o,g.o)/\kappa$ and write $g=g_vg'$, where $g'$ is the part at the other places. It commutes with $\bG(K_v)$. So $\xi:=\pi(g')F_2$ has the same norm as $F_2$, and $F_2$ and $\xi$ behave in the same way under $U_v$ and $\Lie U_v$. The left side is $|\langle\pi(g_v)\xi,\bar F_1\rangle|$.

If $v$ is non-archimedean, $\xi$ and $\bar F_1$ are $U_{v,j}$-invariant, and Proposition~\ref{prop:oneplace} applies.

If $v$ is archimedean, let $\bar F_1=\sum_\nu F_{1,\nu}$ and $\xi=\sum_\nu\xi_\nu$ be the decompositions into $U_v$-types and $\Delta_v=1-\sum_nZ_n^2$, for a suitable basis $(Z_n)$ of $\Lie U_v$, the elliptic element of the enveloping algebra of $\Lie U_v$, with eigenvalue $c_\nu$ on the type $\nu$. Then $\dim\langle U_vF_{1,\nu}\rangle\le(\dim\nu)^2$ by the Peter--Weyl theorem, $\|F_{1,\nu}\|\le c_\nu^{-i}\|\Delta_v^i\bar F_1\|$, and the same holds for $\xi$. By Proposition~\ref{prop:oneplace} the left side is at most
\[
C\,e^{-\eta_2\,d(o_v,g_v.o_v)}\Bigl(\sum_\nu\dim\nu\cdot c_\nu^{-i}\Bigr)^2\|\Delta_v^i\bar F_1\|\,\|\Delta_v^i\xi\| .
\]
The sum converges for large $i$, as $\dim\nu$, by Weyl's dimension formula, and the number of types grow polynomially in the highest weight. As $\|\Delta_v^i\xi\|=\|\Delta_v^iF_2\|$, the claim follows with $l=2i$.
\end{proof}

\subsection{The linear Lipschitz bound}\label{sec:lin}

We now prove part~(a) of the Main Theorem with a linear bound.

\begin{theorem}\label{thm:lin}
Let $k\ge2$ and $T\ge1$. There are $T'$ and $C$ such that for $1\le i\le k-1$ and $M>0$ every $M$-Lipschitz map $\partial I^i\to X_T$ extends to a $CM$-Lipschitz map $I^i\to X_{T'}$.
\end{theorem}

For $K$-rank one this is Proposition~\ref{prop:rankonelip}. So we assume \eqref{eq:rankass} from now on. The proof uses reduction theory (Proposition~\ref{prop:red}), the descent (Theorem~\ref{thm:extend}) and the decay of matrix coefficients. Apart from the descent, it uses neither the cones of Section~\ref{sec:infinity} nor any other random maps.

\emph{The idea.} After rescaling we have to extend a $1$-Lipschitz map $\alpha$ from the boundary of a large cube $Q$. We first construct a random map $f\colon Q\to X$ with a uniform Lipschitz constant which is high only at rare places. The descent can repair $f$ there, but on a place of size $s$ it costs a factor $\mu$, a power of $\log s$. To pay for it we make room \emph{in the cube}. Around the bad place we precompose $f$ with a radial map of $Q$ that contracts a ball of radius about $\mu s$ by the factor $\mu$, is the identity outside a ball of radius $s^{1+\nu}$, and has Lipschitz constant $1+\varepsilon$ in between, where $\varepsilon\approx\log\mu/\log s$. Since the sizes of the bad places that matter grow like iterated powers, the product of all factors $1+\varepsilon$ converges. For this, large bad places must be very rare, and the bad places near a point must lie in few small balls. The first holds because the heights of two points at distance $D$ in a random position are independent up to $e^{-\eta D}$. So two bad places near each other have about the square of the probability of one. The second holds if $f$ is injective, up to a bounded error, on each of boundedly many pieces of every simplex. We arrange this by a general position argument, which also keeps $f$ away from the points near $\alpha(\partial Q)$ from which we look at it. Here the condition $i\le k-1$ enters, as it does in the descent.

\subsection{Flowing towards a chamber}\label{ss:linflow}
Let $\fa$ be the space of translations of $E_0$, a euclidean space of dimension $k$, and $\fa^+\subset\fa$ the closed Weyl chamber that belongs to $z$. A vector $w\in\fa^+$ is \emph{deep by} $D$ if $\gamma(w)\ge D$ for all simple roots $\gamma$ of all factors. Let $c=gz\in\Fl$. Every $y\in X$ has the form $y=g'e$ with $g'z=c$ and $e\in E_0$. Put
\[
S_{y,c}(w):=g'(e+w)\qquad(w\in\fa^+),
\]
the point in position $w$ in the sector with tip $y$ and direction $c$. Let $\rr_c\colon X\to\fa$ be the $\fa$-part of the Iwasawa decomposition for $c$, which is determined up to a translation. It is isometric on every apartment $F$ with $c\in\Ch(\partial F)$, and $\rr_c(S_{y,c}(w))=\rr_c(y)+w$. For opposite $b,c$ let $F(c,b)$ be the apartment with $b,c\in\Ch(\partial F(c,b))$.

\begin{lemma}\label{lem:facts}
\begin{enumerate}[label=(\arabic*)]
\item The maps $\rr_c$ and $y\mapsto S_{y,c}(w)$ are $1$-Lipschitz, and $d(S_{y,c}(w),S_{y,c}(w'))=|w-w'|$.
\item \textup{(Merging)} If $w$ is deep by $C\,d(y,y')$ and $\beta=\rr_c(y')-\rr_c(y)$, then $w-\beta\in\fa^+$ and $d(S_{y,c}(w),S_{y',c}(w-\beta))\le C$.
\item \textup{(Changing the apartment)} For every apartment $F$, $c\in\Fl$ and $y\in F$ there is $b\in\Ch(\partial F)$ opposite to $c$ with $d(y,F(c,b))\le C$.
\end{enumerate}
\end{lemma}
\begin{proof}
(1) $\lambda\mapsto S_{y,c}(\lambda w)$ is a ray towards a point of $\partial X$ that does not depend on $y$, and the distance of asymptotic rays does not increase. The last claim is clear. For $\rr_c$ let $\beta:=\rr_c(y')-\rr_c(y)$. If $w$ gets deeper and deeper, $d(S_{y,c}(w),S_{y',c}(w-\beta))\to0$. Indeed, we may assume $c=z$, $y=e\in E_0$ and $y'=n(e+\beta)$ with $n\in N$. Choose $a\in A$ such that $e':=a^{-1}(e+w)$ stays in a bounded set. The distance is $d(e+w,n(e+w))=d(e',a^{-1}na.e')$, and $a^{-1}na\to1$, as in the proof of (2), which does not use the claim on $\rr_c$. The point $S_{y',c}(w)$ has distance at most $d(y,y')$ from the first of these points and distance $|\beta|$ from the second. So $|\beta|\le d(y,y')$.

(2) We may assume $c=z$, $y=o$ and $y'=n(o+\beta)$ with $n\in N$ and $d(o,n.o)\le C(d(y,y')+1)$ by Lemma~\ref{lem:levi}, which also gives $|\beta|\le C(d(y,y')+1)$. Then $S_{y',c}(w-\beta)=n(o+w)$, and $d(o+w,n(o+w))=d(o,a^{-1}na.o)+O(1)$ with a translation $a\in A$ near $w$. In the proof of Lemma~\ref{lem:contract} the generators $f_\iota$ can be chosen as weight vectors for all of $\bA_v$. Their weights are non-zero sums of positive roots. So $|f_\iota(a^{-1}na)|_v\le e^{-cD}|f_\iota(n)|_v$ if $w$ is deep by $D$, while $\log|f_\iota(n)|_v\le C(d(y,y')+1)$. By (1), $|\beta|\le d(y,y')$. So $w-\beta\in\fa^+$ if $w$ is deep by $C\,d(y,y')$ with a large $C$.

(3) By transitivity we may assume $F=E_0$ and $d(y,o)\le C$. For every $c$ some chamber of $\partial E_0$ is opposite to $c$. So $\Fl$ is the union of the open sets $\{c:c\text{ opposite to }wz,\ d(o,F(c,wz))<D\}$, $w\in W$, $D\in\mathbb N$, and since $\Fl$ is compact, one $D$ is enough.
\end{proof}

For $x\in G.o$ let $\nu_x$ be the $\Stab_G(x)$-invariant probability measure on $\Fl$.

\begin{lemma}\label{lem:generic}
There are $c_0,c_1>0$ such that $\nu_x\{c:|\rr_c(y)-\rr_c(x)|<c_0\,d(x,y)\}\le Ce^{-c_1d(x,y)}$ for $x\in G.o$, $y\in X$.
\end{lemma}
\begin{proof}
We may assume $x=o$ and $y=g.o$. Let $2\delta_0$ be the sum of the roots in the $\bN_v$, $v\in S$, with multiplicities. Then $d\nu_y/d\nu_x(c)=e^{2\delta_0(\rr_c(y)-\rr_c(x))}$. Indeed, both sides are $G$-equivariant and multiplicative in $(x,y)$, so we may assume $c=z$, $x=o$ and $y=p.o$ with $p\in P$, and then this is the modular character of $P$ at $p$. So
\[
\int_{\Fl}e^{\delta_0(\rr_c(y)-\rr_c(x))}\,d\nu_x(c)=\prod_{v\in S}\Xi_v(g_v)
\]
is a product of Harish-Chandra functions, and this is at most $Ce^{-c_2d(x,y)}$ by Lemma~\ref{lem:temp} below. On the set in the lemma the integrand is at least $e^{-Cc_0d(x,y)}$. Take $c_0$ small and use Markov's inequality.
\end{proof}

\subsection{Mixing}\label{ss:linmix}
Our main tool is Proposition~\ref{prop:decay}, with two arbitrary functions. We also need its analogue for tempered representations. It holds for every $K$-rank. Norms $\|\cdot\|_{(l)}$ are defined as before Proposition~\ref{prop:decay}.

\begin{lemma}\label{lem:temp}
Let $\pi$ be a unitary representation of $G$ whose restriction to every $\bG(K_v)$, $v\in S$, is weakly contained in the regular representation. There are $l,\eta_3,C$ that do not depend on $\pi$ such that for all $j\ge0$, all $U_j$-invariant vectors $\xi,\eta$ that are smooth for $U_\infty$, and all $g\in G$
\[
|\langle\pi(g)\xi,\eta\rangle|\le C\,e^{Cj-\eta_3\,d(o,g.o)}\,\|\xi\|_{(l)}\,\|\eta\|_{(l)} .
\]
In particular the Harish-Chandra functions satisfy $\Xi_v(g)\le Ce^{-\eta_3\,d(o_v,g.o_v)}$.
\end{lemma}
\begin{proof}
It is enough to prove the bound of Proposition~\ref{prop:oneplace} for $\pi$; the rest is the proof of Proposition~\ref{prop:decay}. For number fields apply \cite[Theorem~2]{CHH88} to $\pi$ itself. For function fields let $\phi\colon\SL_2\to\bG$ be as in the proof of Proposition~\ref{prop:oneplace}; if $r_v=1$, take the positive root of $\Phi'$ for $\alpha$. As $\phi$ has finite kernel and closed image, $\pi\circ\phi$ is weakly contained in the regular representation of $\SL_2(K_v)$. The step ``Decay'' of that proof uses nothing else. Finally $\prod_v\Xi_v(g_v)$ is the coefficient of the constant function $1$ in the unitary representation of $G$ on $L^2(G/P)$. This is induced from an amenable group, hence weakly contained in the regular one.
\end{proof}

\subsection{Bad points}\label{ss:linbad}
Let $D\subset\R^i$ be a compact convex set, $\varphi\colon D\to X$ an $L$-Lipschitz map and $H\ge0$. Let $\rho_0\ge2$ and $\rho_{j+1}:=\rho_j^{3/2}$. Put $B_0(\varphi,H):=\{x\in D:h(\varphi(x))>H\}$ and
\[
B_{j+1}:=\bigl\{x\in B_j:\text{ there is }x'\in B_j\text{ with }|x-x'|\le\rho_{j+1}\text{ and }d(\varphi(x),\varphi(x'))\ge\rho_j^{9/8}\bigr\},
\]
where $B_j=B_j(\varphi,H)$. So the points in $B_0\smallsetminus B_1$ are isolated bad points, those in $B_1\smallsetminus B_2$ belong to isolated pairs, and so on. These sets decrease in $j$ and in $H$, and whether $x$ lies in $B_j$ depends only on $\varphi$ on the ball $B(x,3\rho_j)$.

For $g\in G^+$ let $g\varphi$ be the map $x\mapsto g_S\varphi(x)$, but with the height $h(g_S\varphi(x),g_\flat.o^\flat)$ in place of $h(g_S\varphi(x))$. For $x\in D$ put
\[
E_j(\varphi,x,H):=\{g\in G^+:B_j(g\varphi,H)\cap B(x,1)\ne\emptyset\}.
\]
This set is left $\Gm$-invariant. It is measurable, because it is a projection of a $\sigma$-compact set: $x$ and $x'$ run through compact sets, and every condition is open or closed. Let $\mathsf P:=8k$. For $\mathsf A\ge2$ let $\rho_0:=e^{\eta_1\mathsf A/(2\mathsf P)}$ with $\eta_1$ from Proposition~\ref{prop:red}(4).

\begin{lemma}\label{lem:recursion}
Let $\mathsf A$ be sufficiently large, depending on $L$. For all $L$-Lipschitz maps $\varphi\colon D\to X$, all $x\in D$ and all $j\ge0$ we have $\vol(\Gm\backslash E_j(\varphi,x,\mathsf A-\frac12))\le\rho_j^{-\mathsf P}$.
\end{lemma}
\begin{proof}
Let $\mathsf A_j:=\mathsf A-\frac12-2^{-j-1}$, and let $p_j$ be the supremum of $\vol(\Gm\backslash E_j(\varphi,x,\mathsf A_j))$ over all $D$, $\varphi$, $x$. We show $p_j\le\rho_j^{-\mathsf P}$. Replacing $\varphi$ by $g_0\varphi$ with $g_0\in G$ changes $E_j$ by a right translation, so we may assume $d(o,\varphi(x))\le C$. On $E_0(\varphi,x,\mathsf A_0)$ we have $h(g.o^+)\ge\mathsf A-C$, where $C$ depends on $L$. So $p_0\le Ce^{-\eta_1\mathsf A}\le\rho_0^{-\mathsf P}$.

\emph{Smoothing.} For $0<\delta\le1$ there is a function $F$ on $\Gm\backslash G^+$ with $1_{E_j(\varphi,x,H)}\le F\le1_{E_j(\varphi,x,H-\delta)}$ that is $U_m$-invariant with $m\le C(\rho_j+\log\delta^{-1})$ and has $\|F\|_{(l)}\le(\delta^{-1}e^{\rho_j})^C$. Indeed, if $u\in G^+$ has distance at most $\delta e^{-C\rho_j}$ from $1$, then $u$ moves the points of $\varphi(B(x,3\rho_j+1))$ and $o^\flat$ so little that all heights that matter for $g\varphi$ and $gu\varphi$ differ by at most $\delta/2$. The distances $d(\varphi(x),\varphi(x'))$ do not change under $G$. So convolve the indicator function of $E_j(\varphi,x,H-\delta/2)$ from the right with a smooth density on the set of these $u$.

\emph{Recursion.} Let $g\in E_{j+1}(\varphi,x,\mathsf A_{j+1})$. Choose points $x'$ of a net of mesh one in $D$. By definition there is such a point with $|x-x'|\le\rho_{j+1}+2$, $d(\varphi(x),\varphi(x'))\ge\rho_j^{9/8}-C$ and $g\in E_j(\varphi,x,\mathsf A_{j+1})\cap E_j(\varphi,x',\mathsf A_{j+1})$. Choose $g'\in G$ with $d(g'.o,\varphi(x'))\le C$. Then $E_j(\varphi,x',H)=E_j(g'^{-1}\varphi,x',H)\,g'^{-1}$. Apply Proposition~\ref{prop:decay} to the functions $F$ for $(\varphi,x)$ and $(g'^{-1}\varphi,x')$ with $\delta=\mathsf A_{j+1}-\mathsf A_j$, and sum over $x'$:
\[
p_{j+1}\le C\rho_{j+1}^i\bigl(p_j^2+Ce^{C\rho_j-\eta_3\rho_j^{9/8}}\bigr)\le2C\rho_j^{\frac32k-2\mathsf P}\le\rho_j^{-\frac32\mathsf P}=\rho_{j+1}^{-\mathsf P},
\]
because $\frac12\mathsf P=4k$ and $\rho_0$ is large.
\end{proof}

So bad points of level $j$ are rare to an arbitrarily high power of their size. Only the Haar measure is used here, and nothing about $\varphi$ except its Lipschitz constant.

\subsection{The random map}\label{ss:linmap}
Let $i\le k-1$, $Q=[0,M]^i$, and let $\alpha\colon\partial Q\to X_T$ be $1$-Lipschitz. Let $r_*$ be a large constant. For $M\le4r_*$ we take the geodesic cone. Otherwise let $Q_0:=[r_*,M-r_*]^i$, and let $\TT$ be a triangulation of $Q_0$ of uniform shape whose simplices near $x$ have diameter $\approx r_*+d(x,\partial Q_0)$. Let $r_\sigma$ be the diameter of $\sigma\in\TT$, and for a vertex that of an adjacent simplex. For a vertex $\lambda$ let $x_\lambda\in G.o$ be a point at distance at most $C$ from $\alpha(\bar\lambda)$, where $\bar\lambda\in\partial Q$ is nearest to $\lambda$, and let $x_\sigma:=x_\lambda$ for a vertex $\lambda\in\sigma$. Then $h(x_\sigma)\le T+C$, and $d(x_\sigma,x_{\sigma'})\le Cr_\sigma$ if $\sigma\cap\sigma'\ne\emptyset$. Let $R_\sigma:=\mathsf Kr_\sigma$ with a large constant $\mathsf K$.

The construction of the map $f$ below and Lemma~\ref{lem:pieces} do not use \eqref{eq:rankass}, and neither do Lemmas~\ref{lem:facts} and~\ref{lem:generic}. In \S\ref{ss:cutpoints} we use them for every $K$-rank.

\emph{Random data.} Write $x_\sigma=\hat g_\sigma.o$. Choose independently for all $\sigma\in\TT$
\begin{itemize}
\item $g_\sigma\in G$, uniformly in $\hat g_\sigma V$ with $V:=\{g\in G:d(o,g.o)\le1\}$, and put $c_\sigma:=g_\sigma z$. As $V$ is left $U$-invariant, $c_\sigma$ has the law $\nu_{x_\sigma}$.
\item $v_\sigma\in\fa^+$, uniformly in the ball of radius $1$ around $C_3\mathsf u$, where $\mathsf u$ is a fixed interior unit vector of $\fa^+$ and $C_3$ is a large constant that may depend on $\dim\sigma$.
\end{itemize}

\emph{The map $f\colon Q_0\to X$.} For a vertex put $f(\lambda):=S_{g_\lambda.o,c_\lambda}(R_\lambda\mathsf u)$. Let $\dim\sigma\ge1$ and let $f$ be defined on $\partial\sigma$. We identify $\sigma$ with the union of a collar $\partial\sigma\times[0,2]$ and a cone over $\partial\sigma\times\{2\}$, by a homeomorphism that is the identity on $\partial\sigma=\partial\sigma\times\{0\}$, affine on the simplices of a finite subdivision, and bi-Lipschitz with a uniform constant after scaling by $r_\sigma$. Write $c=c_\sigma$, $R=R_\sigma$, $v=v_\sigma$, let $q=f(x_0')$ for a fixed vertex $x'_0$ of $\sigma$, and put $\Theta(x'):=\rr_c(f(x'))-\rr_c(g_\sigma.o)$ for $x'\in\partial\sigma$. Define
\[
f(x',t):=S_{f(x'),c}(tRv)\qquad(0\le t\le1).
\]
For $1\le t\le2$ let $f(x',t)$ be the point with parameter $t-1$ on the geodesic from $S_{f(x'),c}(tRv)$ to $S_{q,c}(tRv+\Theta(x')-\Theta(x_0'))$. On the point of the cone with parameter $s\in[0,1]$ over $x'$, with $s=1$ at the apex, let
\[
f(x',s):=S_{q,c}\bigl((1-s)\Theta(x')+(2+s)Rv-\Theta(x_0')\bigr).
\]
By induction $\diam f(\partial\sigma)\le CR$. So if $C_3$ is large, all vectors here lie in $\fa^+$, and by Lemma~\ref{lem:facts}(2) the two end points of this geodesic have distance at most $C$. Hence $f$ is $L$-Lipschitz for a constant $L=C\mathsf K$. As $d(g_\sigma.o,x_\sigma)\le1$ and $\rr_c$ is $1$-Lipschitz, we may replace $g_\sigma.o$ by $x_\sigma$ in the following formula. Everywhere on $\sigma$ we have up to a bounded error
\begin{equation}\label{eq:lincoord}
\rr_c(f(x))-\rr_c(x_\sigma)=\Theta(x')+tRv\quad\text{or}\quad(1-s)\Theta(x')+(2+s)Rv .
\end{equation}
The map is equivariant: if all $g_\sigma$ are replaced by $\vartheta g_\sigma$ with one $\vartheta\in G$, then $f$ is replaced by $\vartheta f$.

\begin{lemma}\label{lem:pieces}
For every $p>0$ there are $c>0$ and $\mathsf N$, and for $\mathsf K$, $r_*$ large a constant $C$, such that the following holds for every $\sigma$ with probability at least $1-p$.
\begin{enumerate}[label=(\arabic*)]
\item $d(f(x),x_\sigma)\ge cR_\sigma$ for all $x\in\sigma$.
\item $\sigma$ is the union of at most $\mathsf N$ sets $P_a$, and for each $a$ there are an apartment $F_a$ and an affine map $\ell_a$ from the affine hull of $\sigma$ to $F_a$ with $d(f(x),\ell_a(x))\le C$ for $x\in P_a$ and $|\ell_a(x)-\ell_a(y)|\ge c\,|x-y|$.
\end{enumerate}
In particular $|x-y|\le C(d(f(x),f(y))+1)$ for $x,y\in P_a$. The number $c$ in \textup{(1)} does not depend on $\mathsf K$, and $C$ does not depend on $r_*$.
\end{lemma}
\begin{proof}
For vertices this is clear. Let $n=\dim\sigma\ge1$. By induction, with a smaller $p$, we may suppose that (1) and (2) hold for the proper faces.

\emph{Two conditions.} Let $\tau\subset\sigma$ be a facet and $P_a\subseteq\tau$, $F_a$, $\ell_a$ as in (2). Let $b\in\Ch(\partial F_a)$ be opposite to $c=c_\sigma$, and let $P_{a,b}$ be the set of all $x'\in P_a$ for which $\ell_a(x')$ has distance at most $C$ from $F(c,b)$. By Lemma~\ref{lem:facts}(3) these sets cover $P_a$. Both $F_a$ and $F(c,b)$ have $b$ in their boundary. Let $\iota\colon F_a\to F(c,b)$ be the isometry with $\rr_b\circ\iota=\rr_b$. If $y\in F_a$ has distance at most $C$ from $y'\in F(c,b)$, then $d(\iota(y),y')=|\rr_b(y)-\rr_b(y')|\le C$. So
\begin{equation}\label{eq:newaff}
d(f(x'),\ell'(x'))\le C\quad\text{for }x'\in P_{a,b},\qquad\ell':=\iota\circ\ell_a .
\end{equation}
Let $\mathsf E_{a,b}$ be the image of the affine hull of $\tau$ under $\rr_c\circ\ell'-\rr_c(x_\sigma)$, an affine subspace of $\fa$ of dimension $n-1$. Its linear span has dimension at most $n\le i\le k-1$. This is the only place in this proof where $i\le k-1$ is needed, apart from the use of the descent. We require, with small numbers $c',\eta_0>0$,
\begin{enumerate}[label=(\roman*)]
\item $|\Theta(x')|\ge c'R$ for all $x'\in\partial\sigma$,
\item $v$ has distance at least $\eta_0$ from the linear spans of all $\mathsf E_{a,b}$.
\end{enumerate}
The chamber $c_\sigma$ is independent of $f|_{\partial\sigma}$, and $d(f(x'),x_\sigma)\ge cR-Cr_\sigma\ge\frac c2R$ by (1) for the faces, if $\mathsf K$ is large. By Lemma~\ref{lem:generic}, applied to the at most $Cr_\sigma^{k}$ points of a net in $\partial\sigma$, (i) fails at most with probability $Cr_\sigma^ke^{-c''R}$. As $v_\sigma$ is independent of everything else and the number of proper subspaces in (ii) is at most $C\mathsf N$, (ii) fails at most with probability $C\mathsf N\eta_0$. Choose $\eta_0$ small and then $r_*$ large.

\emph{Proof of} (1). $\rr_c$ is $1$-Lipschitz, so we have to bound \eqref{eq:lincoord} from below. On $P_{a,b}$ the vector $\Theta(x')$ has distance at most $C$ from $\mathsf E_{a,b}$. So by (ii) $|\Theta(x')+tRv|\ge t\eta_0R-C$, and the second vector in \eqref{eq:lincoord} has length at least $2\eta_0R-C$. For small $t$ we use $|\Theta(x')+tRv|\ge c'R-CtR$.

\emph{Proof of} (2). \emph{Collar.} By Lemma~\ref{lem:facts}(1) and \eqref{eq:newaff} $f(x',t)$ has bounded distance from $S_{\ell'(x'),c}(tRv)$ for $x'\in P_{a,b}$. This point lies in $F(c,b)$ and has the $\rr_c$-coordinate $\rr_c(\ell'(x'))+tRv$. So it is an affine function of $(x',t)$. By (ii) $v$ has distance at least $\eta_0$ from the space of directions of $\mathsf E_{a,b}$, so this affine function is injective with a lower bound as required. \emph{Cone.} Let $F$ be an apartment that contains the sector $S_{q,c}(\fa^+)$. By \eqref{eq:lincoord} $f$ has on the cone over $P_{a,b}$ bounded distance from the map to $F$ whose $\rr_c$-coordinate is, up to a constant, $(1-s)\mathsf e(x')+(2+s)Rv$, where $\mathsf e$ is an affine map onto $\mathsf E_{a,b}$. This is the affine map on the cone over $\tau$ with $x'\mapsto\mathsf e(x')+2Rv$ that sends the apex to $3Rv$. The distance of $3Rv$ from $\mathsf E_{a,b}+2Rv$ is at least $\eta_0R$. So it is injective with a lower bound, too. Finally the homeomorphism of $\sigma$ with collar and cone is affine on boundedly many pieces.
\end{proof}

\begin{lemma}\label{lem:transfer}
Let $\mathsf K$ be large. Let $\sigma\in\TT$, $x\in\sigma$, $j\ge0$ with $\rho_j\le r_\sigma^{1/4}$. The probability that \textup{(1)} of Lemma~\textup{\ref{lem:pieces}} holds for $\sigma$ and $B_j(f,\mathsf A)\cap B(x,1)\ne\emptyset$ is at most $C\rho_j^{-\mathsf P}+Ce^{-r_\sigma}$. The probability that \textup{(1)} holds and $h(f(x))>s$ is at most $Ce^{-\eta_1s}+Ce^{-r_\sigma}$ for $s\ge0$.
\end{lemma}
\begin{proof}
Write $r,\hat g$ for $r_\sigma$ and $(\hat g_\sigma,1)\in G^+$. Let $\psi\ge0$ be a smooth function on $G^+$ with integral $1$ and support in the ball of radius $e^{-C_2r}$ around $1$, invariant under some $U_m$ with $m\le Cr$, and with derivatives of order at most $l$ bounded by $e^{Cr}$. If $u$ lies in this ball and $\vartheta:=\hat gu\hat g^{-1}$, then $\vartheta_S$ moves the points $x_\tau$ for all $\tau$ near $\sigma$ by at most $1$, if $C_2$ is large. So $\vartheta_S^{-1}\hat g_\tau V\subseteq\hat g_\tau V_2$ with $V_2:=\{g:d(o,g.o)\le2\}$. The event in question depends only on the data for boundedly many simplices $\tau$ near $\sigma$. As the Haar measure is invariant, its probability is at most
\[
C\,\E_2\int\psi(u)\,1\bigl[\text{the event holds for }\vartheta_Sf\bigr]\,du ,
\]
where $\E_2$ is the mean for $V_2$ in place of $V$. Now fix the data. If (1) holds for $\vartheta_Sf$ with one $u$, then $d(f(x),x_\sigma)\ge cR_\sigma-1$. Let $g_x\in G$ with $d(g_x.o,f(x))\le C$, and $\varphi:=g_x^{-1}f$. The heights of $\vartheta_Sf$ and of $\vartheta f$ in the sense of \S\ref{ss:linbad} differ by at most $\frac14$. So if the first event holds, then $\hat gu\hat g^{-1}g_x\in E_j(\varphi,x,\mathsf A-\frac14)$. Put $F_1(\Gm g'):=\sum_{\gamma\in\Gm}\psi(\hat g^{-1}\gamma g')$. As $h(x_\sigma)\le T+C$, the number of non-zero terms is bounded by Lemma~\ref{lem:count}. So $F_1$ has integral $1$ and $\|F_1\|_{(l)}\le e^{Cr}$. With $F_2$ from the proof of Lemma~\ref{lem:recursion} for $H=\mathsf A-\frac14$, $\delta=\frac14$ the inner integral is at most $\int F_1(g')F_2(g'\hat g^{-1}g_x)\,dg'$. By Proposition~\ref{prop:decay} and Lemma~\ref{lem:recursion} this is at most
\[
\rho_j^{-\mathsf P}+C\exp\bigl(Cr+C\rho_j-\eta_3cR_\sigma\bigr),
\]
and the exponent is at most $-r$ for large $\mathsf K$, as $R_\sigma=\mathsf Kr$ and $\rho_j\le r^{1/4}$. (Here $C$ and $c$ do not depend on $\mathsf K$, except for the factor in front of $\rho_j$.) For the second event use in the same way a smoothed indicator function of $\{g:h(g.o^+)>s-C\}$ and Proposition~\ref{prop:red}(4).
\end{proof}

\emph{Fixing the data.} For $\sigma\in\TT$ let $j(\sigma)$ be the largest $j$ with $\rho_j\le r_\sigma^{1/4}$. Then $\rho_{j(\sigma)}>r_\sigma^{1/6}$. By Lemma~\ref{lem:transfer}, applied to a net in $\sigma$, we have
\begin{equation}\label{eq:G2}
B_{j(\sigma)}(f,\mathsf A)\cap\sigma=\emptyset
\end{equation}
except with probability $Cr_\sigma^{k}(r_\sigma^{-\mathsf P/6}+e^{-r_\sigma})\le Cr_*^{-k/3}$, if (1) holds for $\sigma$. The event that (1), (2) or \eqref{eq:G2} fails for $\sigma$ depends only on the data for simplices in a combinatorially bounded neighborhood. By the Lov\'asz local lemma \cite{EL75} there is a choice of the data such that \textup{(1)}, \textup{(2)} and \eqref{eq:G2} hold for all $\sigma\in\TT$. In the same way one can obtain
\begin{equation}\label{eq:Glog}
h\circ f\le C\log r_\sigma\quad\text{on }\sigma
\end{equation}
in place of \eqref{eq:G2}, with the second part of Lemma~\ref{lem:transfer} for $s=C\log r_\sigma$. First we use \eqref{eq:Glog}.

\begin{proposition}\label{prop:polylog}
For every $T\ge1$ there are $T'$, $C$ and $E\ge1$ such that for $1\le i\le k-1$ and $M>0$ every $M$-Lipschitz map $\partial I^i\to X_T$ extends to a map $I^i\to X_{T'}$ with Lipschitz constant at most $M\,\theta(M)$, where $\theta(M):=C(1+\log^+M)^E$.
\end{proposition}
\begin{proof}
Rescale as above, and let $f$ satisfy \eqref{eq:Glog}. Triangulate $Q_0$ by simplices whose diameter near $x$ is $\approx\log(r_*+d(x,\partial Q_0))$. Send each vertex $w$ to a point of $X_1$ nearest to $f(w)$. By Proposition~\ref{prop:red}(2) and \eqref{eq:Glog} adjacent vertices have images at distance at most $C\log(r_*+d(w,\partial Q_0))$. Extend over the simplices of dimension $1,\dots,i$ by Theorem~\ref{thm:extend}, one dimension after the other. The bounds for $h$ depend only on $i$, and the Lipschitz constant is at most $C(1+\log M)^E$. On $\partial Q_0$ the new map has bounded distance from $x\mapsto\alpha(\bar x)$, where $\bar x$ is the radial projection of $x$ to $\partial Q$. Fill $Q\smallsetminus Q_0$ with the geodesic homotopy.
\end{proof}

\subsection{Stretching the cube}\label{ss:linstretch}
From now on let $f$ satisfy \eqref{eq:G2}, and write $B_j:=B_j(f,\mathsf A)$. The constants $C$ may depend on $\mathsf K$ and $T$, hence on $L$ and $\mathsf N$, but not on $\mathsf A$ and $r_*$, and not on the constant $C_5$ below. We assume that $\rho_0$ is large compared to all of them. If $x\in B_j\cap\sigma$, then $j<j(\sigma)$ by \eqref{eq:G2}, and $\rho_{j+1}\le r_\sigma^{1/4}$.

\emph{Clusters.} Let $w\in B_j\smallsetminus B_{j+1}$. For all $w'\in B_j$ with $|w-w'|\le\rho_{j+1}$ we have $d(f(w),f(w'))<\rho_j^{9/8}$. The ball $B(w,\rho_{j+1})$ meets boundedly many simplices. So by Lemma~\ref{lem:pieces} these $w'$ lie in at most $\mathsf N'$ sets of diameter at most $S_0:=C\rho_j^{9/8}$, where $\mathsf N'$ depends only on $\mathsf N$. Let $S_{l+1}:=S_l^{1+\nu}$, where $\nu>0$ is so small that $S_{\mathsf N'+1}\le\rho_j^{11/8}$. The distances of $w$ from the points of one of the sets lie in an interval of length $S_0$. So there is $l=l(w)\in\{0,\dots,\mathsf N'\}$ such that
\begin{equation}\label{eq:gap}
\text{no }w'\in B_j\text{ satisfies }2S_l<|w-w'|<\tfrac12S_{l+1}.
\end{equation}
For $l=\mathsf N',\dots,0$ choose successively, as long as possible, points $w\in B_j\smallsetminus B_{j+1}$ with $l(w)=l$ that have distance more than $2S_{l(w')}$ from all points $w'$ chosen before. The chosen points $w_\kc$ are the centers of the \emph{clusters $\kc$ of level $j$}. Put
\[
s_\kc:=2S_{l(w_\kc)},\ \ \mu_\kc:=C_5\theta(s_\kc)^i,\ \  N^-_\kc:=4\mu_\kc s_\kc,\ \  N^+_\kc:=S_{l(w_\kc)}^{1+\nu/2},\ \ \varepsilon_\kc:=\frac{\log\mu_\kc}{\log(N^+_\kc/N^-_\kc)} .
\]
There are finitely many clusters, and for large $\rho_0$ the following holds.
\begin{enumerate}[label=(H\arabic*)]
\item\label{H1} Every $w\in B_j\smallsetminus B_{j+1}$ has distance at most $s_\kc$ from $w_\kc$ for a cluster $\kc$ of level $j$.
\item\label{H2} For different clusters of level $j$ we have $|w_\kc-w_{\kc'}|>8\max(N_\kc^+,N^+_{\kc'})$. Indeed, if $\kc$ was chosen first, then the distance is more than $2S_l$ with $l=l(w_\kc)\ge l(w_{\kc'})$, so by \eqref{eq:gap} it is at least $\frac12S_{l+1}$.
\item\label{H3} $N^+_\kc\le\rho_j^{11/8}\le\frac1{100}\rho_{j+1}$, and $\sum\varepsilon_\kc\le1$, if we take one cluster for each level. Indeed, $\log\mu_\kc\le C\log\log s_\kc$ and $\log(N_\kc^+/N_\kc^-)\ge c\log s_\kc$, so $\varepsilon_\kc\le C\log\log\rho_j/\log\rho_j$, and $\log\rho_j=(3/2)^j\log\rho_0$.
\end{enumerate}

\emph{The maps $\phi_j$.} For a cluster $\kc$ let $m_\kc(N):=\mu_\kc^{-1}$ for $N\le N^-_\kc$, $m_\kc(N):=(N/N_\kc^+)^{\varepsilon_\kc}$ for $N_\kc^-\le N\le N_\kc^+$ and $m_\kc(N):=1$ for $N\ge N_\kc^+$. This is a continuous non-decreasing function. Let $\phi_j\colon Q_0\to Q_0$ be the map with
\[
\phi_j(x)=w_\kc+m_\kc(|x-w_\kc|)\,(x-w_\kc)\quad\text{if }|x-w_\kc|\le N^+_\kc\text{ for a cluster }\kc\text{ of level }j,
\]
and $\phi_j(x)=x$ otherwise. It is well defined by \ref{H2}, it has values in $Q_0$, as $Q_0$ is convex, and at $x$ its local Lipschitz constant is at most $(1+\varepsilon_\kc)m_\kc(|x-w_\kc|)$. Let $j_{\max}$ be the highest level that occurs, and for $x\in Q_0$ put
\[
x_{j_{\max}+1}:=x,\qquad x_j:=\phi_j(x_{j+1}),\qquad\phi(x):=x_0 .
\]
For a cluster $\kc$ of level $j$ let $N_\kc(x):=|x_{j+1}-w_\kc|$, $U_\kc:=\{x\in Q_0:N_\kc(x)<N^-_\kc\}$ and $\hat U_\kc:=\{x\in Q_0:N_\kc(x)<2N^-_\kc\}$. By \ref{H3} the steps after level $j$ move $x_j$ altogether by at most $\sum_{j'<j}\frac1{100}\rho_{j'+1}\le\frac1{50}\rho_j$.

\begin{lemma}\label{lem:high}
For $x\notin\bigcup_\kc U_\kc$ we have $h(f(\phi(x)))\le\mathsf A$.
\end{lemma}
\begin{proof}
Otherwise $w:=\phi(x)\in B_0$, and $w\in B_j\smallsetminus B_{j+1}$ for some $j$. Take $\kc$ from \ref{H1}. Then $|x_j-w_\kc|\le s_\kc+\frac1{50}\rho_j<2s_\kc$. If $N_\kc(x)\ge N^+_\kc$, then $|x_j-w_\kc|\ge N^+_\kc$, because $\phi_j$ maps the balls around the other centers to themselves. If $N^-_\kc\le N_\kc(x)\le N^+_\kc$, then $|x_j-w_\kc|=N_\kc(x)m_\kc(N_\kc(x))\ge N^-_\kc/\mu_\kc=4s_\kc$. Both are impossible.
\end{proof}

\begin{lemma}\label{lem:separated}
Let $\mathcal C$ be a connected component of the intersection graph of the sets $U_\kc$ \textup{(}of all levels\textup{)}, and $W:=\bigcup_{\kc\in\mathcal C}U_\kc$. Then $\mathcal C$ has exactly one cluster $\kc$ of highest level, $W\subset\hat U_\kc$, $h\circ f\circ\phi\le\mathsf A$ on the boundary $\partial W$ of $W$ in $Q_0$, and with a number $\bar m\le1$ that depends on $\mathcal C$
\[
|\phi(e)-\phi(e')|\le C\min\bigl(\bar m\mu_\kc^{-1}|e-e'|,\ s_\kc\bigr)\qquad(e,e'\in\partial W).
\]
\end{lemma}
\begin{proof}
\emph{Small clusters do not see large ones.} Let $\kc'$ have level $j'$ and $\kc$ a higher level $j$. On $\hat U_{\kc'}$ the points $x_{j'+1}$ lie in a ball of radius $2N^-_{\kc'}\le\frac1{100}\rho_j$. So the points $x_j$ lie in a set of diameter at most $\frac1{10}\rho_j\le\frac1{10}s_\kc$. Suppose that $N_\kc\le N^+_\kc$ at some point of $\hat U_{\kc'}$. By \ref{H2} no other cluster of level $j$ acts on $\hat U_{\kc'}$, so $|x_j-w_\kc|=N_\kc(x)m_\kc(N_\kc(x))$ on $\hat U_{\kc'}$. If moreover $N_\kc\ge\frac12N^-_\kc$ at some point of $\hat U_{\kc'}$, this number is at least $2s_\kc$ there, so it varies on $\hat U_{\kc'}$ at most by the factor $1.1$. As $m_\kc$ is non-decreasing, $N_\kc$ varies at most by the same factor. So on $\hat U_{\kc'}$ either $N_\kc$ varies at most by the factor $1.1$, or $N_\kc<\frac12N_\kc^-$ everywhere, or $N_\kc>N^+_\kc$ everywhere. In all cases $m_\kc(N_\kc)$ varies at most by the factor $1.1^{\varepsilon_\kc}$.

\emph{Components.} For clusters of the same level the sets $\hat U_\kc$ are disjoint by \ref{H2}. We show by induction on $j$ for the clusters of level at most $j$ that every component has exactly one cluster $\kc$ of highest level and that $N_\kc\le1.1N^-_\kc$ on its union. If we remove from a component the clusters of level $j$, it decomposes into components that lie in some $\hat U_{\kc'}$ of lower level. If one of them meets $U_\kc$ with $\kc$ of level $j$, then $N_\kc\le1.1N^-_\kc$ on it by the first part, so it meets no other $U_{\kc_2}$ of level $j$. The claim follows.

\emph{Boundary.} A point of $\partial W$ lies in no $U_{\kc'}$, since these sets are open and $\kc'$ would belong to $\mathcal C$. So Lemma~\ref{lem:high} gives the height. Let $j$ be the level of $\kc$. For $e,e'\in\partial W$ the points $e_j,e'_j$ have distance at most $1.1N^-_\kc m_\kc(1.1N^-_\kc)\le5s_\kc$ from $w_\kc$, and the later steps move them by at most $\rho_j\le s_\kc$. This gives the second bound. For $x\in\hat U_\kc$ let $m_>(x)$ be the product of the $m_{\kc_1}(N_{\kc_1}(x))$ over the clusters $\kc_1$ of higher level, and $\bar m$ its supremum on $\hat U_\kc$. By the first part and \ref{H3} $m_>\ge c\,\bar m$ on $\hat U_\kc$. By \ref{H3} the product of all factors $1+\varepsilon$ is at most $e$. So on $\hat U_\kc$ the local Lipschitz constant of $x\mapsto x_{j+1}$ is at most $C\bar m$, and that of $\phi$ at most $C\bar m\,m_\kc(2N^-_\kc)\le2C\bar m\mu_\kc^{-1}$. If the segment $[e,e']$ lies in $\hat U_\kc$, the first bound follows. Otherwise $N_\kc$ grows on a part of the segment in $\hat U_\kc$ from $1.1N^-_\kc$ to $2N^-_\kc$. So $|e-e'|\ge cN^-_\kc/\bar m=4c\,\mu_\kc s_\kc/\bar m$, and the first bound follows from the second.
\end{proof}

\subsection{Filling again}\label{ss:linrefill}
\begin{lemma}\label{lem:refill}
There is $C$, and for every $\mathsf A\ge1$ there is $\mathsf A'$, with the following property. Let $W\subset Q_0$ be relatively open with $\partial W\ne\emptyset$, let $D\ge\mathsf A$ and $\ell>0$, and let $g\colon\partial W\to X_{\mathsf A}$ be a map with $d(g(e),g(e'))\le\min(\ell|e-e'|,D)$. Then $g$ extends to a map $\bar g\colon\overline W\to X_{\mathsf A'}$ with $\Lip\bar g\le C\theta(D)^i\ell$. The constant $C$ does not depend on $\mathsf A$.
\end{lemma}
\begin{proof}
Triangulate $W$ by simplices of uniform shape whose diameter is $\approx c\,d(\cdot,\partial W)$ with a small $c$. For a vertex $w$ let $e(w)\in\partial W$ be a nearest point. If $\ell\,d(w,\partial W)\le\mathsf A$, let $\bar g(w):=g(e(w))$. Otherwise let $\bar g(w)$ be a point of $X_1$ at distance at most $C\mathsf A$ from $g(e(w))$. The images of the vertices of a simplex of diameter $\delta$ have distance at most $C\min(\ell\delta,D)$.

Fill the simplices whose vertices are all of the second kind by Proposition~\ref{prop:polylog}, in the order of their dimension. The heights then depend only on $i$, and every dimension costs a factor $C\theta(\cdot)$, evaluated at a number at most $CD\,\theta(D)^i$, which is at most $C\theta(D)$. For the other simplices $\ell\delta\le C\mathsf A$. Fill them by geodesic cones, in the order of their dimension. Their faces may be filled already, with images of diameter at most $C\theta(C\mathsf A)^i\mathsf A$. So the heights stay below a number $\mathsf A'$ that depends only on $\mathsf A$, and the Lipschitz constant grows only by factors $C$. On a simplex of diameter $\delta$ the map $\bar g$ has distance at most $C\theta(D)^i\ell\delta$ from $g(e(w))$. So $\bar g$ is continuous on $\overline W$ and has the required Lipschitz constant.
\end{proof}

\begin{proof}[Proof of Theorem~\ref{thm:lin}]
The constants are chosen in this order: first $p$, $\eta_0$, $C_3$, $\mathsf N$, then $\mathsf K$, $L$, $\nu$ and $\theta$, then $C_5$, then $\mathsf A$, and with it $\rho_0$, and finally $r_*$. For every component $W$ in Lemma~\ref{lem:separated} replace $f\circ\phi$ on $W$ by the extension $\bar g$ of Lemma~\ref{lem:refill} for $g=f\circ\phi|_{\partial W}$, $D=Cs_\kc$ and $\ell=C\bar m\mu_\kc^{-1}$. We have $D\ge\mathsf A$, because $s_\kc\ge\rho_0$ and $\rho_0$ grows exponentially in $\mathsf A$. And $\partial W\ne\emptyset$, because $W\subset\hat U_\kc$ has diameter at most $r_\sigma^{1/3}$ for a simplex $\sigma$ that contains $w_\kc$, while $Q_0\supseteq\sigma$. The Lipschitz constant of $\bar g$ is at most
\[
C\,\theta(Cs_\kc)^i\,\mu_\kc^{-1}\le C'\,\theta(s_\kc)^i\,\mu_\kc^{-1}=C'/C_5\le1,
\]
if $C_5$ is large. Outside the sets $W$ the map $f\circ\phi$ is $CL$-Lipschitz, since $\phi$ is $e$-Lipschitz, and its height is at most $\mathsf A$ by Lemma~\ref{lem:high}. The sets $W$ are disjoint. So we get a $C$-Lipschitz map $f'\colon Q_0\to X_{\mathsf A'}$.

For $x\in\partial Q_0$ let $\bar x$ be the radial projection to $\partial Q$. Then $d(f'(x),\alpha(\bar x))$ is bounded by a number that depends only on $\mathsf A$ and $r_*$. This is clear for $f(x)$. All clusters that act near $x$ have $N^+_\kc\le Cr_*^{1/4}$, so $|\phi(x)-x|$ is bounded, and so are the numbers $D$ for the sets $W$ near $x$. So the geodesic homotopy between $\alpha(\bar x)$ and $f'(x)$ on $Q\smallsetminus Q_0$ has a Lipschitz constant and a height that are bounded by a number that depends only on $T$, $\mathsf A$ and $r_*$. This completes the extension.
\end{proof}

\begin{proof}[Proof of part \textup{(a)} of the Main Theorem]
For $k=1$ there is nothing to prove, and for $k\ge2$ this is Theorem~\ref{thm:lin}.
\end{proof}

\emph{A question of Leuzinger and Young.} Let $S=V_\infty$ and $k\ge3$. Leuzinger and Young consider a $\Gm$-invariant submanifold with corners $X_0\subset X$ with compact quotient and a retraction $\rho\colon X\to X_0$ whose Lipschitz constant is bounded on every neighborhood of $X_0$ of finite radius \cite[Theorem~2.5]{LY}. They call it an open question whether $X_0$ is Lipschitz $1$-connected \cite[remark before \S8.1]{LY}, that is, whether every $L$-Lipschitz map from the circle to $X_0$ extends to a $CL$-Lipschitz map of the disc to $X_0$. By Theorem~\ref{thm:lin} the answer is yes, and the same holds for spheres of every dimension $d\le k-2$. Indeed, $X_0$ lies in some $X_T$. Extend the given map to a $CL$-Lipschitz map of the ball into $X_{T'}$. By Proposition~\ref{prop:orbits} $X_{T'}$ has bounded distance from $X_0$, so $\rho$ has a bounded Lipschitz constant there. Compose the extension with $\rho$.
\section{Linear fillings}\label{sec:linear}

In this section we prove part~(b) of the Main Theorem: the image of a Lipschitz map of a finite complex can be moved into a sublevel set $X_{T'}$ such that the part in $X_T$ stays fixed and volumes grow at most by a constant factor. We use Theorem~\ref{thm:lin}. We do not deform chains, but compose the given map with a map $\Phi$ that is defined on its image and is the identity on $X_T$. This is possible because the parameter of the homotopies can be made to depend on the distance to $X_T$, on a strip of fixed width where all tracks are short. So no boundary terms occur, the topological type of a filling is kept, and the statements about chains, cubes and balls all follow from one theorem.

\Needspace{8\baselineskip}
\subsection{The result}\label{ss:linres}

\begin{definition}\label{def:datum}
Let $d\ge1$. A \emph{filling datum of rank $d$} consists of a \textup{CAT(0)} space $X$ of finite Assouad--Nagata dimension and non-empty closed subsets $Z_T\subseteq X$, $T\ge1$, increasing in $T$, such that for every $T$ there are $T'\ge T$ and constants $C\ge1$ and $\varepsilon_1>0$ with the following properties.
\begin{enumerate}[label=(D\arabic*)]
\item\label{D2} There is a Lipschitz map $\rho\colon N_{\varepsilon_1}(Z_T)\to Z_{T'}$ that is the identity on $Z_T$.
\item\label{D3} For $1\le i\le d$ and $M>0$ every $M$-Lipschitz map $\partial I^i\to Z_T$ extends to a map $I^i\to Z_{T'}$ with Lipschitz constant at most $CM$.
\end{enumerate}
\end{definition}

A metric space has \emph{Assouad--Nagata dimension} at most $n$ if there is $C$ such that for every $s>0$ it has a cover by sets of diameter at most $Cs$ for which every set of diameter at most $s$ meets at most $n+1$ members \cite{LS05}. We use this condition only through (QC) in \S\ref{ss:chains}. That the diameters are bounded linearly in $s$ is important, because the scale $a+d(\cdot,Z_T)$ with a fixed $a>0$, with which we shall apply (QC), is unbounded: a simplex of size $s$ must correspond to points of $X$ at distance $\lesssim s$, so that the maps $\Sigma_w\to X$ constructed below are Lipschitz with a uniform constant. We need the dimension to be finite, because these maps are extended over one dimension after the other with a loss in each, and because the constant in Lemma~\ref{lem:skel} depends on the dimension of the nerve.

\begin{example}\label{ex:data}
Let $X$ be as in Section~\ref{sec:setting} and $k\ge2$. The sublevel sets $Z_T:=X_T$ form a filling datum of rank $k-1$. Indeed, in \ref{D2} we take $\varepsilon_1=1$, $T'=T+\kappa$ and the inclusion for $\rho$. \ref{D3} is Theorem~\ref{thm:lin}. In Appendix~\ref{sec:thick} we shall see a second filling datum, in which all $Z_T$ are equal to one set $Z$.
\end{example}

For a Lipschitz map $f$ from a finite simplicial complex $P$ of dimension at most $n$ to a metric space let $\vol_nf$ be its $n$-dimensional volume, that is, the integral of the Jacobian over the $n$-simplices of $P$. So volume is counted with multiplicity, and lower-dimensional simplices do not contribute. Let $\Hm^n$ be the $n$-dimensional Hausdorff measure, normalized such that it agrees with the volume on euclidean spaces. Then $\Hm^n(f(P))\lesssim\vol_nf$.

\begin{theorem}[Linear fillings]\label{thm:maps}
Let $(X,(Z_T))$ be a filling datum of rank $d$ and $T\ge1$. There are $T'\ge T$ and $C$ such that the following hold for $1\le n\le d$.
\begin{enumerate}[label=(\arabic*)]
\item For every compact set $E\subset X$ with $\Hm^n(E)<\infty$ there is a Lipschitz map $\Phi\colon E\to Z_{T'}$ that is the identity on $E\cap Z_T$ and satisfies $\Hm^n(\Phi(E))\le C\,\Hm^n(E)$.
\item If $E=f(P)$ for a Lipschitz map $f$ of a finite simplicial complex $P$ of dimension at most $n$, then $\Phi$ can be chosen such that also $\vol_n(\Phi\circ f)\le C\vol_nf$.
\end{enumerate}
\end{theorem}

The map $f':=\Phi\circ f$ agrees with $f$ on every subset $A\subseteq P$ with $f(A)\subseteq Z_T$. If $P$ is a ball and $A$ its boundary sphere, this is the statement about spheres and balls. More generally, $P$ may be a compact triangulated manifold with boundary $A$. Then $f'$ is a filling of the same topological type.

\begin{corollary}\label{cor:chains}
Let $(X,(Z_T))$ be a filling datum of rank $d$ and $T\ge1$. There are $T'\ge T$ and $C$ such that the following hold.
\begin{enumerate}[label=(\arabic*)]
\item For $0\le m\le d-1$ every Lipschitz $m$-cycle $\alpha$ in $Z_T$ satisfies $\FV_{Z_{T'}}(\alpha)\le C\,\FV_X(\alpha)$.
\item For $1\le i\le d$ and $M>0$ every $M$-Lipschitz map $\partial I^i\to Z_T$ extends to a $CM$-Lipschitz map $I^i\to Z_{T'}$. In particular its volume is at most $(CM)^i$.
\end{enumerate}
\end{corollary}
\begin{proof}
(1) Let $\beta=\sum_in_i\sigma_i$ be a filling of $\alpha$ in $X$. Let $P$ be the disjoint union of $|n_i|$ copies of the standard simplex for every $i$, and let $f\colon P\to X$ be given by the $\sigma_i$. Then $\vol_{m+1}f=\mass\beta$. Let $\Phi$ be the map of Theorem~\ref{thm:maps}(2) with $n=m+1$. The image of $\alpha$ lies in $f(P)\cap Z_T$, where $\Phi$ is the identity. So $\Phi_\#\beta$ is a chain in $Z_{T'}$ with boundary $\Phi_\#\alpha=\alpha$ and mass at most $C\mass\beta$.

(2) This is \ref{D3}.
\end{proof}

\subsection{Two lemmas on volumes}
The first lemma replaces the deformation (FF) of chains.

\begin{lemma}[Pushing into a skeleton]\label{lem:skel}
Let $\Sigma$ be a finite-dimensional simplicial complex with simplices of uniform shape and with sizes $s(\delta)$ that are comparable for adjacent simplices. Let $Y\subset\Sigma$ be compact with $\Hm^n(Y)<\infty$, and let $\nu_1,\nu_2$ be finite Borel measures on $Y$. There are a homotopy $p_\lambda\colon Y\to\Sigma$, $\lambda\in[0,1]$, from the inclusion $p_0$ to a map $p_1$ into the $n$-skeleton $\Sigma^{(n)}$ and a bounded Borel function $\Theta\ge1$ on $Y$ with the following properties.
\begin{enumerate}[label=(\arabic*)]
\item $p_\lambda(x)$ lies in the closed carrier of $x$, and $p_\lambda(x)=x$ for $x\in\Sigma^{(n)}$.
\item Every $x\in Y$ has a neighborhood $W$ in $Y$ such that $p_\lambda|_W$ is Lipschitz with constant at most $C\inf_W\Theta$ for every $\lambda$. The path $\lambda\mapsto p_\lambda(x)$ has Lipschitz constant at most $Cs$, where $s$ is the size of the carrier of $x$.
\item If $\omega$ is a positive Borel function on $\Sigma$ whose values on adjacent simplices are comparable, then $\int_Y\omega\,\Theta^n\,d\nu_i\le C\int_Y\omega\,d\nu_i$ for $i=1,2$.
\end{enumerate}
The constant $C$ depends only on $\dim\Sigma$, the shapes and the constants of comparison.
\end{lemma}
\begin{proof}
We push $Y$ out of the open simplices of dimension $j=\dim\Sigma,\dots,n+1$, one dimension at a time. Suppose that $Y\subseteq\Sigma^{(j)}$ with $j>n$. In every $j$-simplex $\delta$, of size $s$, we choose a point $p$ in the middle half $\delta'$, that is, in the image of $\delta$ under the homothety with factor $\frac12$ at its barycenter. Then we apply the radial projection from $p$ to $\partial\delta$ and join it to the identity by the straight homotopy in $\delta$. Near $x\in\delta$ both have Lipschitz constant at most $C\theta(x)$ with $\theta(x):=s/|x-p|$. On $\Sigma^{(j-1)}$ nothing is moved, and we put $\theta:=1$ there. As $\theta\ge c$, and $\theta\le C$ near $\partial\delta$, this only changes constants.

\emph{Choice of $p$.} Put $I_i(p):=\int_{\operatorname{int}\delta}(s/|x-p|)^n\,d\nu_i(x)$. By Fubini's theorem the mean of $I_i(p)$ over $p\in\delta'$ is the integral over $x$ of the means of $(s/|x-p|)^n$, and these are at most a constant $C$ for every $x$, because $n<j$. By Markov's inequality $I_i(p)>4C\nu_i(\operatorname{int}\delta)$ holds at most on a quarter of $\delta'$. So on at least half of $\delta'$ we have $I_i(p)\le4C\nu_i(\operatorname{int}\delta)$ for $i=1$ and $i=2$. As $\Hm^n(Y)<\infty$, the set $Y\cap\delta$ has measure $0$ in $\delta$, and we can choose such a point $p\notin Y$.

\emph{$\theta$ is bounded on $Y$.} Points in the middle three quarters of different $j$-simplices have distance at least $cs$, and $s$ is bounded below on the compact set $Y$. So $Y$ meets the middle three quarters of only finitely many $\delta$. In these $|x-p|$ is bounded below on $Y$ by a positive number, and in all others $|x-p|\ge cs$.

\emph{Iteration.} The new set is a Lipschitz image of $Y$, so it is compact and has finite measure $\Hm^n$. Replace $\nu_i$ by the image of $\theta^n\nu_i$, whose mass in the closed simplex $\delta$ is controlled by the choice of $p$, and continue with $j-1$. Let $\Theta$ be a constant times the product of the factors $\theta$ along the way. Only points in open simplices of dimension $j>n$ are moved, and every point stays in its closed carrier, where $\omega$ and the sizes are comparable. This gives (1)--(3).
\end{proof}

\begin{lemma}\label{lem:mass}
Let $E$ be a compact metric space, $\varphi$ a continuous map from $E$ to a metric space and $\Theta\colon E\to(0,\infty)$ a Borel function such that every point of $E$ has a neighborhood $W$ on which $\varphi$ is Lipschitz with constant at most $\inf_W\Theta$. Then $\Hm^n(\varphi(E))\le\int_E\Theta^n\,d\Hm^n$. If $E=f(P)$ as in Theorem~\ref{thm:maps}\textup{(2)} and $\nu$ is the image under $f$ of the volume measure of $f$ on $P$, then $\vol_n(\varphi\circ f)\le\int_E\Theta^n\,d\nu$.
\end{lemma}
\begin{proof}
For the first claim divide $E$ into finitely many Borel sets that lie in such neighborhoods, and add up the estimates for them. For the second claim let $f$ have the metric differential $q_x$ at $x$, a seminorm that exists for almost all $x$ \cite{Kir94}. The metric differential of $\varphi\circ f$ at $x$ is at most $\Theta(f(x))\,q_x$, so its Jacobian is at most $\Theta(f(x))^n$ times that of $f$.
\end{proof}

\subsection{The proof}

\begin{proof}[Proof of Theorem~\ref{thm:maps}]
Let $\nu_1$ be the restriction of $\Hm^n$ to $E$. In (2) let $\nu_2$ be the image under $f$ of the volume measure of $f$, and in (1) put $\nu_2:=0$. Put $u:=d(\cdot,Z_T)$, and for a number $a\in(0,1)$ that is fixed below
\[
\lambda(y):=\min\bigl(2,\max(0,\tfrac{u(y)}a-1)\bigr).
\]

\emph{The map $\mathsf q$.} Put $T_0:=T$ and let $T_j$ be a number $T'$ that \ref{D3} gives for $T_{j-1}$, $j=1,\dots,d$. Let $\rho\colon N_{\varepsilon_1}(Z_{T_d})\to Z_{T'}$ be the map of \ref{D2} for $T_d$. Apply (QC) to the $1$-Lipschitz function $w:=a+u$, and let $g\colon X\to\Sigma_w$ be the map to the nerve. For a vertex $\iota$ choose $x_\iota\in C_\iota$ and $\mathsf q(\iota)\in Z_T$ with $d(\mathsf q(\iota),x_\iota)\le u(x_\iota)+a\lesssim s(\iota)$. Adjacent vertices have images at distance $\lesssim s(\iota)$. Extend $\mathsf q$ over the simplices of dimension $j=1,\dots,d$ by \ref{D3}, with values in $Z_{T_j}$. As the bound is linear, $\mathsf q$ is $C$-Lipschitz on the $d$-skeleton of $\Sigma_w$, for the metric in which a simplex $\delta$ has diameter $s(\delta)$.

Let $u(z)\le4a$. The simplices in a fixed combinatorial neighborhood of the one that contains $g(z)$ have size $\approx a$, and their images under $\mathsf q$ have distance $\lesssim a$ from $z$, with constants that do not depend on $a$. Extend $\mathsf q$ over the simplices of dimension $>d$ in this neighborhood by geodesic coning in $X$. Now choose $a$ so small that all these images, and the geodesics from $z$ to their points, lie in $N_{\varepsilon_1}(Z_T)$.

\emph{The map $\Phi$.} Let $p_\lambda$ and $\Theta$ be as in Lemma~\ref{lem:skel} for the set $g(E)$ and the measures $g_*\nu_1$, $g_*\nu_2$. For $z\in E$ let $\lambda\mapsto\psi_\lambda(z)$ be the geodesic from $z$ to $\mathsf q(g(z))$, followed by the path $\mathsf q(p_{\lambda-1}(g(z)))$, $1\le\lambda\le2$; here $u(z)\le4a$. For $\lambda=2$ the point $\psi_2(z)=\mathsf q(p_1(g(z)))$ is defined for every $z$, and it lies in $Z_{T_d}$, since $n\le d$. So we can put
\[
\Phi(z):=\rho\bigl(\psi_{\lambda(z)}(z)\bigr)\in Z_{T'} .
\]
For $u(z)\le4a$ the path $\lambda\mapsto\psi_\lambda(z)$ has a bounded Lipschitz constant, and for $u(z)\ge3a$ the parameter $\lambda(z)$ is constant. So $\Phi$ is Lipschitz near $z$ with a constant at most $C\,\Theta(g(z))$, and as $\Theta$ is bounded and $E$ is compact, $\Phi$ is Lipschitz. For $z\in E\cap Z_T$ we have $\Phi(z)=\rho(z)=z$. By Lemma~\ref{lem:mass} $\Hm^n(\Phi(E))$ and $\vol_n(\Phi\circ f)$ are at most $C\int_E\Theta(g(z))^n\,d\nu_i(z)$ for $i=1$ and $i=2$, and by Lemma~\ref{lem:skel}(3) with $\omega=1$ this is at most $C'\nu_i(E)$.
\end{proof}

\begin{proof}[Proof of part \textup{(b)} of the Main Theorem]
For $k=1$ there is nothing to prove. For $k\ge2$ apply Theorem~\ref{thm:maps} to the filling datum of Example~\ref{ex:data}.
\end{proof}

No group occurs in Theorem~\ref{thm:maps}. It holds for every $\textup{CAT(0)}$ space of finite Assouad--Nagata dimension with sets $Z_T$ that satisfy \ref{D2} and \ref{D3}.

\subsection{A second proof of part \textup{(b)}, without the linear bound}\label{ss:second}
This subsection can be skipped. Its purpose is to make part~(b) independent of the longest argument in Section~\ref{sec:random}. We show that the polynomial bound of Theorem~\ref{thm:extend} is enough if the filling is first replaced by a random one, as in \cite{LY}. In $K$-rank one the linear bound has a short proof (Proposition~\ref{prop:rankonelip}), so we assume \eqref{eq:rankass}. We use Proposition~\ref{prop:decay}, the construction of the map $f$ in \S\ref{ss:linmap} and Lemmas~\ref{lem:facts}, \ref{lem:generic}, \ref{lem:temp}, \ref{lem:pieces} and the second part of Lemma~\ref{lem:transfer}, but neither Lemma~\ref{lem:recursion} nor anything from \S\S\ref{ss:linstretch} and~\ref{ss:linrefill}.

\begin{lemma}[Exponential moments]\label{lem:moments}
Let $\Sigma$ be a simplicial complex of dimension at most $k-1$ with simplices $\sigma$ of uniform shape and of diameter $r_\sigma\ge r_*$, where $r_\sigma\le C_0r_{\sigma'}$ if $\sigma\cap\sigma'\ne\emptyset$. For every vertex $\lambda$ let $x_\lambda\in G.o$ be a point with $h(x_\lambda)\le C_0$, such that $d(x_\lambda,x_{\lambda'})\le C_0r_\sigma$ for the vertices $\lambda,\lambda'$ of a simplex $\sigma$. If $r_*$ is large, depending on $C_0$, there are $b,C>0$, depending only on $C_0$, $r_*$ and the shapes, and a random map $f\colon\Sigma\to X$ such that every realization is $C$-Lipschitz on every simplex, $d(f(x),x_\lambda)\le Cr_\sigma$ for $x\in\sigma$ and $\lambda\in\sigma$, and
\[
\E\bigl[e^{b\,h(f(x))}\bigr]\le C\qquad\text{for every }x\in\Sigma .
\]
\end{lemma}
\begin{proof}
Construct $f$ as in \S\ref{ss:linmap}, with $x_\sigma:=x_\lambda$ for a vertex $\lambda\in\sigma$. The construction and the proof of Lemma~\ref{lem:pieces} concern only one simplex and its faces. So it does not matter how many simplices meet in a vertex. But we choose the data $(g_\sigma,v_\sigma)$ one after the other, in the order of $\dim\sigma$, and not uniformly: given the data of the proper faces of $\sigma$, we choose $(g_\sigma,v_\sigma)$ uniformly among those for which the conditions (i) and (ii) in the proof of Lemma~\ref{lem:pieces} hold. (The finitely many choices in that proof can be made measurably.) By induction (1) and (2) of Lemma~\ref{lem:pieces} then hold for \emph{all} $\sigma$ and all realizations, with constants that depend only on $\dim\sigma$. The estimates in that proof hold for every fixed $f|_{\partial\sigma}$ with (1) and (2). So (i) and (ii) have at least the conditional probability $\frac12$, if $\eta_0$ is small and $r_*$ is large. Hence the joint law of the data of $\sigma$ and its faces has a density at most $C$ with respect to the law of independent data in \S\ref{ss:linmap}.

Let $x\in\sigma$. Then $f(x)$ depends only on these data. By the second part of Lemma~\ref{lem:transfer}
\[
\PR[h(f(x))>s]\le C\bigl(e^{-\eta_1s}+e^{-r_\sigma}\bigr)\qquad(s\ge0).
\]
Since $d(f(x),x_\sigma)\le Cr_\sigma$, we always have $h(f(x))\le C_1r_\sigma$. So for $b:=\min(\frac12\eta_1,1/C_1)$
\[
\begin{aligned}\E\bigl[e^{b\,h(f(x))}\bigr]&\le1+\int_0^{C_1r_\sigma}b\,e^{bs}\,\PR[h(f(x))>s]\,ds\\&\le1+C\int_0^\infty e^{(b-\eta_1)s}\,ds+C\,e^{bC_1r_\sigma-r_\sigma}\le C.\end{aligned}\qedhere
\]
\end{proof}

\begin{proof}[Second proof of part \textup{(b)} of the Main Theorem, for $K$-rank at least $2$]
Let $T\ge1$, $1\le n\le k-1$, $f_0\colon P\to X$ the given map and $E:=f_0(P)$. Put $u:=d(\cdot,X_T)$, and let $\nu_1$ be the restriction of $\Hm^n$ to $E$ and $\nu_2$ the image under $f_0$ of the volume measure of $f_0$.

\emph{Step 1: a map whose deep part is thin.} Apply (QC) to $w:=C_2r_*+u$ with a constant $C_2$, and let $g\colon X\to\Sigma_w$ be the map to the nerve. For large $C_2$ all simplices have size at least $r_*$. For every vertex $\iota$ let $x_\iota\in G.o$ be a point of bounded distance from $X_T$ with $d(x_\iota,C_\iota)\lesssim s(\iota)$. Let $f$ be the random map of Lemma~\ref{lem:moments} on the $(k-1)$-skeleton of $\Sigma_w$, extended over the simplices of higher dimension by geodesic coning. It is $C$-Lipschitz on $\Sigma_w$ and satisfies $d(f(g(y)),y)\lesssim w(y)$.

Let $p_\lambda$ and $\Theta$ be as in Lemma~\ref{lem:skel} for the set $g(E)$ and the measures $g_*\nu_1$, $g_*\nu_2$. They do not depend on the random data. For $y\in E$ let $\lambda\mapsto\gamma_\lambda(y)$ be the geodesic from $y$ to $f(g(y))$, $0\le\lambda\le1$, followed by the path $f(p_{\lambda-1}(g(y)))$, $1\le\lambda\le2$, and put
\[
\gamma(y):=\gamma_{\lambda(y)}(y),\qquad\lambda(y):=\min\bigl(2,\max(0,u(y)-1)\bigr).
\]
For $u(y)\le4$ the path $\lambda\mapsto\gamma_\lambda(y)$ has a bounded Lipschitz constant, and for $u(y)\ge3$ the parameter $\lambda(y)$ is constant. So $\gamma$ is Lipschitz near $y$ with a constant at most $\Theta_\gamma(y):=C\,\Theta(g(y))$, in the sense of Lemma~\ref{lem:mass}, and $\gamma(y)=y$ if $y\in X_T$.

If $u(y)\le3$, then $h(\gamma(y))\le C$. If $u(y)\ge3$, then $\gamma(y)=f(p_1(g(y)))$, and $p_1(g(y))$ lies in the $n$-skeleton, where $n\le k-1$. So in both cases the mean of $e^{b\,h(\gamma(y))}$ is at most $C$. The compact set $g(E)$ and its image under $p_1$ meet only countably many open simplices, and on each of them $f$ is continuous and depends on finitely many random variables. So Fubini's theorem applies, and with Lemma~\ref{lem:skel}(3) for $\omega=1$ we get
\[
\E\int_Ee^{b\,h\circ\gamma}\,\Theta_\gamma^n\,d\nu_i\le C\int_E\Theta_\gamma^n\,d\nu_i\le C'\nu_i(E)\qquad(i=1,2).
\]
By Markov's inequality there is a realization for which both integrals are at most $4C'\nu_i(E)$. We fix it. Put $E_1:=\gamma(E)$, and let $\mu_i$ be the image of the measure $\Theta_\gamma^n\nu_i$ under $\gamma$. So
\begin{equation}\label{eq:thindeep}
\int_{E_1}e^{b\,h}\,d\mu_i\le C\,\nu_i(E)\qquad(i=1,2).
\end{equation}

\emph{Step 2: replacing the deep part.} Carry out the proof of Theorem~\ref{thm:maps} for $Z_T=X_T$, the compact set $E_1$ and the measures $\mu_1$, $\mu_2$ in place of $\nu_1$, $\nu_2$, but use Theorem~\ref{thm:extend} in place of \ref{D3}. So the map $\mathsf q$ now has on a simplex of size $s$ a Lipschitz constant at most $C(1+s)^{E'}$, for some $E'$. For $u\le4a$ nothing changes if $a$ is small: then all maps that we extend there are $M$-Lipschitz on the unit cube with $M\le1$, and for these the bound in Theorem~\ref{thm:extend} is linear. We get a map $\Psi\colon E_1\to X_{T'}$ that is the identity on $E_1\cap X_T$ and is Lipschitz near $z$ with a constant at most $C(1+u(z))^{E'}\Theta'(z)$, where by Lemma~\ref{lem:skel}(3), for a function $\omega$ that is comparable to $(1+s(\delta))^{nE'}$ on every simplex $\delta$,
\[
\int_{E_1}(1+u)^{nE'}\,(\Theta')^n\,d\mu_i\le C\int_{E_1}(1+u)^{nE'}\,d\mu_i .
\]
Put $\Phi:=\Psi\circ\gamma$. This is the identity on $E\cap X_T$. At $y$ it has the local Lipschitz constant $C\,\Theta_\gamma(y)\,(1+u(\gamma(y)))^{E'}\,\Theta'(\gamma(y))$. By Lemma~\ref{lem:mass} $\Hm^n(\Phi(E))$ and $\vol_n(\Phi\circ f_0)$ are at most $C$ times the left side for $i=1$ and $i=2$. As $u\le C(1+h)$ by Proposition~\ref{prop:red}(2), the right side is at most $C\int_{E_1}e^{b\,h}\,d\mu_i$, and by \eqref{eq:thindeep} this is at most $C\,\nu_i(E)$.
\end{proof}
\section{Dimension \texorpdfstring{$k$}{k}}\label{sec:dimk}

In this section we prove part~(c) of the Main Theorem. We construct spheres of dimension $k-1$ near the orbit that run around a point deep in a cusp (Proposition~\ref{prop:deepspheres}) and show that they are hard or impossible to fill near the orbit (Theorem~\ref{thm:dimk}). We use the descent, Lemma~\ref{lem:pair}, and in $K$-rank at least $2$ the decay of matrix coefficients.

The principle is that of \cite{BW07} and goes back to the proof of Epstein and Thurston that $\SL_3(\Z)$ is not combable \cite[Chapter~10]{ECH92}: one looks for cycles near the orbit that surround a point deep in a cusp. In \cite{BW07} these cycles are assembled modulo $p$ from pieces of many apartments. Ours are single spheres, obtained from one flat with a deep center.

\subsection{Flats with a deep center}\label{ss:deepflat}
We need flats that enter a cusp deeply and leave it again in all directions. We construct them in two ways, depending on the $K$-rank. The first proposition does not need $k\ge2$. On a ray towards $\xi_\zeta$ the function $\mu(\zeta)$ grows linearly, so $h$ is unbounded on $X$, and it is Lipschitz. Hence for every large $L$ there are points $x\in G.o$ with $|h(x)-L|\le C$.

\begin{proposition}[$K$-rank one]\label{prop:deepflat}
Let the $K$-rank of $\bG$ be one. There is $C$ such that for every large $L$ there are a flat $E\subset X$ of dimension $k$, a point $y_0\in E$ with $h(y_0)\ge L-C$ and a compact convex set $B\subset E$ with
\[
E\cap B(y_0,L/2\kappa)\subseteq B\subseteq B(y_0,CL),\qquad h=0\text{ on }\partial B,\qquad\vol_{k-1}(\partial B)\le CL^{k-1}.
\]
Here $\partial B$ is the boundary of $B$ in $E$.
\end{proposition}
\begin{proof}
Choose $x\in G.o$ with $|h(x)-L|\le C$ and let $\zeta=\zeta^*(x)$. As $U$ is transitive on chambers, there is $g\in G$ with $g.o=x$ such that $\xi_\zeta$ lies in the closed chamber $gz$. Let $E'$ be the apartment spanned by $n_0\zst$ and $\zst$, and put $E:=gE'$. The flat $E'$ is fixed, so $E$ has bounded distance from $x$. Let $y_0\in E$ be a point nearest to $x$.

Let $y\in E$, $y\ne y_0$, and let $\sigma\in\partial E$ be the end point of the ray from $y_0$ through $y$. It lies in a closed chamber $c$ of $\partial E$. By Lemma~\ref{lem:pair} $c=gn\zst$ with $n$ in a fixed compact subset of $N$. The chamber $c$ is opposite $gz$, and $E_{gz,c}=gnE_0$ contains the point $e:=gn.o$, for which $d(e,x)=d(n.o,o)\le C$ and hence $d(e,y_0)\le C$. The antipode of $\sigma$ in $\partial E_{gz,c}$ lies in the closed chamber $gz$, which contains $\xi_\zeta$. So $\cos\dT(\xi_\zeta,\sigma)\le-\varepsilon_0$ by Lemma~\ref{lem:eps}. On $E_{gz,c}$ the function $\mu(\zeta)$ is affine, so along the ray from $e$ to $\sigma$ it has the slope $\kappa\cos\dT(\xi_\zeta,\sigma)\le-\kappa\varepsilon_0$. The rays from $y_0$ and from $e$ to $\sigma$ are asymptotic, so for equal parameters they stay at distance at most $d(y_0,e)\le C$. With constants that do not depend on $\sigma$, because $n$ stays in one compact set, we get
\[
\mu_y(\zeta)\le\mu_e(\zeta)-\kappa\varepsilon_0\,d(y,y_0)+C\le L+C-\kappa\varepsilon_0\,d(y,y_0)\qquad(y\in E).
\]
The function $\mu(\zeta)$ is concave on $E$. So $B:=\{y\in E:\mu_y(\zeta)\ge0\}$ is convex, compact and contained in $B(y_0,CL)$. As $\mu(\zeta)$ is $\kappa$-Lipschitz and $\mu_{y_0}(\zeta)\ge L-C$, it contains $E\cap B(y_0,L/2\kappa)$ for large $L$. On $\partial B$ we have $\mu(\zeta)=0$, hence $h=0$ by Lemma~\ref{lem:disjoint}. The nearest-point projection to $B$ does not increase volumes, so the volume of $\partial B$ is at most that of a round sphere around it.
\end{proof}

\begin{lemma}[$K$-rank at least $2$]\label{lem:randomflat}
Let the $K$-rank of $\bG$ be at least $2$. There are $b,C,C_0>0$ such that for every large $L$ and every $x\in G.o$ with $|h(x)-L|\le C$ there are $x'\in G.o$ with $d(x,x')\le2$ and a flat $E\subset X$ of dimension $k$ through $x'$ such that the sphere $S(x',t)\subset E$ of radius $t:=C_0L$ around $x'$ satisfies $\int_{S(x',t)}e^{b\,h}\le CL^{k-1}$. In particular $h\lesssim\log L$ on $S(x',t)$.
\end{lemma}
\begin{proof}
Let $x=g.o$ with $|h(x)-L|\le C$, let $V_2=\{g'\in G:d(o,g'.o)\le2\}$, and let $g'\in gV_2$ be random with a smooth density $\psi(g^{-1}g')$, where $\psi$ is a fixed function with support in $V_2$. The flat $E:=g'E_0$ contains the point $x':=g'.o$ with $d(x,x')\le2$. Let $e\in E_0$, $t:=d(o,e)$, $s\ge0$, and let $a\in A$ with $d(a.o,e)\le C$. Define $F_1$ on $\Gm\backslash G^+$ by $F_1(\Gm y)=\sum_{\gamma\in\Gm}\psi^+((g,1)^{-1}\gamma y)$, where $\psi^+$ is the product of $\psi$ and a fixed bump function on $G^\flat$ around $1$. By Lemma~\ref{lem:count} its norm is at most $e^{C(L+1)}$. Let $F_2$ be a smooth function between the indicator functions of $\{h(y.o^+)>s-C\}$ and $\{h(y.o^+)>s-2C\}$, with derivatives bounded independently of $s$. Then Proposition~\ref{prop:decay} and Proposition~\ref{prop:red}(4) give
\[
\PR[h(g'e)>s]\le\int F_1(y)F_2(ya)\,dy\le Ce^{-\eta_1s}+Ce^{C(L+1)-\eta_3t-\eta_1s/2}.
\]
So for $t=C_0L$ with a large constant $C_0$ we have $\E[e^{b\,h(g'e)}]\le C$ for $b<\eta_1/2$. Integrate over the sphere $S(o,t)\subset E_0$ and choose $g'$ such that the integral is at most its mean.
\end{proof}

\subsection{Deep spheres}
\begin{figure}[ht]
\centering
\begin{tikzpicture}[scale=1.0]
\begin{scope}[xshift=-4.75cm]
\fill[gray!14] (-2.05,0.32) rectangle (2.05,2.95);
\draw[gray] (-2.05,0.32) -- (2.05,0.32);
\draw (0.000,2.150) -- (-0.950,1.550);\draw (0.000,2.150) -- (0.950,1.550);
\draw (-0.950,1.550) -- (-1.425,0.950);\draw (-0.950,1.550) -- (-0.475,0.950);\draw (0.950,1.550) -- (0.475,0.950);\draw (0.950,1.550) -- (1.425,0.950);
\draw (-1.425,0.950) -- (-1.662,0.320);\draw (-1.425,0.950) -- (-1.188,0.320);\draw (-0.475,0.950) -- (-0.712,0.320);\draw (-0.475,0.950) -- (-0.238,0.320);\draw (0.475,0.950) -- (0.237,0.320);\draw (0.475,0.950) -- (0.712,0.320);\draw (1.425,0.950) -- (1.188,0.320);\draw (1.425,0.950) -- (1.663,0.320);
\draw (-1.662,0.320) -- (-1.781,-0.200);\draw (-1.662,0.320) -- (-1.544,-0.200);\draw (-1.188,0.320) -- (-1.306,-0.200);\draw (-1.188,0.320) -- (-1.069,-0.200);\draw (-0.712,0.320) -- (-0.831,-0.200);\draw (-0.712,0.320) -- (-0.594,-0.200);\draw (-0.238,0.320) -- (-0.356,-0.200);\draw (-0.238,0.320) -- (-0.119,-0.200);\draw (0.237,0.320) -- (0.119,-0.200);\draw (0.237,0.320) -- (0.356,-0.200);\draw (0.712,0.320) -- (0.594,-0.200);\draw (0.712,0.320) -- (0.831,-0.200);\draw (1.188,0.320) -- (1.069,-0.200);\draw (1.188,0.320) -- (1.306,-0.200);\draw (1.663,0.320) -- (1.544,-0.200);\draw (1.663,0.320) -- (1.781,-0.200);
\draw[line width=1.6pt] (0.000,2.150) -- (-0.950,1.550) -- (-0.475,0.950) -- (-0.712,0.320);
\draw[line width=1.6pt] (0.000,2.150) -- (0.950,1.550) -- (0.475,0.950) -- (0.712,0.320);
\draw[-{Latex[length=2mm]}] (0,2.15) -- (0,2.9) node[right=1pt,yshift=-3pt] {\footnotesize $\xi_\zeta$};
\fill (0,2.15) circle (2pt) node[right=3pt] {\footnotesize $x$};
\fill (-0.712,0.320) circle (2pt);\fill (0.712,0.320) circle (2pt);
\node[fill=white,inner sep=1pt] at (0,-0.62) {\footnotesize $a_L$}; \draw[very thin] (-0.25,-0.55) -- (-0.712,0.24); \draw[very thin] (0.25,-0.55) -- (0.712,0.24);
\node at (-1.25,1.95) {\footnotesize $E$}; \draw[very thin] (-1.12,1.95) -- (-0.62,1.87);
\node at (0,-1.1) {\footnotesize tree, $k=1$};
\end{scope}
\begin{scope}[xshift=0.25cm]
\fill[gray!14] (-2.35,0.32) rectangle (2.35,2.95);
\draw[gray] (-2.35,0.32) -- (2.35,0.32);
\draw (-2.35,-0.45) -- (2.35,-0.45);
\draw[fill=gray!35] (0,1.871) circle (0.739);
\draw[line width=1.6pt] (2.061,0.320) arc (20.49:159.51:2.20);
\draw (2.061,0.320) arc (20.49:0:2.20); \draw (-2.061,0.320) arc (159.51:180:2.20);
\draw[line width=1.2pt,densely dashed] (-2.061,0.320) -- (2.061,0.320);
\fill (0,1.750) circle (2pt) node[below=2pt] {\footnotesize $x$}; \fill (2.061,0.320) circle (2pt); \fill (-2.061,0.320) circle (2pt);
\node at (0,2.28) {\footnotesize $B(x,\varrho)$};
\node at (-1.95,1.35) {\footnotesize $E$};
\node at (0,0.55) {\footnotesize length $\approx e^{cL}$};
\node at (0,-0.05) {\footnotesize $a_L$}; \draw[very thin] (-0.25,-0.02) -- (-1.961,0.270); \draw[very thin] (0.25,-0.02) -- (1.961,0.270);
\node at (0,-1.1) {\footnotesize hyperbolic plane, $k=1$};
\end{scope}
\begin{scope}[xshift=5.05cm]
\draw[fill=gray!8] (-2.0,-0.45) -- (1.45,-0.45) -- (2.05,1.05) -- (-1.4,1.05) -- cycle;
\node at (1.72,0.83) {\footnotesize $E$};
\fill[gray!30] (0,0.3) circle (0.36);
\draw (0,0.3) circle (0.36);
\fill (0,0.3) circle (1.6pt) node[right=-1pt] {\footnotesize $x$};
\fill[gray!60,opacity=.25] (-1.35,0.3) .. controls (-1.35,2.75) and (1.35,2.75) .. (1.35,0.3) arc (0:-180:1.35 and 0.48);
\draw[densely dashed] (-1.35,0.3) .. controls (-1.35,2.75) and (1.35,2.75) .. (1.35,0.3);
\draw[line width=1.6pt] (0,0.3) ellipse (1.35 and 0.48);
\node at (1.2,-0.24) {\footnotesize $a_L$};
\node at (0,2.5) {\footnotesize filling near the orbit};
\node at (0,-1.1) {\footnotesize symmetric space, $k=2$};
\end{scope}
\end{tikzpicture}
\caption{\emph{Deep spheres.} The flat $E$ enters a cusp, where $h$ is large, up to a point $x$ of height about $L$, and leaves it in all directions. The sphere $a_L$ has dimension $k-1$, lies in $\{h\le T_0\}$ and runs around $x$. For $k=1$ it consists of two points; the cusp is shaded, and its boundary is a horosphere. In the tree $x$ separates the two points, so every path between them passes through $x$. In the same way, in a building of dimension $k$ every filling of $a_L$ passes through $x$. In the hyperbolic plane (upper half plane) a path can avoid the ball $B(x,\varrho)$ and stay near the horocycle, but then its length is exponential in $L$. On the right the same is shown for $k=2$: a disc near the orbit has to pass over the ball around $x$, and its area is exponential in $L$. The figure is schematic: in $K$-rank at least $2$ the sphere $a_L$ leaves the flat a little.}\label{fig:deep}
\end{figure}
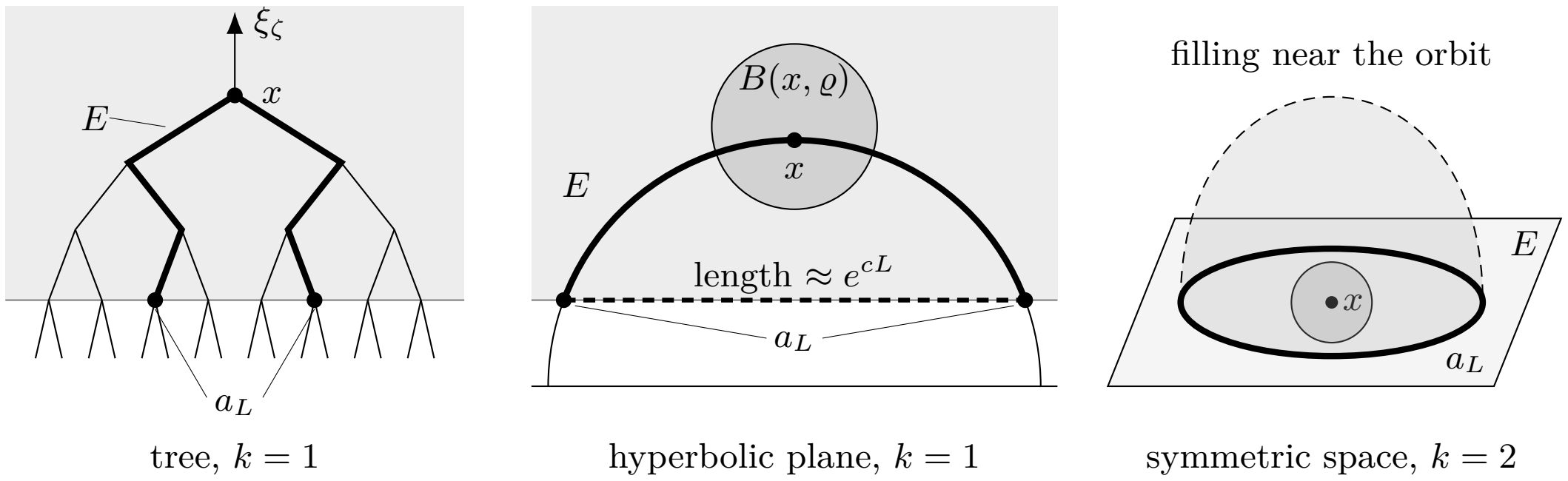

Put $\varrho:=L/4\kappa$. The next proposition is illustrated in Figure~\ref{fig:deep}.

\begin{proposition}[Deep spheres]\label{prop:deepspheres}
There are $T_0\ge1$ and $C$ such that for every large $L$ there are
\begin{itemize}
\item a flat $E\subset X$ of dimension $k$ and a point $x\in E$ with $h(x)\ge L-C$,
\item a Lipschitz map $a_L\colon S^{k-1}\to X_{T_0}$ with $\vol_{k-1}(a_L)\le CL^{k-1}$ and image in $B(x,CL)$,
\item a homotopy in $X\smallsetminus B(x,\varrho)$ from the round sphere $S(x,\varrho)\subset E$ to $a_L$, of $k$-dimensional volume at most $L^C$.
\end{itemize}
Moreover $h\ge L/2$ on the open ball $B(x,\varrho)\subset X$. The number $T_0$ does not depend on $L$.
\end{proposition}
\begin{proof}
The last claim about $h$ holds because $h$ is $\kappa$-Lipschitz.

\emph{$K$-rank one.} Take $E$, $x:=y_0$ and $B$ from Proposition~\ref{prop:deepflat}. The radial projection from $x$ gives a parametrization $a_L$ of $\partial B\subset X_0$, and the homotopy runs in $B\smallsetminus B(x,\varrho)$, which has volume at most $CL^k$.

\emph{$K$-rank at least $2$.} Then $k\ge2$. Replace $x$ by the point $x'$ of Lemma~\ref{lem:randomflat}, and let $E$ and $S(x,t)$, $t=C_0L$, be as in Lemma~\ref{lem:randomflat}. So $\int_{S(x,t)}e^{b\,h}\le CL^{k-1}$ and $h\le C\log L$ on $S(x,t)$. In particular $t>\varrho$ for large $L$. Triangulate $S(x,t)$ by simplices of uniform shape and diameter about $1$. Send every vertex $v$ to a nearest point of $X_1$; by Proposition~\ref{prop:red}(2) its distance from $v$ is at most $2h(v)/\kappa$. Put $T^{(0)}:=1$, and let $T^{(j)}$ be the number $T'$ that Theorem~\ref{thm:extend} gives for $T=T^{(j-1)}$. Extend the map over the simplices of dimension $j=1,\dots,k-1$, one dimension after the other, by Theorem~\ref{thm:extend} with values in $X_{T^{(j)}}$. This is possible because $j\le k-1$. The numbers $T^{(j)}$ do not depend on the Lipschitz constants, hence not on $L$. Put $T_0:=T^{(k-1)}$.

On a simplex $\sigma$ the Lipschitz constant is at most $C(1+h)^{E'}$, where $h$ is taken at any point of $\sigma$ and $E'$ depends only on $k$ and the exponent in Theorem~\ref{thm:extend}. Hence the volume of the map is at most
\[
C\int_{S(x,t)}(1+h)^{(k-1)E'}\le C\int_{S(x,t)}e^{b\,h}\le CL^{k-1}.
\]
Points are moved by at most $C(1+h)^{E'}\le(\log L)^C$. So the geodesic homotopy to $S(x,t)$ lies in $\{h\le(\log L)^C\}$ and has volume at most $L^C$. For large $L$ it does not meet $B(x,\varrho)$, where $h\ge L/2$. Add the annulus in $E$ between the radii $\varrho$ and $t$.
\end{proof}

\Needspace{7\baselineskip}
\subsection{Filling deep spheres}

\begin{theorem}[Dimension $k$]\label{thm:dimk}
Let $a_L$ and $T_0$ be as in Proposition~\ref{prop:deepspheres} and $T\ge T_0$.
\begin{enumerate}[label=(\arabic*)]
\item Suppose that $S$ contains no archimedean place, and let $R\ne0$ be a commutative ring. For all large $L$ the sphere $a_L$ is not a boundary in $X_T$ with coefficients in $R$. So the map $\tilde H_{k-1}(X_{T_0};R)\to\tilde H_{k-1}(X_T;R)$ is not zero.
\item Suppose that $S$ contains an archimedean place. There is $c>0$, independent of $T$, such that for all large $L$ every filling of $a_L$ in $X_T$ has mass at least $e^{cL}$.
\end{enumerate}
\end{theorem}
\begin{proof}
Let $L>2T$. Then $X_T$ does not meet $B(x,\varrho)$. Suppose that $\gamma$ is a $k$-chain in $X_T$ with boundary $a_L$. Let $D$ be the closed ball of radius $\varrho$ around $x$ in $E$, and let $\beta$ be the chain given by the homotopy, so that $\partial\beta=a_L-\partial D$ for suitable orientations.

(1) The chain $D+\beta-\gamma$ is a $k$-cycle in $X$. As $X$ is contractible, it is a boundary, so its class in $H_k(X,X\smallsetminus\{p\};R)$ is zero for every point $p$. Choose $p\in E\cap B(x,\varrho)$ in the interior of a chamber of $E$. This interior is open in $X$ and isometric to an open subset of $\R^k$, because $\dim X=k$. So $H_k(X,X\smallsetminus\{p\};R)\cong R$, and $D$ represents a generator, whereas $\beta$ and $\gamma$ lie in $X\smallsetminus\{p\}$. This is a contradiction.

(2) The chain $\gamma':=\gamma-\beta$ lies outside $B(x,\varrho)$ and has the boundary $\partial D=S(x,\varrho)$. We regard Lipschitz chains as integral currents. Let $k_{\mathrm f}:=\dim\Xf$ and $k_\infty:=\rk\Xinf\ge1$, so $k=k_\infty+k_{\mathrm f}$. Write $E=E_\infty\times E_{\mathrm f}$ and $x=(x_\infty,x_{\mathrm f})$.

\emph{Slicing over a chamber.} If $k_{\mathrm f}=0$, put $\mathcal N:=\gamma'$. Otherwise let $\mathfrak c$ be a closed chamber of $\Xf$ in $E_{\mathrm f}$ that contains $x_{\mathrm f}$, and let $\Xf\to E_{\mathrm f}$ be the retraction centered at $\mathfrak c$. It is $1$-Lipschitz, and the preimage of an interior point $p$ of $\mathfrak c$ is $\{p\}$. We slice $\gamma'$ with respect to the composition $X\to\Xf\to E_{\mathrm f}\cong\R^{k_{\mathrm f}}$, and only over interior points $p$ of $\mathfrak c$. Over other points of $E_{\mathrm f}$ the preimage is larger and a slice could meet the ball. For almost every $p$ in the interior of $\mathfrak c$ the slice $\gamma'_p$ is an integral current of dimension $k_\infty$ in $\Xinf\times\{p\}$, its boundary is up to sign that of the slice of $D$, and, by the coarea inequality,
\begin{equation*}
\int_{\mathfrak c}\mass\gamma'_p\,dp\le C\mass\gamma' .\tag{$*$}
\end{equation*}
The slice of $D$ is the round ball in $E_\infty\times\{p\}$ around $x_\infty$ of radius $\varrho_p:=(\varrho^2-d(p,x_{\mathrm f})^2)^{1/2}$, and $\varrho-C\le\varrho_p\le\varrho$ for large $L$. A point $(y,p)$ outside $B(x,\varrho)$ satisfies $d(y,x_\infty)\ge\varrho_p$. So $\mathcal N:=\gamma'_p$ is a $k_\infty$-dimensional integral current in $\Xinf$ outside the ball $B(x_\infty,s_0)$ with $s_0:=\varrho-C$, and its boundary is a round sphere in $E_\infty$ around $x_\infty$.

\emph{Divergence of symmetric spaces.} We claim $\mass\mathcal N\ge ce^{c\varrho}$. This is a theorem of Leuzinger \cite{Leu00}, and a proof for fillings by balls is in \cite[Theorem~A.1]{Hin}. For chains we argue as follows, along the same lines.

Let $\mathbb S$ be the unit sphere around $x_\infty$ in $\Xinf$, $\mathsf r\colon\Xinf\smallsetminus\{x_\infty\}\to\mathbb S$ the radial projection and $\pi\colon\Xinf\to E_\infty$ the nearest-point projection. The map $\Pi:=\pi\circ\mathsf r$ is Lipschitz outside $B(x_\infty,s_0)$. Its image lies in the closed unit ball $D_1$ of $E_\infty$, because $\pi$ is $1$-Lipschitz and fixes $x_\infty$. On $E_\infty\smallsetminus\{x_\infty\}$ it is the usual radial projection. So it maps the round sphere $\partial\mathcal N$ to $\pm\partial D_1$ with degree one, and for the right sign $\Pi_*\mathcal N\mp D_1$ is an integral $k_\infty$-cycle with compact support in $E_\infty\cong\R^{k_\infty}$. By the constancy theorem it is $0$. Hence for every relatively open set $\mathcal O\subseteq D_1$
\begin{equation*}
\vol(\mathcal O)\le\int_{\Pi^{-1}(\mathcal O)}J_{k_\infty}(\Pi)\,d\|\mathcal N\| ,\tag{$**$}
\end{equation*}
where $J_{k_\infty}(\Pi)$ is the Jacobian of $\Pi$ on the tangent planes of $\mathcal N$.

\emph{Only regular directions matter.} Choose $v_0\in\partial D_1$ in a regular direction. Let $w\in\mathbb S$. The angle at $\pi(w)$ between $w$ and $x_\infty$ is at least $\pi/2$ \cite[II.2.4(3)]{BH99} if these points are different, so by the law of cosines in CAT(0) spaces $d(w,\pi(w))^2\le1-d(x_\infty,\pi(w))^2$. If $\pi(w)$ is close to $v_0$, the right side is small, so $w$ is close to $v_0$. As the regular directions form an open set, there are a relatively open neighborhood $\mathcal O$ of $v_0$ in $D_1$, of positive volume, and $c_0>0$ such that for all $w\in\mathbb S$ with $\pi(w)\in\mathcal O$ the unit vector $u_w$ at $x_\infty$ pointing to $w$ satisfies $|\alpha(u_w)|\ge c_0$ for all roots $\alpha$ with respect to the maximal flat through $x_\infty$ and $w$. The isometry group of $\Xinf$ is transitive on pairs of a maximal flat and a point in it. So we can choose $v_0$ and $\mathcal O$ such that $\vol(\mathcal O)$ and $c_0$ do not depend on $L$.

\emph{The Jacobian.} Let $y$ be a point at distance $s\ge s_0$ from $x_\infty$ with $w:=\mathsf r(y)$ and $\pi(w)\in\mathcal O$. The differential of $\mathsf r$ at $y$ sends the radial direction to $0$, and it sends $J(s)$ to $J(1)$ for every Jacobi field $J$ along the geodesic from $x_\infty$ through $y$ that is orthogonal to it and vanishes at $x_\infty$. The tangent space at $y$ is the orthogonal sum of the radial line, the $k_\infty-1$ remaining directions of the flat through $x_\infty$ and $y$, and the root spaces. In the directions of the flat $|J(t)|$ is proportional to $t$, which gives the factor $1/s\le1$. In the space of a root $\alpha$ it is proportional to $\sinh(|\alpha(u_w)|\,t)$, which gives the factor
\[
\frac{\sinh|\alpha(u_w)|}{\sinh(|\alpha(u_w)|\,s)}\le Ce^{-c_0s}.
\]
A plane of dimension $k_\infty$ needs $k_\infty$ singular values, and at most $k_\infty-1$ of the non-zero ones are not exponentially small. So on every such plane the Jacobian of $\mathsf r$ is at most $Ce^{-c_0s}$, and the same holds for $\Pi$. This is the only place where the dimension enters.

\emph{Conclusion.} By $(**)$ $0<\vol(\mathcal O)\le Ce^{-c_0s_0}\mass\mathcal N$, which proves the claim. By $(*)$ $\mass\gamma'\ge ce^{c\varrho}$. As $\mass\beta\le L^C$ and $\varrho=L/4\kappa$, we get $\mass\gamma\ge e^{cL}$ for a smaller constant $c$ and all large $L$. Only the lower bound for $L$ depends on $T$.
\end{proof}

If $\Xf$ is a point, the slicing is empty and we are in the situation of \cite[Theorem~1.3]{LY}. The two cases separate only in the last step: a building of dimension $k$ has no room to go around $x$, while a symmetric space has, at exponential cost.

\begin{proof}[Proof of part \textup{(c)} of the Main Theorem]
This is Proposition~\ref{prop:deepspheres} together with Theorem~\ref{thm:dimk}.
\end{proof}

\begin{remark}\label{rem:coeff}
Theorem~\ref{thm:dimk}(1) is the negative half of the Rank Theorem, see \S\ref{ss:rank}. In $K$-rank one its proof needs neither the descent nor random maps. In $K$-rank at least $2$ it uses Lemma~\ref{lem:randomflat} and hence the decay of matrix coefficients. The proofs in \cite{BW07} and in Gandini's paper \cite{Gan12} do not need this. The first one is elementary and works with coefficients in $\F_p$, where $p$ is the characteristic. The second one is very short: a group of type $FP_k$ that acts with finite stabilizers on a contractible complex of dimension $k$ has a bound for the orders of its finite subgroups. It uses that modules induced from finite subgroups are projective over $\Q$, and it gives the result over $\Z$. Neither of the two covers the coefficients $\Q$.
\end{remark}

\begin{remark}\label{rem:hausdorff}
The lower bound in part~(c) also holds for the Hausdorff measure of the image of a filling. We use the notation of the proof of Theorem~\ref{thm:dimk}(2). Let $F$ be the union of the images of $\gamma$ and of the homotopy $\beta$, a compact set outside $B(x,\varrho)$. It is a Lipschitz image of a finite complex of dimension $k$, so it is $k$-rectifiable, and $\Hm^k(F)<\infty$. If $k_{\mathrm f}=0$, put $F_p:=F$. Otherwise put $F_p:=F\cap(\Xinf\times\{p\})$ for $p$ in the interior of $\mathfrak c$. The part of $X$ over the interior of $\mathfrak c$ is a Riemannian manifold. So the coarea formula for rectifiable sets \cite[3.2.22]{Fed69} says that $F_p$ is $k_\infty$-rectifiable for almost all $p$, up to a null set, and that the integral of $\Hm^{k_\infty}(F_p)$ over $p$ is at most $C\,\Hm^k(F)$. For almost all $p$ the current $\mathcal N=\gamma'_p$ has support in $F_p$. As $\Pi_*\mathcal N=\pm D_1$, we have $\mathcal O\subseteq\Pi(F_p)$, and the area formula for rectifiable sets gives
\[
\vol(\mathcal O)\le\int_{F_p\cap\Pi^{-1}(\mathcal O)}J_{k_\infty}(\Pi)\,d\Hm^{k_\infty}\le Ce^{-c_0s_0}\,\Hm^{k_\infty}(F_p),
\]
because the bound for the Jacobian holds for every plane of dimension $k_\infty$. Hence $\Hm^k(F)\ge ce^{c\varrho}$, and the image of $\beta$ contributes at most $L^C$.
\end{remark}
\section{Finiteness, distortion and filling functions}\label{sec:cor}

In this section we deduce Corollaries~\ref{cor:rank}, \ref{cor:dist} and~\ref{cor:fill} from the Main Theorem. We use Proposition~\ref{prop:orbits} to pass from the sets $X_T$ to the orbit, and Brown's criterion or its version for approximate groups. The only new argument is a flow for the case that $S$ contains an archimedean place.

\subsection{The flow}\label{ss:flow}
To lower the height one need not move in the building at all, if there is a symmetric space. We use the Hessian of a Busemann function on a symmetric space.

\begin{lemma}[Hessian of a Busemann function]\label{lem:hessian}
Let $Y$ be a symmetric space of noncompact type and $b$ the Busemann function of a point $\xi\in\partial Y$. For $z\in Y$ let $u=u(z)$ be the unit vector at $z$ pointing to $\xi$, and let $R_u(w):=R(w,u)u$. Then $b$ is of class $C^2$, $\operatorname{grad}b=-u$ and $\operatorname{Hess}b=(-R_u)^{1/2}$. In particular
\[
0\le\operatorname{Hess}b\le a_Y,\qquad a_Y:=\max_{\alpha,\,|x|=1}|\alpha(x)|,
\]
where $\alpha$ runs over the roots with respect to a maximal flat. The number $a_Y$ does not depend on $z$ or $\xi$.
\end{lemma}
\begin{proof}
\emph{The distance to a point.} Let $q\ne z$ be points of $Y$, $\tau:=d(z,q)$, $c$ the unit-speed geodesic from $z$ to $q$ and $u:=\dot c(0)$. The function $d_q:=d(\cdot,q)$ has the gradient $-u$ at $z$, and its Hessian vanishes on $u$. For $w\perp u$ let $J$ be the Jacobi field along $c$ with $J(0)=w$ and $J(\tau)=0$. By the second variation formula $\operatorname{Hess}d_q(w,w)=-\langle J'(0),J(0)\rangle$. As $R$ is parallel, $R_{\dot c}$ is diagonal in a parallel orthonormal frame of $\dot c^\perp$, with constant eigenvalues $-a_i^2$, $a_i\ge0$. So $J_i''=a_i^2J_i$ and $J_i'(0)=-a_i\coth(a_i\tau)\,w_i$, where $a\coth(a\tau)$ means $1/\tau$ for $a=0$. Hence
\[
\operatorname{Hess}d_q(w,w)=\sum_ia_i\coth(a_i\tau)\,w_i^2 .
\]

\emph{The limit.} We have $0\le a\coth(a\tau)-a\le1/\tau$ for $a\ge0$. So $\operatorname{Hess}d_q$ differs from $(-R_u)^{1/2}$ by at most $1/\tau$ in norm. Let $r$ be a ray to $\xi$ and $f_n:=d(\cdot,r(n))-n$. Up to a constant $f_n\to b$, uniformly on compact sets. Let $u_n(z)$ be the unit vector at $z$ pointing to $r(n)$.

We claim that $u_n\to u$ uniformly on compact sets, see Figure~\ref{fig:comparison}. Let $z$ vary in a compact set, let $D_0\ge d(z,r(0))$ for all these $z$, and let $m>n>2D_0$. The triangle with the vertices $z,r(n),r(m)$ has the sides $\ell_n:=d(z,r(n))\ge n-D_0$, $\ell_m:=d(z,r(m))\ge m-D_0\ge m/2$ and $m-n$, and $m-n-2D_0\le\ell_m-\ell_n\le m-n$. By the CAT(0) inequality its angle $\theta$ at $z$ is at most the angle $\bar\theta$ of the comparison triangle, and by the law of cosines
\[
1-\cos\bar\theta=\frac{(m-n)^2-(\ell_m-\ell_n)^2}{2\ell_n\ell_m}\le\frac{2D_0\cdot2(m-n)}{2\ell_n\ell_m}\le\frac{4D_0}{n-D_0},
\]
because $m-n\le m\le2\ell_m$. So the $u_n$ converge uniformly. The limit is $u$, since the geodesics from $z$ to $r(n)$ converge to the ray from $z$ to $\xi$ \cite[II.8.3]{BH99}.

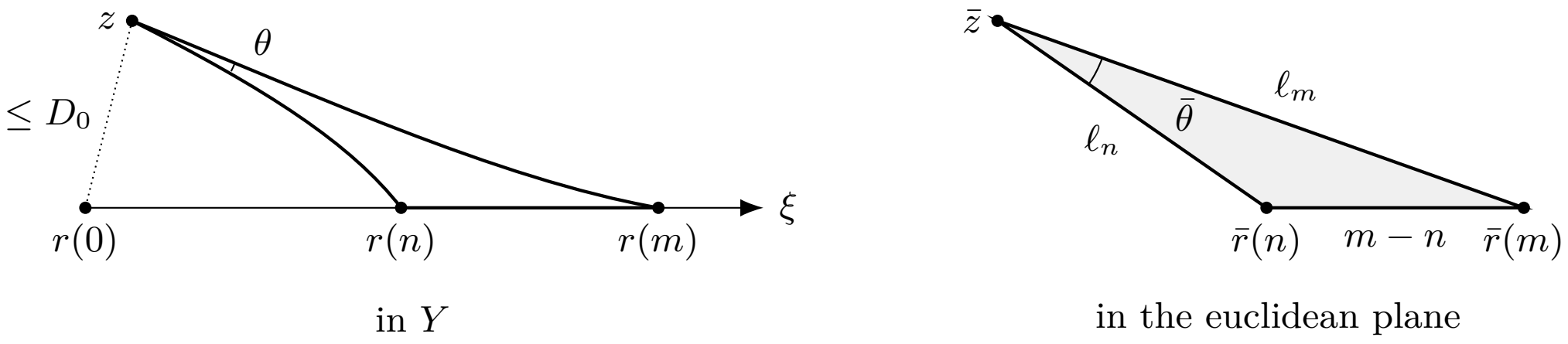
\begin{figure}[ht]
\centering
\begin{tikzpicture}[scale=1.0]
\begin{scope}
\coordinate (z) at (0,1.6); \coordinate (rn) at (2.3,0); \coordinate (rm) at (4.5,0);
\draw[-{Latex[length=2mm]}] (-0.4,0)--(5.4,0) node[right] {\footnotesize $\xi$};
\draw[densely dotted] (z)--(-0.4,0);
\draw[thick] (z) .. controls +(-27:1.3) and +(128:0.7) .. (rn);
\draw[thick] (z) .. controls +(-22:1.6) and +(170:1.4) .. (rm);
\draw[thick] (rn)--(rm);
\fill (z) circle (1.5pt) node[left] {\footnotesize $z$};
\fill (-0.4,0) circle (1.5pt) node[below] {\footnotesize $r(0)$};
\fill (rn) circle (1.5pt) node[below] {\footnotesize $r(n)$};
\fill (rm) circle (1.5pt) node[below] {\footnotesize $r(m)$};
\node[left] at (-0.2,0.8) {\footnotesize $\le D_0$};
\draw (z)+(-27:0.95) arc (-27:-22:0.95);
\node at (1.12,1.42) {\footnotesize $\theta$};
\node at (2.4,-0.95) {\footnotesize in $Y$};
\end{scope}
\begin{scope}[xshift=7.4cm]
\coordinate (z) at (0,1.6); \coordinate (rn) at (2.3,0); \coordinate (rm) at (4.5,0);
\draw[thick,fill=gray!12] (z)--node[below left=-2pt] {\footnotesize $\ell_n$}(rn)--node[below] {\footnotesize $m-n$}(rm)--node[above right=-1pt] {\footnotesize $\ell_m$}cycle;
\draw (z)+(-34.8:0.95) arc (-34.8:-19.6:0.95);
\node at (1.6,0.8) {\footnotesize $\bar\theta$};
\fill (z) circle (1.5pt) node[left] {\footnotesize $\bar z$};
\fill (rn) circle (1.5pt) node[below] {\footnotesize $\bar r(n)$};
\fill (rm) circle (1.5pt) node[below] {\footnotesize $\bar r(m)$};
\node at (2.4,-0.95) {\footnotesize in the euclidean plane};
\end{scope}
\end{tikzpicture}
\caption{\emph{The directions $u_n(z)$ converge.} The sides $\ell_n$ and $\ell_m$ are long, and $\ell_m-\ell_n$ differs from $m-n$ by at most $2D_0$. So the comparison triangle is nearly degenerate, its angle $\bar\theta$ is small, and $\theta\le\bar\theta$.}\label{fig:comparison}
\end{figure}

Hence $\operatorname{grad}f_n=-u_n\to-u$ uniformly on compact sets. The square root of a positive semidefinite operator depends continuously on the operator, so $\operatorname{Hess}f_n\to(-R_u)^{1/2}$ uniformly on compact sets. Hence $b$ is of class $C^2$ with the derivatives claimed.

\emph{The bound.} Let $\mathfrak p$ be the tangent space at $z$ in the Cartan decomposition and $\mathfrak a\subseteq\mathfrak p$ a maximal abelian subspace containing $u$. Then $-R_u=\operatorname{ad}(u)^2|_{\mathfrak p}$ vanishes on $\mathfrak a$ and is $\alpha(u)^2$ on the part of $\mathfrak p$ that belongs to $\pm\alpha$. So the eigenvalues of $\operatorname{Hess}b$ are $0$ and the numbers $|\alpha(u)|$. The isometry group is transitive on pairs of a maximal flat and a point in it, so $a_Y$ is independent of $z$ and $\mathfrak a$.
\end{proof}

\begin{proposition}\label{prop:flow}
Suppose that $S$ contains an archimedean place, and let $T\ge1$. There is a strong deformation retraction of $X$ onto $X_T$. Its final map $\rho\colon X\to X_T$ satisfies $d(y,\rho(y))\le h(y)$, and its local Lipschitz constant on $\{h\le r\}$ is at most $Ce^{Cr}$. If $S^+=S$, the retraction is $\Gm$-equivariant. In particular $X_T$ is contractible, and in Theorem~\ref{thm:extend} we may take $T'=T$.
\end{proposition}
\begin{proof}
Let $n_\infty\ge1$ be the number of archimedean places in $S$. For $h(y)>0$ let $\mathbf v(y)$ be the vector tangent to $\Xinf$ at $y$ whose component at each archimedean place $v\in S$ has length $1$ and points away from the component of $\xi_{\zeta^*(y)}$ at $v$. The component of $y$ in $\Xf$ is not moved.

\emph{Speed.} By Lemma~\ref{lem:P}(1), applied with $b=y$, the function $h$ is differentiable at $y$ in the directions of $\Xinf$ and has the same derivative as $\mu(\zeta^*(y))$. Each archimedean place contributes $-1$ to the derivative in the direction $\mathbf v(y)$. So $h$ decreases along the flow at the constant rate $n_\infty$.

\emph{Regularity.} For a fixed rational point $\zeta$ let $\mathbf v_\zeta$ be the vector field on $\Xinf$ that points away from $\xi_\zeta$ in the same way. At each place it is the gradient of a Busemann function. So $\mathbf v(y)=\mathbf v_{\zeta^*(y)}(y_\infty)$, where $y_\infty$ is the component of $y$ in $\Xinf$, and by Lemma~\ref{lem:hessian} the covariant derivative of $\mathbf v_\zeta$ is bounded by a constant $C_H$ that does not depend on $\zeta$.

Let $y,y'$ be points with $h(y),h(y')\ge\frac12$ that move with the velocities $\mathbf v(y)$ and $\mathbf v(y')$. Put $D:=d(y,y')$, $D_\infty:=d(y_\infty,y'_\infty)$, $\zeta:=\zeta^*(y)$ and $\zeta':=\zeta^*(y')$, and let $\gamma$ be the unit-speed geodesic in $\Xinf$ from $y_\infty$ to $y'_\infty$. By the first variation formula
\[
\dot D_\infty=\bigl\langle\mathbf v_{\zeta'}(y'_\infty)-\mathbf v_\zeta(y'_\infty),\dot\gamma\bigr\rangle+\Bigl(\langle\mathbf v_\zeta(y'_\infty),\dot\gamma\rangle-\langle\mathbf v_\zeta(y_\infty),\dot\gamma\rangle\Bigr).
\]
The second term is the integral of Hessians along $\gamma$, so it is at most $C_HD_\infty$. For the first one let $\theta:=\angle(\zeta,\zeta')$. At each place the two unit vectors form an angle of at most $\theta$. By Lemma~\ref{lem:P}(2)
\[
|\mathbf v_{\zeta'}(y'_\infty)-\mathbf v_\zeta(y'_\infty)|\le2\sqrt{n_\infty}\,\sin\tfrac\theta2\le2\sqrt{n_\infty}\,\frac{\kappa D}{h(y)+h(y')}\le2\sqrt{n_\infty}\,\kappa D .
\]
Here $D$ includes the distance in $\Xf$, which does not change. So $\dot D_\infty\le C_FD$ and $D\dot D=D_\infty\dot D_\infty\le C_FD^2$, hence $D(t)\le e^{C_Ft}D(0)$ by Gr\"onwall's inequality. If $D_\infty=0$ at some time, use the upper right derivative. The same estimate shows that for a fixed component in $\Xf$ the field $\mathbf v$ is locally Lipschitz on $\{h>\frac12\}$. So by the Picard--Lindel\"of theorem the flow $\Phi_t$ exists and is unique as long as $h>\frac12$.

\emph{Retraction.} Put $\tau(y):=\max(h(y)-T,0)/n_\infty$ and $\rho(y):=\Phi_{\tau(y)}(y)$. Since $h$ decreases at the rate $n_\infty$ and $T\ge1$, this is defined, and $\rho(y)\in X_T$. Let $h(y)\le r$, let $\kappa d(y,y')<\frac12$, and suppose that $\tau(y)\ge\tau(y')$ and $\tau(y)>0$. Then $h(y')-n_\infty\tau(y)\ge T-\kappa d(y,y')>\frac12$. So $\Phi_{\tau(y)}(y')$ is defined, and
\[
d(\rho(y),\rho(y'))\le d\bigl(\Phi_{\tau(y)}(y),\Phi_{\tau(y)}(y')\bigr)+\sqrt{n_\infty}\,|\tau(y)-\tau(y')|\le\Bigl(e^{C_F\tau(y)}+\frac\kappa{\sqrt{n_\infty}}\Bigr)d(y,y').
\]
As $\tau(y)\le r/n_\infty$, the local Lipschitz constant of $\rho$ on $\{h\le r\}$ is at most $Ce^{Cr}$. The homotopy is $\Phi_{s\tau(y)}(y)$, $0\le s\le1$. The flow line from $y$ to $\rho(y)$ has length $\sqrt{n_\infty}\,\tau(y)\le h(y)$. If $S^+=S$, everything is equivariant. For the last claim compose the extension of Theorem~\ref{thm:extend} with $\rho$, which is the identity on $X_T$ and has bounded local Lipschitz constants on $X_{T'}$.
\end{proof}

For $S=V_\infty$ there are classical constructions of this kind. Grayson \cite[Theorems~4.5 and~5.1]{Gra86} uses flows to construct a deformation retraction of the symmetric space onto a contractible subset with compact quotient. Leuzinger \cite{Leu95} exhausts the locally symmetric space by compact submanifolds with corners, see also \cite{Leu04}, and Saper \cite{Sap97} constructs a deformation retraction onto a compact submanifold with corners. Here $S$ is arbitrary, only the symmetric space is moved, and we need the bound for the Lipschitz constants.

\subsection{The Rank Theorem}\label{ss:rank}
A filtration of a space is \emph{essentially $n$-connected} if for every member there is a larger one such that the inclusion is trivial on $\pi_0,\dots,\pi_n$. \emph{Essentially $n$-acyclic} is defined in the same way with reduced homology.

For groups we use Brown's criterion \cite[Theorems~2.2 and~3.2]{Bro87}, see \cite[Theorem~1.3.6]{Wit12}: if $\Gm$ acts with finite stabilizers on a contractible complex that is exhausted by $\Gm$-cocompact subcomplexes, then $\Gm$ is of type $F_n$ if and only if this filtration is essentially $(n-1)$-connected, and of type $FP_n$ over a commutative ring $R$ if and only if it is essentially $(n-1)$-acyclic with coefficients in $R$. The same criterion holds for approximate groups. To state it we recall two notions. For a metric space $\Xi$ and $r\ge0$ the \emph{Vietoris--Rips complex} $\operatorname{VR}_r(\Xi)$ is the simplicial complex with vertex set $\Xi$ in which a finite non-empty set of points spans a simplex if its diameter is at most $r$. A map $\varphi\colon\Xi\to\Xi'$ of metric spaces is a \emph{coarse equivalence} if there are non-decreasing functions $\varrho_-,\varrho_+\colon[0,\infty)\to[0,\infty)$ with $\varrho_-(t)\to\infty$ for $t\to\infty$ and
\[
\varrho_-(d(x,y))\le d(\varphi(x),\varphi(y))\le\varrho_+(d(x,y))\qquad(x,y\in\Xi),
\]
and every point of $\Xi'$ has bounded distance from $\varphi(\Xi)$. We call $\varrho_+$ an upper control function. If $\varrho_\pm$ can be taken affine, $\varphi$ is a \emph{quasi-isometry}. Two metrics on the same set belong to the same coarse class if the identity is a coarse equivalence. A metric space is \emph{large-scale geodesic} if there is $C$ such that any two points $x,y$ are joined by a chain of at most $C\,d(x,y)+C$ steps of length at most $C$. A coarse equivalence between large-scale geodesic spaces is a quasi-isometry. A countable approximate group carries a canonical coarse class of metrics \cite[Section~2.2]{HW22}, and for $\Lm$ this class $[\Lm]_{\mathrm{ext}}$ is represented by $\Lm.o$ with the metric of $X$ \cite[Lemma~2.22]{HW22}. We say that $\Lm$ is of type $F_n$, or of type $FP_n$ over $R$, if the Vietoris--Rips complexes of this space are essentially $(n-1)$-connected, or essentially $(n-1)$-acyclic over $R$. For groups these are the usual notions. The property holds if and only if the filtration of $X$ by the neighborhoods $N_r(\Lm.o)$ has it \cite[Lemma~2.24, Proposition~2.23]{HW22}.

\begin{proof}[Proof of Corollary~\ref{cor:rank}]
First let $\bG$ be simply connected.

\emph{Reduction to the filtration $(X_T)$.} If $S^+\ne S$, then by the criterion and Proposition~\ref{prop:orbits} the finiteness properties of $\Lm$ are those of the filtration $(X_T)$. If $S^+=S$ and $K$ is a function field, $X$ is, after a barycentric subdivision, a contractible, locally finite simplicial complex on which $\Gm$ acts simplicially with finite stabilizers. Let $\bar X_T$ be the union of the closed simplices that meet $X_T$. This is a $\Gm$-cocompact subcomplex by Proposition~\ref{prop:orbits}, and $X_T\subseteq\bar X_T\subseteq X_{T+C}$. So Brown's criterion for $(\bar X_T)$ leads to the filtration $(X_T)$ as well.

\emph{Positive half.} Let $0\le j\le k-2$ and let $f$ be a continuous map from the $j$-sphere to $X_T$. By part~(a) of the Main Theorem, in the form of Theorem~\ref{thm:extend} with $i=j+1$, it extends to a map of the ball into $X_{T'}$, where $T'$ depends only on $T$. So the filtration is essentially $(k-2)$-connected, and $\Lm$ is of type $F_{k-1}$.

\emph{Negative half.} Let $S$ contain no archimedean place. By part~(c), in the form of Theorem~\ref{thm:dimk}(1), $\tilde H_{k-1}(X_{T_0};R)\to\tilde H_{k-1}(X_T;R)$ is not zero for any $T\ge T_0$. So the filtration is not essentially $(k-1)$-acyclic over $R$, and $\Lm$ is not of type $FP_k$ over $R$.

\emph{Archimedean places.} If $S$ contains an archimedean place, all $X_T$ with $T\ge1$ are contractible by Proposition~\ref{prop:flow}. For $S^+\ne S$ this shows that $\Lm$ is of type $F_\infty$. For $S^+=S$ this is a theorem of Borel and Serre \cite{BS76}; it also follows as in the case $S^+\ne S$, because \cite[Lemma~2.24]{HW22} concerns arbitrary subsets of CAT(0) spaces, and for groups the finiteness properties defined by Vietoris--Rips complexes are the usual ones.

\emph{Function fields, general $\bG$.} Let $\tilde\bG\to\bG$ be the simply connected cover, a central isogeny. It does not change local ranks, and $\tilde\bG$ is $K$-isotropic. After passing to a subgroup of finite index $\tilde\bG(\OO_S)$ is mapped with finite kernel onto a subgroup of finite index in $\bG(\OO_S)$, see Lemma~\ref{lem:commens} or \cite[Satz~1]{Beh68}. The property $F_{k-1}$ is not affected by passing to subgroups of finite index and to quotients by finite normal subgroups. Type $FP_k$ over $R$ is invariant under passage to subgroups of finite index, and an extension of a group of type $FP_k$ over $R$ by a finite group is of type $FP_k$ over $R$.
\end{proof}

\emph{Comparison with the original proofs.} The positive half uses neither random maps nor matrix coefficients, and it is complete at the end of Section~\ref{sec:descent}. Of \cite{BKW13} only Harder's reduction theory and the compactness of anisotropic adelic quotients enter, Theorems~11.6 and~11.2 there, so the argument is not circular. In \cite{BKW13} there are edges along which the height decreases from both ends, and therefore the height is modified with the help of zonotopes, and cells on which it is constant are treated with a secondary and a tertiary Morse function. As a result a \emph{single} sublevel complex is $(k-2)$-connected. Here the input about descending links is replaced by the cones at infinity of Proposition~\ref{prop:cones}. They exist only up to dimension $k-1$, and this is where the argument stops, as it must. We get only pairs $X_T\subseteq X_{T'}$, but by part~(a) the extensions have a linear bound for the Lipschitz constant. In Appendix~\ref{sec:thick} the two methods are combined. For the negative half see Remark~\ref{rem:coeff}.

\subsection{Distortion}\label{ss:dist}

\begin{proof}[Proof of Corollary~\ref{cor:dist}\textup{(1)}]
By Proposition~\ref{prop:orbits} we may use the sets $X_T$ instead of the neighborhoods $X(r)=N_r(\Lm.o)$.

\emph{At least $k-1$.} Given $T$ let $T'$ and $C$ be as in part~(b) of the Main Theorem. Let $\alpha$ be a Lipschitz sphere of dimension at most $k-2$ in $X_T$, and let $V_0$ be the infimum of the volumes of the Lipschitz balls in $X$ with boundary $\alpha$. Apply (b) to a ball of volume at most $V_0+1$. We get a ball in $X_{T'}$ with boundary $\alpha$ and volume at most $CV_0+C$.

\emph{At most $k-1$.} The spheres $a_L$ of part~(c) lie in $X_{T_0}$. The geodesic cone over $a_L$ is a ball in $X$ of volume at most $CL^k$. Let $T\ge T_0$. For large $L$ the sphere $a_L$ bounds no ball in $X_T$ at all if $S$ contains no archimedean place, and only balls of volume at least $e^{cL}$ otherwise. So no linear bound holds.
\end{proof}

To state the second part of Corollary~\ref{cor:dist} precisely, let $\Lm'$ be an approximate subgroup of $G$ that is commensurable to $\Lm$, and let $(\Lm')^\infty$ be the group generated by it. Following \cite[Definition~3.41]{CHT} we call $\Lm'$ \emph{undistorted} if $(\Lm')^\infty$ is finitely generated, $\Lm'$ is geometrically finitely generated, that is, its coarse class contains a large-scale geodesic metric, and the quasi-isometry class $[\Lm']_{\mathrm{int}}$ of such a metric agrees with that of the restriction of a word metric of $(\Lm')^\infty$. For a group this is always true if it is finitely generated. The content of the following proposition is therefore the comparison with $X$.

\begin{proposition}\label{prop:undist}
\begin{enumerate}[label=(\arabic*)]
\item Let $k\ge2$. The metric of $X$ on $\Lm'.o$ is large-scale geodesic and quasi-isometric to the restriction of a word metric of $(\Lm')^\infty$. In particular $\Lm'$ is undistorted, and if $S^+=S$, then the word metric of $\Gm$ is equivalent to the metric of $X$ on $\Gm.o$.
\item Let $k=1$. If the place in $S$ is not archimedean, $\Lm$ is not geometrically finitely generated. If it is archimedean, $\Lm$ is geometrically finitely generated, and there are points of $\Lm.o$ at distance at most $CL$ whose distance in any large-scale geodesic metric in the coarse class of $\Lm$ is at least $ce^{cL}$. If moreover $S^+\ne S$, then $\Lm$ is distorted.
\end{enumerate}
\end{proposition}
\begin{proof}
(1) As $\Lm'$ and $\Lm$ are commensurable, $\Lm'.o$ and $\Lm.o$ have finite Hausdorff distance. By part~(b) of the Main Theorem with $n=1$ two points of $\Lm'.o$ at distance $D$ are joined by a path of length at most $CD+C$ in a fixed neighborhood of $\Lm.o$. Hence they are joined by a chain $\lambda_0.o,\dots,\lambda_n.o$ with $\lambda_i\in\Lm'$, $n\le CD+C$ and bounded steps. So the metric of $X$ is large-scale geodesic on $\Lm'.o$ and represents $[\Lm']_{\mathrm{int}}$. The elements $\lambda_{i-1}^{-1}\lambda_i$ lie in a compact set and in $(\Lm')^2$, which is contained in $\Lm\Phi$ for a finite set $\Phi$. As $\Lm$ is locally finite in $G$, they lie in a finite set $D_0\subset(\Lm')^2$. As in the \v{S}varc--Milnor lemma, starting the chain at $1\in\Lm'$ we see that $D_0$ generates $(\Lm')^\infty$, and that its word metric is at most $C$ times the metric of $X$, up to an additive constant, on $\Lm'$. Conversely $(\Lm')^\infty\subset G$ acts on $X$ by isometries, so the metric of $X$ is at most $C$ times the word metric.

(2) If the place is not archimedean, $\Lm$ is not of type $F_1$ by Corollary~\ref{cor:rank}, so it is not coarsely connected. Let the place be archimedean. $X_T$ is connected for $T\ge1$ by Proposition~\ref{prop:flow}, so $\Lm$ is geometrically finitely generated. Theorem~\ref{thm:dimk}(2) gives pairs of points $a_L$ of the fixed set $X_{T_0}$ at distance at most $CL$ that are joined in $X_T$ only by paths of length at least $e^{cL}$. This is the claim about distances. Now let $S^+\ne S$. We show that $[\Lm]_{\mathrm{ext}}$ comes from a word metric of $\Lm^\infty$ and is represented by the metric of $X$. First, $\Lm^\infty=\Gm$, where we identify $\Gm$ with its projection to $G$. The group $G^\flat$ is connected: $\bG$ is simply connected and isotropic at the archimedean places, so $G^\flat$ is generated by unipotent one-parameter groups \cite[1.3]{Pra77}. Moreover $\Gm$ is dense in $G^\flat$ by strong approximation. For $\gamma\in\Gm$ subdivide a path in $G^\flat$ from $1$ to $\gamma_\flat$ finely and choose $1=\gamma_0,\dots,\gamma_n=\gamma$ in $\Gm$ whose components in $G^\flat$ are close to the points of the subdivision. Then $\gamma_{i-1}^{-1}\gamma_i$ projects to $\Lm$. The sum of the local ranks over $S^+$ is at least $2$. So by (1), applied to $S^+$, the word metric of $\Gm$ is equivalent to the metric of $X^+$ on $\Gm.o^+$. On $\Lm$ the components in $G^\flat$ are bounded.
\end{proof}

For $k\ge2$ and $S^+=S$ part~(1) is a case of the theorem of Lubotzky, Mozes and Raghunathan \cite[Theorem~A]{LMR00}, which we do not use. In $K$-rank one the proof given here uses only the geometry of disjoint horoballs.

\subsection{Coarse filling functions}
Filling functions can be defined for coarse classes if volumes are counted at a fixed scale. In this way they make sense for approximate groups. For loops such a definition goes back to Gromov, see \cite[III.H.2]{BH99}. We use a version for cycles in Vietoris--Rips complexes, because it applies to approximate groups. For groups it is known that the usual filling functions are invariant under quasi-isometries, by Alonso, Wang and Pride \cite{AWP99} for spheres and by Fletcher \cite{Fle98} and Young \cite{You11} for cycles; see \cite{Wei26b} for general coefficients.

\begin{definition}\label{def:coarsefv}
Let $\Xi$ be a metric space and $\operatorname{VR}_r(\Xi)$ its Vietoris--Rips complex, see \S\ref{ss:rank}. For $m\ge1$ and $r\le s$ let $\FV^{m+1}_{r,s}(V)\in[0,\infty]$ be the supremum, over all integral simplicial $m$-cycles $z$ in $\operatorname{VR}_r(\Xi)$ with at most $V$ simplices, counted with multiplicity, of the least number of simplices of a chain in $\operatorname{VR}_s(\Xi)$ with boundary $z$. It is $\infty$ if some $z$ has no filling. Let $f$ be a function.
\begin{enumerate}[label=(\alph*)]
\item $\FV^{m+1}_\Xi\preceq f$ means: for every $r$ there are $s$ and $C$ with $\FV^{m+1}_{r,s}(V)\le Cf(CV+C)+CV+C$.
\item $\FV^{m+1}_\Xi\succeq f$ means: there are $r$ and $c>0$ such that for every $s\ge r$ there is $c_s>0$ with $\FV^{m+1}_{r,s}(V)\ge c_sf(cV)$ for large $V$.
\item $\FV^{m+1}_\Xi=\infty$ means: there is $r$ such that for every $s$ the number $\FV^{m+1}_{r,s}(V)$ is infinite for large $V$.
\end{enumerate}
If (a) and (b) hold, we write $\FV^{m+1}_\Xi\approx f$. The \emph{Dehn function} is defined in the same way, with edge loops of length at most $n$ in $\operatorname{VR}_r(\Xi)$ and simplicial maps of triangulated discs to $\operatorname{VR}_s(\Xi)$, counted by the number of triangles of the disc.
\end{definition}

\begin{lemma}[Invariance]\label{lem:coarse}
Let $f$ be non-decreasing and grow faster than linearly. The properties \textup{(a)}, \textup{(b)} and \textup{(c)} are invariant under coarse equivalences. The same holds for the Dehn function.
\end{lemma}
\begin{proof}
Let $\varphi\colon\Xi\to\Xi'$ and $\psi\colon\Xi'\to\Xi$ be mutually inverse coarse equivalences with upper control function $\varrho$ and $d(\psi\varphi(x),x)\le C$. They induce simplicial maps $\operatorname{VR}_r(\Xi)\to\operatorname{VR}_{\varrho(r)}(\Xi')$ and $\operatorname{VR}_{s'}(\Xi')\to\operatorname{VR}_{\varrho(s')}(\Xi)$, which do not increase the number of simplices. The maps $\psi\varphi$ and $\mathrm{id}$ are contiguous in $\operatorname{VR}_{\varrho(\varrho(r))+C}(\Xi)$. So $z$ and $\psi\varphi z$ differ by the boundary of a chain with at most $(m+1)V$ simplices, and
\[
\FV^{m+1}_{r,s}(V)\ \text{for }\Xi\quad\le\quad\FV^{m+1}_{\varrho(r),s'}(V)\ \text{for }\Xi'\quad+\quad(m+1)V
\]
if $s\ge\max(\varrho(s'),\varrho(\varrho(r))+C)$. All claims follow. For loops and discs attach the annulus given by the contiguity.
\end{proof}

So filling functions of $\Lm$ are defined and depend only on its commensurability class. For groups nothing changes. The next lemma compares with the usual definition by a complex with a free action, as in \cite{SW26}. Such a complex exists if and only if the group is of type $F_{m+1}$, also if the group has torsion.

\begin{lemma}[Agreement]\label{lem:agree}
Let $m\ge1$ and let $\Gm$ be a group that acts freely on an $m$-connected simplicial complex $W$ with cocompact $(m+1)$-skeleton. Let $\FV^{m+1}_W(V)$ be the largest filling volume of a simplicial $m$-cycle in $W$ with at most $V$ simplices, volumes being numbers of simplices. If $f$ is non-decreasing and grows faster than linearly, then $\FV^{m+1}_W\approx f$ if and only if $\FV^{m+1}_\Gm\approx f$ in the sense of Definition~\ref{def:coarsefv}. For $m=1$ the same holds for Dehn functions.
\end{lemma}
\begin{proof}
Let $\Gm$ carry a word metric.

\emph{Two chain maps.} Choose an equivariant map $\varphi$ from the vertices of $W$ to $\Gm$. Adjacent vertices have images at distance at most some $r_0$. So $\varphi$ is a simplicial map from the $(m+1)$-skeleton of $W$ to $\operatorname{VR}_{r_0}(\Gm)$. Conversely fix $s$ and a vertex $w_0$, and put $\psi(\gamma):=\gamma w_0$. Extend $\psi$ to a chain map $\psi_s\colon C_j(\operatorname{VR}_s(\Gm))\to C_j(W)$ for $j\le m+1$, one degree after the other. This is possible because $W$ is $m$-connected. By induction the boundary chain that has to be filled for a simplex has a bounded number of simplices, all at bounded distance from the image of a vertex. Up to translation by $\Gm$ there are only finitely many such chains. So $\psi_s$ can be chosen such that the image of every simplex has at most $C_s$ simplices and lies within bounded distance of the image of its vertices.

\emph{Homotopies.} For the same reason $\psi_s\varphi$ is chain homotopic to the identity of $C_*(W)$ in degrees at most $m$, by a homotopy that sends each simplex to a chain with at most $C_s$ simplices. If $s'$ is large compared with $r$, then $\varphi\psi_r$ and the inclusion are chain homotopic as maps $C_*(\operatorname{VR}_r(\Gm))\to C_*(\operatorname{VR}_{s'}(\Gm))$ in degrees at most $m$, again with bounded constants: a simplex and its image span a set of bounded diameter, hence a simplex of $\operatorname{VR}_{s'}(\Gm)$.

\emph{Upper bound for $\Gm$.} Let $z$ be an $m$-cycle in $\operatorname{VR}_r(\Gm)$ with at most $V$ simplices. Fill $\psi_r(z)$ in $W$, apply $\varphi$ and add the second homotopy. So $\FV^{m+1}_{r,s'}(V)\le\FV^{m+1}_W(C_rV)+C_rV$.

\emph{Lower bound for $\Gm$.} Let $z$ be an $m$-cycle in $W$ with at most $V$ simplices. If $\varphi(z)$ bounds a chain with $A$ simplices in $\operatorname{VR}_s(\Gm)$, apply $\psi_s$ and add the first homotopy: $z$ bounds a chain with at most $C_s(A+V)$ simplices. So $\FV^{m+1}_W(V)\le C_s\bigl(\FV^{m+1}_{r_0,s}(V)+V\bigr)$ for every $s\ge r_0$. As $f$ grows faster than linearly, the terms $V$ do not matter.

For Dehn functions replace chains by maps of circles, annuli and discs; $W$ is simply connected.
\end{proof}

\begin{lemma}[Discretization]\label{lem:discrete}
Let $r>0$ and $m\ge1$. There are $T$ and $C$, and for every $T'$ there are $s$ and $C'$, such that the following hold for every $m$-cycle $z$ in $\operatorname{VR}_r(\Lm.o)$ with at most $V\ge1$ simplices.
\begin{enumerate}[label=(\arabic*)]
\item Geodesic coning realizes $z$ as a Lipschitz cycle $\alpha$ in $X_T$ with $\mass\alpha\le CV$.
\item If $\alpha$ bounds a chain of mass $A$ in $X_{T'}$, then $z$ bounds a chain with at most $C'(A+V)$ simplices in $\operatorname{VR}_s(\Lm.o)$.
\end{enumerate}
Conversely, a filling of $z$ with $A$ simplices in $\operatorname{VR}_s(\Lm.o)$ gives a filling of $\alpha$ of mass at most $C_sA$ in some $X_{T'}$, where $T'$ depends only on $s$. The same holds for edge loops, discs and areas.
\end{lemma}
\begin{proof}
(1) and the converse are clear: geodesic coning, in the order given by a fixed total order of $\Lm.o$, maps a simplex of $\operatorname{VR}_s(\Lm.o)$ to a set of bounded diameter and volume near $\Lm.o$, and it is compatible with faces.

(2) Let $g\colon X\to\Sigma$ be the map to the nerve of (QC) in \S\ref{ss:chains} for the constant function $w=1$. The simplices of $z$ are realized with bounded Lipschitz constants. So there is $j=j(r)$ such that $g\circ\alpha$ has a simplicial approximation $g'$ on the $j$-th barycentric subdivision $\operatorname{sd}^jz$. The cycle $z'':=g'(\operatorname{sd}^jz)$ is cellular with at most $CV$ simplices, and it is joined to $g\circ\alpha$ by a homotopy of mass at most $CV$ in the carriers. The image under $g$ of the given filling of $\alpha$ and this homotopy together form a chain of mass at most $C(A+V)$ whose boundary $z''$ is cellular. By (FF) there is a cellular chain $\beta$ with $\partial\beta=z''$ and mass at most $C(A+V)$ in a bounded combinatorial neighborhood of $g(X_{T'})$. For each vertex $\iota$ in this neighborhood choose $q(\iota)\in\Lm.o$ at bounded distance from $C_\iota$. This defines a simplicial map to $\operatorname{VR}_s(\Lm.o)$ for a suitable $s$, and $q(\beta)$ has at most $C'(A+V)$ simplices and the boundary $q(z'')$. The map $q\circ g'$ and a simplicial approximation $\operatorname{sd}^jz\to z$ of the identity move the vertices by a bounded distance. So they are contiguous for large $s$, and $q(z'')$ and $z$ differ by the boundary of a chain with at most $C'V$ simplices.

For a loop of length $V$ and a disc of area $A$ push the disc into the $2$-skeleton of $\Sigma$ by Lemmas~\ref{lem:skel} and~\ref{lem:mass}, applied to the image of the disc in $\Sigma$. This fixes the boundary if it is an edge loop. A disc of area $A$ in a $2$-complex whose boundary is an edge loop of length $V$ can be replaced by a simplicial disc with at most $C(A+V)$ triangles \cite{Bri02}, \cite{BT02}. Compose it with $q$ and attach the annulus given by the contiguity.
\end{proof}

\Needspace{9\baselineskip}
\subsection{Periodic flats and filling functions}\label{ss:periodic}

\begin{lemma}\label{lem:flat}
There is a $K$-anisotropic maximal $K$-torus $\bT$ of $\bG$ that contains, for every $v\in S^+$, a maximal $K_v$-split torus of $\bG$. There is a $k$-dimensional flat $F$ of $X$ on which $h$ is bounded.
\end{lemma}
\begin{proof}
The group $\bG$ splits over a finite Galois extension of $K$. By Chebotarev's theorem there is a place $w\notin S^+$ that splits completely in it, and we may choose $w$ such that $\bG$ has a reductive model over $\OO_w$, necessarily split. Over the residue field of $w$ there is a maximal torus on which Frobenius acts through a Coxeter element of the Weyl group \cite[Proposition~3.3.3]{Car85}. It lifts to a maximal torus over $\OO_w$ \cite[XII, Corollaire~1.10]{SGA3}, because the scheme of maximal tori is smooth and $\OO_w$ is henselian. A Coxeter element does not have the eigenvalue $1$ on the cocharacters, so the lift $\bT_w$ is $K_w$-anisotropic.

For $v\in S^+$ let $\bT_v$ be a maximal $K_v$-torus containing $\bA_v$. The variety of maximal tori of $\bG$ is smooth and $K$-rational \cite[XIV, Th\'eor\`eme~6.1]{SGA3}, so it satisfies weak approximation. The normalizer of a maximal torus is smooth, so the orbits of $\bG(K_v)$ on the $K_v$-points of this variety are open. Hence there is a maximal $K$-torus $\bT$ that is conjugate to $\bT_v$ under $\bG(K_v)$ for all $v\in S^+$ and to $\bT_w$ under $\bG(K_w)$. It is $K_w$-anisotropic, so it is $K$-anisotropic.

By \cite[Th\'eor\`eme~4]{God64} and \cite[Theorem~11.2]{BKW13} the quotient $\bT(\A)/\bT(K)$ is compact. So $\bT(K)\cap\Gm$ is cocompact in $\prod_{v\in S^+}\bT(K_v)$, and this group acts cocompactly on the product of the apartments of the maximal split tori contained in $\bT$, a flat $F\times F^\flat\subset X\times X^\flat$. As $h$ is $\Gm$-invariant and continuous, it is bounded on this flat. Fix $p\in F^\flat$. As $h$ is Lipschitz, $h(x,o^\flat)\le h(x,p)+C\,d(p,o^\flat)$ is bounded for $x\in F$.
\end{proof}

This lemma is close to \cite[Propositions~3.2(a) and~3.2(b)]{BW07}, where weak approximation in the variety of maximal tori is used in the same way, with an anisotropic torus at one more place. Over function fields \cite[Lemma~4(a)]{BW07}, which also rests on a Coxeter element, gives this torus at every place, and Chebotarev's theorem is not needed.

\begin{proof}[Proof of Corollary~\ref{cor:fill}]
\emph{Upper bounds in} (1) \emph{and} (2). Let $z$ and $\alpha$ be as in Lemma~\ref{lem:discrete}. If $m\le k-2$, then $\alpha$ bounds a chain of mass at most $CV^{(m+1)/m}$ in some $X_{T'}$, by (Iso) and Corollary~\ref{cor:chains}(1). If $\mass\alpha<1$, choose once and for all an $m$-cycle $\beta$ of mass $2$ in some $X_T$ and apply this to $\alpha+\beta$ and to $\beta$. The difference of the two fillings has boundary $\alpha$ and mass at most $C\le CV^{(m+1)/m}$, as $V\ge1$. A loop of length at most $V$ in $X_T$ bounds a disc of area at most $CV^2$ in $X$, its geodesic cone from one of its points. By part~(b) of the Main Theorem with $n=2\le k-1$, applied to this disc, it bounds a disc of area at most $CV^2$ in some $X_{T'}$. Apply Lemma~\ref{lem:discrete}(2).

\emph{Lower bounds in} (1) \emph{and} (2). By Lemma~\ref{lem:flat} there is a flat $F$ of dimension $k$ in some $X_T$. For $m+1\le k$ approximate a round $m$-sphere of radius $R$ in $F$ at unit scale by a cycle in $\operatorname{VR}_r(\Lm.o)$ with at most $CR^m$ simplices. If it bounds a chain with $A$ simplices in $\operatorname{VR}_s(\Lm.o)$, then the sphere bounds a chain of mass at most $C_sA+CR^m$ in $X$. The nearest-point projection to the $(m+1)$-plane in $F$ that contains the sphere is $1$-Lipschitz, and it maps this chain to a filling of the sphere in the plane. So $C_sA\ge cR^{m+1}-CR^m$. For discs use this with $m=1$.

(3) \emph{Lower bounds.} We replace the spheres $a_L$ of part~(c) of the Main Theorem by simplicial cycles and use that they are maps with a controlled local Lipschitz constant.

\emph{Step 1: a fine triangulation.} We claim that for all large $L$ there is a triangulation $\Theta_L$ of the domain $S^{k-1}$ of $a_L$ with at most $CL^{k-1}$ simplices such that $a_L$ is $C$-Lipschitz on every simplex, after the simplex has been rescaled to unit size.

If the $K$-rank is one, $a_L$ parametrizes $\partial B$ by radial projection. The convex set $B$ contains a ball of radius $cL$ and lies in a ball of radius $CL$, both around $y_0$. So $a_L$ is $C$-Lipschitz on the round sphere of radius $L$, and we take a triangulation at unit scale.

Let the $K$-rank be at least $2$. The domain is $S(x,t)$ with $t=C_0L$, and by the proof of Proposition~\ref{prop:deepspheres} the local Lipschitz constant of $a_L$ near a point $y$ is at most $C(1+h(y))^{E'}$. Identify $S(x,t)$ by a bi-Lipschitz map, with constants independent of $L$, with the boundary of a cube whose side is an integer $\approx L$, and divide it into unit cubes. The function $u(y):=c\,(1+h(y))^{-E'}$ has values in $(0,1]$, and its Lipschitz constant is small if $c$ is small. So there is a triangulation $\Theta_L$ of scale $u$ as in \S\ref{ss:triang}. On a simplex of size $\approx u$ the map $a_L$ has the Lipschitz constant $\lesssim1/u$. The number of simplices is at most
\[
C\int_{S(x,t)}u^{-(k-1)}\le C\int_{S(x,t)}(1+h)^{(k-1)E'}\le C\int_{S(x,t)}e^{b\,h}\le CL^{k-1},
\]
by the same integral as in the proof of Proposition~\ref{prop:deepspheres}.

\emph{Step 2: a cycle in the orbit.} The image of $a_L$ lies in $X_{T_0}$, which has bounded distance from $\Lm.o$ by Proposition~\ref{prop:orbits}. For every vertex $v$ of $\Theta_L$ choose $q(v)\in\Lm.o$ with $d(q(v),a_L(v))\le C$. Adjacent vertices have images at distance at most some $r$ that does not depend on $L$. So $q$ defines a simplicial map from $\Theta_L$ to $\operatorname{VR}_r(\Lm.o)$, and the image of the fundamental cycle is a $(k-1)$-cycle $z_L$ with at most $CL^{k-1}$ simplices.

\emph{Step 3: comparison with $a_L$.} Let $\alpha_L\colon S^{k-1}\to X$ be the composition of $q$ with the geodesic realization of $\operatorname{VR}_r(\Lm.o)$ in Lemma~\ref{lem:discrete}. As a chain it is the realization of $z_L$, since simplices on which $q$ is degenerate contribute only degenerate simplices. On every rescaled simplex $\alpha_L$ and $a_L$ are $C$-Lipschitz, and their distance is at most $C$. So the geodesic homotopy between them has volume at most $CL^{k-1}$. It stays in $X_{T_1}$ with $T_1$ independent of $L$.

\emph{Step 4: conclusion.} Let $s\ge r$, and suppose that $z_L$ bounds a chain with $A$ simplices in $\operatorname{VR}_s(\Lm.o)$. Its realization is a chain of mass at most $C_sA$ in some $X_{T_2}$, where $T_2$ depends only on $s$. Together with the homotopy of Step~3 it is a filling of $a_L$ in $X_T$, $T:=\max(T_1,T_2)$, of mass at most $C_sA+CL^{k-1}$. By Theorem~\ref{thm:dimk} this is impossible for large $L$ if $S$ contains no archimedean place. Otherwise
\[
C_sA\ge e^{cL}-CL^{k-1}\ge\tfrac12e^{cL}
\]
for all large $L$, where $c$ does not depend on $s$. Since $\FV^k_{r,s}(V)$ is non-decreasing in $V$, the choice $L\approx c'V^{1/(k-1)}$ gives the lower bound of Definition~\ref{def:coarsefv}(b), or (c). For $k=2$ the cycle $z_L$ is given by an edge loop of length at most $CL$. A disc that fills it is a chain, so its area is at least $c_se^{cL}$.

\emph{Upper bounds.} Let $S$ contain an archimedean place. We follow Gromov's argument for loops in lattices \cite[5.A$_7$]{Gro93}: apply a retraction with exponentially growing Lipschitz constants to a filling that stays close to the cycle. Let $m:=k-1$ and let $z$ and $\alpha$ be as in Lemma~\ref{lem:discrete}, so that $\alpha$ is a cycle in $X_T$ with $\mass\alpha\le CV$. We may assume $\mass\alpha\ge1$ as above. By (Iso) $\alpha$ bounds a chain $\beta$ in $X$ of mass at most $CV^{(m+1)/m}$ whose support has distance at most $CV^{1/m}$ from $\supp\alpha$. Since $h$ is Lipschitz, $h\le T+CV^{1/m}$ on $\supp\beta$. The retraction $\rho\colon X\to X_T$ of Proposition~\ref{prop:flow} fixes $\alpha$, and its local Lipschitz constant on $\supp\beta$ is at most $C\exp(CV^{1/m})$. So $\rho(\beta)$ is a filling of $\alpha$ in $X_T$ of mass at most $C\exp(CV^{1/m})$. Apply Lemma~\ref{lem:discrete}(2). For a loop of length at most $V$ use the geodesic cone from a point of the loop, a disc of area at most $CV^2$ on which $h\le T+CV$.
\end{proof}

The proof of the upper bound in (3) works in every dimension: if $S$ contains an archimedean place, then $\FV^{m+1}_\Lm(V)\preceq\exp(V^{1/m})$ for all $m\ge1$. For $m\ge k$ we do not know the exact growth.

\subsection{Spheres and balls, and uniqueness in dimension \texorpdfstring{$k$}{k}}\label{ss:balls}
We add two statements on the filling functions, one on spheres and one on dimension $k$. They are not used elsewhere.

\emph{Spheres and balls.} Corollary~\ref{cor:fill}(1) concerns cycles and chains, whereas the conjecture of Bestvina, Eskin and Wortman \cite[Conjecture~3]{BEW13} is about spheres and balls. For $m=1$ this is Corollary~\ref{cor:fill}(2). The other dimensions follow from the relative Hurewicz theorem. The homotopical and the homological filling functions of spheres are known to be closely related for $m\ge2$, see \cite{You11}.

\begin{proposition}\label{prop:balls}
Let $k\ge3$ and $1\le m\le k-2$.
\begin{enumerate}[label=(\arabic*)]
\item For every $T\ge1$ there are $T'$ and $C$ such that every Lipschitz map $f\colon S^m\to X_T$ of volume $V\ge1$, for $m=1$ of length $V\ge1$, extends to a Lipschitz map $D^{m+1}\to X_{T'}$ of volume at most $CV^{(m+1)/m}$.
\item Let $S\supseteq V_\infty$, $m\ge2$, and let $W$ be an $m$-connected simplicial complex on which $\Gm$ acts freely, with cocompact $(m+1)$-skeleton. Every admissible map $S^m\to W$ of volume $V$, that is, one for which the preimage of the open $m$-cells consists of $V$ open balls that are mapped homeomorphically onto cells, extends to an admissible map $D^{m+1}\to W$ of volume at most $CV^{(m+1)/m}+C$.
\end{enumerate}
\end{proposition}
\begin{proof}
(2) The image of the fundamental class is a cellular cycle $z$ with at most $V$ cells. By Corollary~\ref{cor:fill}(1) and Lemma~\ref{lem:agree} it bounds a cellular chain $c$ with $A\le CV^{(m+1)/m}+C$ cells. The space $W^{(m)}$ is $(m-1)$-connected, hence simply connected, and $(W^{(m+1)},W^{(m)})$ is $m$-connected. So the Hurewicz maps
\[
\pi_{m+1}(W^{(m+1)},W^{(m)})\to H_{m+1}(W^{(m+1)},W^{(m)}),\qquad\pi_m(W^{(m)})\to H_m(W^{(m)})
\]
are isomorphisms. The first group is therefore free abelian on the $(m+1)$-cells, and $c$ is the class of a map of $D^{m+1}$ that maps $A$ disjoint balls homeomorphically onto the cells of $c$ and the rest to $W^{(m)}$. Its boundary has the class $\partial c=z$ in $H_m(W^{(m)})=\pi_m(W^{(m)})$, so it is homotopic in $W^{(m)}$ to the given map. Attach this homotopy.

(1) For $m=1$ parametrize the loop proportionally to arc length and apply part~(b) of the Main Theorem with $n=2$ to its geodesic cone, as in the proof of Corollary~\ref{cor:fill}(2). Let $m\ge2$. By part~(b) of the Main Theorem, applied to a ball with its boundary sphere, it is enough to find an extension $D^{m+1}\to X$ of volume at most $CV^{(m+1)/m}$. The symmetric space $\Xinf$ has a torsion-free discrete cocompact group of isometries \cite{Bor63}, so it has an invariant triangulation. Together with the cells of $\Xf$ this gives a triangulation of $X$ whose simplices are uniformly bi-Lipschitz to simplices of finitely many shapes. Push $f(S^m)$ into the $m$-skeleton by Lemma~\ref{lem:skel}, for the image of the volume measure of $f$. By Lemma~\ref{lem:mass} the resulting map $f_1\colon S^m\to X^{(m)}$ has volume at most $CV$. The homotopy moves points by a bounded distance, so its $(m+1)$-dimensional volume is at most $CV$ as well. The degrees of $f_1$ over the open $m$-simplices form a cellular cycle with at most $CV$ simplices. By (Iso) and (FF) it bounds a cellular chain with at most $C(V^{(m+1)/m}+1)$ simplices. Now argue as in~(2), with $X$ in place of $W$. All maps can be taken Lipschitz, and the parts with values in $X^{(m)}$ have $(m+1)$-dimensional volume zero.
\end{proof}

So for $S\supseteq V_\infty$ the inequality of \cite[Conjecture~3]{BEW13} holds for spheres and balls, if the volume is the number of cells of the top dimension. In \cite{BEW13} it is the number of all cells. In that form we do not claim it for $m\ge2$, because a sphere with few $m$-cells in our sense may have a cell structure with many cells.

\emph{Dimension $k$ without archimedean places.} If $S$ contains no archimedean place, Corollary~\ref{cor:fill}(3) says $\FV^k_\Lm=\infty$. This means that some $(k-1)$-cycles near $\Lm$ have no filling near $\Lm$, and it does not mean that fillings are large: a cycle that has a filling near $\Lm$ has a small one.

\begin{proposition}\label{prop:unique}
Suppose that $S$ contains no archimedean place, and let $k\ge2$.
\begin{enumerate}[label=(\arabic*)]
\item Two $k$-chains in $X$ with the same boundary are equal as currents.
\item There is $C$ such that for all $T'\ge T\ge1$ every $(k-1)$-cycle $\alpha$ in $X_T$ of mass $V\ge1$ that bounds a chain in $X_{T'}$ bounds a chain of mass at most $CV^{k/(k-1)}$ in $X_{T'+C}$.
\item For all $r\le s$ there are $s'$ and $C$ such that every $(k-1)$-cycle in $\operatorname{VR}_r(\Lm.o)$ with at most $V\ge1$ simplices that bounds in $\operatorname{VR}_s(\Lm.o)$ bounds a chain with at most $CV^{k/(k-1)}$ simplices in $\operatorname{VR}_{s'}(\Lm.o)$.
\end{enumerate}
\end{proposition}
\begin{proof}
(1) The difference is an integral current $\mathcal B$ of dimension $k$ with compact support and $\partial\mathcal B=0$. Now $X$ is a locally finite polyhedral complex of dimension $k$. By the constancy theorem \cite[4.1.7]{Fed69} $\mathcal B$ is an integral multiple of the current of integration on every open $k$-cell, and the $(k-1)$-skeleton is a null set. So $\mathcal B$ is a cellular cycle of dimension $k=\dim X$. As $X$ is contractible, it is a boundary, and since there are no cells of dimension $k+1$, it is $0$.

(2) Let $\gamma$ be a filling of $\alpha$ in $X_{T'}$, and $\mathcal B$ the current of $\gamma$. By (1) every filling of $\alpha$ in $X$ gives the same current. So $\mass\mathcal B\le\FV_X(\alpha)\le CV^{k/(k-1)}$ by (Iso), and $\supp\mathcal B\subseteq X_{T'}$. The chain $\gamma$ itself may have a larger mass, because its simplices can cancel. Apply (FF) to $\alpha$ in a simplicial subdivision of $X$ with finitely many shapes: $\alpha-\partial Q(\alpha)=P(\alpha)$ is cellular, $Q(\alpha)$ has mass at most $CV$, and it lies near $\supp\alpha$. The current $\mathcal B-Q(\alpha)$ has a cellular boundary. The construction of (FF) replaces it by a cellular chain near its support with the same boundary; by the argument of~(1) it is equal to this chain. So it is a cellular chain of mass at most $CV^{k/(k-1)}$. Together with $Q(\alpha)$ it is the filling we want.

(3) Realize the cycle and its filling by geodesic coning. By Lemma~\ref{lem:discrete} we get a cycle $\alpha$ in some $X_T$ with $\mass\alpha\le CV$ that bounds in some $X_{T'}$, where $T'$ depends only on $s$. If $\mass\alpha\ge1$, apply~(2) and Lemma~\ref{lem:discrete}(2). If $\mass\alpha<1$, the argument of~(2) applies as well, because then $\FV_X(\alpha)\le C$, as in the proof of Corollary~\ref{cor:fill}.
\end{proof}

For example, let $k=2$ and $\Gm=\SL_3(\Fq[t])$. This group is not finitely presented. Fix a length $s$ and take all relations of length at most $s$. The proposition says that every loop of length $V$ that is a consequence of them, in the homological sense, has homological area at most $CV^2$ with respect to the relations of some length $s'$.
\section{Asymptotic cones}\label{sec:acones}

In this section we prove Corollary~\ref{cor:cones}: every asymptotic cone of $\Lm$ is $(k-2)$-connected, and none is $(k-1)$-connected. In \S\ref{ss:cutpoints} we remove a compact set from the cone and prove Corollary~\ref{cor:divergence}. For the first two statements we carry out the descent inside the cone and use the flats with a deep center. Let $k\ge2$.

Let $\omega$ be a non-principal ultrafilter and $(s_i)$ a sequence of scales tending to infinity. The \emph{asymptotic cone} $\Xi_\omega$ of a metric space $\Xi$ is the ultralimit of the spaces $(\Xi,d/s_i)$ with chosen base points. This means the following. Points of $\Xi_\omega$ are represented by sequences $(x_i)$ in $\Xi$ for which $d(x_i,e_i)/s_i$ is bounded, where $(e_i)$ are the base points, the distance of two of them is $\lim_\omega d(x_i,y_i)/s_i$, and points at distance $0$ are identified. The space $\Xi_\omega$ is complete, and it is geodesic if $\Xi$ is. Asymptotic cones were introduced by Gromov and, in this form, by van den Dries and Wilkie \cite{DW84}; for introductions see \cite[\S2]{Gro93}, \cite[\S2.4]{KL97}, \cite[Section~3]{DS05} and \cite{DK18}. Quasi-isometric spaces have bi-Lipschitz homeomorphic cones \cite[Remark~3.16]{DS05}: if $f\colon\Xi\to\Xi'$ satisfies $L^{-1}d(x,y)-A\le d(f(x),f(y))\le L\,d(x,y)+A$, then $(x_i)\mapsto(f(x_i))$ defines a map $\Xi_\omega\to\Xi'_\omega$ with the same inequalities without the constant $A$, because $A/s_i\to0$, and it is onto if every point of $\Xi'$ has distance at most $A$ from $f(\Xi)$. For $\Lm$ we use a large-scale geodesic metric in its coarse class, which is unique up to quasi-isometry; for a group this is a word metric. A space is $n$-connected if it is non-empty and $\pi_0,\dots,\pi_n$ vanish.

\begin{theorem}\label{thm:acones}
Every asymptotic cone $\Lm_\omega$ of $\Lm$ is $(k-2)$-connected. More precisely, there is a constant $C$ such that for $1\le i\le k-1$ every continuous map $\alpha\colon\partial I^i\to\Lm_\omega$ extends to a continuous map $I^i\to\Lm_\omega$ whose image has diameter at most $C\diam\alpha(\partial I^i)$.
\end{theorem}

The idea of the proof is to carry out the descent of \S\ref{ss:descent} \emph{inside} the cone. There a step at height $H$ multiplies the Lipschitz constant by a fixed factor, so after logarithmically many steps the loss is polynomial. But it moves points only by a distance $\lesssim H$, and $H$ decreases geometrically. In the cone we can therefore take infinitely many steps, and they converge to a continuous map. Random maps enter this proof only through the undistortedness of $\Lm$ (Proposition~\ref{prop:undist}), that is, through the statement that the cones of $\Lm$ are those of $\Lm.o$ with the metric of $X$. For $S^+=S$ one can quote \cite[Theorem~A]{LMR00} instead.

\subsection{The height on the cone}\label{ss:conesupper}
Fix $\omega$ and $(s_i)$ and take base points in $\Lm.o$. The cone $X_\omega$ is a complete CAT(0) space. As $h$ is $\kappa$-Lipschitz and bounded on $\Lm.o$, the function $h_\omega(y):=\lim_\omega h(y_i)/s_i$ is well defined and $\kappa$-Lipschitz on $X_\omega$.

\begin{lemma}\label{lem:conelimit}
\begin{enumerate}[label=(\arabic*)]
\item $\Lm_\omega$ is bi-Lipschitz homeomorphic to $\{h_\omega=0\}\subset X_\omega$.
\item Let $h_\omega(b)>0$. There is a $\kappa$-Lipschitz function $\mu$ on $X_\omega$ with $\mu(b)=h_\omega(b)$ and
\[
\mu(y)\le h_\omega(y)\le\mu(y)+\frac{\kappa^2d(y,b)^2}{2h_\omega(b)}\qquad\text{for all }y\in X_\omega .
\]
If $\mu(y)\ge H$, there is $y'$ with $\mu(y')=H$ and $d(y,y')=(\mu(y)-H)/\kappa$.
\item For $h_\omega(b)>0$ and $0\le r\le h_\omega(b)/\kappa$ there is $y$ with $d(b,y)=r$ and $h_\omega(y)\le h_\omega(b)-\kappa r/2$.
\item Let $\mu$ be as in \textup{(2)}. For every $H$ there is a map $\Omega\colon\Sk(\{\mu=H\})\to\{\mu=H\}$ that is the identity on vertices and $C\diam V(\delta)$-Lipschitz on every simplex $\delta$. Here $C$ does not depend on $\mu$ and $H$.
\end{enumerate}
\end{lemma}
\begin{proof}
(1) By Proposition~\ref{prop:red}(2) $d(y,X_1)\le2h(y)/\kappa$, and $X_1$ has bounded distance from $\Lm.o$ by Proposition~\ref{prop:orbits}. So $\{h_\omega=0\}$ consists of the points that are represented by sequences in $\Lm.o$. By Proposition~\ref{prop:undist}(1) the metric of $X$ on $\Lm.o$ is quasi-isometric to the metrics that define $\Lm_\omega$. (2) Let $b$ be represented by $(b_i)$ and put $\mu(y):=\lim_\omega\mu_{y_i}(\zeta^*(b_i))/s_i$. Divide the inequality in Lemma~\ref{lem:P}(1) by $s_i$. For the last claim move $y_i$ along a ray pointing away from the center. (3) is the limit of Lemma~\ref{lem:lower}. 

(4) Let $Z^i:=\{y\in X:\mu_y(\zeta^*(b_i))=Hs_i\}$ and let $\Omega^i\colon\Sk(Z^i)\to N_C(Z^i)$ be the map of Proposition~\ref{prop:young}. Every point $y$ of $\{\mu=H\}$ is represented by a sequence $(y_i)$ with $\mu_{y_i}(\zeta^*(b_i))=Hs_i+o(s_i)$. Moving $y_i$ by $o(s_i)$ along a ray towards or away from the center we may assume $y_i\in Z^i$. Fix one such representative for every $y$. For a simplex with the different vertices $y^0,\dots,y^m$ the points $y^0_i,\dots,y^m_i$ are different for $\omega$-almost all $i$, so they span a simplex of $\Sk(Z^i)$. For barycentric coordinates $p=(p_0,\dots,p_m)$ put
\[
\Omega\Bigl(\sum_np_ny^n\Bigr):=\lim_\omega\Omega^i\Bigl(\sum_np_ny^n_i\Bigr)\in X_\omega .
\]
The limit exists, since the point on the right has distance at most $C(\diam\{y^n_i\}+1)=O(s_i)$ from $y^0_i$. With respect to $d/s_i$ the map $\Omega^i$ has on the simplex the Lipschitz constant $C(\diam\{y^n_i\}+1)/s_i$, which tends to $C\diam\{y^n\}$. As $d(\Omega^i(y^n_i),y^n_i)\le C$, $\Omega$ is the identity on vertices. On $N_C(Z^i)$ we have $|\mu(\zeta^*(b_i))-Hs_i|\le C$, so $\mu=H$ in the limit. The representatives are chosen for the points and not for the simplices, so the definitions agree on common faces.
\end{proof}

Bux and Wortman remarked that it would be of interest to generalize their theorem on horospheres to asymptotic cones of buildings \cite[end of Section~7]{BW11}. Part~(4) is a step in this direction, for limits of horospheres centered at Kempf--Rousseau centers.

From now on we work in $X_\omega$. There are no additive constants, and maps need only be continuous.

\emph{The cone is not a discrete building.} By Kleiner and Leeb \cite[Theorem~5.2.1, Corollary~5.1.3, \S4.3]{KL97} the asymptotic cones of symmetric spaces of noncompact type and of euclidean buildings, and finite products of them, are euclidean buildings of the same rank in the sense of \cite[\S4.1]{KL97}. So $X_\omega$ is a euclidean building of rank $k$. But its affine Weyl group contains all translations of an apartment, so it is \emph{not discrete}. It has no cell structure, and arguments with chambers of $X_\omega$, with local finiteness or with retractions centered at a chamber are not available. We do not use any of these. All constructions with sectors, chambers at infinity and opposite chambers take place in $X$, in the proof of Proposition~\ref{prop:young}, and only their results are passed to the limit. For Theorem~\ref{thm:acones} we need only that $X_\omega$ is a complete CAT(0) space and Lemma~\ref{lem:conelimit}; the triangulations below are triangulations of the cube $I^i$. The building structure of $X_\omega$ is used only in \S\ref{ss:coneslower}, through one homological statement of \cite{KL97} that holds without discreteness.

\begin{lemma}[Local extension in the cone]\label{lem:conelocal}
There is $C_1\ge1$ such that for $1\le i\le k-1$, $T>0$ and $0\le \varrho\le T/2\kappa$ every continuous map $\alpha\colon\partial I^i\to\{h_\omega\le T\}$ whose image has diameter at most $\varrho$ extends to a continuous map $I^i\to\{h_\omega\le T+C_1\varrho^2/T\}$ whose image has diameter at most $C_1\varrho$.
\end{lemma}
\begin{proof}
Let $a\colon I^i\to X_\omega$ be the geodesic cone of $\alpha$ from a point of its image. Let $b_0$ maximize $h_\omega$ on the image of $\alpha$ and put $H:=h_\omega(b_0)$, so that $h_\omega\circ a\le H+\kappa \varrho$. If $H\le T-\kappa \varrho$, take $a$. Otherwise $H\ge T/2$. Let $\mu$ be the function of Lemma~\ref{lem:conelimit}(2) for $b_0$, and put $d^+:=(\mu\circ a-H)/\kappa\le \varrho$ and $\mathcal U:=\{d^+>0\}$. This open subset of $I^i$ is disjoint from $\partial I^i$, where $\mu\circ a\le h_\omega\circ a\le H$.

Take a locally finite triangulation of $\mathcal U$ that is so fine that $\diam a(\sigma)\le\frac12\min_\sigma d^+$ for every simplex $\sigma$. Then $d^+$ varies on $\sigma$ at most by the factor $\frac32$. For a vertex $v$ choose $z_v\in\{\mu=H\}$ with $d(a(v),z_v)=d^+(v)$. For the vertices of $\sigma$ these points have mutual distance $\lesssim\min_\sigma d^+$. On $\mathcal U$ let $a'$ be the composition of the simplicial map $v\mapsto z_v$ with the map $\Omega$ of Lemma~\ref{lem:conelimit}(4), which is possible because $i\le k-1$. Outside $\mathcal U$ let $a':=a$. For $x\in\mathcal U$ we have $d(a'(x),a(x))\lesssim d^+(x)$, and this tends to $0$ when $x$ approaches the frontier of $\mathcal U$. So $a'$ is continuous. On its image $\mu\le H$ and $d(\cdot,b_0)\lesssim \varrho$, hence $h_\omega\le H+C \varrho^2/H\le T+C_1\varrho^2/T$.
\end{proof}

\begin{lemma}[Descent in the cone]\label{lem:conedescent}
There are $\delta\in(0,\frac18)$ and $C_2$ such that the following holds for $1\le i\le k-1$ and $H>0$. Let $\beta\colon I^i\to\{h_\omega\le H\}$ be continuous with $\beta(\partial I^i)\subset\{h_\omega\le H/2\}$. There is a continuous map $\beta'\colon I^i\to\{h_\omega\le(1-\delta)H\}$ with $\beta'=\beta$ on $\partial I^i$ and $d(\beta(x),\beta'(x))\le C_2H$ for all $x$.
\end{lemma}
\begin{proof}
\emph{Constants.} Let $C_1\ge1$ be the constant of Lemma~\ref{lem:conelocal}, and put
\[
D_1:=1+\frac8\kappa,\qquad D_{j+1}:=2C_1D_j,\qquad C_4:=D_k .
\]
Let $\delta\in(0,\frac18)$ be so small that
\begin{equation*}
(\kappa+2)\delta\le\tfrac12,\qquad\tfrac{8\kappa}3C_4\delta\le1,\qquad\tfrac43kC_1C_4^2\delta\le1 .\tag{$*$}
\end{equation*}
Put $r:=\delta H$ and $T_0:=(1-2\delta)H\ge\frac34H$.

\emph{The part that is kept.} Triangulate $I^i$ such that $\diam\beta(\sigma)\le r$ for all simplices. Let $\mathcal K$ be the union of the closed simplices on which $h_\omega\circ\beta\le T_0$, and $\beta':=\beta$ on $\mathcal K$. On a simplex that meets $\partial I^i$ we have $h_\omega\circ\beta\le\frac H2+\kappa\delta H\le T_0$. So $\partial I^i\subset\mathcal K$.

\emph{Vertices.} Let $v\notin\mathcal K$. If $h_\omega(\beta(v))\le T_0$, put $\beta'(v):=\beta(v)$. Otherwise $h_\omega(\beta(v))>\frac34H\ge4r$, and Lemma~\ref{lem:conelimit}(3) for the distance $4r/\kappa$ gives a point $\beta'(v)$ with height at most $H-2r=T_0$. Adjacent vertices have images at distance at most $r+8r/\kappa=D_1r$.

\emph{Simplices.} Put $T_j:=T_{j-1}+C_1(D_jr)^2/T_{j-1}$. For $j=1,\dots,i$ we extend $\beta'$ over the $j$-simplices outside $\mathcal K$, with height at most $T_j$ and an image of diameter at most $C_1D_jr$. The image of the boundary of such a simplex has diameter at most $D_jr$: for $j=1$ this was just shown; for $j\ge2$ every proper face has an image of diameter at most $\max(r,C_1D_{j-1}r)=C_1D_{j-1}r$, and any two faces of codimension one meet, so the diameter is at most $2C_1D_{j-1}r=D_jr$. By ($*$)
\[
D_jr\le C_4\delta H\le\frac{3H}{8\kappa}\le\frac{T_0}{2\kappa}\le\frac{T_{j-1}}{2\kappa}.
\]
So Lemma~\ref{lem:conelocal} applies with $T=T_{j-1}$ and $\varrho=D_jr$ and gives the extension.

\emph{Height.} By ($*$) $T_i\le T_0+kC_1C_4^2\delta^2H^2/(\frac34H)\le(1-2\delta)H+\delta H=(1-\delta)H$.

\emph{Displacement.} On $\mathcal K$ nothing moves. Let $x$ lie in a simplex $\sigma\not\subset\mathcal K$ and let $v$ be a vertex of $\sigma$. Then
\[
d(\beta(x),\beta'(x))\le\diam\beta(\sigma)+d(\beta(v),\beta'(v))+\diam\beta'(\sigma)\le\Bigl(1+\frac4\kappa+C_1C_4\Bigr)r .\qedhere
\]
\end{proof}

\begin{proof}[Proof of Theorem~\ref{thm:acones}]
By Lemma~\ref{lem:conelimit}(1) we may replace $\Lm_\omega$ by $\{h_\omega=0\}$. Let $\alpha\colon\partial I^i\to\{h_\omega=0\}$ be continuous, $1\le i\le k-1$, let $D$ be the diameter of its image and $\beta_0$ a geodesic cone of $\alpha$ in $X_\omega$. Then $h_\omega\circ\beta_0\le H_0:=\kappa D$. Put $H_j:=(1-\delta)^jH_0$. As $h_\omega=0$ on the image of $\alpha$, Lemma~\ref{lem:conedescent} can be applied again and again. We get continuous extensions $\beta_j\colon I^i\to\{h_\omega\le H_j\}$ of $\alpha$ with
\[
\sup_xd(\beta_j(x),\beta_{j+1}(x))\le C_2(1-\delta)^jH_0 .
\]
So the $\beta_j$ converge uniformly. The limit is continuous, extends $\alpha$, satisfies $h_\omega=0$, and its image has diameter at most $CD$.
\end{proof}

\subsection{No asymptotic cone is \texorpdfstring{$(k-1)$}{(k-1)}-connected}\label{ss:coneslower}

\begin{theorem}\label{thm:aconeslower}
We have $\pi_{k-1}(\Lm_\omega)\ne0$ for every asymptotic cone $\Lm_\omega$ of $\Lm$.
\end{theorem}
\begin{proof}
We construct a flat $E_\omega\subset X_\omega$ of dimension $k$, a point $x\in E_\omega$ with $h_\omega(x)>0$, and a compact convex neighborhood $B$ of $x$ in $E_\omega$ with $h_\omega=0$ on $\partial B$. For this we need points $x_i\in G.o$ with $h(x_i)=s_i+O(1)$ at distance $\lesssim s_i$ from the given base points $\lambda_i.o$. Take any $x_i'\in G.o$ of this height; $h$ is unbounded on $G.o$. By Propositions~\ref{prop:red}(2) and~\ref{prop:orbits} there is $\lambda_i'\in\Lm$ with $d(x_i',\lambda_i'.o)\lesssim s_i$. Put $x_i:=\lambda_i\lambda_i'^{-1}x_i'$. As $\lambda_i\lambda_i'^{-1}$ lies in $\Lm_{\mathsf W^2}$, the height changes only by a bounded amount, by Lemma~\ref{lem:window}(2).

If the $K$-rank is one, apply the proof of Proposition~\ref{prop:deepflat} to $x_i$ and $L=s_i$. We get flats $E_i$ at bounded distance from $x_i$ and convex sets $B_i\subset E_i$ that contain balls of radius $s_i/2\kappa$, lie in balls of radius $Cs_i$ and satisfy $h=0$ on $\partial B_i$. In the limit we get $E_\omega$, $x$ and $B$. Since the $B_i$ contain balls of a radius proportional to $s_i$, the boundary of $B$ is the limit of the $\partial B_i$. If the $K$-rank is at least $2$, Lemma~\ref{lem:randomflat} gives points $x'_i$ with $d(x_i,x'_i)\le2$ and flats $E_i$ through $x'_i$ with $h\lesssim\log s_i$ on the sphere of radius $C_0s_i$ around $x'_i$. In the limit we get $E_\omega$, a point $x$ with $h_\omega(x)=1$ and a round ball $B$.

Recall that $X_\omega$ is a euclidean building of rank $k$ that is not discrete. The set $B$ is a closed $k$-ball embedded in $X_\omega$. It represents a class in $H_k(X_\omega,\partial B)$ whose image in $H_k(X_\omega,X_\omega\smallsetminus\{x\})$ is not zero \cite[Lemma~6.2.1]{KL97}. As $X_\omega$ is contractible, the boundary map from this group to the reduced homology group $\tilde H_{k-1}(X_\omega\smallsetminus\{x\})$ is injective. So $\partial B$ is not a boundary in $X_\omega\smallsetminus\{x\}$, which contains $\{h_\omega=0\}$. Hence $\partial B$ is not null-homotopic in $\{h_\omega=0\}$.
\end{proof}

\subsection{Complements of compact sets, and divergence}\label{ss:cutpoints}
\begin{theorem}\label{thm:compact}
Let $k\ge2$, let $\Lm_\omega$ be an asymptotic cone of $\Lm$, and let $\mathsf F\subset\Lm_\omega$ be compact. Then $\Lm_\omega\smallsetminus\mathsf F$ is $(k-2)$-connected. Likewise $X_\omega\smallsetminus\mathsf F$ is $(k-2)$-connected for every asymptotic cone $X_\omega$ of $X$ and every compact $\mathsf F\subset X_\omega$.
\end{theorem}
The second claim concerns only products of symmetric spaces and buildings. Its proof, which follows that of the first claim for $K$-rank at least $2$, uses no lattice.
For $\mathsf F=\emptyset$ the first claim is Theorem~\ref{thm:acones}, which is used in the proof. It is part~(1) of Corollary~\ref{cor:divergence}. The proof for $K$-rank at least $2$ is in this subsection, the one for $K$-rank one in \S\ref{ss:rankonecompact}. We first deduce the rest of the corollary. For cut points, that is, for the other two parts, \S\ref{ss:rankonecompact} is not needed: in $K$-rank one $X_T$ has, by Lemma~\ref{lem:disjoint}, bounded distance from the complement of a family of disjoint open horoballs, and $k\ge2$, so no asymptotic cone of $\Lm$ has a cut point by a theorem of Dru\c tu, Mozes and Sapir \cite[Theorem~5.12 and Lemma~3.17(i)]{DMS10}. Their theorem assumes that the rays defining the horoballs do not lie in a factor of rank one. This holds here, since $\xi_\zeta$ has a non-zero component at every place in $S$ and $k\ge2$.

\begin{proof}[Proof of Corollary~\ref{cor:divergence} from Theorem~\ref{thm:compact}]
(1) is the first claim of the theorem. A space that is $0$-connected is path-connected, so there are no cut points.

(2) By \cite[Lemma~3.17]{DMS10} a finitely generated infinite group has linear divergence if and only if none of its asymptotic cones has a cut point. This property is invariant under quasi-isometries, in particular under passage to subgroups of finite index, to quotients by finite normal subgroups and to extensions by finite groups.

(3) Let $H$ be a connected semisimple Lie group of real rank at least $2$ and $\Gm_0$ a lattice in $H$.

\emph{Infinite center.} Let $H_{\mathrm c}$ be the largest connected compact normal subgroup of $H$. Its intersection with $\Gm_0$ is finite, and $\Gm_0$ maps onto a lattice in $H/H_{\mathrm c}$. So we may assume that $H$ has no compact factors. Let $Z$ be its center. Then $\Gm_0Z$ is discrete \cite[Corollary~5.17]{Rag72}. As it contains a lattice, $\Gm_0$ has finite index in it, and so $\Gm_0\cap Z$ has finite index in $Z$. If $Z$ is infinite, it is a finitely generated infinite abelian group, and $\Gm_0$ contains a central element of infinite order. Such a group has no cut points in its asymptotic cones, unless it is virtually cyclic \cite[Theorem~6.5]{DS05}, and a lattice in $H$ is not virtually cyclic, because its image in the adjoint group is Zariski dense by Borel's density theorem \cite[Chapter~V]{Rag72}.

\emph{Finite center.} Now we may divide by $Z$ and assume that $H$ is a product of non-compact simple groups with trivial center. After passing to a subgroup of finite index $\Gm_0$ is a product of irreducible lattices in partial products \cite[Theorem~5.22]{Rag72}. If there are at least two factors, every asymptotic cone of $\Gm_0$ is bi-Lipschitz homeomorphic to a product $Y_1\times Y_2$ of path-connected spaces with more than one point. It has no cut point $(p,q)$: the sets $\{y_1\}\times Y_2$ with $y_1\ne p$ and $Y_1\times\{y_2\}$ with $y_2\ne q$ are path-connected, cover the complement of $(p,q)$, and each of the first kind meets each of the second. So let $\Gm_0$ be irreducible. If it is cocompact, we argue as in \cite[\S1.5]{DMS10}: it is quasi-isometric to a symmetric space $Y$ of rank at least $2$. Any two points of $Y$ lie in a common flat of dimension at least $2$, hence the same is true for $Y_\omega$, and so $Y_\omega$ has no cut point. If it is not cocompact, then by Margulis' arithmeticity theorem \cite[Theorem~IX.1.11]{Mar91} it is, up to finite kernels and commensurability, one of the groups $\bG(\OO_S)$ for a number field $K$ and $S=V_\infty$, as in the last paragraph of \S\ref{ss:history}. Here $\bG$ is $K$-isotropic, so $k$ is the real rank of $H$, and (2) applies.
\end{proof}

The last argument also applies to an irreducible lattice in a semisimple group over local fields of any characteristic, if the sum of the ranks is at least $2$ and there are no anisotropic factors, see Corollary~\ref{cor:irred}. In positive characteristic one cannot omit the word irreducible: $\SL_2(\Fq[t])\times\SL_2(\Fq[t])$ is not finitely generated.

We now prove the theorem. The geometric reason is simple. A point $n(o+w)$, with a random element $n$ of the unipotent group $N$, is hard to predict as soon as $w$ does not lie in the sector $z$.

\begin{lemma}[Random unipotent elements]\label{lem:unip}
For a simple root $\alpha$ of a factor $\bG(K_v)$ let $N\to N_\alpha$, $n\mapsto n_\alpha$, be the quotient of $N$ by all root groups of positive roots other than $\alpha$. This is a vector space over $K_v$ on which $A$ acts through $\alpha$. There are $C,c>0$ such that the following holds for $w\in\fa$, $x\in X$ and $R\ge0$. If $n,n'\in N$ satisfy $d(n(o+w),x)\le R$ and $d(n'(o+w),x)\le R$, then
\[
|n_\alpha-n'_\alpha|\le e^{C(R+1)+c\,\alpha(w)}.
\]
\end{lemma}
\begin{proof}
Let $a\in A$ be such that $d(a.o,o+w)\le C$. Then $b:=a^{-1}n^{-1}n'a\in N$ moves $o$ by at most $2R+2C$. By \eqref{eq:entries} $|b_\alpha|\le e^{C(R+1)}$, because the coordinates of $b_\alpha$ are polynomials in the matrix entries. As $N_\alpha$ is commutative, $n'_\alpha-n_\alpha=(aba^{-1})_\alpha=\alpha(a)b_\alpha$, and $\log|\alpha(a)|_v=c_v\alpha(w)+O(1)$ with $c_v>0$.
\end{proof}
So if $\alpha(w)$ is very negative, only a very small set of elements $n_\alpha$ is possible. A vector $w\in\fa$ that is not in the closed cone $\fa^+$ of $z$ has $\alpha(w)<0$ for some simple root $\alpha$.

\begin{lemma}\label{lem:avoid}
For a chamber $c$ and a type $\zeta\in\Delta$ let $e_x(c,\zeta,t):=e_x(\xi,t)$, where $\xi$ is the point of type $\zeta$ in $c$. There are $C,c>0$ such that for all $f\in G.o$, all random chambers $\mathfrak c$ whose law has a density at most $e^\ell$ with respect to $\nu_f$, all types $\zeta\in\Delta$, all $r,R\ge0$ and all $x\in X$
\[
\PR\bigl[d(e_f(\mathfrak c,\zeta,r),x)\le R\bigr]\le C\,e^{\ell+C R-cr}.
\]
\end{lemma}
\begin{proof}
We may assume $f=o$. The set $\Fl$ is covered by finitely many translates $u_jQ$ with $u_j\in U$ and $Q=Q_N\zst$, $Q_N\subset N$ compact, and on each of them $\nu_o$ is at most $C$ times the image of the Haar measure of $N$. So let $\mathfrak c=u_jn\zst$ with $n\in Q_N$ of density at most $Ce^\ell$. The rays from $o$ and from $u_jn.o$ to a point of $\mathfrak c$ are asymptotic, so $e_o(\mathfrak c,\zeta,r)$ has distance at most $C$ from $u_jn(o+w)$, where $w\in\fa$ is the vector of length $r$ that points to the point of type $\zeta$ in $\zst$. As $-w\in\fa^+$ and $|w|=r$, there is a simple root with $\alpha(w)\le-cr$. By Lemma~\ref{lem:unip}, applied to $u_j^{-1}x$, $n_\alpha$ lies in a set of diameter at most $e^{C(R+1)-cr}$. The image of the Haar measure on $Q_N$ in $N_\alpha$ has a bounded density. This gives the claim.
\end{proof}

We use the random map $f$ of \S\ref{ss:linmap}, for every $K$-rank. Its construction and the proofs of Lemmas~\ref{lem:facts}, \ref{lem:generic} and~\ref{lem:pieces} do not use \eqref{eq:rankass}. Let $i\le k-1$, let $\TT$ be a finite triangulated cube $I^i$ whose vertices have at most $C$ neighbors, let $r\ge1$, and for every vertex $\lambda$ let $x_\lambda\in G.o$ be a point such that $d(x_\lambda,x_{\lambda'})\le r$ for adjacent vertices. Give every simplex the metric of a regular simplex of diameter $r$, put $r_\sigma:=r$ for all $\sigma\in\TT$, and construct $f\colon\TT\to X$ as in \S\ref{ss:linmap}. Then Lemma~\ref{lem:pieces} holds for large $r$, with the same proof, and $f$ is $L$-Lipschitz on every simplex, with $L$ independent of $r$ and $\TT$.

\begin{lemma}\label{lem:avoidnew}
There are $\mathsf K$, $c',C>0$ such that for every $r\ge1$, $\sigma\in\TT$ and $y\in X$ the probability that \textup{(1)} of Lemma~\textup{\ref{lem:pieces}} holds for $\sigma$ and $f(\sigma)\cap B(y,c'r)\ne\emptyset$ is at most $Ce^{-r/2}$.
\end{lemma}
\begin{proof}
Let $x\in\sigma$ and $0\le R\le r$. We proceed as in the proof of Lemma~\ref{lem:transfer}, with $G$ in place of $G^+$. So we fix the data and have to estimate the measure, with respect to $\psi(u)\,du$, of the set of all $u$ with $d(\hat gu\hat g^{-1}.f(x),y)\le R$. Put $b:=\hat g^{-1}g_x$ and let $B$ be the set of all $g\in G$ with $d(g.o,\hat g^{-1}.y)\le R+C$. The measure is at most
\[
\int_G\psi(u)\,1_B(ub)\,du=\langle\pi(b)1_B,\psi\rangle
\]
in the right regular representation $\pi$ of $G$ on $L^2(G)$. Lemma~\ref{lem:temp} applies to it. The function $1_B$ is right $U$-invariant, and $\vol B\le e^{C(R+1)}$. So the measure is at most $Ce^{Cr+C R-\eta_3\,d(o,b.o)}$, and $d(o,b.o)\ge c\,\mathsf Kr-C$ by (1). For $R=2c'r\le r$ and large $\mathsf K$ this is at most $Ce^{-r}$. Apply this to the points $x$ of a net in $\sigma$ with at most $Cr^k$ points.
\end{proof}

\begin{proof}[Proof of Theorem~\ref{thm:compact} for $\Lm_\omega$ and $K$-rank at least $2$]
By Lemma~\ref{lem:conelimit}(1) we work in $\{h_\omega=0\}\subset X_\omega$. This space is unbounded, so the complement of $\mathsf F$ is not empty. Let $1\le i\le k-1$, and let $\alpha\colon\partial I^i\to\{h_\omega=0\}\smallsetminus\mathsf F$ be continuous. Its image has distance at least $4\varepsilon>0$ from $\mathsf F$. By Theorem~\ref{thm:acones} $\alpha$ extends to a continuous map $\bar\alpha\colon I^i\to\{h_\omega=0\}$, which may meet $\mathsf F$. Let $\eta>0$ be small compared to $\varepsilon$, and let $\TT$ be a triangulation of $I^i$ of uniform shape, so fine that $\bar\alpha$ maps adjacent vertices to points at distance less than $\eta$. For $T\ge0$ let $\Ve_T$ be the set of points of $G.o$ of height at most $T$. Represent the points $\bar\alpha(\lambda)$ by sequences of points $x_\lambda$ in $\Ve_T$ for a fixed $T$. For $\omega$-almost every index, with the scaling factor $s$, we have $d(x_\lambda,x_{\lambda'})\le\eta s$ for adjacent vertices. Construct $f$ as above with $r:=\eta s$. Then $d(f(x),x_\sigma)\le C\eta s$ for $x\in\sigma$.

Cover $\mathsf F$ by finitely many balls of radius $c'\eta/2$, and let $y^1,\dots,y^m\in X$ represent their centers. Their number does not depend on $s$. For $\sigma\in\TT$ consider the event that (1) fails for $\sigma$, or that (1) holds and $f(\sigma)$ meets some $B(y^j,c'r)$, or that (1) holds and $h\circ f>C\log s$ somewhere on $\sigma$. If $s$ is large, its probability is at most $2p$, by Lemma~\ref{lem:avoidnew} and the second part of Lemma~\ref{lem:transfer}. By the Lov\'asz local lemma there is a choice of the data for which none of these events occurs; $p$ depends only on $i$ and the shapes of the simplices. In the limit we get a continuous map $\Omega\colon I^i\to\{h_\omega=0\}\smallsetminus\mathsf F$ whose restriction to $\partial I^i$ has distance at most $C\eta$ from $\alpha$.

It remains to connect $\alpha$ and $\Omega|_{\partial I^i}$. Extend the map given by $\alpha$ and $\Omega$ on the two ends of $\partial I^i\times[0,1]$ over the cells $\sigma\times[0,1]$, in the order of their dimension, which is at most $i\le k-1$, by Theorem~\ref{thm:acones}. In every step the diameters grow at most by a constant factor. So the homotopy stays in the $C\eta$-neighborhood of the image of $\alpha$, which is disjoint from $\mathsf F$ if $\eta$ is small.
\end{proof}

\begin{proof}[Proof of Theorem~\ref{thm:compact} for $X_\omega$, for every $K$-rank]
Proceed in the same way, with $X_\omega$ in place of $\{h_\omega=0\}$. The space $X_\omega$ is unbounded, so the complement of $\mathsf F$ is not empty. As $X_\omega$ is a CAT(0) space, it is contractible, so $\bar\alpha$ exists. Represent the points $\bar\alpha(\lambda)$ by arbitrary points $x_\lambda\in G.o$. The height plays no role, so only Lemmas~\ref{lem:pieces} and~\ref{lem:avoidnew} and the Lov\'asz local lemma are needed. Connect $\alpha$ and $\Omega|_{\partial I^i}$ by geodesics. They have length at most $C\eta$.
\end{proof}

\subsection{The same for \texorpdfstring{$K$}{K}-rank one}\label{ss:rankonecompact}
This subsection can be skipped. It proves Theorem~\ref{thm:compact} for $K$-rank one.

Now the random map $f$ of \S\ref{ss:linmap} may run high into the horoballs. As in Lemma~\ref{lem:rankonepush} we push it out of them, but with random choices. For this we need Lemma~\ref{lem:avoidnew} for Young's map. The rays in this map are not longer than necessary, so the argument with a large constant $\mathsf K$ is not available. Instead we use that the chambers in the construction are spread along the root groups of single simple roots.

Let $\zeta$ be rational with $|\zeta|=1$, $Z$ a level set of $\mu(\zeta)$, and let $\Omega_D$ be the map in the proof of Proposition~\ref{prop:young}, where now the chambers $d_\delta=g_\delta\mathfrak r'_\delta$ are independent and random, with $\mathfrak r'_\delta$ of a fixed bounded density on $Q_2$. The proof there works for every choice $d_\delta\in g_\delta Q_2$, with constants that do not depend on the choice.

\begin{proposition}\label{prop:avoidyoung}
Let $k\ge2$. For $\varepsilon,D>0$ there are $\varepsilon',c>0$ and $C$, independent of $\zeta$ and $Z$, such that for $s\ge1$, every simplex $\delta$ of $\Sk(Z)$ with $\diam V(\delta)\le Ds$ and every $x\in X$ with $d(x,v)\ge\varepsilon s$ for all vertices $v$ of $\delta$
\[
\PR\bigl[\Omega_D(\delta)\cap B(x,\varepsilon's)\ne\emptyset\bigr]\le C\,e^{-cs}.
\]
\end{proposition}
\begin{proof}
We use the notation of the proof of Proposition~\ref{prop:young}; so $\xi_\zeta=\tau\in z$, and $\eta$ is minus the Busemann function with $\eta=0$ on $Z$. Let $\rr\colon X\to\fa$ be the projection for the chamber $z$ with $\rr(o)=0$. On $E_{z,b}$ it is an isometry. The function $\eta$ factors through $\rr$. For $g\in P$, $n\in N$ and $w\in\fa$ we have
\begin{equation}\label{eq:rrg}
\rr\bigl(gn(o+w)\bigr)=\rr(g.o)+w .
\end{equation}

\emph{Step 1: one point.} Fix $p\in\delta$ and put $q:=\Omega_D(p)$. The point $\theta(p)$ has a carrier; write $\theta(p)=(t_1,\psi_1)_{\lambda_1}$, $\psi_1=(t_2,\psi_2)_{\lambda_2}$, and so on, with faces $\lambda_1\supsetneq\lambda_2\supsetneq\dots\supsetneq\lambda_m=\{v_0\}$. This chain depends only on $p$. (If $t_j=0$, the point is the barycenter of $\lambda_j$, and the chamber $b_j$ below is $d_{\lambda_j}$. Then continue with any vertex $v_0$ of $\lambda_j$ and put $w_j=w_0$, which is correct because $m_{w_0}(b,d)=d$.) By Proposition~\ref{prop:cones}(3) the chambers $b_j:=b_D(\psi_{j-1})$, with $\psi_0:=\theta(p)$, satisfy $b_m=d_{v_0}$ and $b_j=m_{w_j}(b_{j+1},d_{\lambda_j})$ with elements $w_j\in W$ that do not depend on $D$, and $F(p)$ lies in the closed chamber $b_1$. By (b) in that proof, with the chamber $c=b_1$, $\mathbf x(p)$ has distance at most $C$ from $E_{z,b_1}$. The points $\mathbf x(p)$ and the type of $F(p)$ do not depend on $D$. So $T(p)$, $\rr(\mathbf x(p))$ and, up to a bounded error, $\bar q:=\rr(q)$ do not depend on $D$, and $q$ has distance at most $C$ from the point of $E_{z,b_1}$ with projection $\bar q$. We have $\eta(q)=O(1)$.

\emph{Step 2: coordinates of a chamber.} A chamber $b$ opposite $z$ is of the form $b=n\zst$ with a unique $n\in N$. For a simple root $\alpha$ let $b_\alpha:=n_\alpha\in N_\alpha$. Let $w\in W$, let $J(w)$ be the set of simple reflections in a reduced word for $w$ and $J^*(w)$ the set of the simple roots $-w_0\alpha$ with $s_\alpha\in J(w)$. Suppose that $b'$ and $b=m_w(b',d)$ are opposite $z$. They lie in the same residue of type $J(w)$. The chambers opposite $z$ in the residue of type $J(w)$ of $n'\zst$ are the $n'n''\zst$ with $n''$ in the group generated by the root groups of the roots $J^*(w)$. Hence
\begin{equation}\label{eq:coord}
b_\alpha=b'_\alpha\qquad\text{for }\alpha\notin J^*(w).
\end{equation}
Now let $\alpha\in J^*(w)$, $b'\in Q_1$ fixed and $d\in Q_2$ random with bounded density. We claim that
\begin{equation}\label{eq:spread}
\PR\bigl[|m_w(b',d)_\alpha-y|\le\epsilon\bigr]\le C\epsilon^{c}\qquad\text{for all }y\in N_\alpha,\ 0<\epsilon\le1,
\end{equation}
with $C$ and $c$ independent of $b'$ and $y$. Write $b'=u z$ with $u$ in a compact subset of $G$. The chambers opposite $b'$ are the $d=un\zst$, $n\in N$, and $m_w(b',d)=unwz$. For $d\in Q_2$ the element $n$ stays in a compact set and has a bounded density. The coordinate of $unwz$ is a quotient of polynomials in $n$, whose degrees are bounded and whose coefficients depend continuously on $u$, and the denominator is bounded away from $0$ on the compact set in question, because $m_w(Q_1\times Q_2)\subset Q$. The coordinate is not constant in $n$. Otherwise it would be constant on the Schubert cell $\{unwz:n\in N\}$, hence on all chambers opposite $z$ in its Zariski closure. The closure contains the chambers that are $s$-adjacent to $b'$ for every $s\in J(w)$. Take $s$ corresponding to $\alpha$. Among these chambers those opposite $z$ are the $n'n''\zst$ with $n''$ in the root group of $\alpha$, where $b'=n'\zst$, and their coordinates fill $N_\alpha$. This is a contradiction. So for all $u$ and $y$ in compact sets the polynomial \emph{numerator minus $y$ times denominator} is not zero, and by compactness its norm is bounded below. Now a polynomial $f\ne0$ over a local field is small only on a small set: for a ball $B$ the set $\{x\in B:|f(x)|<\epsilon\}$ has measure at most $C\epsilon^{c}$, where $C$ and $c$ depend only on $B$, the degree and a lower bound for the norm of $f$. In one variable this follows from Lagrange interpolation, and in general from Fubini's theorem. This gives \eqref{eq:spread}; for large $|y|$ the probability is $0$.

\emph{Step 3: the last random choice for each root.} For a simple root $\alpha$ let $j(\alpha)$ be the smallest $j<m$ with $\alpha\in J^*(w_j)$, and $j(\alpha):=m$ if there is none. Put $\lambda_\alpha:=\lambda_{j(\alpha)}$, $g_\alpha:=g_{\lambda_\alpha}$ and $x_\alpha:=x_{\lambda_\alpha}=g_\alpha o$. By \eqref{eq:coord}, which is invariant under $P$, the chambers $g_\alpha^{-1}b_1$ and $g_\alpha^{-1}b_{j(\alpha)}$ have the same coordinate at $\alpha$. Fix all chambers of $D$ except $d_{\lambda_\alpha}$. By Proposition~\ref{prop:families} $g_\alpha^{-1}b_{j(\alpha)+1}\in Q_1$. So \eqref{eq:spread} holds for the coordinate of $g_\alpha^{-1}b_1$. For $j(\alpha)=m$ the chamber is $d_{v_0}$ itself and \eqref{eq:spread} is clear.

Put $w_\alpha:=\bar q-\rr(x_\alpha)$. By Step~1 and \eqref{eq:rrg} $q$ has distance at most $C$ from $g_\alpha n(o+w_\alpha)$, where $g_\alpha^{-1}b_1=n\zst$. If $d(q,x)\le R$, then by Lemma~\ref{lem:unip} $n_\alpha$ lies in a set of diameter at most $e^{C(R+1)+c\,\alpha(w_\alpha)}$, which does not depend on $d_{\lambda_\alpha}$. Hence for every simple root $\alpha$
\begin{equation}\label{eq:oneroot}
\PR[d(q,x)\le R]\le C\,e^{C R+c\,\alpha(w_\alpha)} .
\end{equation}

\emph{Step 4: all roots together.} Let $c_1>0$. If $\alpha(w_\alpha)\le-c_1s$ for some $\alpha$, then for $R=2\varepsilon's$ and small $\varepsilon'$ the probability \eqref{eq:oneroot} is at most $Ce^{-c_2s}$. Suppose that $\alpha(w_\alpha)>-c_1s$ for all $\alpha$. The vertex $v_0$ belongs to all $\lambda_j$. By Proposition~\ref{prop:families}(4) $x_\alpha$ is near the sector $x_{v_0}+z$, so $\alpha(\rr(x_\alpha)-\rr(x_{v_0}))\ge-C$. Therefore $w_0':=\bar q-\rr(x_{v_0})$ satisfies $\alpha(w'_0)\ge-c_1s-C$ for all simple roots $\alpha$. On the other hand $\eta(q)-\eta(x_{v_0})=O(1)$. By Lemma~\ref{lem:eps} the linear part of $\eta$ is at least $\varepsilon_0|w|$ on $\fa^+$. As $w'_0$ has distance at most $C(c_1s+1)$ from $\fa^+$, we get $|w'_0|\le C(c_1s+1)$. So $q$ has distance at most $C(c_1s+1)$ from the point $q_0$ of $E_{z,b_1}$ with $\rr(q_0)=\rr(x_{v_0})$.

We claim $d(q_0,x_{v_0})\le C(c_1s+1)$. Let $l_j$ be the distance of $x_{\lambda_j}$ from $x_{v_0}$. By the choice of $g_\delta$ in Proposition~\ref{prop:families} $\rr(x_{\lambda_j})-\rr(x_{v_0})$ lies in $\fa^+$ up to a bounded error, and its values at the simple roots are $\ge c\,l_j-C$ for all roots, if the constants $C_1\le\dots\le C_{k-1}$ there are large. The proof of that proposition allows us to enlarge them, one dimension after the other; we do this once, depending only on $\bG$, $K$ and $S$, and then keep them fixed. For every $\alpha$ we get
\[
\alpha(w'_0)=\alpha(w_\alpha)+\alpha(\rr(x_\alpha)-\rr(x_{v_0}))\ge-c_1s+c\,l_{j(\alpha)}-C .
\]
With $|w'_0|\le C(c_1s+1)$ this gives $l_{j(\alpha)}\le C(c_1s+1)$ for every $\alpha$. If all $w_j=e$, then $b_1=d_{v_0}$ and $x_{v_0}$ is near $E_{z,b_1}$. Otherwise let $j_0$ be the smallest index with $w_{j_0}\ne e$. It is $j(\alpha)$ for some $\alpha$, and $b_1=b_{j_0}$. By Proposition~\ref{prop:families}(5) $x_{\lambda_{j_0}}$ is near $E_{z,b_1}$, and $l_{j_0}\le C(c_1s+1)$. This proves the claim.

So $d(q,v_0)\le C(c_1s+1)$. If $c_1$ is small compared to $\varepsilon$ and $s$ is large, then $d(q,x)\ge\varepsilon s/2$ for every realization.

\emph{Step 5.} So for every $p\in\delta$ the probability of $d(\Omega_D(p),x)\le2\varepsilon's$ is at most $Ce^{-c_2s}$. As $\Omega_D$ is $C(Ds+1)$-Lipschitz on $\delta$, a net with a bounded number of points is enough.
\end{proof}

\begin{proof}[Proof of Theorem~\ref{thm:compact} for $\Lm_\omega$ and $K$-rank one]
Let $\alpha$, $\varepsilon$, $\eta$, $\mathcal T$ be as in the proof for higher $K$-rank, and $s=s_{i'}$. By Lemma~\ref{lem:avoidnew} and the Lov\'asz local lemma there is, as in that proof, a $Cs$-Lipschitz map $a:=f\colon I^i\to X$ whose image has distance at least $\varepsilon_1s$ from the points that represent $\mathsf F$, and $d(a(p),x_\sigma)\le C\eta s$ for $p\in\sigma$, with $x_\sigma\in\Ve_T$. Its height is not controlled. Apply the construction in the proof of Lemma~\ref{lem:rankonepush} to $a$. (The assumption $a(\partial I^i)\subset X_T$ is used there only to have $a'=a$ on $\partial I^i$, which we do not need.) It gives a $Cs$-Lipschitz map $a'\colon I^i\to X_{T+C}$ with
\begin{equation}\label{eq:near}
d(a'(p),a(p))\le C_3(d^+(p)+1),\qquad d^+=\max(h\circ a-T,0).
\end{equation}
In this construction two choices are free: the points $z_v$ for the vertices $v$ of the triangulation, and the chambers in Young's map.

\emph{Shallow simplices.} Let $\varepsilon_2:=\varepsilon_1/(8C_3)$. On a simplex with a vertex at which $d^+\le\varepsilon_2s$ we have $d^+\le2\varepsilon_2s+C$, and by \eqref{eq:near} $a'$ has distance at least $\varepsilon_1s/2$ from $\mathsf F$ for large $s$, whatever the choices are.

\emph{The points $z_v$.} Let $d^+(v)\ge\varepsilon_2s$ and let $\zeta$ be the center of the horoball of $a(v)$. By homogeneity let $\xi_\zeta\in z$, and let $g\in P$ with $d(g.o,a(v))\le C$. For $n\in Q_N$ the apartment $gnE_0$ passes near $a(v)$. In it follow the ray from $gn.o$ pointing away from $\xi_\zeta$ to the point $z_v$ on $\{\mu(\zeta)=T\}$. So $z_v=gn(o+w)$ with $-w\in\fa^+$ and $|w|\ge c\varepsilon_2s$. By Lemma~\ref{lem:unip}, as in the proof of Lemma~\ref{lem:avoid}, a random $n$ gives with probability at least $1-Ce^{-cs}$ a point at distance at least $\varepsilon_3s$ from the finitely many centers of balls of radius $\varepsilon_3s/2$ that cover $\mathsf F$.

\emph{The other simplices.} If $d^+>\varepsilon_2s$ at all vertices of $\sigma$, then $a'|_\sigma$ is the composition of the simplicial map $v\mapsto z_v$ with Young's map for one horosphere, and all $z_v$ have distance at least $\varepsilon_3s/2$ from $\mathsf F$. Choose the chambers in Young's map at random, independently of the $z_v$. By Proposition~\ref{prop:avoidyoung} the image of $\sigma$ has distance at least $\varepsilon_4s$ from $\mathsf F$ with probability at least $1-Ce^{-cs}$. The simplicial map may be degenerate; then $\sigma$ is mapped to a face.

The number of simplices is at most $Cs^{i}$. So for large $s$ there is a choice for which $a'$ has distance at least $\varepsilon_5s$ from $\mathsf F$. In the limit $a'$ gives a Lipschitz map $I^i\to\{h_\omega=0\}\smallsetminus\mathsf F$. On $\partial I^i$ we have $d^+\le C\eta s$, so by \eqref{eq:near} its distance from $\alpha$ is at most $C\eta$. The last step is as before, except that $a'$ agrees with $\alpha$ on the vertices of $\partial I^i$ only up to $C\eta$. So the segments over the vertices are filled with Theorem~\ref{thm:acones} as well, which is possible because $k\ge2$.
\end{proof}

\begin{remark}\label{rem:divergence}
(1) The proof is quantitative. For $K$-rank one we get: if $\varphi\colon S^m\to X_T$, $m\le k-2$, is $s$-Lipschitz with $s\ge s_0$ and its image has distance at least $\varepsilon s$ from $x$, then $\varphi$ extends to a $Cs$-Lipschitz map $D^{m+1}\to X_{T'}$ that avoids the ball $B(x,\varepsilon's)$. For $m=0$ this is linear divergence. For higher $K$-rank one can show the same with the Lipschitz constant $s(\log s)^C$. For this one uses a triangulation of the ball that becomes finer towards the boundary, as in the proof of Proposition~\ref{prop:polylog}, and Lemma~\ref{lem:avoidnew} for its large simplices. The small ones stay near the image of $\varphi$, and the last step of that proof moves points only by $(\log s)^C$. We do not use this. So we get an upper bound for a \emph{Lipschitz version} of the higher divergence functions up to dimension $k-2$, which measure fillings of spheres outside of balls. The invariants that Brady and Farb defined for manifolds of non-positive curvature admit all spheres of volume at most $Ar^m$ outside a ball of radius $r$, and for $m\ge1$ we prove nothing about them. For symmetric spaces and Hadamard spaces they were studied by Leuzinger \cite{Leu00}, Hindawi \cite{Hin} and Wenger \cite{Wen06}, and they detect the rank. These results concern $X$ and not $\Lm$.

(2) The compact set $\mathsf F$ may lie in $X_\omega$ and need not lie in $\Lm_\omega$.

(3) The second claim of Theorem~\ref{thm:compact} is the corresponding statement for uniform lattices, whose cones are bi-Lipschitz homeomorphic to those of $X$. As no lattice occurs in the proof, it gives Corollary~\ref{cor:localcompact} below.

(4) The number $k-2$ is optimal for every compact $\mathsf F$ if $\Lm=\Gm$ is a group. By Theorem~\ref{thm:aconeslower} there is a map $S^{k-1}\to\Gm_\omega$ that is not null-homotopic. The cone is homogeneous and unbounded, so the map can be moved away from $\mathsf F$. It is not null-homotopic in $\Gm_\omega\smallsetminus\mathsf F$ either.
\end{remark}

\begin{corollary}\label{cor:localcompact}
Let $G$ be a finite product of groups of rational points of simply connected, absolutely almost simple and isotropic groups over arbitrary local fields, let $k\ge2$ be the sum of their ranks, and let $X$ be the product of their symmetric spaces and buildings. For every asymptotic cone $X_\omega$ of $X$ and every compact $\mathsf F\subset X_\omega$ the space $X_\omega\smallsetminus\mathsf F$ is $(k-2)$-connected. The same holds for the asymptotic cones of every uniform lattice in $G$.
\end{corollary}
\begin{proof}
The proof of the second claim of Theorem~\ref{thm:compact} uses only the group $G$. Lemma~\ref{lem:temp}, which it needs, is proved one place at a time, so the local fields may be unrelated. A uniform lattice is quasi-isometric to $X$.
\end{proof}
\section{Reductive groups and approximate lattices}\label{sec:reductive}

In this section we extend the results to reductive groups (Theorem~\ref{thm:red}) and to general approximate lattices in characteristic zero (Corollary~\ref{cor:lattices}). We decompose a reductive group up to finite index into simple factors and use that filling data can be multiplied.

Let $\bG$ be a connected reductive $K$-group. Let $\bG_1,\dots,\bG_s$ be the $K$-isotropic $K$-simple factors of the simply connected cover of its derived group, and let $\bH_1,\dots,\bH_{s'}$ be the $K$-anisotropic ones. Put
\[
k_i:=\sum_{v\in S}\rk_{K_v}\bG_i,\qquad\kmin:=\min_ik_i .
\]
We follow the reduction in the introduction of \cite{BKW13} and keep track of the metric.

\subsection{The factors}
Let $\bZ$ be the maximal central $K$-torus of $\bG$. The product map
\[
f\colon\tilde\bG:=\bZ\times\prod_i\bG_i\times\prod_j\bH_j\longrightarrow\bG
\]
is a central isogeny, possibly inseparable. For each $i$ there are a finite separable extension $L_i/K$ and a simply connected, absolutely almost simple $L_i$-group $\bG_i'$ with $\bG_i=R_{L_i/K}\bG_i'$ \cite[6.21]{BT65}. Let $S_i$ be the set of places of $L_i$ above $S$. Then $S_i^+$ is the set of places above $S^+$, $\bG_i(K_v)=\prod_{w|v}\bG_i'(L_{i,w})$ and $\sum_{w\in S_i}\rk_{L_{i,w}}\bG_i'=k_i$, the group $\bG_i'$ is $L_i$-isotropic, and $\bG_i(\OO_{S^+})$ is commensurable to $\bG_i'(\OO_{L_i,S_i^+})$. So everything we prove for the groups of Section~\ref{sec:setting} applies to $\bG_i'$ over $L_i$ and $S_i$. We write $X_{(i)}$ and $h_i$ for the corresponding space and height, and $X_{(i),T}:=\{h_i\le T\}$. Let $X'_{(j)}$ be the product of the symmetric spaces and buildings of $\bH_j(K_v)$, $v\in S$. We use the sign $+$ for the objects that belong to $S^+$. The group $\bH_j(\OO_{S^+})$ acts cocompactly on $X_{(j)}'^+$ \cite{God64}, \cite[Theorem~11.2]{BKW13}.

For $v\in S^+$ let $E_v:=X_*(\bZ_{K_v})\tensor\R$, where $X_*$ denotes the cocharacters defined over $K_v$. The group $\bZ(K_v)$ acts on $E_v$ by the translations $H_v$ with $\chi(H_v(c))=\log|\chi(c)|_v$ for all $K_v$-characters $\chi$. Put
\[
E^1_S:=\Bigl\{(e_v)\in\prod_{v\in S}E_v:\ \sum_{v\in S}\chi(e_v)=0\text{ for all }\chi\in X^*(\bZ)_K\Bigr\}
\]
and
\[
\hat X:=E^1_S\times\prod_iX_{(i)}\times\prod_jX'_{(j)},\qquad\hat h:=\sum_ih_i .
\]

\begin{lemma}\label{lem:center}
$\bZ(\OO_{S^+})$ acts on $\prod_{v\in S^+}E_v$ by translations in $E^1_{S^+}$, and it acts cocompactly on $E^1_{S^+}$.
\end{lemma}
\begin{proof}
The first claim is the product formula. Let $\bZ(K_{S^+})^1$ be the group of elements of $\prod_{v\in S^+}\bZ(K_v)$ whose translation lies in $E^1_{S^+}$. Together with a compact open subgroup outside $S^+$ it forms an open subgroup of $\bZ(\A)^1$, the common kernel of the $|\chi|_\A$ with $\chi\in X^*(\bZ)_K$. As $\bZ(\A)^1/\bZ(K)$ is compact, $\bZ(K_{S^+})^1/\bZ(\OO_{S^+})$ is compact. It remains to show that the translations by elements of $\bZ(K_{S^+})^1$ are cocompact in $E^1_{S^+}$.

If $K$ is a function field, all translations by elements of $\bZ(K_{S^+})$ form a lattice in $\prod_{v\in S^+}E_v$ on which the linear forms defining $E^1_{S^+}$ take values in $\Z\log q$. So its intersection with $E^1_{S^+}$ is a lattice in $E^1_{S^+}$. If $K$ is a number field, write $E:=\prod_{v\in S^+}E_v=E_\infty\times E_{\mathrm f}$. The translations fill $E_\infty$ and form a lattice in $E_{\mathrm f}$. For a single archimedean place $v$ the restriction $X^*(\bZ)_K\to X^*(\bZ)_{K_v}$ is injective, so for every $e_{\mathrm f}\in E_{\mathrm f}$ there is $e_\infty\in E_\infty$ with $(e_\infty,e_{\mathrm f})\in E^1_{S^+}$. Hence the translations in $E^1_{S^+}$ contain $E^1_{S^+}\cap E_\infty$ and project onto a lattice in $E_{\mathrm f}$. They are cocompact in $E^1_{S^+}$.
\end{proof}

\begin{lemma}\label{lem:commens}
Put $\tilde\Gm:=\bZ(\OO_{S^+})\times\prod_i\bG_i(\OO_{S^+})\times\prod_j\bH_j(\OO_{S^+})$. After passing to a subgroup of finite index, $f$ maps $\tilde\Gm$ with finite kernel onto a subgroup of finite index in $\bG(\OO_{S^+})$.
\end{lemma}
\begin{proof}
The kernel of $f$ is finite. The preimage under $f$ of the open subgroup outside $S^+$ that defines $\bG(\OO_{S^+})$ is open, so a subgroup of finite index in $\tilde\Gm$ is mapped to $\bG(\OO_{S^+})$. We replace $\tilde\Gm$ by it.

Write $\bG(K_{S^+}):=\prod_{v\in S^+}\bG(K_v)$ and similarly for $\tilde\bG$. Put $E:=\prod_{v\in S^+}E_v$. The group $\bG(K_{S^+})$ acts properly on $E\times\prod_iX_{(i)}^+\times\prod_jX_{(j)}'^+$, because this is, up to the choice of the metric, the product of the extended buildings and symmetric spaces of $\bG$ over the $K_v$, and $f$ is equivariant. Let $\bG(K_{S^+})^1$ be the common kernel of the $\prod_{v\in S^+}|\chi|_v$ with $\chi\in X^*(\bG)_K$. The restriction $X^*(\bG)_K\to X^*(\bZ)_K$ has finite cokernel. So $\bG(K_{S^+})^1$ acts on $E$ by translations in $E^1_{S^+}$, and it acts properly on $\hat X^+$. It contains $\bG(\OO_{S^+})$ and $f(\tilde\bG(K_{S^+})^1)$. The group $\tilde\bG(K_{S^+})^1=\bZ(K_{S^+})^1\times\prod\bG_i(K_{S^+})\times\prod\bH_j(K_{S^+})$ acts cocompactly on $\hat X^+$ by the proof of Lemma~\ref{lem:center}. As $f$ is finite, it is proper on $K_{S^+}$-points. So $D:=f(\tilde\bG(K_{S^+})^1)$ is a closed cocompact subgroup of $\bG(K_{S^+})^1$. It is normal, because $\bG(K_{S^+})$ acts on $\tilde\bG(K_{S^+})$ by automorphisms compatible with $f$.

$\tilde\Gm$ is a lattice in $\tilde\bG(K_{S^+})^1$. So $f(\tilde\Gm)$ is a lattice in $D$ and hence in $\bG(K_{S^+})^1$. It is contained in the discrete group $\bG(\OO_{S^+})$, so the index is finite.
\end{proof}

The $S$-arithmetic approximate group $\Lm$ of $\bG$ is defined as in \S\ref{ss:base}, with a window in $\prod_{v\in S^\flat}\bG(K_v)$; for $S^+=S$ we put $\Lm:=\bG(\OO_S)$. We regard $\hat X$ as the set of points of $\hat X^+$ whose components at the missing places are the base points. The orbit $\Lm.o$ has bounded distance from $\hat X$, and we write $\hat N_r$ for $N_r(\Lm.o)\cap\hat X$. The space $\hat X$ contains $E^1_S$ and not the whole euclidean factor $\prod_{v\in S}E_v$. For filling volumes this makes no difference, since the orthogonal projection to the linear subspace $E^1_S$ is $1$-Lipschitz.

\begin{lemma}\label{lem:redorbits}
Put $\hat X_T:=E^1_S\times\prod_iX_{(i),T}\times\prod_jX'_{(j)}$. The filtrations $(\hat X_T)$ and $(\hat N_r)$ of $\hat X$ are cofinal in each other.
\end{lemma}
\begin{proof}
By Lemmas~\ref{lem:center} and~\ref{lem:commens} and Proposition~\ref{prop:red}(3) a subgroup of finite index in $\bG(\OO_{S^+})$ acts cocompactly on the sublevel sets of $\hat h$ in $\hat X^+$, and $\hat h$ is Lipschitz and invariant. The proofs of Lemma~\ref{lem:window} and Proposition~\ref{prop:orbits} use only this.
\end{proof}

\subsection{Products of filling data}

\begin{proposition}\label{prop:product}
Suppose that $s\ge1$ and $\kmin\ge2$. For each $i$ let $(X_{(i)},(Z^i_T))$ be a filling datum of rank $k_i-1$, for example that of Example~\ref{ex:data} for $\bG_i'$. Put
\[
\hat Z_T:=E^1_S\times\prod_iZ^i_T\times\prod_jX'_{(j)} .
\]
Then $(\hat X,(\hat Z_T))$ is a filling datum of rank $\kmin-1$.
\end{proposition}
\begin{proof}
Put $d:=\kmin-1$ and $\hat X_0:=E^1_S\times\prod_jX'_{(j)}$. The given data are also filling data of rank $d\le k_i-1$. Finite products of spaces of finite Assouad--Nagata dimension have the same property. Fix $T$, and let $T'$ be large enough for all $i$.

For \ref{D2} take the product of the maps $\rho_i$ and the identity on $\hat X_0$. For \ref{D3} extend in each $X_{(i)}$ by \ref{D3}, and in the CAT(0) space $\hat X_0$ by geodesic coning. \end{proof}

\subsection{Reductive groups}

\begin{theorem}\label{thm:red}
Let $\bG$ be a connected reductive $K$-group and $s\ge1$.
\begin{enumerate}[label=(\arabic*)]
\item If $S$ contains no archimedean place, then $\Lm$ is of type $F_{\kmin-1}$, but not of type $FP_{\kmin}$ over any commutative ring $R\ne0$. If $S$ contains an archimedean place, then $\Lm$ is of type $F_\infty$.
\item The distortion dimension of $\Lm$ in $\hat X$ is $\kmin-1$. If $\kmin\ge2$, then part~\textup{(b)} of the Main Theorem holds for the sets $\hat X_T$ and $n\le\kmin-1$, and Proposition~\ref{prop:undist}\textup{(1)} holds with $\hat X$ in place of $X$.
\item The statements of Corollary~\ref{cor:fill} hold with $\kmin$ in place of $k$.
\item If $\kmin\ge2$, every asymptotic cone of $\Lm$ is $(\kmin-2)$-connected, and none is $(\kmin-1)$-connected. None has a cut point. In particular $\bG(\OO_S)$ has linear divergence if $S\supseteq V_\infty$.
\item Parts~\textup{(a)} and~\textup{(c)} of the Main Theorem hold for the sets $\hat X_T$ with $\kmin$ in place of $k$.
\end{enumerate}
If $s=0$, then $\Lm$ is coarsely equivalent to the \textup{CAT(0)} space $\hat X$.
\end{theorem}
\begin{proof}
The last claim is Lemma~\ref{lem:redorbits}. We use this lemma throughout to replace the sets $\hat N_r$ by the sets $\hat X_T$. Fix an index $i$ with $k_i=\kmin$ and let $p_i\colon\hat X\to X_{(i)}$ be the projection. It is $1$-Lipschitz and maps $\hat X_T$ to $X_{(i),T}$.

(1) By \cite[Lemma~2.24]{HW22}, which concerns arbitrary subsets of CAT(0) spaces, the finiteness properties of $\Lm$ are those of the filtration $(\hat X_T)$, also if $S^+=S$. It is a product of the filtrations $(X_{(i),T})$ and contractible spaces. So it is essentially $(\kmin-2)$-connected, and if $S$ contains an archimedean place, all $\hat X_T$ with $T\ge1$ are contractible by Proposition~\ref{prop:flow}. If $S$ contains no archimedean place, put the spheres $a_L$ of Theorem~\ref{thm:dimk}(1) for $\bG_i'$ into the factor $X_{(i)}$, with base points in the other factors. If such a sphere is a boundary in $\hat X_T$ with coefficients in $R$, apply $p_i$ to see that it is one in $X_{(i),T}$. This is false for large $L$.

(2) By Proposition~\ref{prop:product} and Theorem~\ref{thm:maps} part~(b) holds. With this, the lower bound for the distortion dimension and the proof of Proposition~\ref{prop:undist}(1) carry over, with the isometric action of $\prod_{v\in S}\bG(K_v)$ on $\prod_{v\in S}E_v\times\prod_iX_{(i)}\times\prod_jX'_{(j)}$. For the upper bound take again the spheres $a_L$ in the factor $X_{(i)}$ and project fillings by $p_i$.

(3) The upper bounds in dimensions below $\kmin$ follow from (2) as before; Lemma~\ref{lem:discrete} holds for $\hat X$. If $S$ contains an archimedean place, apply the retraction of Proposition~\ref{prop:flow} in every factor $X_{(i)}$. This gives a retraction of $\hat X$ onto $\hat X_T$ with the same bound for the local Lipschitz constants, and the proof of the upper bound in dimension $\kmin$ carries over. For the lower bounds take the periodic flat of Lemma~\ref{lem:flat} and the spheres $a_L$ in the factor $X_{(i)}$, and project fillings by $p_i$.

(4) By (2) the cones of $\Lm$ are those of $\Lm.o$ with the metric of $\hat X$. So by Lemma~\ref{lem:redorbits} such a cone is the product of the sets $\{(h_i)_\omega=0\}\subset(X_{(i)})_\omega$ and contractible spaces. The homotopy groups of a product are the products of the homotopy groups. Apply Theorems~\ref{thm:acones} and~\ref{thm:aconeslower} to the factors. For cut points let first $s=1$ and let the contractible factor be a point. Then the claim is Corollary~\ref{cor:divergence}(1). Otherwise the cone is a product of at least two path-connected spaces with more than one point, and such a product has no cut point, as we saw in the proof of Corollary~\ref{cor:divergence}(3). The last claim follows from Corollary~\ref{cor:divergence}(2) or its proof.

(5) For $\kmin=1$ part~(a) is empty. Otherwise it is \ref{D3} in Proposition~\ref{prop:product}. For part~(c) put the spheres $a_L$ for $\bG_i'$ into the factor $X_{(i)}$, with base points in the other factors, and project fillings by $p_i$.
\end{proof}

\subsection{Approximate lattices}\label{ss:applat}
Approximate lattices were introduced by Bj\"orklund and Hartnick \cite{BH18}. We use the definition of Hrushovski \cite{Hru}. An \emph{approximate lattice} in a locally compact group $H$ is a discrete approximate subgroup $\Lm_0$ with $\Lm_0B=H$ for a Borel set $B$ of finite Haar measure. It is \emph{uniform} if $B$ can be chosen relatively compact. In a product of simple groups it is \emph{irreducible} if it is not commensurable to a product of approximate lattices in two complementary non-trivial partial products.

\begin{corollary}\label{cor:lattices}
Let $\Lm_0$ be an irreducible non-uniform approximate lattice in a finite product of non-compact adjoint simple groups over local fields of characteristic zero that is not commensurable to a lattice, and let $k$ be the sum of the ranks of the factors. If no factor is archimedean, then $\Lm_0$ is of type $F_{k-1}$, but not of type $FP_k$. Otherwise it is of type $F_\infty$. Corollaries~\ref{cor:dist}, \ref{cor:fill}, \ref{cor:cones} and~\ref{cor:divergence}(1) hold for $\Lm_0$.
\end{corollary}
\begin{proof}
By Hrushovski's arithmeticity theorem \cite[Theorem~7.4]{Hru} it is commensurable to a product of lattices and arithmetic approximate lattices of direct factors. As $\Lm_0$ is irreducible and not commensurable to a lattice, there is only one factor, and it is arithmetic. So $\Lm_0$ is commensurable to an $S$-arithmetic approximate group of an absolutely almost simple group $\bG$ over a global field $K$, after a restriction of scalars has been undone if necessary. As the local fields have characteristic zero, $K$ is a number field, and $S$ does not contain all archimedean places at which $\bG$ is isotropic, since otherwise $\Lm_0$ would be commensurable to a lattice. If $\bG$ were $K$-anisotropic, $\Gm$ would be cocompact and $\Lm_0$ uniform. So $\bG$ is $K$-isotropic, and Theorem~\ref{thm:red} applies with $s=1$. The statements concern coarse invariants, and Proposition~\ref{prop:undist}(1) covers all commensurable approximate subgroups.
\end{proof}

If every factor has rank at least $2$, the arithmeticity theorem is also due to Machado \cite[Theorem~2]{Mac23a}, together with Margulis' theorem for lattices \cite[Theorem~IX.1.11]{Mar91}. The factors may be archimedean or not. He assumes that $\Lm_0$ is a $\star$-approximate lattice, that is, that a suitable hull of $\Lm_0$ carries a proper invariant probability measure. In general this is more restrictive than the definition used here, which only requires finite covolume \cite[Theorem~1.1]{Mac23c}. Factors of rank one, as in $\SL_2(\Q_p)\times\SL_2(\Q_q)$, are not covered by his theorem, and there we rely on \cite{Hru} alone.

Arithmetic lattices are covered by the case $S^+=S$. In rank one there are also non-uniform lattices that are not arithmetic, for example in $\SL_2(\R)$, and we say nothing about them.

\subsection{Irreducible lattices}\label{ss:irred}
The next corollary states the results for lattices in general semisimple groups, as in the question of Bux and Wortman. It contains no new argument; it only carries out the reduction at the end of \S\ref{ss:history}.

\begin{corollary}[Irreducible lattices]\label{cor:irred}
Let $H=\prod_jH_j(k_j)$ be a finite product, where the $k_j$ are local fields of any characteristic and the $H_j$ are connected, almost simple and $k_j$-isotropic $k_j$-groups. Let $k\ge2$ be the sum of their $k_j$-ranks, and let $\Gm_0\subset H$ be a lattice that is not cocompact and is irreducible, that is, not commensurable to a product of lattices in two complementary partial products. Then Corollaries~\textup{\ref{cor:rank}--\ref{cor:cones}} and~\textup{\ref{cor:divergence}(1)} hold for $\Gm_0$ with the product $X$ of the symmetric spaces and buildings of the $H_j(k_j)$, where ``$S$ contains an archimedean place'' means that some $k_j$ is archimedean. Moreover $\Gm_0$ has linear divergence.
\end{corollary}
\begin{proof}
By Margulis' arithmeticity theorem \cite[Theorem~IX.1.11, Remarks~IX.1.6(i),(vii)]{Mar91}, see also \cite{Ven88} in positive characteristic, there are a global field $K$, a simply connected, absolutely almost simple and $K$-isotropic $K$-group $\bG$, a finite set $S\supseteq V_\infty$ and a homomorphism $\varphi\colon\prod_{v\in S}\bG(K_v)\to H$ with finite kernel and closed cocompact image such that $\varphi(\bG(\OO_S))$ is commensurable to $\Gm_0$. It is composed of isomorphisms of local fields, restrictions of scalars and central isogenies. So the sum of the local ranks of $\bG$ over $S$ is $k$, some $k_j$ is archimedean if and only if $S$ contains an archimedean place, and $\varphi$ induces an equivariant bijection between the spaces $X$ of the two groups that only multiplies the metric of each factor by a constant. It changes volumes of dimension $m$ at most by a constant factor. The orbits of $\Gm_0$ and of $\bG(\OO_S)$ in $X$ have finite Hausdorff distance, and the two groups are commensurable up to finite kernels. All properties in question are invariant under these changes: for type $F_n$ and $FP_n$ see the end of the proof of Corollary~\ref{cor:rank}, for filling functions Lemma~\ref{lem:coarse}, and asymptotic cones and divergence are invariant under quasi-isometries. The last claim is Corollary~\ref{cor:divergence}(2).
\end{proof}

Bader and Sauer compare the cohomology of a group $\Gm$ with its \emph{polynomial cohomology} $H^*_{\mathrm{pol}}(\Gm,V)$, which is defined by cochains of polynomial growth with respect to the word length \cite[\S6.1]{BaS}.

\begin{corollary}[Polynomial cohomology, after Bader and Sauer]\label{cor:polcoh}
Let $\Gm_0$ and $k$ be as in Corollary~\textup{\ref{cor:irred}}, for example $\Gm_0=\bG(\OO_S)$ with $S\supseteq V_\infty$ and $k\ge2$. The polynomial filling rank of $\Gm_0$ in the sense of \cite[Definition~6.8]{BaS} is $k$. For every Banach space $V$ with a linear isometric action of $\Gm_0$, for example a unitary representation, the comparison map
\[
H^i_{\mathrm{pol}}(\Gm_0,V)\to H^i(\Gm_0,V)
\]
is an isomorphism for $0\le i<k$.
\end{corollary}
\begin{proof}
The polynomial filling rank is the supremum of all $d\ge3$ for which $\Gm_0$ is of type $F_{d-1}$ and the functions $\FV^i_{\Gm_0}$ are polynomial for $2\le i<d$, and it is $2$ if there is no such $d$. By Corollaries~\ref{cor:rank}, \ref{cor:fill}(1) and~\ref{cor:irred} it is at least $k$. It is not larger: otherwise $\Gm_0$ would be of type $F_k$ and $\FV^k_{\Gm_0}$ would be polynomial, which contradicts Corollary~\ref{cor:rank}(1) or Corollary~\ref{cor:fill}(3). By Lemma~\ref{lem:agree} the functions defined in \cite{BaS} by a contractible complex with cocompact $(k-1)$-skeleton agree with ours for $2\le i\le k-1$, and also for $i=k$ if $\Gm_0$ is of type $F_k$; the passage to weighted chains in \cite[Lemma~6.7]{BaS} needs no larger skeleton.

For $i$ smaller than the polynomial filling rank the comparison map is an isomorphism. This is \cite[Proposition~6.14]{BaS} for unitary representations, and the proof works word for word for isometric representations on Banach spaces, as noted in \cite[before Theorem~3.16]{BBBS}.
\end{proof}

For lattices in Lie groups this is \cite[Corollary~6.16]{BaS}, which rests on \cite{LY}, and for $\bG(\OO_S)$ it was known in degrees $i<|S|-2$ \cite[Corollary~6.17]{BaS}, by \cite{BEW13}. For Banach spaces and lattices in Lie groups see \cite[Theorem~3.16]{BBBS}.

For a lattice in a simple group of rank $r$ over a non-archimedean local field the unitary cohomology vanishes in the degrees $1,\dots,r-1$. In characteristic zero this is due to Dymara and Januszkiewicz \cite{DJ02} and to Grinbaum-Reizis and Oppenheim \cite{GRO}, see \cite[Theorem~1]{BaS2}; such a lattice is always cocompact. In positive characteristic the case of $r\ge3$ and lattices that are not cocompact was open in general, see \cite[Remark~3]{BaS2} and \cite[\S1.4]{Marc}. For $\SL_n(\Fq[t])$ and $(q-1)/\sqrt q>2(n-1)$ it follows from a theorem of Marchionna \cite[Theorem~B(i)]{Marc}, since the group $U_+$ there, taken for $\SL_n(\Fq[t,t^{-1}])$, has finite index in $\SL_n(\Fq[t])$. The method there is different and also covers twin building lattices of non-affine type. Bader and Sauer announced that the general case follows from polynomial bounds for the filling functions \cite[Theorem~88]{BaS2}. With these bounds at hand, we give the argument, which puts together results of \cite{BaS}, \cite{BBBS} and \cite{GRO}.

\begin{corollary}[Higher property T, after Bader and Sauer]\label{cor:highert}
Let $F$ be a non-archimedean local field, $\mathbf H$ a connected, almost simple $F$-group of $F$-rank $r\ge2$, and $\Gm_0\subset\mathbf H(F)$ a lattice. Then $H^j(\Gm_0,V)=0$ for every unitary representation $V$ of $\Gm_0$ and $1\le j\le r-1$.
\end{corollary}
\begin{proof}
Put $H:=\mathbf H(F)$. We may assume that $V$ is separable: a cocycle on the countable group $\Gm_0$ has countably many values, and they lie in a separable invariant closed subspace, which is a direct summand.

\emph{The group $H$.} Let $M\subseteq H$ be the image of the $F$-points of the simply connected cover of $\mathbf H$. It is normal, and it is closed because the cover is a finite morphism. It acts strongly transitively on the Bruhat--Tits building $X$, which is a thick affine building of dimension $r$. In particular $H=MK_0$ with $K_0$ the compact stabilizer of a chamber. The group $M$ acts on $X$ through $M/Z$ with a finite group $Z$, and $H^j(M,W)=H^j(M/Z,W^Z)$. So $H^j(M,W)=0$ for every separable unitary representation $W$ of $H$ and $1\le j\le r-1$ by \cite[Corollary~1.2]{GRO}. As $M$ is cocompact in $H$, the restriction $H^j(H,W)\to H^j(M,W)$ is injective \cite[Corollary~3.7]{BBBS}. Hence $H^j(H,W)=0$.

\emph{The lattice.} Let $I(V)$ be the unitary representation of $H$ induced from $V$ in the sense of $L^2$. It is separable. If $\Gm_0$ is cocompact, $H^j(\Gm_0,V)\cong H^j(H,I(V))=0$ \cite[Theorem~3.6]{BBBS}. Otherwise Corollary~\ref{cor:irred} applies with $k=r$, since a lattice in an almost simple group is irreducible. So $\Gm_0$ is finitely generated and undistorted in $H$, which is compactly generated, as it acts properly and cocompactly on $X$. By Proposition~\ref{prop:red}(2) and~(4) the volume of the set of all $\Gm_0g$ for which $g.o$ has distance at least $s$ from $\Gm_0.o$ decays exponentially in $s$; this carries over from $\bG(\OO_S)$ to $\Gm_0$ with the map $\varphi$ in the proof of Corollary~\ref{cor:irred}, because its image $M$ satisfies $H=MK_0$, and commensurability changes only constants. Choose in each coset an element $g$ for which $d(g.o,o)$ is minimal. This gives a fundamental domain on which all powers of the word length of $H$ are integrable. This means that $\Gm_0$ is a polynomial lattice in the sense of \cite[Definition~3.8]{BBBS}. By Corollary~\ref{cor:polcoh} the comparison map is surjective in the degrees $j<r$. So $H^j(H,I(V))\to H^j(\Gm_0,V)$ is surjective in these degrees \cite[Corollary~3.15]{BBBS}, and the left side is $0$ for $1\le j\le r-1$.
\end{proof}

For $r=2$ this is property (T). For example, $H^j(\SL_n(\Fq[t]),V)=0$ for all $q$, $n\ge3$ and $1\le j\le n-2$. For $V=\mathbb C$ and congruence subgroups this agrees with Harder's theorem quoted after Corollary~\ref{cor:rank}. By Corollary~\ref{cor:irred} the hypothesis of \cite[Theorem~87]{BaS2} on $S$-arithmetic lattices is satisfied as well; its proof is announced there.

\begin{remark}[Cohomology below the rank]\label{rem:bdgg}
Bader and Sauer conjectured that the cohomology of an irreducible lattice below the rank comes from the ambient group \cite[Conjecture~1.5]{BaS}, \cite[Conjecture~8]{BaS2}: a unitary representation $V$ of the lattice has a closed invariant subspace $V_0$ on which the action extends to the group, and below the rank the cohomology of the lattice in $V$ is that of the group in $V_0$. Bader, Dogon, Glasner and Gorfine proved this for semisimple Lie groups \cite[Theorem~1.9]{BDGG}. They state that a similar theorem holds for non-uniform $S$-arithmetic lattices in characteristic zero, provided that \cite[Conjecture~86]{BaS2} holds. Corollary~\ref{cor:irred} proves this conjecture. In the proof of \cite[Theorem~1.9]{BDGG} the bounds for filling functions enter only through the polynomial filling rank, which is determined in Corollary~\ref{cor:polcoh}.
\end{remark}
\appendix
\section{A single thick part, after Bux, K\"ohl and Witzel}\label{sec:thick}

Part~(b) of the Main Theorem concerns pairs $X_T\subseteq X_{T'}$. Here we show that one can take a single set, as in \cite{LY} and in Young's version of the conjecture \cite[Conjecture~1.2]{You14}. We use Theorem~\ref{thm:maps} and, if $S$ contains an archimedean place, the flow of \S\ref{ss:flow}. Otherwise we use the Morse function of \cite{BKW13} and its descending links, and the reduction theory of \cite{HW22}. In \cite{BKW13} a group acts cocompactly on the sublevel sets. For approximate groups this is not so, and it is replaced by Lemma~\ref{lem:paths}.

\subsection{The result}

\begin{theorem}\label{thm:thick}
Let $k\ge2$. There are a closed, $(k-2)$-connected set $Z\subset X$, at finite Hausdorff distance from $\Lm.o$ and $\Gm$-cocompact if $S^+=S$, and a constant $C$ such that the following hold.
\begin{enumerate}[label=(\arabic*)]
\item Theorem~\ref{thm:maps} holds for $Z$ in place of $Z_T$ and $Z_{T'}$, with $d=k-1$.
\item For $0\le m\le k-2$ every Lipschitz $m$-cycle $\alpha$ in $Z$ satisfies $\FV_Z(\alpha)\le C\,\FV_X(\alpha)$.
\item For $1\le i\le k-1$ and $M>0$ every $M$-Lipschitz map $\partial I^i\to Z$ extends to a $CM$-Lipschitz map $I^i\to Z$. In particular its volume is at most $(CM)^i$.
\end{enumerate}
The set $Z$ can be chosen so large that it contains a given subset of $X$ on which $h$ is bounded. If $S$ contains an archimedean place, we may take $Z=X_T$ for any $T\ge1$, and this set is contractible.
\end{theorem}

In \cite{LY} a multiple of $\mass\alpha$ and a constant are allowed on the right side of (2), and in \cite{You14} a constant. Here neither is needed.

\begin{lemma}\label{lem:single}
Let $Z\subset X$ be closed with the following properties.
\begin{enumerate}[label=(\roman*)]
\item $h$ is bounded on $Z$, and every point of $X_1$ has bounded distance from $Z$.
\item There is a Lipschitz map $\rho\colon N_\varepsilon(Z)\to Z$, $\varepsilon>0$, that is the identity on $Z$.
\item For every $M$ there is $M'$ such that for $1\le i\le k-1$ every $M$-Lipschitz map $\partial I^i\to Z$ extends to an $M'$-Lipschitz map $I^i\to Z$.
\end{enumerate}
Then the sets $Z_T:=Z$, $T\ge1$, form a filling datum of rank $k-1$, with $T'=T$.
\end{lemma}
\begin{proof}
\ref{D2} is (ii). For \ref{D3} let $\alpha\colon\partial I^i\to Z$ be $M$-Lipschitz. If $M$ is small, the geodesic cone of $\alpha$ lies in $N_\varepsilon(Z)$, and we compose it with $\rho$. So let $M\ge1$; the remaining $M$ are covered by enlarging constants. By Theorem~\ref{thm:lin} $\alpha$ has a $CM$-Lipschitz extension $I^i\to X_{T'}$ for a fixed $T'$. Triangulate $I^i$ at scale $\approx M^{-1}$, keep $\alpha$ on $\partial I^i$ and send every other vertex to a nearest point of $Z$, which has bounded distance by (i). So the images of adjacent vertices have bounded distance. Rescale the simplices to unit size and extend the map over them in order of dimension by (iii). At every step the Lipschitz constant on the boundary is bounded by a number that depends only on the dimension. Scaling back gives the constant $CM$.
\end{proof}

\begin{proof}[Proof of Theorem~\ref{thm:thick} if $S$ contains an archimedean place]
By Lemma~\ref{lem:single}, Theorem~\ref{thm:maps} and Corollary~\ref{cor:chains} it is enough to verify (i)--(iii) for $Z:=X_T$, $T\ge1$. By Proposition~\ref{prop:flow} this set is contractible, and there is a retraction $\rho\colon X\to Z$ whose local Lipschitz constant is bounded on every $X_{T'}$. (i) is clear. For (ii) restrict $\rho$ to $N_1(Z)$. For two points at distance at most $1$ the geodesic between them stays in some $X_{T'}$, and for points further apart use that $\rho$ moves points of $N_1(Z)$ by a bounded distance. (iii) follows from Theorem~\ref{thm:extend} by composition with $\rho$.
\end{proof}

From now on $S$ contains no archimedean place. Then $X$ is a product of euclidean buildings, of dimension $k$.

\subsection{The Morse function of Bux, K\"ohl and Witzel}\label{ss:bkw}
We recall what we need from \cite{BKW13} and \cite{HW22}. A \emph{reduction datum} consists of a multiple $\beta_v$ of a Busemann function for every vertex $v$ of the building $\Delta_K$, and of two constants. It says which chambers $c$ of $\Delta_K$ \emph{reduce} a given point of $X$. In \cite{BKW13} the gradients of the $\beta_v$ have length one. The existence proof there tacitly uses that certain normal cones are nested, and in type $D_4$ this fails for this normalization \cite[Example~8.17]{HW22}. Hartnick and Witzel multiply the functions by constants that depend only on the type of $v$ and obtain a reduction datum for all $K$ and $S$ \cite[Theorem~8.15]{HW22}. We use this one. By \cite[Sections~8.4 and~9]{HW22} the arguments of \cite[Sections~2--9]{BKW13} remain valid for it. For every $d_0$ it can be chosen $d_0$-uniform: every subset of $X$ of diameter at most $d_0$ is reduced by one chamber $c$. Only the two constants depend on $d_0$. If $S^+=S$, it is $\Gm$-invariant.

Let $D$ be a finite set of vectors that is rich in the sense of \cite{BKW13} and invariant under the spherical Weyl group, and let $\mathcal Z$ be its zonotope. Let $c$ reduce $x$, and let $\Sigma$ be an apartment that contains $x$ and has $c$ in its boundary. The height of \cite[Section~5]{BKW13} is
\begin{equation}\label{eq:bkwheight}
\mathsf h(x)=\dist\bigl(x,\,Y_{\Sigma,c}-\mathcal Z\bigr),\qquad Y_{\Sigma,c}:=\{y\in\Sigma:\beta_v(y)\le r^*\text{ for }v\in c\},
\end{equation}
where $v$ runs through the vertices of $c$ and $r^*$ is a large constant. The height does not depend on $\Sigma$ and $c$ \cite[Proposition~5.2]{BKW13}. The filtrations of $X$ by the sets $\{\mathsf h\le s\}$, $N_r(\Lm.o)$ and $X_T$ are cofinal in each other \cite[(9.2)]{HW22}, Proposition~\ref{prop:orbits}.

Let $\mathring X$ be the barycentric subdivision of $X$. Its vertices are the barycenters $\mathring\tau$ of the cells $\tau$ of $X$, and two of them are adjacent if one of the cells is a proper face of the other. The Morse function is
\[
\mathsf f(\tau):=\bigl(\max_\tau\mathsf h,\ \operatorname{dp}(\tau),\ \dim\tau\bigr)
\]
in lexicographic order. Here $\operatorname{dp}$ is a function with finitely many values \cite[Proposition~7.4, Section~8]{BKW13}. Adjacent vertices have different values. If $\max_\tau\mathsf h>0$, the descending link of $\mathring\tau$, that is, the full subcomplex of its link on the vertices with smaller values, is contractible or spherical of dimension $k-1$, in particular non-empty and $(k-2)$-connected \cite[Proposition~9.17]{BKW13}. This statement is local and uses no group.

If $\Gm$ acts cocompactly, $\mathsf f$ has only finitely many values below every bound, and one can build up $X$ from a sublevel complex in the order of these values \cite[Section~10]{BKW13}. In general the values can accumulate, because the missing archimedean places contribute an additive constant to every $\beta_v$, and these constants vary with $v$. We replace the finiteness of the values by the following lemma. A \emph{descending path} is a sequence $\tau_0,\dots,\tau_m$ of cells such that $\mathring\tau_j$ and $\mathring\tau_{j+1}$ are adjacent and $\mathsf f(\tau_{j+1})<\mathsf f(\tau_j)$ for all $j<m$.

\begin{lemma}[Descending paths]\label{lem:paths}
There is a number $N$ such that, if the reduction datum is $d_0$-uniform for a sufficiently large $d_0$, the following holds. For all $t>s_0>0$ there is $\varepsilon>0$ such that every descending path $\tau_0,\dots,\tau_N$ with $s_0<\max_{\tau_j}\mathsf h\le t$ for all $j$ satisfies
\[
\max_{\tau_N}\mathsf h\le\max_{\tau_0}\mathsf h-\varepsilon .
\]
\end{lemma}
\begin{proof}
\emph{The number $N$.} The linear parts $\ell_v$ of the functions $\beta_v$, for the vertices $v$ of $c$, on an apartment with $c$ in its boundary are linearly independent, and up to isometry they do not depend on the apartment and on $c$ \cite[Lemma~8.6]{HW22}. For a set $I$ of types let $Y_I\subset\R^k$ be the cone given by $\ell_v\le0$ for the vertices $v$ of $c$ with type in $I$, and put $Q_I:=Y_I-\mathcal Z$, a closed polyhedron. Let $N_1$ be the largest number of faces of a $Q_I$, let $N_2$ be the number of values of $\operatorname{dp}$, and put $N:=N_1N_2(k+1)$. This number does not depend on the constants of the reduction datum. So we can choose $d_0\ge(N+2)\max_\tau\diam\tau$.

\emph{Passage to one apartment.} Suppose that the claim is false for some $s_0$ and $t$. Then for every $n$ there is a descending path $(\tau^n_j)_{0\le j\le N}$ in the given range on which $\max\mathsf h$ decreases by less than $1/n$. The union of its cells has diameter at most $d_0$, so it is reduced by one chamber $c_n$. Let $C_n$ be a chamber of $\partial X$ that contains $c_n$, $\Sigma_n$ an apartment that contains $\tau^n_0$ and has $C_n$ in its boundary, and $\varrho_n\colon X\to\Sigma_n$ the retraction centered at $C_n$. On every apartment that has $C_n$ in its boundary it is an isometry that preserves the functions $\beta_v$, $v\in c_n$, and types. So by \eqref{eq:bkwheight} $\mathsf h=\mathsf h_n\circ\varrho_n$ on all $\tau^n_j$, where $\mathsf h_n:=\dist(\cdot,Y_{\Sigma_n,c_n}-\mathcal Z)$, see \cite[Observation~9.14]{BKW13}. Identify $\Sigma_n$ with one Coxeter complex on $\R^k$ by an isomorphism that preserves types, maps $C_n$ to a fixed chamber $C$ at infinity and $\tau^n_0$ into a fixed compact set. Then there are only finitely many possibilities for the cells $\varrho_n(\tau^n_j)$. After passing to a subsequence they are cells $\tau_j$ that do not depend on $n$.

The position of $c_n$ in $C$ does not depend on $n$ either. Indeed, the chambers of $\Delta_K$ are conjugate under $\bG(K)$. The chambers of $\partial X$ that contain $c_n$ belong to the products of minimal parabolic $K_v$-subgroups, $v\in S$, of the minimal parabolic $K$-subgroup of $c_n$, and these products are conjugate under the points of this $K$-subgroup over the $K_v$. So the pairs $(C_n,c_n)$ form one orbit under $G$, which preserves types on $\partial X$. Hence the linear parts of the functions $\beta_v$, $v\in c_n$, are independent of $n$ in the coordinates of $\R^k$, and only the additive constants depend on $n$.

\emph{The limit.} So $Y_{\Sigma_n,c_n}$ is given by inequalities $\ell_v\le a_{v,n}$. As $\mathsf h_n\le t$ on the $\tau_j$, it meets a fixed ball, so the $a_{v,n}$ are bounded below. After passing to a subsequence $a_{v,n}$ converges for the types in a set $I$ and tends to $+\infty$ for the others. For large $n$ only the inequalities in $I$ matter near the cells $\tau_j$. So there
\[
\mathsf h_n(x)=\dist(x-x_n,Q_I),\qquad x_n\to x_\infty,
\]
with points $x_n$ that satisfy $\ell_v(x_n)=a_{v,n}$ for the types in $I$. As these $\ell_v$ are linearly independent and the $a_{v,n}$ converge, we can choose the $x_n$ convergent. Put $\mathsf h_\infty(x):=\dist(x-x_\infty,Q_I)$. The numbers $\max_{\tau_j}\mathsf h_n$ decrease in $j$ by less than $1/n$ in total. So $H:=\max_{\tau_j}\mathsf h_\infty$ does not depend on $j$, and $H\ge s_0>0$.

\emph{A common normal vector.} Let $V_j\ne\emptyset$ be the set of vertices of $\tau_j$ at which $\mathsf h_\infty=H$. As $D$ is rich, $\mathsf h_\infty$ is equal to $H$ on the convex hull of $V_j$ \cite[Proposition~3.5(2), Example~3.6]{BKW13}. If the distance from a closed convex set is constant on a segment, then the vector from the nearest point to $x$ is constant on this segment. So this vector is the same for all $x\in V_j$. One of the cells $\tau_j,\tau_{j+1}$ contains the other, hence one of the sets $V_j,V_{j+1}$ contains the other. So there is a unit vector $\mathsf n$ such that for all $x\in\bigcup_jV_j$
\[
x-x_\infty=q_x+H\mathsf n,\qquad q_x\in Q_I\text{ the point nearest to }x-x_\infty .
\]

\emph{Few values.} Put $w_n:=x_\infty-x_n\to0$, and let $F_x$ be the face of $Q_I$ that contains $q_x$ in its relative interior. Near $q_x$ the polyhedron $Q_I$ agrees with $q_x+\mathcal C(F_x)$, where the cone $\mathcal C(F_x)$ depends only on the face. For large $n$ the point of $Q_I$ nearest to $x-x_n=q_x+H\mathsf n+w_n$ is close to $q_x$, so
\[
\mathsf h_n(x)=\dist\bigl(H\mathsf n+w_n,\,\mathcal C(F_x)\bigr)\qquad\text{for all }x\in\textstyle\bigcup_jV_j .
\]
For fixed $n$ this depends only on $F_x$. So $\mathsf h_n$ has at most $N_1$ values on $\bigcup_jV_j$. The convex function $\mathsf h_n$ attains its maximum on $\tau_j$ at a vertex, for large $n$ at one in $V_j$. Hence for large $n$ there are at most $N_1$ different numbers among the $\max_{\tau^n_j}\mathsf h$, and at most $N_1N_2(k+1)=N$ different values among the $\mathsf f(\tau^n_j)$, $0\le j\le N$. But these $N+1$ values are strictly decreasing. This is a contradiction.
\end{proof}

We fix $D$, a $d_0$-uniform reduction datum as in the lemma, and $s>0$. Let $F_s$ be the union of the cells $\tau$ with $\max_\tau\mathsf h\le s$. This is a subcomplex of $X$, and it is the full subcomplex of $\mathring X$ on the vertices $\mathring\tau$ with $\max_\tau\mathsf h\le s$. For a finite set $L$ of cells outside $F_s$ let $\mathcal R(L)$ be the set of all cells that can be reached from $L$ by descending paths outside $F_s$, including those of $L$ itself. If $\mathsf h\le t$ on the cells of $L$, these paths have at most $N((t-s)/\varepsilon+1)$ steps by Lemma~\ref{lem:paths} with $s_0=s$. As $\mathring X$ is uniformly locally finite, $\mathcal R(L)$ is finite, and the number of its elements is bounded in terms of $|L|$, $s$ and $t$.

\begin{lemma}\label{lem:localattach}
Let $\mathcal L$ be a finite subcomplex of $\mathring X$, $L$ the set of its vertices outside $F_s$ and $\mathcal R:=\mathcal R(L)$. Let $\mathcal A$ be the set of the vertices of $\mathcal L$ in $F_s$ and of all vertices of $F_s$ that are adjacent to an element of $\mathcal R$. Let $\langle\mathcal A\rangle$ and $\langle\mathcal A\cup\mathcal R\rangle$ be the full subcomplexes of $\mathring X$. Then the inclusion $\langle\mathcal A\rangle\subseteq\langle\mathcal A\cup\mathcal R\rangle$ induces isomorphisms on $\pi_m$ for $0\le m\le k-2$ and all base points. In particular every map of a sphere of dimension at most $k-2$ to $\mathcal L\cap F_s$ that is nullhomotopic in $\mathcal L$ is nullhomotopic in $\langle\mathcal A\rangle\subseteq F_s$.
\end{lemma}
\begin{proof}
Let $\mathcal R=\{v_1,\dots,v_q\}$ with $\mathsf f(v_1)\le\dots\le\mathsf f(v_q)$, and let $\mathcal K_j$ be the full subcomplex on $\mathcal A\cup\{v_1,\dots,v_j\}$. We claim that the neighbors of $v_j$ in $\mathcal K_{j-1}$ are exactly its neighbors in $\mathring X$ with a smaller value of $\mathsf f$. Neighbors in $F_s$ have a smaller value, because $\max\mathsf h>s$ at $v_j$, and neighbors never have the same value. Conversely a neighbor with a smaller value either lies in $F_s$, hence in $\mathcal A$, or it lies in $\mathcal R$ and has a smaller index. So $\mathcal K_j$ arises from $\mathcal K_{j-1}$ by attaching a cone over the descending link of $v_j$. This link is not empty and $(k-2)$-connected, so $\pi_m$ does not change for $m\le k-2$. The last claim follows, since $\mathcal L\subseteq\langle\mathcal A\cup\mathcal R\rangle$.
\end{proof}

\subsection{The connected set}

\begin{proof}[Proof of Theorem~\ref{thm:thick} if $S$ contains no archimedean place]
Put $Z:=F_s$. By cofinality it has finite Hausdorff distance from $\Lm.o$ if $s$ is large, and it contains a given set on which $h$ is bounded, in particular $X_1$. If $S^+=S$, then $\mathsf h$ is $\Gm$-invariant, and $Z$ is $\Gm$-cocompact by Proposition~\ref{prop:orbits}.

\emph{$Z$ is $(k-2)$-connected.} A simplicial map of a sphere of dimension at most $k-2$ to a subdivision of $Z$ is nullhomotopic in the contractible space $X$, and the homotopy lies in a finite subcomplex $\mathcal L$ of $\mathring X$. Apply Lemma~\ref{lem:localattach}.

By Lemma~\ref{lem:single}, Theorem~\ref{thm:maps} and Corollary~\ref{cor:chains} it remains to verify (i)--(iii). (i) is clear.

\emph{Property }(ii). $Z$ is a subcomplex of a simplicial subdivision of $X$ with finitely many shapes. After one more barycentric subdivision it is a full subcomplex. For $y\in X$ let $\iota_y$ be the vector of barycentric coordinates and $s(y)$ the sum of the coordinates that belong to vertices of $Z$. As in Lemma~\ref{lem:bary}, $\iota$ is Lipschitz along geodesics, hence Lipschitz. We have $s=1$ on $Z$, so $s\ge\frac12$ on $N_{\varepsilon}(Z)$ for some $\varepsilon>0$. Let $\rho(y)$ be the point whose coordinates at the vertices of $Z$ are those of $y$ divided by $s(y)$ and whose other coordinates vanish. It lies in $Z$, because $Z$ is full, and in the closed carrier of $y$. As for the collar in the proof of Proposition~\ref{prop:cones}, the local Lipschitz constant of $\rho$ is bounded. Integrating along a geodesic to a nearest point of $Z$ we get $d(y,\rho(y))\le C\,d(y,Z)$. Now let $y,y'\in N_{\varepsilon/2}(Z)$. If $d(y,y')<\varepsilon/2$, the geodesic between them stays in $N_{\varepsilon}(Z)$, and the local bound can be integrated along it. Otherwise $d(\rho(y),\rho(y'))\le d(y,y')+C\varepsilon\le(1+2C)\,d(y,y')$. So $\rho$ is Lipschitz after replacing $\varepsilon$ by $\varepsilon/2$.

\emph{Property }(iii). Let $1\le i\le k-1$ and let $\alpha\colon\partial I^i\to Z$ be $M$-Lipschitz. Triangulate $\partial I^i$ with mesh $c/M$ and a number of simplices that is bounded in terms of $M$, such that $\alpha$ has a simplicial approximation $\varphi$ with values in the subcomplex $Z$ of $\mathring X$. The straight homotopy from $\alpha$ to $\varphi$ stays in $Z$, and its Lipschitz constant is bounded in terms of $M$. The geodesic cone of $\varphi$ has a simplicial approximation as well. So $\varphi$ is nullhomotopic in a subcomplex $\mathcal L$ of $\mathring X$ for which the number of vertices and the maximum of $\mathsf h$ are bounded in terms of $M$. By Lemma~\ref{lem:localattach} $\varphi$ is nullhomotopic in $\langle\mathcal A\rangle\subseteq Z$, and the number of vertices of $\langle\mathcal A\rangle$ is bounded in terms of $M$. So up to isomorphism there are only finitely many pairs $(\langle\mathcal A\rangle,\varphi)$. For each of them choose a simplicial nullhomotopy on a triangulation of $I^i$, and attach the homotopy from $\alpha$ to $\varphi$ on a collar. The Lipschitz constant of the resulting extension of $\alpha$ is bounded by a number that depends only on $M$.
\end{proof}

\subsection{Complements}\label{ss:complements}

\begin{proposition}\label{prop:rankoneZ}
Let $k\ge2$, and let $S$ contain an archimedean place. Then $X_T$ is Lipschitz $(k-2)$-connected for every $T\ge1$: for $1\le i\le k-1$ and $M>0$ every $M$-Lipschitz map $\partial I^i\to X_T$ extends to a $CM$-Lipschitz map $I^i\to X_T$.
\end{proposition}
\begin{proof}
Compose the extension of Theorem~\ref{thm:lin} with the retraction of Proposition~\ref{prop:flow}.
\end{proof}

\begin{corollary}[Reductive groups]\label{cor:singlered}
Let $\bG$ be a connected reductive $K$-group with $s\ge1$ and $\kmin\ge2$ in the notation of Section~\ref{sec:reductive}, and let $Z_i\subseteq X_{(i)}$ be the set of Theorem~\ref{thm:thick} for $\bG_i'$. The set
\[
\hat Z:=E^1_S\times\prod_iZ_i\times\prod_jX'_{(j)}\subseteq\hat X
\]
is $(\kmin-2)$-connected and has finite Hausdorff distance from $\Lm.o$, and there is $C$ with $\FV_{\hat Z}(\alpha)\le C\,\FV_{\hat X}(\alpha)$ for all Lipschitz cycles $\alpha$ in $\hat Z$ of dimension at most $\kmin-2$. If $S\supseteq V_\infty$, a subgroup of finite index in $\bG(\OO_S)$ acts cocompactly on $\hat Z$.
\end{corollary}
\begin{proof}
The claim on the Hausdorff distance follows from Lemma~\ref{lem:redorbits}. If $S\supseteq V_\infty$, the group $\tilde\Gm$ of Lemma~\ref{lem:commens} acts cocompactly on $\hat Z$, and so does its image in $\bG(\OO_S)$, because the kernel of $f$ acts trivially on $\hat X$. As a product of contractible spaces and of the $(k_i-2)$-connected spaces $Z_i$, the space $\hat Z$ is $(\kmin-2)$-connected. By Proposition~\ref{prop:product} the constant family $\hat Z$ is a filling datum of rank $\kmin-1$. Apply Corollary~\ref{cor:chains}(1).
\end{proof}

The linear constants make $Z$ a good target for Lipschitz maps. A metric space $Y$ is \emph{Lipschitz $n$-connected} if there is $C$ such that for $0\le m\le n$ every $M$-Lipschitz map $S^m\to Y$ extends to a $CM$-Lipschitz map of the unit ball.

\begin{corollary}[Lipschitz connectivity and extension]\label{cor:lipconn}
Let $k\ge2$, and let $Z$ be the set of Theorem~\textup{\ref{thm:thick}}, or $Z=X_T$ with $T\ge1$ if $S$ contains an archimedean place, or the submanifold $X_0$ of \cite[Theorem~2.5]{LY} if $S=V_\infty$ and $k\ge3$.
\begin{enumerate}[label=(\arabic*)]
\item $Z$ is Lipschitz $(k-2)$-connected, and it is not Lipschitz $(k-1)$-connected.
\item Let $Y$ be a metric space of Assouad--Nagata dimension at most $k-1$. There is $C$ such that every $M$-Lipschitz map from a subset of $Y$ to $Z$ extends to a $CM$-Lipschitz map $Y\to Z$. The constant depends only on $Z$, $k$ and the constant in the definition of the dimension of $Y$.
\end{enumerate}
\end{corollary}
\begin{proof}
(1) \emph{Positive part.} The unit ball and the cube are bi-Lipschitz homeomorphic. For the set of Theorem~\ref{thm:thick} the claim is part~(3) there, for $X_T$ it is Proposition~\ref{prop:rankoneZ}, and for $X_0$ see the end of \S\ref{ss:linrefill}.

\emph{Negative part.} Suppose that every $M$-Lipschitz map $S^{k-1}\to Z$ extends to a $CM$-Lipschitz map of the ball. In all cases $Z$ has finite Hausdorff distance from the sets $X_{T'}$, $T'\ge1$. Let $a_L\colon S^{k-1}\to X_{T_0}$ be the spheres of part~(c) of the Main Theorem, and let $\Theta_L$ be the triangulation of their domain in Step~1 of the proof of Corollary~\ref{cor:fill}(3). Send every vertex to a point of $Z$ nearest to its image under $a_L$, and extend over the simplices, which have dimension at most $k-1$, by the positive part. We get a map $a_L'\colon S^{k-1}\to Z$. As in Step~3 of that proof, the geodesic homotopy from $a_L$ to $a'_L$ has volume at most $CL^{k-1}$ and lies in some $X_{T_1}$ with $T_1$ independent of $L$. On a simplex of $\Theta_L$, rescaled to unit size, $a'_L$ is $C$-Lipschitz. The domain has diameter $\approx L$, and the simplices have size at least $(\log L)^{-C}$, because $h\le C\log L$ on the deep flat there (Lemma~\ref{lem:randomflat}); in $K$-rank one they have unit size. So $a'_L$ is $L^C$-Lipschitz on the unit sphere. By assumption it has a filling in $Z$ of volume at most $L^{C'}$. Together with the homotopy $a_L$ has a filling of volume at most $L^{C''}$ in a fixed set $X_{T_2}$. For large $L$ this contradicts Theorem~\ref{thm:dimk}.

(2) This is a theorem of Lang and Schlichenmaier \cite[Theorem~1.4]{LS05} for the complete space $Z$. That $C$ depends only on the data in the statement follows from the proof there.
\end{proof}
\section{Twin buildings: the height as a codistance}\label{sec:twin}

For $\Fq[t,t^{-1}]$ the two euclidean buildings form a twin building. Abramenko \cite{Abr96} filtered one half by the numerical codistance to a chamber of the other half. Bux, Gramlich and Witzel \cite[Section~1]{BGW09} introduced the metric codistance, observed that its level sets in apartments are round spheres and that it has a gradient, and used it, after a perturbation, as a Morse function for $\bG(\Fq[t])$. For $\bG(\Fq[t,t^{-1}])$ this was done in \cite{Wit}, \cite{Wit12}. The metric codistance, the canonical rays and their basic properties are taken from \cite{BGW09} and \cite{Wit12}. Here we show that the Kempf--Rousseau height \emph{is} the metric codistance: for $\bG(\Fq[t,t^{-1}])$ this is Theorem~\ref{thm:twequal}, and for $\bG(\Fq[t])$ it is Corollary~\ref{cor:fqt}. So in these cases the height can be defined by the twin building alone, without reduction theory. The proof uses only Sections~\ref{sec:setting} and~\ref{sec:height}, and the rest of the paper does not depend on this appendix.

\subsection{Setting}\label{ss:twset}
Let $\bG$ be a simply connected, absolutely almost simple, isotropic group over $\Fq$ of $\Fq$-rank $r\ge1$. Let $K=\Fq(t)$ and $S=\{0,\infty\}$, with completions $\Kp=\Fq(\!(t)\!)$ and $\Km=\Fq(\!(t^{-1})\!)$. Let $X_\pm$ be the Bruhat--Tits building of $\bG(K_\pm)$, $X=\Xp\times\Xm$ and $\kappa=\sqrt2$. By Lang's theorem $\bG$ is quasi-split over $\Fq$. Since $\Fq$ is the field of constants of $K$, $\Kp$ and $\Km$, the group has rank $r$ over each of these fields, so $k=2r$. Let $\bA_0$ be a maximal $\Fq$-split torus. As base points we take the points $o_\pm$ with stabilizers $\bG(\Fq[\![t]\!])$ and $\bG(\Fq[\![t^{-1}]\!])$, and outside $S$ the points with stabilizers $\bG(\OO_v)$. Then $\Gm=\bG(\Fq[t,t^{-1}])$.

Let $\bB\supset\bT\supset\bA_0$ be a Borel subgroup of $\bG$ over $\Fq$ and a maximal torus of $\bB$ over $\Fq$. As $\bG$ is quasi-split, $\bT$ is the centralizer of $\bA_0$. Since $\bG$ is also simply connected, $\bT$ is a product of tori $R_{\F_{Q'}/\Fq}\mathbb G_m$, one for each Galois orbit of simple coroots. Let $\Sigma_{0,\pm}\subset X_\pm$ be the apartments of $\bA_0$, with the coordinates $v\mapsto o_\pm+v$, $v\in V$.

\begin{proposition}[The twin building]\label{prop:twin}
The pair $(\Xp,\Xm)$ is a thick, irreducible, locally finite euclidean twin building, on which $\Gm$ acts strongly transitively. The pair $\Sigma_0:=(\Sigma_{0,+},\Sigma_{0,-})$ is a twin apartment, and its opposition map is the isometry
\[
\op\colon\Sigma_{0,-}\to\Sigma_{0,+},\qquad o_-+v\mapsto o_+-v .
\]
\end{proposition}

This is known. For most types there are explicit computations of Abramenko \cite{Abr96}, and in general it follows from the work of R\'emy on almost split Kac--Moody groups \cite[Theorem~12.4.3]{Rem02}, see \cite[Propositions~A.3 and~A.4, Fact~A.7]{Wit12} and \cite[Section~10]{BGW09}. In \cite{Wit12} and \cite{BGW09} the verification is only sketched if $\bG$ does not split. So we give a direct proof. We use twin BN-pairs in the sense of \cite[Definition~6.78]{AB08}.

\begin{proof}
\emph{Notation.} Let $\bB^-$ be the Borel subgroup opposite to $\bB$ with $\bB\cap\bB^-=\bT$, let $\F_Q$ be a splitting field of $\bG$, and let $x_\beta$ parametrize the root groups of $\bG$ over $\F_Q$ with respect to $\bT$. We regard $X_\pm$ as the set of Galois-fixed points in the building of $\bG(\F_Q(\!(t^{\pm1})\!))$ \cite[\S2.6]{Tit79}. For $c\ne0$ and an affine function $\psi(v)=\beta(v)+n\log q$ on $V$ the element $x_\beta(ct^n)$ fixes
\begin{equation}\label{eq:twfix}
o_++v\text{ if and only if }\psi(v)\ge0,\qquad o_-+v\text{ if and only if }\psi(-v)\le0 .
\end{equation}
So its fixed points in $\Sigma_{0,+}$ and in $\op(\Sigma_{0,-})$ are the two half-apartments $\{\psi\ge0\}$ and $\{\psi\le0\}$. For $\nu\in X_*(\bA_0)$ the element $\nu(t)\in\Gm$ translates $\Sigma_{0,\pm}$ by $\mp\nu\log q$.

Let $N\subset\Gm$ be the group generated by $N_\bG(\bA_0)(\Fq)$ and all $\nu(t)$. The first group fixes $o_\pm$ and acts linearly on $V$. Hence $N$ commutes with $\op$. As $W_0$ is represented in $\bG(\Fq)$ \cite[Section~5]{BT65}, $N$ acts on $\Sigma_{0,+}$ as $W_0\ltimes X_*(\bA_0)\log q$. Here we write $W_0\ltimes X_*(\bA_0)\log q$ for the group of affine maps $x\mapsto wx+\nu\log q$ of $V$ with $w\in W_0$ and $\nu\in X_*(\bA_0)$. The factor $\log q$ comes from our normalization of the metric: $a\in\bA_0(K_v)$ translates by the vector $H_v(a)$ with $\chi(H_v(a))=\log|\chi(a)|_v$ (\S\ref{ss:metric}), and $\log|t|_v=\mp\log q$ at the two places.

The walls of $\Sigma_{0,+}$ are the zero sets of all functions $\beta|_V+n\log q$ with $n\in\Z$; for both sides of such a hyperplane the group $U_\alpha$ defined below is not trivial. Because $\bG$ is simply connected, the sums over the Galois orbits of simple coroots form a basis of $X_*(\bA_0)$, and they are coroots of roots $\beta|_V$. So $W_0\ltimes X_*(\bA_0)\log q$ is generated by the reflections in the walls. It is the affine Weyl group $W$, and it is simply transitive on the chambers. Let $C_+$ be the chamber of $\Sigma_{0,+}$ at $o_+$ that lies in the Weyl chamber of $\bB$, $C_-:=\op^{-1}(C_+)$, and let $S_W\subset W$ be the set of reflections in the walls of $C_+$. The stabilizers $I_\pm$ of $C_\pm$ in $\Gm$ are
\[
I_+=\{g\in\bG(\Fq[t]):g|_{t=0}\in\bB(\Fq)\},\qquad I_-=\{g\in\bG(\Fq[t^{-1}]):g|_{t=\infty}\in\bB^-(\Fq)\}.
\]
$N\cap I_+$ and $N\cap I_-$ both consist of the elements of $N$ that act trivially on $\Sigma_0$. We verify the axioms for $(I_+,I_-,N)$.

\emph{(TBN0).} By strong approximation $\Gm$ is dense in $\bG(K_\pm)$. So it is Weyl transitive on $X_\pm$ \cite[Proposition~6.119]{AB08}. As $N$ is transitive on the chambers of $\Sigma_{0,\pm}$, the action is strongly transitive for some system of apartments that contains $\Sigma_{0,\pm}$ \cite[Proposition~6.14]{AB08}. Hence $(I_\pm,N)$ is a BN-pair with Weyl group $W$, and its building is $X_\pm$ \cite[Theorem~6.56]{AB08}.

\emph{Root groups.} Let $\alpha\subset\Sigma_{0,+}$ be a half-apartment bounded by a wall. There are a non-divisible root $a$ of $\bA_0$ and $\lambda\in X_*(\bA_0)\tensor\Q$ with $\alpha=\{a+a(\lambda)\log q\ge0\}$. Let $\mathcal U_a$ be the unipotent $\Fq$-group with the weights $a$ and $2a$, and
\[
U_\alpha:=\Gm\cap\lambda(t)\,\mathcal U_a(\Fq)\,\lambda(t)^{-1},
\]
where $\lambda(t):=(m\lambda)(t^{1/m})$ for some $m\ge1$ with $m\lambda\in X_*(\bA_0)$. We work with the rational points of $\mathcal U_a$ and not with coordinates in $\Fq$, because a Frobenius element may act on a root group that it preserves by $c\mapsto-c^q$, as for the divisible roots of $\operatorname{SU}_3$. As $t$ is fixed by the Galois group, this sign does not depend on the power of $t$. The elements of $U_\alpha$ are products of elements $x_\beta(c_\beta t^n)$ with $\beta|_V=ja$ and $n=j\,a(\lambda)\in\Z$, $j\in\{1,2\}$. So $U_\alpha$ depends only on $\alpha$, $nU_\alpha n^{-1}=U_{n\alpha}$ for $n\in N$, and by \eqref{eq:twfix}
\begin{equation}\label{eq:twroot}
U_\alpha\subset I_+\ \text{ if }C_+\subset\alpha,\qquad U_\alpha\subset I_-\ \text{ if }C_+\not\subset\alpha .
\end{equation}
Let $s\in S_W$, and let $\alpha$ be the half-apartment that contains $C_+$ and is bounded by the wall of $s$. We claim that
\begin{equation}\label{eq:twiwahori}
I_+=(I_+\cap sI_+s^{-1})\,U_\alpha .
\end{equation}
Let $\hat I$ be the stabilizer of $C_+$ in $\bG(\Kp)$. It consists of the elements of $\bG(\Fq[\![t]\!])$ whose value at $t=0$ is in $\bB(\Fq)$. As $\bB$ lies in the open cells $\bN^-\bT\bN$ and $\bN\bT\bN^-$, where $\bN$ and $\bN^-$ are the unipotent radicals of $\bB$ and $\bB^-$, $\hat I$ is contained in the $\Fq[\![t]\!]$-points of both cells. So it is the product of its intersections with $\bT(\Kp)$ and with the groups $\mathcal U_b(\Kp)$, where $b$ runs through the non-divisible roots and $b=a$ may be taken last. Let $b\ne a$. The elements of $\hat I\cap\mathcal U_b(\Kp)$ are products of elements $x_\beta(f)$ with $f\in\F_Q[\![t]\!]$, and by \eqref{eq:twfix} each term of $f$ fixes a half-apartment that contains $C_+$ and is bounded by a wall, but not by the wall of $s$. So it fixes $sC_+$ as well. Now let $u\in\hat I\cap\mathcal U_a(\Kp)$. Since $u$ fixes $C_+$, and hence the wall of $s$ at its panel, the coefficients of $\lambda(t)^{-1}u\lambda(t)$ are power series in $t^{1/m}$. Let $u_0$ be its value at $t=0$. Then $u_1:=\lambda(t)u_0\lambda(t)^{-1}\in U_\alpha$, and in $uu_1^{-1}$ only terms occur that fix half-apartments larger than $\alpha$. So $uu_1^{-1}$ fixes $sC_+$. This shows $\hat I=(\hat I\cap s\hat Is^{-1})U_\alpha$. As $U_\alpha\subset I_+$ and $s$ is represented in $\Gm$, \eqref{eq:twiwahori} follows.

\emph{(TBN1).} Let $w\in W$ and $s\in S_W$ with $\ell(sw)<\ell(w)$. Then $wC_+$ and $C_+$ lie on different sides of the wall of $s$, so $C_+\not\subset w^{-1}\alpha$. By \eqref{eq:twiwahori} and \eqref{eq:twroot}
\[
I_+sI_+wI_-\subseteq I_+\,s\,U_\alpha\,wI_-=I_+\,sw\,U_{w^{-1}\alpha}I_-=I_+swI_- .
\]
The proof with the signs exchanged is the same, with $t^{-1}$ and $\bB^-$ in place of $t$ and $\bB$.

\emph{(TBN2).} We show that every $n\in N\cap I_+I_-$ acts trivially on $\Sigma_0$. Write $n=bb'$ with $b\in I_+$, $b'\in I_-$, and $n=w\,\nu(t)$ with $w\in N_\bG(\bA_0)(\Fq)$. Let $\omega$ be a fundamental weight of $\bT$, let $E$ be the irreducible representation of $\bG$ over $\F_Q$ with highest weight $\omega$, and let $e\in E$ be a vector of highest or of lowest weight $\mu$. Then
\[
t^{\langle\mu,\nu\rangle}\,b^{-1}we=b^{-1}ne=b'e .
\]
Here $b^{-1}we\in E\tensor\F_Q[t]$ and $b'e\in E\tensor\F_Q[t^{-1}]$, and both have a non-zero constant term. Comparing the lowest degree on the left with the degree $0$ on the right we get $\langle\mu,\nu\rangle\le0$. The lowest weight of $E$ is the negative of a fundamental weight, and every fundamental weight occurs in this way. So $\langle\omega,\nu\rangle=0$ for all $\omega$, that is, $\nu=0$. Now let $e$ have lowest weight. Both sides are constant, and at $t=\infty$ the right side is a multiple of $e$, because $\bB^-$ stabilizes the line of $e$. The left side is the image of $we$ under an element of $\bB(\Fq)$, so it has a non-zero component of weight $w\mu$. Hence $w\mu=\mu$. This holds for all $\omega$, so $w\in\bT(\Fq)$.

\emph{Conclusion.} By \cite[Theorem~6.87]{AB08} the triple $(I_+,I_-,N)$ defines a thick twin building with the halves $\Gm/I_\pm$, that is, $\Xp$ and $\Xm$, on which $\Gm$ acts strongly transitively. The chambers of its fundamental twin apartment are the $nC_\pm$ with $n\in N$, and $nC_+$ is opposite $nC_-$. As $\op$ commutes with $N$ and $\op(C_-)=C_+$, it is the opposition map.
\end{proof}

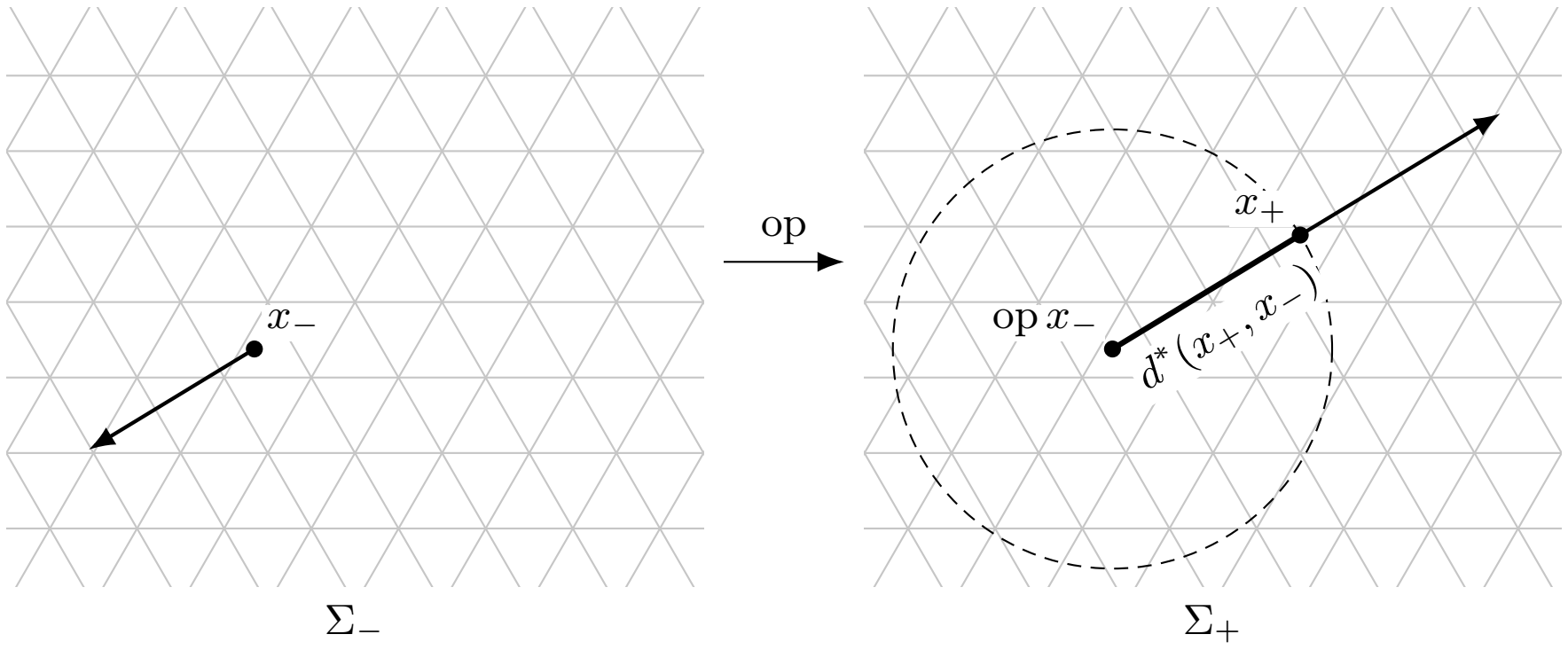
\begin{figure}[ht]
\centering
\begin{tikzpicture}[scale=1.0]
\begin{scope}
\clip (-5.80,-2.12) rectangle (-0.60,2.2);
\draw[gray!45] (-6.200,-3.377) -- (-0.200,-3.377);
\draw[gray!45] (-6.200,-2.815) -- (-0.200,-2.815);
\draw[gray!45] (-6.200,-2.252) -- (-0.200,-2.252);
\draw[gray!45] (-6.200,-1.689) -- (-0.200,-1.689);
\draw[gray!45] (-6.200,-1.126) -- (-0.200,-1.126);
\draw[gray!45] (-6.200,-0.563) -- (-0.200,-0.563);
\draw[gray!45] (-6.200,0.000) -- (-0.200,0.000);
\draw[gray!45] (-6.200,0.563) -- (-0.200,0.563);
\draw[gray!45] (-6.200,1.126) -- (-0.200,1.126);
\draw[gray!45] (-6.200,1.689) -- (-0.200,1.689);
\draw[gray!45] (-6.200,2.252) -- (-0.200,2.252);
\draw[gray!45] (-6.200,2.815) -- (-0.200,2.815);
\draw[gray!45] (-6.200,3.377) -- (-0.200,3.377);
\draw[gray!45] (-6.200,3.940) -- (-0.200,3.940);
\draw[gray!45] (-12.300,-2.252) -- (-8.400,4.503);
\draw[gray!45] (-11.650,-2.252) -- (-7.750,4.503);
\draw[gray!45] (-11.000,-2.252) -- (-7.100,4.503);
\draw[gray!45] (-10.350,-2.252) -- (-6.450,4.503);
\draw[gray!45] (-9.700,-2.252) -- (-5.800,4.503);
\draw[gray!45] (-9.050,-2.252) -- (-5.150,4.503);
\draw[gray!45] (-8.400,-2.252) -- (-4.500,4.503);
\draw[gray!45] (-7.750,-2.252) -- (-3.850,4.503);
\draw[gray!45] (-7.100,-2.252) -- (-3.200,4.503);
\draw[gray!45] (-6.450,-2.252) -- (-2.550,4.503);
\draw[gray!45] (-5.800,-2.252) -- (-1.900,4.503);
\draw[gray!45] (-5.150,-2.252) -- (-1.250,4.503);
\draw[gray!45] (-4.500,-2.252) -- (-0.600,4.503);
\draw[gray!45] (-3.850,-2.252) -- (0.050,4.503);
\draw[gray!45] (-3.200,-2.252) -- (0.700,4.503);
\draw[gray!45] (-2.550,-2.252) -- (1.350,4.503);
\draw[gray!45] (-1.900,-2.252) -- (2.000,4.503);
\draw[gray!45] (-1.250,-2.252) -- (2.650,4.503);
\draw[gray!45] (-0.600,-2.252) -- (3.300,4.503);
\draw[gray!45] (0.050,-2.252) -- (3.950,4.503);
\draw[gray!45] (0.700,-2.252) -- (4.600,4.503);
\draw[gray!45] (1.350,-2.252) -- (5.250,4.503);
\draw[gray!45] (2.000,-2.252) -- (5.900,4.503);
\draw[gray!45] (2.650,-2.252) -- (6.550,4.503);
\draw[gray!45] (3.300,-2.252) -- (7.200,4.503);
\draw[gray!45] (-9.700,-2.252) -- (-13.600,4.503);
\draw[gray!45] (-9.050,-2.252) -- (-12.950,4.503);
\draw[gray!45] (-8.400,-2.252) -- (-12.300,4.503);
\draw[gray!45] (-7.750,-2.252) -- (-11.650,4.503);
\draw[gray!45] (-7.100,-2.252) -- (-11.000,4.503);
\draw[gray!45] (-6.450,-2.252) -- (-10.350,4.503);
\draw[gray!45] (-5.800,-2.252) -- (-9.700,4.503);
\draw[gray!45] (-5.150,-2.252) -- (-9.050,4.503);
\draw[gray!45] (-4.500,-2.252) -- (-8.400,4.503);
\draw[gray!45] (-3.850,-2.252) -- (-7.750,4.503);
\draw[gray!45] (-3.200,-2.252) -- (-7.100,4.503);
\draw[gray!45] (-2.550,-2.252) -- (-6.450,4.503);
\draw[gray!45] (-1.900,-2.252) -- (-5.800,4.503);
\draw[gray!45] (-1.250,-2.252) -- (-5.150,4.503);
\draw[gray!45] (-0.600,-2.252) -- (-4.500,4.503);
\draw[gray!45] (0.050,-2.252) -- (-3.850,4.503);
\draw[gray!45] (0.700,-2.252) -- (-3.200,4.503);
\draw[gray!45] (1.350,-2.252) -- (-2.550,4.503);
\draw[gray!45] (2.000,-2.252) -- (-1.900,4.503);
\draw[gray!45] (2.650,-2.252) -- (-1.250,4.503);
\draw[gray!45] (3.300,-2.252) -- (-0.600,4.503);
\draw[gray!45] (3.950,-2.252) -- (0.050,4.503);
\draw[gray!45] (4.600,-2.252) -- (0.700,4.503);
\draw[gray!45] (5.250,-2.252) -- (1.350,4.503);
\draw[gray!45] (5.900,-2.252) -- (2.000,4.503);
\draw[thick,-{Latex[length=2mm]}] (-3.950,-0.350) -- (-5.189,-1.103);
\end{scope}
\begin{scope}
\clip (0.60,-2.12) rectangle (5.80,2.2);
\draw[gray!45] (0.200,-3.377) -- (6.200,-3.377);
\draw[gray!45] (0.200,-2.815) -- (6.200,-2.815);
\draw[gray!45] (0.200,-2.252) -- (6.200,-2.252);
\draw[gray!45] (0.200,-1.689) -- (6.200,-1.689);
\draw[gray!45] (0.200,-1.126) -- (6.200,-1.126);
\draw[gray!45] (0.200,-0.563) -- (6.200,-0.563);
\draw[gray!45] (0.200,0.000) -- (6.200,0.000);
\draw[gray!45] (0.200,0.563) -- (6.200,0.563);
\draw[gray!45] (0.200,1.126) -- (6.200,1.126);
\draw[gray!45] (0.200,1.689) -- (6.200,1.689);
\draw[gray!45] (0.200,2.252) -- (6.200,2.252);
\draw[gray!45] (0.200,2.815) -- (6.200,2.815);
\draw[gray!45] (0.200,3.377) -- (6.200,3.377);
\draw[gray!45] (0.200,3.940) -- (6.200,3.940);
\draw[gray!45] (-5.900,-2.252) -- (-2.000,4.503);
\draw[gray!45] (-5.250,-2.252) -- (-1.350,4.503);
\draw[gray!45] (-4.600,-2.252) -- (-0.700,4.503);
\draw[gray!45] (-3.950,-2.252) -- (-0.050,4.503);
\draw[gray!45] (-3.300,-2.252) -- (0.600,4.503);
\draw[gray!45] (-2.650,-2.252) -- (1.250,4.503);
\draw[gray!45] (-2.000,-2.252) -- (1.900,4.503);
\draw[gray!45] (-1.350,-2.252) -- (2.550,4.503);
\draw[gray!45] (-0.700,-2.252) -- (3.200,4.503);
\draw[gray!45] (-0.050,-2.252) -- (3.850,4.503);
\draw[gray!45] (0.600,-2.252) -- (4.500,4.503);
\draw[gray!45] (1.250,-2.252) -- (5.150,4.503);
\draw[gray!45] (1.900,-2.252) -- (5.800,4.503);
\draw[gray!45] (2.550,-2.252) -- (6.450,4.503);
\draw[gray!45] (3.200,-2.252) -- (7.100,4.503);
\draw[gray!45] (3.850,-2.252) -- (7.750,4.503);
\draw[gray!45] (4.500,-2.252) -- (8.400,4.503);
\draw[gray!45] (5.150,-2.252) -- (9.050,4.503);
\draw[gray!45] (5.800,-2.252) -- (9.700,4.503);
\draw[gray!45] (6.450,-2.252) -- (10.350,4.503);
\draw[gray!45] (7.100,-2.252) -- (11.000,4.503);
\draw[gray!45] (7.750,-2.252) -- (11.650,4.503);
\draw[gray!45] (8.400,-2.252) -- (12.300,4.503);
\draw[gray!45] (9.050,-2.252) -- (12.950,4.503);
\draw[gray!45] (9.700,-2.252) -- (13.600,4.503);
\draw[gray!45] (-3.300,-2.252) -- (-7.200,4.503);
\draw[gray!45] (-2.650,-2.252) -- (-6.550,4.503);
\draw[gray!45] (-2.000,-2.252) -- (-5.900,4.503);
\draw[gray!45] (-1.350,-2.252) -- (-5.250,4.503);
\draw[gray!45] (-0.700,-2.252) -- (-4.600,4.503);
\draw[gray!45] (-0.050,-2.252) -- (-3.950,4.503);
\draw[gray!45] (0.600,-2.252) -- (-3.300,4.503);
\draw[gray!45] (1.250,-2.252) -- (-2.650,4.503);
\draw[gray!45] (1.900,-2.252) -- (-2.000,4.503);
\draw[gray!45] (2.550,-2.252) -- (-1.350,4.503);
\draw[gray!45] (3.200,-2.252) -- (-0.700,4.503);
\draw[gray!45] (3.850,-2.252) -- (-0.050,4.503);
\draw[gray!45] (4.500,-2.252) -- (0.600,4.503);
\draw[gray!45] (5.150,-2.252) -- (1.250,4.503);
\draw[gray!45] (5.800,-2.252) -- (1.900,4.503);
\draw[gray!45] (6.450,-2.252) -- (2.550,4.503);
\draw[gray!45] (7.100,-2.252) -- (3.200,4.503);
\draw[gray!45] (7.750,-2.252) -- (3.850,4.503);
\draw[gray!45] (8.400,-2.252) -- (4.500,4.503);
\draw[gray!45] (9.050,-2.252) -- (5.150,4.503);
\draw[gray!45] (9.700,-2.252) -- (5.800,4.503);
\draw[gray!45] (10.350,-2.252) -- (6.450,4.503);
\draw[gray!45] (11.000,-2.252) -- (7.100,4.503);
\draw[gray!45] (11.650,-2.252) -- (7.750,4.503);
\draw[gray!45] (12.300,-2.252) -- (8.400,4.503);
\draw[densely dashed] (2.450,-0.350) circle (1.638);
\draw[very thick] (2.450,-0.350) -- (3.850,0.500);
\draw[thick,-{Latex[length=2mm]}] (3.850,0.500) -- (5.346,1.408);
\end{scope}
\fill (-3.950,-0.350) circle (1.8pt); \node[fill=white,inner sep=1pt,above right=2pt] at (-3.950,-0.350) {\footnotesize $x_-$};
\fill (2.450,-0.350) circle (1.8pt); \node[fill=white,inner sep=1pt,above left=2pt] at (2.450,-0.350) {\footnotesize $\op x_-$};
\fill (3.850,0.500) circle (1.8pt); \node[fill=white,inner sep=1pt,above left=2pt] at (3.850,0.500) {\footnotesize $x_+$};
\node[fill=white,inner sep=1pt,rotate=31.3] at (3.316,-0.199) {\footnotesize $d^*(x_+,x_-)$};
\draw[-{Latex[length=2mm]}] (-0.45,0.3) -- node[above] {\footnotesize $\op$} (0.45,0.3);
\node at (-3.20,-2.4) {\footnotesize $\Sigma_-$}; \node at (3.20,-2.4) {\footnotesize $\Sigma_+$};
\end{tikzpicture}
\caption{\emph{The metric codistance}, seen in a twin apartment $\Sigma=(\Sigma_+,\Sigma_-)$ that contains $x_+$ and $x_-$. It is the distance between $x_+$ and the point $\op x_-$ opposite $x_-$. The arrows are the canonical rays. They lead away from the opposite point of the other coordinate, and along them the codistance grows as fast as possible. On the dashed circle the codistance to $x_-$ is constant.}\label{fig:codist}
\end{figure}

Two points $x_+\in\Xp$ and $x_-\in\Xm$ lie in a common twin apartment $\Sigma=(\Sigma_+,\Sigma_-)$. Let $\op\colon\Sigma_-\to\Sigma_+$ be the opposition map. It is an isometry by Proposition~\ref{prop:twin}, since $\Gm$ is transitive on the twin apartments. The \emph{metric codistance} $d^*(x_+,x_-):=|x_+-\op x_-|$ does not depend on $\Sigma$ \cite[Lemma~1.2]{BGW09}, \cite[Lemma~2.2.2]{Wit12}. For $x=(x_+,x_-)\in X$ put
\[
h^*(x):=d^*(x_+,x_-).
\]
If $h^*(x)>0$, the ray in $\Sigma_+$ from $x_+$ pointing away from $\op x_-$ lies in every twin apartment containing $x_+$ and $x_-$ \cite[Lemma~2.2.3]{Wit12}, see also \cite[Proposition~1.4]{BGW09}, and similarly for $x_-$. These are the \emph{canonical rays} of $x$, see Figure~\ref{fig:codist}. Let $w_\pm(x)$ be their directions at $x_\pm$, and let $x^s$ be the point obtained by moving both coordinates a distance $s$ along them. Then $h^*(x^s)=h^*(x)+2s$.

A direction at a point of $X$ is a pair $a=(a_+,a_-)$ with speeds $|a_\pm|$, and $\angle$ is the Alexandrov angle in $X_\pm$. A term with $|a_\pm|=0$ is read as $0$.

\begin{lemma}[First variation]\label{lem:twfirst}
Let $\gamma=(\gamma_+,\gamma_-)$ be a pair of geodesics of constant speeds, starting at $x$ with direction $a$.
\begin{enumerate}[label=(\arabic*)]
\item For small $s\ge0$ we have $h^*(\gamma(s))=|\lambda+su|$, where $\lambda=x_+-\op x_-$ and $u=a_+-\op a_-$ are computed in a twin apartment containing initial segments of $\gamma_+$ and $\gamma_-$.
\item If $h^*(x)>0$, the right derivative of $h^*$ along $\gamma$ at $x$ is
\begin{equation}\label{eq:twfirst}
|a_+|\cos\angle(a_+,w_+(x))+|a_-|\cos\angle(a_-,w_-(x)).
\end{equation}
\item $h^*$ is $1$-Lipschitz in each variable and $\kappa$-Lipschitz on $X$.
\end{enumerate}
\end{lemma}

\begin{proof}
(1) An initial segment of $\gamma_\pm$ lies in a closed chamber $c_\pm$ containing $x_\pm$, and $c_+,c_-$ lie in a common twin apartment. (2) In this twin apartment $\lambda/|\lambda|=w_+(x)$ and $-\lambda/|\lambda|=\op w_-(x)$, so the derivative of $|\lambda+su|$ at $s=0$ is \eqref{eq:twfirst}; the angles are Alexandrov angles because the apartment contains the germs of $\gamma_\pm$ and the canonical rays. (3) By (1), applied in both directions, $h^*$ is continuous along $\gamma$, and by (1) and (2) its right derivative is at most $|a_+|+|a_-|$ everywhere.
\end{proof}

\begin{proposition}[Distance to sublevel sets]\label{prop:twdist}
For $R\ge0$ and $x\in X$, $d(x,\{h^*\le R\})=\frac1\kappa\max(0,h^*(x)-R)$. If $h^*(x)>0$, then inside $\Sigma_+\times\Sigma_-$, for any twin apartment $\Sigma$ containing $x_+$ and $x_-$, there is a geodesic from $x$ to $\{h^*=0\}$ along which $h^*$ decreases at the constant rate $\kappa$.
\end{proposition}

\begin{proof}
``$\ge$'' is Lemma~\ref{lem:twfirst}(3). In $\Sigma$ move $x_+$ towards $\op x_-$ and $x_-$ towards the point opposite $x_+$, each by $s\le h^*(x)/2$. This shortens $\lambda$ by $2s$ along a segment of length $\kappa s$.
\end{proof}

\subsection{Twin Busemann functions}\label{ss:twbus}
Let $\Sigma$ be a twin apartment and $e$ a unit vector in the direction space of $\Sigma_+$. Let $\xi_+\in\partial\Sigma_+$ be the point in direction $e$, and $\xi_-\in\partial\Sigma_-$ the point whose image under $\op$ is the direction $-e$. We call the pair $\zeta=(\xi_+,\xi_-)$ a \emph{twin-rational} direction. With unit-speed rays $c_\pm$ in $\Sigma_\pm$ towards $\xi_\pm$, put
\begin{equation}\label{eq:twmu}
\mu^*_y(\zeta):=\lim_{s\to\infty}\bigl[d^*(c_+(s),c_-(s))-d(y_+,c_+(s))-d(y_-,c_-(s))\bigr].
\end{equation}
With $\lambda_0=c_+(0)-\op c_-(0)$ we have $d^*(c_+(s),c_-(s))=|\lambda_0+2se|=2s+\langle e,\lambda_0\rangle+O(1/s)$, so the limit exists and
\begin{equation}\label{eq:twbus}
\mu^*_y(\zeta)=-\beta_{\xi_+}(y_+)-\beta_{\xi_-}(y_-)+\langle e,\lambda_0\rangle ,
\end{equation}
with the Busemann functions normalized at $c_\pm(0)$. For $y_\pm\in\Sigma_\pm$ this is $\langle e,y_+-\op y_-\rangle$. If $h^*(b)>0$, the end points of the canonical rays of $b$ form a twin-rational direction, the \emph{canonical direction} of $b$.

\begin{proposition}[Maximality]\label{prop:twmax}
For every $y\in X$ we have $h^*(y)=\max_\zeta\mu^*_y(\zeta)$ over all twin-rational $\zeta$, and if $h^*(y)>0$ the maximum is attained at the canonical direction of $y$. Moreover, $\mu^*_y(\zeta)$ does not depend on the choice of $\Sigma$ in \eqref{eq:twmu}.
\end{proposition}

\begin{proof}
By Lemma~\ref{lem:twfirst}(3) the bracket in \eqref{eq:twmu} is at most $d^*(y_+,y_-)$ for every $s$. If $h^*(y)>0$ and $c_\pm$ are the canonical rays of $y$, the bracket is $h^*(y)+2s-s-s$. If $h^*(y)=0$, then $\mu^*_y(\zeta)=\langle e,0\rangle=0$ for the directions of a twin apartment containing $y_\pm$. If $\Sigma$ and $\Sigma'$ both define $\zeta$, the two functions differ by a constant by \eqref{eq:twbus}. In $\Sigma$ there are points $y$ with $y_+-\op y_-$ a positive multiple of $e$; there the function defined by $\Sigma$ equals $h^*$ and the one defined by $\Sigma'$ is at most $h^*$. By symmetry the constant is $0$.
\end{proof}

\subsection{Equality with the Kempf--Rousseau height}\label{ss:twkempf}
A \emph{$K$-rational} direction is a point of the spherical building $\Delta_K$ of $\bG$ over $K$, viewed as a pair of points of $\partial\Xp$ and $\partial\Xm$.

\begin{proposition}\label{prop:twrat}
The twin-rational directions are exactly the $K$-rational directions. Hence $h^*(y)=\max_\zeta\mu^*_y(\zeta)$ over all $K$-rational $\zeta$.
\end{proposition}

\begin{proof}
For a cocharacter $\nu$ of $\bA_0$ the element $\nu(t)$ translates $\Sigma_{0,+}$ by $-\nu\log q$ and $\Sigma_{0,-}$ by $\nu\log q$, and these translations correspond to each other under $\op$. The point of $\Delta_K$ defined by $\nu$ is, at both places and with the same sign, the limit of the translations by negative powers of $\nu(\varpi_\pm)$, where $\varpi_+=t$ and $\varpi_-=t^{-1}$. So its two images are opposite to each other under $\op$, as required in \S\ref{ss:twbus}. By continuity the same holds for real cocharacters, and the directions of $\Sigma_0$ are exactly the points of the apartment of $\bA_0$ in $\Delta_K$.

As $\Gm$ is transitive on twin apartments and preserves $\Delta_K$, every twin-rational direction is $K$-rational. For the converse it suffices that $\Gm$ is transitive on $(\bG/\bB)(K)$, since every point of $\Delta_K$ belongs to a Borel subgroup over $K$. As $\bG/\bB$ is projective and $A:=\Fq[t,t^{-1}]$ is a Dedekind domain, $(\bG/\bB)(K)=(\bG/\bB)(A)$ by the valuative criterion of properness, and the $\Gm$-orbits on this set inject into the \'etale cohomology $H^1(A,\bB)$. The map $H^1(A,\bB)\to H^1(A,\bT)$ is injective: the unipotent radical and its twisted forms have filtrations by vector bundles, whose $H^1$ vanishes on the affine scheme $\operatorname{Spec}A$. As $\bT$ is a product of tori $R_{\F_{Q'}/\Fq}\mathbb G_m$, $H^1(A,\bT)$ is, by Shapiro's lemma, a product of groups $\Pic(\F_{Q'}[t,t^{-1}])=0$. The last claim is Proposition~\ref{prop:twmax}.
\end{proof}

\begin{theorem}\label{thm:twequal}
We have $h^*(y)=h(y)$ and $\mu^*_y(\zeta)=\mu_y(\zeta)$ for every $y\in X$ and every rational point $\zeta$ with $|\zeta|=1$. If $h(y)>0$, the canonical direction of $y$ is the Kempf--Rousseau center $\zeta^*(y)$.
\end{theorem}

\begin{proof}
\emph{The correction $x$ of Proposition~\ref{prop:mu} vanishes.} Every element of $W_0$ is represented by an element $n$ of $N_\bG(\bA_0)(\Fq)$ \cite[Section~5]{BT65}. It fixes the base points at all places. So $c(n)=0$ for all these $n$, and $x=0$. Hence $\mu_o([1,\lambda])=0$ for all $\lambda$.

\emph{Equality for $g=1$.} By Proposition~\ref{prop:twin} $\op o_-=o_+$. So by \eqref{eq:twbus} $\mu^*_o([1,\lambda])=0$ for $|\lambda|=1$. By Proposition~\ref{prop:twrat} and its proof $\mu^*(\zeta)$ and $\mu(\zeta)$ are, up to a constant, both the negative sum of the Busemann functions of the two components of $\xi_\zeta$. For $\zeta=[1,\lambda]$ they agree at $o$, so they agree on $X$.

\emph{Equality in general.} Both functions are equivariant under $\Gm$, and every rational point is of the form $\gamma[1,\lambda]$ with $\gamma\in\Gm$, since $\Gm$ is transitive on the Borel subgroups over $K$. The first two claims follow with Proposition~\ref{prop:twmax}, and the last one from the uniqueness in Proposition~\ref{prop:center}.
\end{proof}

The theorem also covers the groups $\bG(\Fq[t])$ of \cite{BGW09}.

\begin{corollary}\label{cor:fqt}
Let $S=\{\infty\}$, so that $\Gm=\bG(\Fq[t])$ acts on $\Xm$. The Kempf--Rousseau height of $y_-\in\Xm$ is the metric codistance $d^*(o_+,y_-)$ to the special vertex $o_+\in\Xp$.
\end{corollary}
\begin{proof}
On $X_\A$ the functions $\mu_y(\zeta)$ and $h$ are defined by sums over all places, with base points that do not depend on $S$. The set $S$ only determines how $X$ is embedded in $X_\A$. For $S=\{\infty\}$ the point $y_-$ corresponds to the family with the component $o_v$ at every place $v\ne\infty$. For $S=\{0,\infty\}$ the point $(o_+,y_-)$ corresponds to the same family. Apply Theorem~\ref{thm:twequal}.
\end{proof}

\subsection{Comparison with the split group}
The next proposition computes the Kempf--Rousseau height of $\bG$ from the twin building of the split group.

\begin{proposition}[Galois descent]\label{prop:galois}
Let $\bG$ be as in \S\ref{ss:twset}, and suppose that $\bG$ splits over $\F_Q$ with $Q=q^n$. Put $K':=\F_Q(t)$, let $X'_\pm$ be the buildings of $\bG$ over $\F_Q(\!(t^{\pm1})\!)$, and let $h'$ be the Kempf--Rousseau height on $X'_+\times X'_-$ for $\bG$ over $K'$ and $S=\{0,\infty\}$. Then
\[
h=\tfrac1n\,h'\quad\text{on }\Xp\times\Xm\subseteq X'_+\times X'_- .
\]
So $h$ is $\frac1n$ times the restriction of the metric codistance of the twin building of the split group.
\end{proposition}
\begin{proof}
Let $\Theta:=\mathrm{Gal}(K'/K)$. There is exactly one place of $K'$ above $0$ and one above $\infty$, and both are unramified of degree $n$. So $\Xp$ and $\Xm$ embed into $X'_+$ and $X'_-$ as the sets of points fixed by $\Theta$ \cite[\S2.6]{Tit79}. The base points correspond to each other at all places.

\emph{Comparison of degrees.} The form \eqref{eq:form} does not change under field extensions. Let $w$ be a place of $K'$ above $v$ of local degree $n_w$. Then $|x|_w=|x|_v^{n_w}$ for $x\in K_v$, so the embedding of buildings multiplies the translation vectors, the metric and the functions $b_{\lambda,v}$ by $n_w$. For every $v$ the numbers $n_w$ add up to $n$. The corrections $x$ of Proposition~\ref{prop:mu} vanish for $K$ and for $K'$ by the first step of the proof of Theorem~\ref{thm:twequal}. Hence the degree $\mu'$ over $K'$ satisfies $\mu'_y(\zeta)=n\,\mu_y(\zeta)$ for $K$-rational $\zeta$ and $y\in\Xp\times\Xm$. In particular $h'\ge n\,h$ on $\Xp\times\Xm$.

\emph{Galois equivariance of $\mu'$.} The torus $\bT$ of \S\ref{ss:twset} splits over $\F_Q$. We use it as the maximal split torus over $K'$ in the definition of $\mu'$. An element $\sigma\in\Theta$ acts on $\bG(K')$ and on $X_*(\bT)\tensor\R$. It maps $\bP_\lambda$ to $\bP_{\sigma\lambda}$ and preserves the normalizer of $\bT$, so $\sigma[g,\lambda]:=[\sigma g,\sigma\lambda]$ is well defined. It preserves \eqref{eq:form}, because it permutes the weight spaces of $\bT$. For every place $w$ of $K'$ it induces an isomorphism $\bG(K'_w)\to\bG(K'_{\sigma w})$ that preserves $\bT$ and maps the stabilizer of the base point $o_w$ to that of $o_{\sigma w}$, as $\bG$ is defined over $\Fq$. So it induces an isometry of the buildings that maps $o_w$ to $o_{\sigma w}$ and $o_w+t\lambda$ to $o_{\sigma w}+t\,\sigma\lambda$, and $b_{\sigma\lambda,\sigma w}(\sigma y)=b_{\lambda,w}(y)$. As the correction $x$ vanishes, summation over all $w$ in \eqref{eq:mu} gives $\mu'_{\sigma y}(\sigma\zeta)=\mu'_y(\zeta)$.

\emph{The center is $K$-rational.} Let $y\in\Xp\times\Xm$. If $h'(y)=0$, then $h(y)=0$. If $h'(y)>0$, the center $\zeta'$ of $y$ over $K'$ is unique by Proposition~\ref{prop:center}. Since $\mu'$ is equivariant under $\Theta$, $|\sigma\zeta'|=|\zeta'|$ and $y$ is fixed, $\zeta'$ is fixed. So its parabolic subgroup is defined over $K$ and has a Levi subgroup $\bM$ over $K$. In the center of $\bM$ the point $\zeta'$ is represented by exactly one real cocharacter. It is fixed by $\Theta$, so it lies in the span of the cocharacters that are defined over $K$. The maximal $K$-split torus in the center of $\bM$ is conjugate under $\bG(K)$ to a subtorus of $\bA_0$. So $\zeta'$ is a $K$-rational point, and $h'(y)=\mu'_y(\zeta')=n\,\mu_y(\zeta')\le n\,h(y)$.

The last claim is Theorem~\ref{thm:twequal} for the split group over $\F_Q$.
\end{proof}

The same argument applies to the unitary forms in \S\ref{ss:results}. We use the notation from there. Let $K'=\F_{q^2}(t)$, let $X'_\pm$ be the buildings of $\mathbf H$ over $\F_{q^2}(\!(t^{\pm1})\!)$ with base points $o_\pm$, and let $d^*$ be the metric codistance on $X'_+\times X'_-$. The automorphism $\theta(A):=\sigma(A)^{-\mathsf T}$ of $\mathbf H(K')$ extends to an isomorphism $\mathbf H(\F_{q^2}(\!(t)\!))\to\mathbf H(\F_{q^2}(\!(t^{-1})\!))$. It induces an isometry $\theta\colon X'_+\to X'_-$ with $\theta(o_+)=o_-$. As $K_s\cong\F_{q^2}(\!(t)\!)$, we have $X=X'_+$.

\begin{proposition}[Unitary forms]\label{prop:flip}
For the unitary forms in \S\ref{ss:results} the Kempf--Rousseau height is
\[
h(x)=\tfrac12\,d^*(x,\theta(x)),\qquad x\in X=X'_+ .
\]
\end{proposition}
\begin{proof}
The group $\bG$ is defined over $\Fq$: it is the form of $\mathbf H$ with the Frobenius map $A\mapsto(A^{(q)})^{-\mathsf T}$, where $A^{(q)}$ has the entries $a_{ij}^q$. The extension $K'=K\F_{q^2}$ of $K$ has the Galois group $\Theta=\{1,\sigma\}$, and $\sigma$ acts on $\bG(K')=\mathbf H(K')$ as $\theta$. The places of $K'$ above $s$ are $0$ and $\infty$, both of local degree $1$. So the building $X$ of $\bG(K_s)$ embeds into $X'_+\times X'_-$ as the set $\{(x,\theta(x))\}$ of fixed points of $\Theta$, and the base points correspond to each other at all places.

Now the proof of Proposition~\ref{prop:galois} applies, with the degree $2$ of $K'$ over $K$ in place of $n$. For every place $v$ of $K$ the local degrees of the places above $v$ add up to $2$. The corrections $x$ of Proposition~\ref{prop:mu} vanish for $K$ and for $K'$, because $W_0$ is represented in $\bG(\Fq)$. So $\mu'_{(x,\theta(x))}(\zeta)=2\mu_x(\zeta)$ for $K$-rational $\zeta$, and the center of $(x,\theta(x))$ over $K'$ is fixed by $\Theta$, hence $K$-rational. This gives $2h(x)=h'(x,\theta(x))$, where $h'$ is the Kempf--Rousseau height of $\mathbf H$ over $K'$ for the places $0$ and $\infty$. By Theorem~\ref{thm:twequal} for $\mathbf H$ over $\F_{q^2}$, $h'=d^*$.
\end{proof}

\subsection{Remarks}
Up to exchanging the two halves, the function of Corollary~\ref{cor:fqt} is the Morse function with which \cite[Section~1]{BGW09} begins, for a special vertex as reference point.

By Theorem~\ref{thm:twequal} the results of Section~\ref{sec:height} hold for the codistance. In particular Lemma~\ref{lem:P}(1), with $\kappa^2/2=1$, says that $h^*(y)\le\mu^*_y(\zeta)+d(y,b)^2/h^*(b)$ for the canonical direction $\zeta$ of $b$. The constant is optimal for $r\ge2$: if $b_+$ and $b_-$ are moved in a twin apartment by $d/\sqrt2$ each, orthogonally to $\lambda=b_+-\op b_-$ and so that the displacements of $\lambda$ add up, then with $H=|\lambda|$ we have $h^*=\sqrt{H^2+2d^2}=H+d^2/H+O(d^4/H^3)$, while $\mu^*(\zeta)$ remains equal to $H$. By Proposition~\ref{prop:twdist} the height is exactly $\kappa$ times the distance to the set of pairs of opposite points.

For $\bG=\SL_n$ and a vertex $y\in G.o$ the vector $y_+-\op y_-$ is, up to the order of its entries and the factor $\log q$, the splitting type of the vector bundle $E_y$ of Example~\ref{ex:SLn}, and the canonical rays point to its Harder--Narasimhan flag, weighted by the slopes.

\section{Undistorted in every ambient space, after Basso, Wenger and Young}\label{sec:ambient}

Part~(b) of the Main Theorem compares fillings in $\Lm$ with fillings in $X$. A theorem of Basso, Wenger and Young \cite{BWY} allows to replace $X$ by an arbitrary space. It is stated for integral currents. For a complete metric space $Y$ let $\mathbf I_m(Y)$ be the group of integral $m$-currents in the sense of Ambrosio and Kirchheim \cite{AK00}, and let $\mathbf M$ be the mass. Every Lipschitz chain gives an integral current. For a cycle $T\in\mathbf I_m(Y)$, that is, $\partial T=0$, and $T(1)=0$ if $m=0$, let $\operatorname{Fillvol}_Y(T)$ be the infimum of $\mathbf M(S)$ over all $S\in\mathbf I_{m+1}(Y)$ with $\partial S=T$.

\begin{theorem}\label{thm:ambient}
Let $k\ge2$, and let $Z\subset X$ be the set of Theorem~\ref{thm:thick}, for any $S$ and with the metric of $X$. There is a constant $C$ such that the following hold.
\begin{enumerate}[label=(\arabic*)]
\item For $1\le m\le k-2$ every cycle $T\in\mathbf I_m(Z)$ satisfies $\operatorname{Fillvol}_Z(T)\le C\,\mathbf M(T)^{(m+1)/m}$.
\item Let $Y$ be any complete metric space that contains $Z$ isometrically. For $0\le m\le k-2$ every cycle $T\in\mathbf I_m(Z)$ satisfies $\operatorname{Fillvol}_Z(T)\le C\operatorname{Fillvol}_Y(T)$. The constant does not depend on $Y$.
\item For $0\le m\le k-2$ every cycle $T\in\mathbf I_m(Z)$ with bounded support has a filling $S\in\mathbf I_{m+1}(Z)$ with
\[
\mathbf M(S)\le C\diam(\operatorname{spt}T)\,\mathbf M(T),\qquad\diam(\operatorname{spt}S)\le C\diam(\operatorname{spt}T).
\]
\end{enumerate}
\end{theorem}

In (2) one may take for $Y$ the space of bounded functions on $Z$, so $\operatorname{Fillvol}_Z(T)$ is comparable to the smallest filling volume of $T$ in any space, the absolute filling volume of Gromov. In (3) the diameter of the filling is controlled as well; Corollary~\ref{cor:fill} says nothing about it.

\begin{proof}
\emph{The hypotheses on $Z$.} As a closed subset of $X$ the space $Z$ is complete and proper, and as a subset of $X$ it has finite Assouad--Nagata dimension. It is quasiconvex: for $x,y\in Z$ Theorem~\ref{thm:thick}(3) with $i=1$ and $M=d(x,y)$ gives a path in $Z$ from $x$ to $y$ of length at most $C\,d(x,y)$.

\emph{Proof of (1) for compact support.} Let $1\le m\le k-2$, $n:=m+1\le k-1$, and let $T\in\mathbf I_m(Z)$ be a cycle with compact support. As $X$ is a proper $\mathrm{CAT}(0)$ space, it satisfies euclidean isoperimetric inequalities for integral currents \cite{Wen05}, and $T$ has a filling $S\in\mathbf I_n(X)$ of minimal mass with compact support. Indeed, by \cite[Lemma~3.7]{BWY} there is a minimizing sequence with supports in one ball, and the compactness and closure theorems of \cite{AK00} give a limit. So $\mathbf M(S)\le C\,\mathbf M(T)^{n/m}$. By minimality and the isoperimetric inequality for slices we have $\|S\|(B(x,r))\ge cr^n$ for $x\in\operatorname{spt}S$ and $r\le d(x,\operatorname{spt}T)$.

Put $u:=d(\cdot,Z)$. Let $E_r:=\{x\in\operatorname{spt}S:u(x)\ge r\}$ for $r>0$. These points have distance at least $r$ from $\operatorname{spt}T\subseteq Z$. For $\delta<r$ choose a maximal $2\delta$-separated subset of $E_r$. The balls of radius $\delta$ around its points are disjoint, so their number is at most $C\delta^{-n}\mathbf M(S)$, and the balls of radius $2\delta$ cover $E_r$. Hence $E_r$ is compact with $\Hm^n(E_r)<\infty$.

By Lemma~\ref{lem:single} the sets $Z_T=Z$ form a filling datum of rank $k-1$, with $Z_{T'}=Z$. Let $a$ and $\rho$ be as in the proof of Theorem~\ref{thm:maps}. They do not depend on the compact set. The proof works for every finite Borel measure in place of $\nu_2$: the map $f$ enters only through the second claim of Lemma~\ref{lem:mass}, which we shall replace by \cite[Lemma~3.3]{BWY}. Fix $r<a$ and carry out this proof for $E:=E_r$, with $\nu_1=\Hm^n|_{E_r}$ and with the restriction of $\|S\|$ to $E_r$ as $\nu_2$. Where $u\le a$ the parameter $\lambda$ vanishes, so there the resulting map $\Phi\colon E_r\to Z$ is equal to $\rho$. Therefore $\Phi$ and $\rho|_{\{u\le a\}}$ together define a map $\hat\Phi\colon\operatorname{spt}S\to Z$. It is locally Lipschitz on a compact set, hence Lipschitz, and it is the identity on $\operatorname{spt}S\cap Z$. So $\hat\Phi_\#S\in\mathbf I_n(Z)$ has boundary $\hat\Phi_\#T=T$. The mass of $\hat\Phi_\#S$ is at most the integral of the $n$-th power of the pointwise Lipschitz constant of $\hat\Phi$ with respect to $\|S\|$ \cite[Lemma~3.3]{BWY}. On $\{u\le a\}$ this constant is bounded. On $E_r$ the last estimate in the proof of Theorem~\ref{thm:maps}, for $i=2$, bounds the integral by $C\nu_2(E_r)$. Together $\mathbf M(\hat\Phi_\#S)\le C\,\mathbf M(S)\le C'\mathbf M(T)^{n/m}$.

\emph{Proof of (1) in general.} Let $T\in\mathbf I_m(Z)$ be a cycle with $\mathbf M(T)>0$, and let $\varepsilon>0$. For suitable large $R$ the current $T$ restricted to a ball $B(o,R)$ is integral, the mass outside is at most $\varepsilon$, and the boundary of the restriction, a slice, is a cycle with compact support and mass at most $\varepsilon$. For $m=1$ its mass is an integer, so it vanishes for $\varepsilon<1$. For $m\ge2$ it has a filling in $Z$ of mass at most $C\varepsilon^{m/(m-1)}$ with compact support, by the case already proved in dimension $m-1$; the filling constructed there has compact support. So $T=T_1+T'$ with cycles in $Z$, where $T_1$ has compact support, $\mathbf M(T_1)\le\mathbf M(T)+C\varepsilon$ and $\mathbf M(T')\le C\varepsilon$. Repeat this with $T'$ and with numbers $\varepsilon$ that decrease geometrically. We get $T=\sum_jT_j$ with compact supports. The fillings of the $T_j$ have masses at most $C\,\mathbf M(T_j)^{(m+1)/m}$, so their sum converges in mass to an integral current in $Z$ that fills $T$. If the first $\varepsilon$ is small compared to $\mathbf M(T)$, its mass is at most $C\,\mathbf M(T)^{(m+1)/m}$.

\emph{Proof of (2) and (3).} By (1) and the first paragraph $Z$ is a complete quasiconvex space of finite Nagata dimension with euclidean isoperimetric inequalities up to dimension $k-2$; for $k=2$ this last condition is empty. So (2) is \cite[Theorem~1.1]{BWY}, and (3) is \cite[Corollary~5.2]{BWY}, both with $k-2$ in place of $k$.
\end{proof}

\begin{remark}\label{rem:ambient}
(1) There is another way. By Corollary~\ref{cor:lipconn} $Z$ is Lipschitz $(k-2)$-connected, and this is also sufficient for \cite[Theorem~1.1 and Corollaries~1.2 and~5.2]{BWY}. So for integral currents we get the euclidean inequalities and part~(b) of the Main Theorem without Section~\ref{sec:linear}. Moreover every current in $\mathbf I_{k-1}(Z)$ is then a limit, in total mass, of Lipschitz chains in $Z$ \cite[Corollary~1.5]{BWY}.

(2) The number $k-2$ is optimal: for $Y=X$ and $Z\supseteq X_{T_0}$, with $T_0$ as in Proposition~\ref{prop:deepspheres}, statement (2) of the theorem is false for $m=k-1$. The spheres $a_L$ there have fillings in $X$ of mass at most $L^C$. If $S$ contains an archimedean place, the proof of Theorem~\ref{thm:dimk}(2) also applies to integral currents, and every filling in $Z$ has mass at least $e^{cL}$. If not, let $\gamma\in\mathbf I_k(Z)$ be a filling of $a_L$, and let $D$ and $\beta$ be as in the proof of Theorem~\ref{thm:dimk}. Then $D+\beta-\gamma$ is a cycle in $\mathbf I_k(X)$, so it has a filling in $\mathbf I_{k+1}(X)$. This group is zero, because $\dim X=k$. So $D+\beta-\gamma=0$. But near $x$ this current is equal to $D\ne0$, a contradiction. So $a_L$ has no filling in $Z$ at all.

(3) The support of the filling is controlled in (2), too. If $T$ has a filling $S$ in $Y$ whose support lies in the $\eta$-neighborhood of $\operatorname{spt}T$, then it has one in $Z$ with mass at most $C\,\mathbf M(S)$ and support in the $C\eta$-neighborhood \cite[Theorem~5.3]{BWY}.

(4) Theorem~1.1 of \cite{BWY} generalizes \cite[Theorem~1.3]{You14}, where $Y$ has finite Nagata dimension. The introduction of \cite{BWY} names the conjecture of Bux and Wortman among the reasons why this kind of distortion is studied.
\end{remark}
\section*{Glossary}
Terms that are used in more than one section. The last column refers to the definition or to the place where the term is explained.

{\footnotesize\setlength{\parindent}{0pt}
\begin{longtable}{@{}>{\raggedright\arraybackslash}p{0.23\textwidth}>{\raggedright\arraybackslash}p{0.57\textwidth}>{\raggedright\arraybackslash}p{0.15\textwidth}@{}}
apartment&maximal flat of $X$, in a symmetric space as well as in a building&\S\ref{ss:metric}\\
approximate group&symmetric set $\Lm\ni1$ with $\Lm\Lm\subseteq\Lm\Phi$ for a finite set $\Phi$&\S\ref{ss:base}\\
approximate lattice&discrete approximate subgroup of finite covolume&\S\ref{ss:applat}\\
Assouad--Nagata dimension&least $n$ such that at every scale $s$ there is a cover by sets of diameter $\lesssim s$ of which every set of diameter $s$ meets at most $n+1$&after Def.~\ref{def:datum}\\
asymptotic cone&limit of the space seen from farther and farther away&Section~\ref{sec:acones}\\
Busemann function, horosphere, horoball&distance to a point at infinity, suitably normalized; its level sets; its sublevel sets&\S\ref{ss:rays}\\
chamber, type, opposite&maximal simplex of the spherical building $\partial X$; position of a point in the model chamber; antipodal in a common apartment&\S\S\ref{ss:infnot}, \ref{ss:cones}\\
coarse equivalence, quasi-isometry&map that distorts large distances in a controlled, or in an affine way, and is almost onto&\S\ref{ss:rank}\\
commensurable&equal up to finite index, or up to finitely many translates&\S\ref{ss:base}\\
cut point&point whose complement is not path-connected&\S\ref{ss:results}\\
Dehn function&largest area needed to fill a loop of given length by a disc&Def.~\ref{def:coarsefv}\\
descent&lowering a filling step by step into a fixed sublevel set&Section~\ref{sec:descent}\\
distortion dimension&largest $d$ such that spheres of dimension less than $d$ near the orbit can be filled near the orbit as well as in $X$&\S\ref{ss:results}\\
divergence&length of paths that avoid a large ball&\S\ref{ss:results}\\
essentially $n$-connected&every member of a filtration lies in a larger one in which its homotopy groups up to dimension $n$ die&\S\ref{ss:rank}\\
filling datum&a space with a family of subsets to which Theorem~\ref{thm:maps} applies&Def.~\ref{def:datum}\\
filling function; euclidean&largest filling volume $\FV^{m+1}(V)$ of an $m$-cycle of volume $V$; of order $V^{(m+1)/m}$&Def.~\ref{def:coarsefv}\\
global field&number field, or function field of a curve over a finite field&\S\ref{ss:places}\\
$K$-rank, $K$-isotropic&dimension of a maximal $K$-split torus; of positive $K$-rank&\S\ref{ss:places}\\
Kempf--Rousseau height, center&largest degree of a rational point of length one at $y$, or $0$ if this is negative; the unique point that attains it&\S\ref{ss:center}\\
Lipschitz $n$-connected&$M$-Lipschitz spheres of dimension at most $n$ bound $CM$-Lipschitz balls&\S\ref{ss:complements}\\
missing place, window&archimedean place outside $S$; compact set that bounds the components there&\S\S\ref{ss:places}, \ref{ss:base}\\
rational point, rational flat&point of the spherical building of $\bG$ over $K$, with a length; cone over an apartment of that building&\S\ref{ss:degree}\\
slope one&all components of the point at infinity have the same length&\S\ref{ss:degree}\\
twin building, metric codistance&pair of buildings with an opposition relation between them; a distance from being opposite&\S\ref{ss:twset}\\
type $F_n$, type $FP_n$&there is a classifying space with finite $n$-skeleton; the trivial module has a projective resolution that is finitely generated up to degree $n$&\S\ref{ss:rank}\\
undistorted&the word metric is equivalent to the metric of $X$&\S\ref{ss:dist}\\
Vietoris--Rips complex&simplicial complex whose simplices are the finite sets of bounded diameter&\S\ref{ss:rank}\\
\end{longtable}}

\section*{Index of notation}

{\footnotesize\setlength{\parindent}{0pt}
\begin{longtable}{@{}>{\raggedright\arraybackslash}p{0.20\textwidth}>{\raggedright\arraybackslash}p{0.60\textwidth}>{\raggedright\arraybackslash}p{0.15\textwidth}@{}}
\multicolumn{3}{@{}l}{\emph{Groups, places and spaces}}\\[2pt]
$K$, $S$, $V_\infty$&global field, finite set of places, set of archimedean places&\S\ref{ss:places}\\
$S^+$, $S^\flat$&$S\cup V_\infty$, and the missing places $S^+\smallsetminus S$; the signs $^+$ and $^\flat$ are used in the same way for groups, spaces and points&\S\ref{ss:places}\\
$\bG$, $r_v$, $k$&the $K$-group, its rank over $K_v$, and $\sum_{v\in S}r_v$&\S\ref{ss:places}\\
$\bA_0$, $V$, $W_0$&maximal $K$-split torus, $X_*(\bA_0)\tensor\R$, relative Weyl group&\S\ref{ss:places}\\
$\bP_0$, $\bM_0$, $\bN_0$, $\Cw$&minimal parabolic $K$-subgroup, centralizer of $\bA_0$, unipotent radical, closed Weyl chamber in $V$&\S\ref{ss:places}\\
$(\cdot,\cdot)$, $H_v(a)$&the scalar product \eqref{eq:form}, and the translation vector of $a\in\bA_v(K_v)$&\S\ref{ss:metric}\\
$X$, $\Xinf$, $\Xf$, $\dT$&the space, its symmetric and its building factor, angular metric on $\partial X$&\S\ref{ss:metric}\\
$o$, $U$, $U_v$&base point and its stabilizers; $g.o$ is the image of $o$ under $g$&\S\ref{ss:base}\\
$\Gm$, $\Lm$, $\mathsf W$&$S^+$-arithmetic group; the group $\Gm$ or the approximate group with window $\mathsf W$&\S\ref{ss:base}\\
$X_\A$&families of points in all $X_v$, almost all equal to $o_v$&\S\ref{ss:base}\\[5pt]
\multicolumn{3}{@{}l}{\emph{The height}}\\[2pt]
$\bP_\lambda$, $\chi_\lambda$, $b_{\lambda,v}$&parabolic subgroup, character and Busemann function of $\lambda\in V$&\S\ref{ss:busemann}\\
$\zeta=[g,\lambda]$, $\angle(\zeta,\zeta')$&rational point, and the angle in a rational flat&\S\ref{ss:degree}\\
$\mu_y(\zeta)$, $\mu(\zeta)$&degree of $\zeta$ at $y$, and the function $y\mapsto\mu_y(\zeta)$&\eqref{eq:mu}\\
$\kappa$, $\xi_\zeta$&$\sqrt{|S|}$, and the point of $\partial X$ given by $\zeta$&\S\ref{ss:degree}\\
$h$, $X_T$, $\zeta^*(y)$&Kempf--Rousseau height, set $\{h\le T\}$, Kempf--Rousseau center&\S\ref{ss:center}\\
$H_g(y)$&vector in $V$ with $\mu_y([g,\lambda])=(\lambda,H_g(y))$ for $\lambda\in\Cw$&\eqref{eq:Hg}\\[5pt]
\multicolumn{3}{@{}l}{\emph{Geometry at infinity and random maps}}\\[2pt]
$A$, $P$, $N$, $Z(A)$, $W$&products over $v\in S$ of the local groups, Weyl group of $\partial X$&\S\ref{ss:infnot}\\
$E_0$, $z$, $\zst$, $\Fl$&standard apartment, two opposite chambers of its boundary, set $G/P$ of chambers&\S\ref{ss:infnot}\\
$m_w(b,c)$&chamber in the apartment of $b$ and $c$&\S\ref{ss:infnot}\\
$Q$, $Q_1$, $Q_2$&compact sets of chambers&Lemma~\ref{lem:pair}\\
$\Sk(\Ve)$, $(t,\psi)_\delta$&$(k-1)$-skeleton of the full simplex on $\Ve$, cone coordinates in $\delta$&\S\ref{ss:cones}\\
$P_D$, $b_D$, $\zeta(x)$&cone map to $\partial X$, its chambers, its type&Prop.~\ref{prop:cones}\\
$\Ve_T$&points of $G.o$ of height at most $T$&\S\ref{ss:cutpoints}\\
$\rr_c$, $S_{y,c}(w)$&Iwasawa coordinate and sector for the chamber $c$&\S\ref{ss:linflow}\\
$e_x(\xi,t)$, $e_x(c,\zeta,t)$&point at distance $t$ on a ray from $x$&\S\ref{ss:rays}, Lemma~\ref{lem:avoid}\\
$U_{v,j}$, $U_j$, $\Xi_v$, $\|F\|_{(l)}$&congruence subgroups, Harish-Chandra function, Sobolev norm&\S\ref{ss:mc}\\[5pt]
\multicolumn{3}{@{}l}{\emph{Chains and fillings}}\\[2pt]
$\mass$, $\vol_n$, $\Hm^n$&mass of a chain, volume of a map, Hausdorff measure&\S\S\ref{ss:chains}, \ref{ss:linres}\\
$g_\#$, $\FV_\Xi(\alpha)$&push-forward of chains, filling volume of a cycle&\S\ref{ss:chains}\\
(QC), (FF), (Iso), (Cone)&the four standard tools&\S\ref{ss:chains}\\
$\operatorname{VR}_r(\Xi)$&Vietoris--Rips complex&\S\ref{ss:rank}\\
$\FV^{m+1}_\Lm$, $\preceq$, $\approx$&filling function at a fixed scale, comparison of functions&Def.~\ref{def:coarsefv}\\
$\Xi_\omega$, $h_\omega$&asymptotic cone, and the height on $X_\omega$&Section~\ref{sec:acones}\\
$\kmin$, $\hat X$&smallest $k_i$, and the space of a reductive group&Section~\ref{sec:reductive}\\
$a\lesssim b$, $a\approx b$&inequalities up to a constant&\S\ref{ss:conv}\\
\end{longtable}}

\end{document}